\documentclass[11pt]{article} 
\usepackage{graphicx}
	
\usepackage[T1]{fontenc}
\usepackage{newpxtext,newpxmath}

\usepackage{amsmath}
	\usepackage{accents}
	\usepackage{stmaryrd}
	\usepackage{leftindex}
	\numberwithin{equation}{subsection}
\usepackage{adjustbox}
\usepackage{mathtools}
\usepackage{enumitem}
\usepackage{authblk}
\usepackage{geometry}
\usepackage{amssymb}
\usepackage{amsfonts}
\DeclareSymbolFont{largesymbolsbold}{OMX}{cmex}{bx}{n}
\DeclareMathDelimiter{(}{\mathopen}{operators}{"28}{largesymbolsbold}{"00}
\DeclareMathDelimiter{)}{\mathclose}{operators}{"29}{largesymbolsbold}{"01}
\usepackage{mathrsfs}
\usepackage{multirow}
\usepackage{ytableau}
\usepackage{tikz}
\usetikzlibrary{arrows,positioning, calc} 
\tikzset{
>=stealth',
punkt/.style={
	rectangle,
	rounded corners,
	draw=black, very thick,
	text width=6.5em,
	minimum height=2em,
	text centered
},
pil/.style={
	->,
	thick,
	   line width=1.5pt,
	shorten <=2pt,
	shorten >=2pt,
	   >=stealth,
}
}
\usepackage{dynkin-diagrams}
\usepackage{quiver}
\usetikzlibrary{matrix,arrows,decorations.pathmorphing}
\usepackage{setspace}

\usepackage{xcolor}

\usepackage{titlesec}
	\titleformat*{\section}{\centering\Large\bfseries}
	\titleformat*{\subsection}{\large\bfseries}
	\titleformat{\subsubsection}[runin]
	{\large\itshape}
	{\bfseries\thesubsubsection}
	{0.5em}
	{}
	[.]
	\titleformat*{\paragraph}{\large\bfseries}
	\titleformat*{\subparagraph}{\large\bfseries}

\titlespacing*{\subsubsection}{0pt}{0.5em}{0.5em}
\usepackage[backend=biber,style=alphabetic,sorting=nyt, maxnames=6]{biblatex}
	\AtEveryBibitem{\clearfield{urlyear}}

\usepackage{amsthm}

\usepackage{thmtools}
\usepackage[ CJKbookmarks=true,
bookmarksnumbered=true,
bookmarksopen=true,
colorlinks,
linkcolor=cyan,
anchorcolor=green,
citecolor=cyan
]{hyperref}
\theoremstyle{plain}
\newtheorem{thm}{Theorem}[section]%
\newtheorem{prop}[thm]{Proposition}%
\newtheorem{lma}[thm]{Lemma}%
\newtheorem{cor}[thm]{Corollary}
\newtheorem{conj}[thm]{Conjecture}
\theoremstyle{definition}
\newtheorem{define}[thm]{Definition}%
\newtheorem{eg}[thm]{Example}%
\newtheorem{rmk}[thm]{Remark}

\newtheorem{athm}{Theorem}

\usepackage{indentfirst}
	\makeatletter
\g@addto@macro\normalsize{%
  \setlength{\abovedisplayskip}{3pt plus 1pt minus 1pt}%
  \setlength{\belowdisplayskip}{3pt plus 1pt minus 1pt}%
  \setlength{\abovedisplayshortskip}{2pt plus 1pt minus 1pt}%
  \setlength{\belowdisplayshortskip}{2pt plus 1pt minus 1pt}%
}
\makeatother

\DeclareMathOperator*{\colim}{colim}

\newcommand{\hooklongrightarrow}{\lhook\joinrel\longrightarrow}
\newcommand{\hooklongleftarrow}{\longleftarrow\joinrel\rhook}
\newcommand{\longmid}{\,\middle\vert\,}
\newcommand{\bbigsqcup}{\mathop{\bsym{\bigsqcup}}\limits}

\newcommand{\bcoh}{\mathbf{Coh}}
\newcommand{\coh}{\operatorname{Coh}}
\newcommand{\bbun}{\mathbf{Bun}}
\newcommand{\bun}{\operatorname{Bun}}

\newcommand{\tor}{\operatorname{Tor}}
\newcommand{\bhi}{\mathbf{Higgs}}
\newcommand{\bgn}{\boldsymbol{\Lambda}}
\newcommand{\bal}{\boldsymbol{\alpha}}
\newcommand{\bbe}{\boldsymbol{\beta}}
\newcommand{\dmod}{\mathcal{D}\mathchar`-\mathsf{mod}}

\newcommand{\bsym}[1]{\boldsymbol{#1}}
\newcommand{\bux}{\hat{\boldsymbol{\mathfrak{U}}}_X^+}
\newcommand{\buxas}{\hat{\bsym{\mathfrak{U}}}^{+, \operatorname{as}}_X}
\newcommand{\bhn}{\bsym{\operatorname{HN}}}
\newcommand{\lsr}[1]{\mathbf{LocSys}^{\operatorname{restr}}_{\check{#1}}}
\newcommand{\lsro}[1]{\mathbf{LocSys}^{\operatorname{restr},\circ}_{\check{#1}}}
\newcommand{\lsa}[1]{\mathbf{LocSys}^{\operatorname{arith}}_{\check{#1}}}

\newcommand{\gcow}{\check{\Lambda}_G^{\operatorname{pos}}}
\newcommand{\cHom}{\mathcal{H} \!\mathsf{om}}

\def\eis{\mathsf{Eis}}
\def\ct{\mathsf{CT}}
\def\teta{\text{ét}}

\usepackage{import}
\usepackage{pdfpages}
\usepackage{subcaption}

\begin{document}
\title{Eisenstein sheaves, Hall categories, and Canonical bases}
\author{Jiangfan Yuan}
\date{}
\affil{}
\maketitle
\vspace{-2.5em}
\begin{abstract}
\noindent For a smooth projective curve $X$, we study the stacks of coherent sheaves on $X$, automorphic forms induced by Eisenstein series, and quantum algebraic structures that are encoded by Hall products. We give a construction of Hall categories of curves, and construct a categorification of spherical Hall algebras of curves. We show that Lusztig sheaves, which are simple constituents of Laumon's Eisenstein sheaves, form a canonical basis of spherical Hall algebra. 
We study the microlocal behavior of Lusztig sheaves via Donaldson-Thomas theory. We prove the miraculousity of stacks of coherent sheaves, as byproducts, we describe an Alvis-Curtis-type duality and categorical trace of Frobenius of character sheaves for Lie algebras. 
\end{abstract}
\pagenumbering{Roman}
\tableofcontents
\clearpage

\pagenumbering{arabic}
\section{Introduction}
\addtocontents{toc}{\protect\setcounter{tocdepth}{1}}
This paper studies the stacks of coherent sheaves on a smooth projective curve, the sheaf-theoretic avatars of automorphic forms over these stacks, and the quantum algebraic structures that are encoded by \textit{Hall products}. 

Let us begin with a smooth projective curve $X$ over a field $\mathbf{k}$. 
For a reductive group $G$, let $\bbun_G$ be the stack of $G$-bundles over $X$, 
the space of functions on $\bbun_G$ can be identified as unramified automorphic forms for $G$ over the function field $\mathbf{k}(X)$. 
When functions are replaced by sheaves, one is naturally led to the \textit{geometric Langlands program},
where automorphic forms are geometrized as automorphic sheaves, sheaf-theoretic objects on $\bbun_G$. 
The guiding principle is that taking the trace of Frobenius of a constructible sheaf on stack $\mathcal{Y}$ over $\overline{\mathbb{F}_q}$, one gets a function on $\mathcal{Y}(\mathbb{F}_q)$. 
One can exploit the geometric properties of $\bbun_G$ (for example Harder-Narasimhan stratification) for the study of automorphic forms over function field.
This passage also makes classical theories about dualities, functional operations and microlocal behaviors also visible through a categorical perspective. 
The celebrated geometric Langlands correspondence predicts the following equivalence of DG categories:
\begin{equation}
\mathsf{Shv}_{\mathsf{Nilp}} \left(\bbun_G\right) \cong \mathsf{IndCoh}_{\mathsf{Nilp}} \left(\mathbf{LocSys}_{\check{G}}^{\operatorname{restr}}\right)
\label{diag:intro-rglc}
\end{equation}
where $\mathbf{LocSys}_{\check{G}}^{\operatorname{restr}}$ is the (derived) stack of étale local systems associated with dual group $\check{G}$ on the curve. 
The notion $\mathsf{Shv}$ stands for a suitable category of constructible sheaves and $\mathsf{IndCoh}$ is a certain completion of the category of quasi-coherent sheaves on $\mathbf{LocSys}_{\check{G}}^{\operatorname{restr}}$. 
The decorations $\mathsf{Nilp}$ on both sides add restrictions on the \textit{singular support} of sheaves. Although we will gloss over these restrictions in this introduction, they turn out to be crucial and reflect many arithmetic properties (such as temperedness of automorphic forms). 
Inherent to the Langlands philosophy are two kinds of functors called geometric Eisenstein series and geometric constant term functors, which are geometrizations of the classical ones, obtained by pull-pushing along the following $\bbun_G$-version of parabolic induction:
\begin{equation}
	\bbun_M \xleftarrow{\mathsf{q}_P} \bbun_P \xrightarrow{\mathsf{p}_P} \bbun_G
	\label{diag:intro-eis-g}
\end{equation}
where $P=MU_P$ is a parabolic subgroup of $G$ and $M$ is the Levi subgroup in $P$. The geometric Langlands correspondence functor should be compatible with those functors, in some natural sense.
The paper is closely related to the above story for $G = \mathrm{GL}_n$. 
The stack $\bbun_n=\bbun_{\mathrm{GL}_n}$ classifies rank $n$ vector bundle on the curve $X$. 
There is a natural partial compactification $\bbun_n \subseteq \bcoh_n$, 
where $\bcoh_n$ is the stack of coherent sheaves of rank $n$, introduced by Laumon in the context \cite{laumon1990Faisceaux}.
The work of Frenkel-Gaitsgory-Vilonen \cite{frenkel2001geometric} shows that one can build cuspidal automorphic sheaves on $\bbun_{\mathrm{GL}_n}$ by working with perverse sheaves on the stacks $\bcoh_n$ and their correspondences. 
In place of $\bbun_P$, which classifies flags of subbundles, we consider the stack $\widetilde{\bcoh}_{r,s}$ that classifies subsheaves (in other words, extensions of coherent sheaves). 
We have the following diagram that records the extensions of coherent sheaves:
\begin{equation} \label{diag:intro-coh}
\bcoh_r \times \bcoh_s \xleftarrow{\mathsf{q}^{\coh}} \widetilde{\bcoh}_{r,s} \xrightarrow{\mathsf{p}^{\coh}} \bcoh_{r+s}
\end{equation}
Pull-push along this diagram gives a coherent version of Eisenstein series and constant term functors. Note that here one is allowed to take $s=0$ as the stack $\bcoh_0$ is nonempty and keeps track of torsion sheaves on the curve. 
It plays the role of Hecke operators that act on $\bcoh_r$ through above diagram \ref{diag:intro-coh}: the torsion sheaves records the support and the relative position of the Hecke modification. 
In place of the space of automorphic forms, we consider $\mathbf{H}_X=\bigoplus_{n\geq 0}\mathbf{H}_X[n]$, 
the space functions with compact support on $\bcoh(\mathbb{F}_q)=\bigcup_{n\geq 0 }\bcoh_n(\mathbb{F}_q)$. Since any coherent sheaf on a curve can be decomposed into torsion-free and torsion parts, we see that the space $\mathbf{H}_X[n]$ packages both information of automorphic forms for $\mathrm{GL}_n$ and Hecke modifications.
The vector space $\mathbf{H}_X$ is called the \textit{Hall algebra of the curve } $X$; its algebraic structure is obtained from extensions of coherent sheaves along the diagram \ref{diag:intro-coh}. 
In his seminal work, Kapranov \cite{kapranov1996Eisenstein} showed that a suitable completion of the Hall algebra of a curve is a Hopf algebra and uncovered its connection with quantum affine algebras. 
Thus, the Hall algebras of curves bridge the theory of automorphic forms and theory of quantum groups. \\
Our main results concern a certain sub Hopf algebra of $\mathbf{H}_X^{\operatorname{sph}} \subset \mathbf{H}_X$, generated by the locally constant functions on $\bcoh_n(\mathbb{F}_q)$ for $n \leqslant 1$, introduced and studied in \cite{schiffmann2006Canonical}.
When $g=0$, $\mathbf{H}_X^{\operatorname{sph}}$ is the positive half of the quantum group $\mathfrak{U}_q(\widehat{sl}_2)$ (see \cite{kapranov1996Eisenstein}); when $g=1$, $\mathbf{H}_X^{\operatorname{sph}}$ is the so-called elliptic Hall algebra (see \cite{burban2012Hall}).
For $g>1$, a presentation of $\mathbf{H}_X^{\operatorname{sph}}$ was only recently obtained in \cite{negut2025Shuffle}, using shuffle algebras. 
In general, the role of $\mathbf{H}_X^{\operatorname{sph}}$ in the Langlands program is explained in \cite{schiffmann2012Hall}, as the automorphic counterpart of a natural subcategory of coherent sheaves on $\mathbf{LocSys}$ supported in the formal neighborhood of the trivial local systems. \\
Our first main theorem provides a geometric construction of a canonical basis for (a completion of) $\mathbf{H}_X^{\operatorname{sph}}$, defined geometrically. 
More precisely, following Laumon, we consider a category $\mathsf{Q}^{\coh}_n$ of semisimple complexes obtained from the constant sheaves on $\bcoh_{1}^{\times n}$ by applying the Eisenstein Series functor, taking direct summands and shift, then taking the Karoubi envelope. 
Let us denote by $\mathsf{P}^{\coh}_n$ the set of simple perverse sheaves occurring in $\mathsf{Q}^{\coh}_n$. By the faisceaux-function correspondence, the Frobenius traces of these provide elements $\mathbf{b}_{\mathbf{P}}$ of $\mathbf{H}_{X}$.
We have two kinds of results concerning these. First, we  prove that $\mathbf{b}_{\mathbf{P}}$ all belong to $\mathbf{H}_X^{\operatorname{sph}}$ and 
in fact provide a topological basis of $\mathbf{H}_X^{\operatorname{sph}}$ (see Theorem \ref{intro:thm-cb-fq} in this introduction).
This extends to genera $g >1$ the work \cite{schiffmann2006Canonical} and proves the main conjectures formulated there.
Secondly, in the context of complex curves we give a geometric parametrization of these simple perverse sheaves in terms of their singular support in the global nilpotent cone (see Theorem \ref{intro:thm-cb-cc}). 
Our argument hinges on some recent results in the geometric Langlands program as well as the recent construction of a comultiplication in the cohomological Hall algebra of nilpotent Higgs bundles on a curve (see  \cite{davison2026Hecke}), which we show is compatible with the constant term functor.
In the remainder of this introduction, we discuss in greater details the background, motivation and main results. We refer to the articles themselves for full details.
\subsection{The basics of Hall algebras}
\subsubsection{The Hall algebras of abelian categories}
Hall algebras historically arose from the idea of encoding an abelian category by counting its extensions. 
For a finitary abelian category $\mathsf{A}$, the Hall algebra $\mathbf{H}_{\mathsf{A}}$ of $\mathsf{A}$ has underlying vector space being the space of functions with compact support, over the isomorphism classes of objects of $\mathsf{A}$. 
The multiplication in $\mathbf{H}_{\mathsf{A}}$ records the number of extensions: let $f, g \in \mathbf{H}_{\mathsf{A}}$, then their product $f\star g$ is given by 
\begin{equation*}
f \star g (\mathcal{R}) = 
\sum_{\mathcal{N} \subseteq \mathcal{R}} \left<\mathcal{R}/\mathcal{N}, \mathcal{N}\right> f \left(\mathcal{R}/\mathcal{N}\right) g(\mathcal{N}); \qquad \forall \mathcal{R} \in \operatorname{Obj}(\mathsf{A})/\sim 
\end{equation*}
where $\left<-, -\right>$ is the Euler form in $\mathsf{A}$. 
There is also a comultiplication $\Delta_{\mathsf{A}}: \mathbf{H}_{\mathsf{A}} \to \mathbf{H}_{\mathsf{A}} \widehat{\otimes} \mathbf{H}_{\mathsf{A}}$, given by 
\begin{equation*}
\Delta \left(\mathbf{1}_{[\mathcal{R}]}\right) = \sum_{\mathcal{M}, \mathcal{N}} \left<\mathcal{M}, \mathcal{N}\right> \frac{\mathbf{a}_{\mathcal{M}, \mathcal{N}}^{\mathcal{R}}}{\mathbf{a}_R} \mathbf{1}_{[\mathcal{M}]} \otimes \mathbf{1}_{[\mathcal{N}]}
\end{equation*}
where $\mathbf{a}_{\mathcal{M}, \mathcal{N}}^{\mathcal{R}}$ is the number of short exact sequences $0 \to \mathcal{N} \to \mathcal{R} \to \mathcal{M} \to 0$, $\mathbf{a}_{\mathcal{R}}$ is the size of automorphism groups of $\mathcal{R}$ 
and $\mathbf{1}_{[\mathcal{R}]}$ denotes the characteristic function on the isomorphism class $[\mathcal{R}]$. 
Green proves the following
\begin{thm}[Green] \label{intro:thm-green}
When $\mathsf{A}$ is finitary and hereditary, i.e. $\operatorname{gl.dim}(\mathsf{A}) \leqslant 1$, then 
$\left(\mathbf{H}_{\mathsf{A}}, \star, \Delta \right)$ is a bialgebra. 
\end{thm}
\noindent Together with later discovery of antipode map by Xiao, one can make $\mathbf{H}_{\mathsf{A}}$ into a Hopf algebra under mild homological condition. 
As we shall see in the sequel, different choices of the abelian category $\mathsf{A}$ lead to Hall algebras $\mathbf{H}_{\mathsf{A}}$ that serve as powerful tools and bridges among various areas. 
\subsubsection{The Hall algebras of quivers}
We can take the abelian category $\mathsf{A}$ to be $\operatorname{Rep}_{\mathbf{k}}(\overrightarrow{Q})$, 
the category of representation of quiver $\overrightarrow{Q}$ over finite field $\mathbf{k}=\mathbb{F}_q$. 
Ringel's construction gives Hall algebra $\mathbf{H}_{\overrightarrow{Q}}:=\mathbf{H}_{\operatorname{Rep}_{\mathbf{k}}(\overrightarrow{Q})}$ a representation-theoretic incarnation of a quantum group. \\
Put $\mathbf{H}_{\overrightarrow{Q}}^{\operatorname{sph}}$ the subalgebra of $\mathbf{H}_{\overrightarrow{Q}}$ (called spherical Hall algebra) that generated by simple representations $\left\{\mathbf{1}_{[S_i]}\right\}_{i \in I}$, 
where $I$ is the vertex set of the quiver. 
Ringel shows

\begin{thm}[Ringel, Green]
Assume $\overrightarrow{Q}$ is a finite acyclic quiver with vertex set $I$. Let $\mathfrak{g}_{Q}$ be the Kac-Moody Lie algebra associated with the underlying graph of $\overrightarrow{Q}$. 
Put $v^2= q$, we have 
\begin{equation}
\begin{tikzcd}
	{\mathfrak{U}_v^+ \left(\mathfrak{g}_Q\right)} && {\mathbf{H}_{\overrightarrow{Q}}} \\
	{\mathbf{H}_{\overrightarrow{Q}}^{\operatorname{sph}}}
	\arrow[hook, from=1-1, to=1-3]
	\arrow["\cong"', from=1-1, to=2-1]
	\arrow[hook, from=2-1, to=1-3]
\end{tikzcd}
\label{diag:intro-hall-qgp}
\end{equation}
where $\mathfrak{U}_v^+ \left(\mathfrak{g}_{Q}\right)$ is $v$-deformed quantum group of $\mathfrak{g}_{Q}$ and the left arrow given by the assignment $E_i\longmapsto [S_i],
i\in I$ extends to an isomorphism of $\mathbb Q(v)$-algebras. 
\end{thm}
\noindent In particular, the Hall multiplication encodes the extension theory of quiver representations, while the Ringel's theorem identifies the relations in the Hall algebra with the quantum Serre relations. 

\subsubsection{The Hall algebras of curves}
For a geometrically connected smooth projective curve $X_0$ over $\mathbb{F}_q$, we can take the finitary abelian category $\mathsf{A}$ to be the category of coherent sheaves $\mathsf{Coh}(X_0)$ on $X_0$. 
The same idea for quiver representation leads to the Hall algebra $\mathbf{H}_{X_0}:= \mathbf{H}_{\mathsf{Coh}(X_0)}$ of the curve. 
The functions on isomorphism classes in $\mathsf{Coh}(X_0)$ can be viewed from a geometric perspective, i.e. functions on the moduli stack of the category $\mathsf{Coh}(X_0)$. 
In the case of curve, we take $\bcoh$ to be the moduli of objects of $\mathsf{Coh}(X_0)$. 
Put $\bcoh_n$ the moduli stack of coherent sheaves on $X_0$ with rank $n$, 
where $\widetilde{\bcoh}_{r,s}$ is the stack that classifies extension of coherent sheaves of rank $r$ by those with rank $s$. 
The diagram hinges an algebraic structure on the Hall algebra $\mathbf{H}_{X_0}:= \mathbf{H}_{\mathsf{Coh}(X_0)}$: 
for $$f \in \operatorname{Funct}\left(\bcoh_r(\mathbb{F}_q), \mathbb{C}\right), g \in \operatorname{Funct}\left(\bcoh_s(\mathbb{F}_q), \mathbb{C}\right)$$ 
The product $f \star g$ in $\mathbf{H}_{X_0}$ is then given by $\left(\mathsf{p}^{\coh}\right)_! \left(\mathsf{q}^{\coh}\right)^* \left(f \boxtimes g\right)$, see diagram \ref{diag:intro-coh}. \\
For instance, when $X_0=\mathbb{P}^1$ over $\mathbb{F}_q$,
the (spherical) Hall algebra of $\mathbb{P}^1$ is closely related to the positive half of ($q^{\frac{1}{2}}$-deformed) quantum affine algebra of $\mathfrak{sl}_2$. 
When $X_0$ is an elliptic curve, then the resulting Hall algebra of $X_0$ is called an elliptic Hall algebra; 
this algebra is deeply connected with Cherednik's double affine Hecke algebras and with the equivariant $K$-theory of Hilbert schemes of points on $\mathbb{A}^2$, as in \cite{burban2012Hall, schiffmann2012Halla, schiffmann2013elliptic}.
Thus, through Hall algebras, the geometry of $\bcoh_n$ simultaneously reflects the automorphic theory over function fields and the structure theory of quantum groups.

When $X$ is of genus $g>1$, much less is known about the spherical Hall algebra. One main outcome of this paper in this direction is a theory of canonical bases for them, as well as a geometric parametrization of that basis.

\subsection{Geometrization of automorphic forms}
\subsubsection{\texorpdfstring{$\bbun_G$}{Lg} and automorphic forms}
Let $X$ be a smooth projective curve over $\mathbb F_q$, let $F=\mathbb F_q(X)$ be its function field, and let $\mathbb A_F$ be the ring of adèles. For a reductive group $G$, the moduli stack $\bbun_G$ of $G$-bundles on $X$ is the geometric incarnation of the automorphic quotient: its set of $\mathbb F_q$-points, up to isomorphism, is identified with the double coset space
$$
\bbun_G(\mathbb F_q)
\simeq
G(F)\backslash G(\mathbb A_F)/G(\mathbb O_F),
$$
where $\mathbb O_F\subset \mathbb A_F$ denotes the subring of integral adèles. Thus functions on $\operatorname{Bun}_G(\mathbb F_q)$, more precisely functions on the groupoid of $\mathbb F_q$-points, are precisely unramified automorphic functions for $G$ over the global function field $F$. The Hecke correspondences at closed points $x\in X$ act on these functions by integral operators. For every representation $V$ of the Langlands dual group $\check G$, one obtains a Hecke operator $T_{x,V}$, and an unramified automorphic form $f$ is a Hecke eigenform with Langlands parameter $\sigma\colon \pi_1(X)\to \check G$ if
$$
T_{x,V}(f)
=
\operatorname{Tr}\bigl(\sigma(\operatorname{Frob}_x),V\bigr)\, f
$$
for all closed points $x$ and all $V\in \operatorname{Rep}(\check G)$. In this way, the classical Langlands correspondence over function field predicts given an irreducible Langlands parameter $\sigma$, the existence of a Hecke eigenform as above.  

\subsubsection{Geometric Langlands correspondence} 
In the geometric Langlands program, 
one use "sheaves" to geometrize "functions". 
Depending on the context, we consider the category of $\mathcal{D}$-modules $\dmod \left(\bbun_G\right)$, or a constructible sheaf category $\mathsf{Shv} \left(\bbun_G\right)$ over $\bbun_G$ and regard it as the automorphic category.
The celebrated geometric Langlands correspondence, which has been proved recently for complex curves in the series of works \cite{gaitsgory2024Proofa, arinkin2024Proof, campbell2024Proof, arinkin2024Proofa, gaitsgory2024Proof}, posits the equivalence  
$\mathsf{Shv}_{\mathsf{Nilp}} \left(\bbun_G\right) \cong \mathsf{IndCoh}_{\mathsf{Nilp}} \left(\mathbf{LocSys}_{\check{G}}^{\operatorname{restr}}\right)$ as in \ref{diag:intro-rglc}. 
Given a Langlands parameter $\sigma$, a Hecke eigensheaf $\mathcal{F}_{\sigma}$ corresponds to the skyscraper sheaf $\delta_{\sigma}$ under this equivalence. 
Moreover, taking Frobenius trace of $\mathcal{F}_{\sigma}$ would yield the desired the Hecke eigenform of $\sigma$. 

\subsubsection{Categories of sheaves and dualities}
\label{sect:intro-cat-dual}
One important ingredient in the study of the automorphic category is its dualizability. 
Given the fact that the stack $\bbun_G$ is not quasi-compact, the compact generation of $\dmod \left(\bbun_G\right)$, proved in \cite{drinfeld2015Compact}, is a surprising but foundational result. 
This guarantees that $\dmod \left(\bbun_G\right)$ is dualizable as a DG category. 
Furthermore, there is an equivalence between $\dmod \left(\bbun_G\right)$ and its dual category, in a nontrivial way. 
More precisely, the main theorem in \cite{gaitsgory2017strange} establishes the \textit{miraculousity} of $\bbun_G$, namely that the so-called \textit{Pseudo-identity functor}
\begin{equation*}
	\operatorname{Ps-Id}_{\bbun_G,!}: \dmod \left(\bbun_G\right)^{\vee} \longrightarrow \dmod (\bbun_G)
\end{equation*}
induced by the kernel $\Delta_! \left(\mathbf{e}_{\bbun_G}\right)$, is an equivalence.  
Based on this fact, \cite{chen2023Deligne} shows an automorphic analogue of the Alvis-Curtis duality for finite Chevalley group. 
\subsubsection{Geometric Eisenstein series/constant term functors}
The geometric Langlands program does not only predict an equivalence of categories, but also the compatibilities among groups. 
Let $P=LU$ be a parabolic subgroup of the reductive group $G$, with $L$ its Levi subgroup. Consider the diagram:
\begin{equation}
	\bbun_L \xleftarrow{\mathsf{q}_P} \bbun_P \xrightarrow{\mathsf{p}_P} \bbun_G
	\label{diag:intro-eis-g}
\end{equation}
One can construct geometric Eisenstein series and constant term functors by putting 
$$\eis_P:= \left(\mathsf{p}_P\right)_! \left(\mathsf{q}_P\right)^*; \quad
\ct_P:= \left(\mathsf{q}_P\right)_* \left(\mathsf{p}_P\right)^!$$ 
that are geometric analogs of classical operations that summing over $P$-reductions of $G$-bundles (integrating over the fibers that records $P$-reductions respectively).
It is shown in \cite{campbell2024Proof} that the Langlands functor $\mathbb{L}_G: \dmod \left(\bbun_G\right) \to \mathsf{IndCoh}_{\mathcal{N}} \left(\mathbf{LocSys}_{\check{G}}\right)$, which establishes the geometric Langlands correspondence,
is compatible with both functors $\eis_P$ and $\ct_P$.

\subsection{Geometric and categorical realizations of Hall algebras}

\subsubsection{The canonical bases}
The discovery of the \textit{canonical bases} by Lusztig is one of the central achievements in the theory of quantum groups. 
They provide a rigid structure on quantum groups and carry favorable properties for example the positivity, integrality and compatibility with highest weight representations. 
In a series of work \cite{lusztig1990Canonical}, \cite{lusztig1990Canonicala}, \cite{lusztig1991Quivers}  (see also \cite{lusztig2010Introduction}), 
Lusztig constructed and studied the canonical bases $\mathbf{B}$ of quantized enveloping algebra $\mathbf{U}^+_v \left(\mathfrak{g}\right)$ of Kac-Moody algebra $\mathfrak{g}$, 
based on an observation that the quantized enveloping algebra can be realized as the Hall algebra associated with the underlying quiver $\overrightarrow{Q}$ of the Dynkin diagram of $\mathfrak{g}$.
Lusztig's construction can be described as follows. Let 
$\bsym{\mathfrak{M}}_{\overrightarrow{Q}, \alpha}$ 
be the stack of representations of $\overrightarrow{Q}$ of dimension vector $\alpha$. 
For dimension vectors $\alpha, \beta$, there is an induction diagram 
\begin{equation}
	\bsym{\mathfrak{M}}_{\overrightarrow{Q}, \alpha} \times \bsym{\mathfrak{M}}_{\overrightarrow{Q}, \beta} \xleftarrow{\mathsf{q}_{\alpha, \beta}} \widetilde{\bsym{\mathfrak{M}}}_{\overrightarrow{Q}, \alpha, \beta}
	\xrightarrow{\mathsf{p}_{\alpha,\beta}} \bsym{\mathfrak{M}}_{\overrightarrow{Q}, \alpha+ \beta} 
	\label{diag:intro-qrep-ind}
\end{equation}
Define the induction functor to be $\operatorname{Ind}_{\alpha, \beta}:= \left(\mathsf{p}_{\alpha, \beta}\right)_! \left(\mathsf{q}_{\alpha, \beta}\right)^*$.
It can naturally be generalized to a product $\operatorname{Ind}_{\alpha_1,...,\alpha_s}$ involving any finite ordered collection $\left(\alpha_1,...,\alpha_s\right)$ of weight vectors. 
For any weight vector $\alpha$, let $\mathbf{1}_{\alpha_i}$ be the constant sheaf over the representation stack $\bsym{\mathfrak{M}}_{\overrightarrow{Q}, \alpha}$. 
Consider the complexes $$\operatorname{Ind}_{\alpha_1,...,\alpha_s} \left(\mathbf{1}_{\alpha_1} \boxtimes ... \boxtimes \mathbf{1}_{\alpha_s}\right) \in \mathsf{Shv}_{\operatorname{constr}} \left(\bsym{\mathfrak{M}}_{\overrightarrow{Q},\sum \alpha_i}\right)$$ such that each $\alpha_i$ is of dimension \textit{one}. 
Lusztig considers the category $\mathsf{Q}_{\overrightarrow{Q}}$ of semisimple perverse sheaves over $\bsym{\mathfrak{M}}_{\overrightarrow{Q}, \alpha}$ which are direct sums of simple factors (up to shifts) of a semisimple complex $\operatorname{Ind}_{\alpha_1,...,\alpha_s} \left(\mathbf{1}_{\alpha_1} \boxtimes ... \boxtimes \mathbf{1}_{\alpha_s}\right)$ as above. 
Lusztig proves that $\mathsf{Q}_{\overrightarrow{Q}}$ gives a categorification of the spherical Hall algebra of the quiver $\mathbf{H}_{\overrightarrow{Q}}^{\operatorname{sph}}$ in the sense that 
\begin{equation*}
\operatorname{Tr}\left(\operatorname{Frob}, K_0 \left(\mathsf{Q}_{\overrightarrow{Q}}\right)\right) 
\cong \mathbf{H}_{\overrightarrow{Q}}^{\operatorname{sph}}
\end{equation*}
which is known to be the same as $\mathfrak{U}_v^+ \left(\mathfrak{g}_{Q}\right)$ (see \ref{diag:intro-hall-qgp}).
Correspondingly, the trace of Frobenius of simple Lusztig sheaves gives a basis of $\mathfrak{U}_v^+ \left(\mathfrak{g}_{Q}\right)$, called the canonical basis. \\
The similarity between categories of quiver representations and categories of coherent sheaves on smooth projective curves (notably the example of the Kronecker quiver and of $\mathbb{P}^1$) triggers the natural question of the construction of canonical bases of quantum affine algebras that are related to curves.

This line of research was in particular investigated by Schiffmann, who considered the analogue of Lusztig's construction in the context of curves. 
The construction of the Lusztig category can be readily transposed to this context, by considering all simple factors of the Eisenstein sheaves $\eis^{\coh} \left(\mathbf{1}_{\underline{\alpha}}\right)$ with $\operatorname{rk}(\alpha_i)\leqslant 1$ for each $\alpha_i$ appears in $\underline{\alpha}=(\alpha_1,...,\alpha_s)$. 
Denote $\mathsf{Q}^{\coh}_{\oplus}$ the category of semisimple perverse sheaves on $\bcoh$, which are direct sums of those simple factors (up to shifts).
He showed:
\begin{thm}\label{thm:intro-gleq1} \cite{schiffmann2006Canonical}, \cite{schiffmann2012Halla}
Let $X$ be a smooth, geometrically connected projective curve of genus $g \leq 1$ defined over $\mathbb{F}_q$. Then there is an isomorphism of algebras between $\bux$, a certain completion of $\bsym{\mathfrak{U}}_X^+:= \operatorname{Tr}\left(\operatorname{Frob}, K_0 \left(\mathsf{Q}^{\coh}\right)\right)$, and $\widehat{\mathbf{H}}_X^{\operatorname{sph}}$. 
Moreover, the set $\mathbf{B}_X$ containing trace of Frobenius of those simple factors of Eisenstein series provides a canonical basis of the quantum affine algebra $\widehat{\mathbf{H}}_X^{\operatorname{sph}}$.  
\end{thm}
His proof uses the complete classification (by Grothendieck and Atiyah respectively) of vector bundles on the projective line and elliptic curves. Such an approach cannot work in the case of curves of higher genus, but he conjectured that the same result holds in arbitrary genus.
Our first main result is the proof of this conjecture made twenty years ago in \cite{schiffmann2006Canonical}:
\begin{athm} [=Theorem \ref{thm:sph-isom} + Theorem \ref{thm:tr-inj-lusz}]\label{intro:thm-cb-fq}
Let $X$ be a smooth, geometrically connected projective curve of arbitrary genus, let $\bux$ be constructed as in Theorem \ref{thm:intro-gleq1}. 
Then there is an isomorphism of algebras between $\bux$ and $\widehat{\mathbf{H}}_X^{\operatorname{sph}}$. 
The set $\mathbf{B}_X$ containing trace of Frobenius of those simple factors (who carry a Weil structure) of Eisenstein sheaves provides a canonical basis of $\widehat{\mathbf{H}}_X^{\operatorname{sph}}$.
\end{athm}

Our proof is different from that in \cite{schiffmann2006Canonical,schiffmann2012Halla} and relies in an essential way on some recent advances in the geometric Langlands correspondence in the restricted setting. We note that it is also possible to make sense of this conjecture for complex curves. 

\subsubsection{The microlocal geometry of Eisenstein sheaves}
Finding a good parametrization of canonical bases is a natural and important question in quantum groups theory. This led Lusztig and Kashiwara to introduce piecewise-linear combinatorics in the study of quantum groups. Such a parametrization may often be obtained by considering the microlocal geometry of the perverse sheaves that geometrize the canonical basis. 
Recall that the singular support of a constructible sheaf is a conic subset of the cotangent bundle. It measures the directions in which the sheaf fails to be locally constant. 
From this point of view, a perverse sheaf may be understood not only through its stalks and cohomology, but also through the symplectic geometry of its singularities. 
For the case of quiver $\overrightarrow{Q}$, the set of canonical bases can be arranged by geometric objects with microlocal natures: 
the cotangent bundle $T^* \bsym{\mathfrak{M}}_{\overrightarrow{Q}, \alpha}$ 
of a representation space $\bsym{\mathfrak{M}}_{\overrightarrow{Q}, \alpha}$ can be identified with the representation space of a double quiver. 
It carries a moment map $\mu:T^* \bsym{\mathfrak{M}}_{\overrightarrow{Q}, \alpha} \to \mathfrak{g}_{\alpha}^*$, and the zero fiber of $\mu$ is the space of representation of preprojective algebra. 
Inside it lies Lusztig's nilpotent variety $\Lambda_{\alpha}$, obtained by imposing a nilpotency condition and is turned out to be an Lagrangian in $T^* \bsym{\mathfrak{M}}_{\overrightarrow{Q}, \alpha}$.
Kashiwara and Saito \cite{kashiwara1997Geometric} then constructed crystal operators on the set of irreducible components of $\Lambda = \bbigsqcup_{\alpha} \Lambda_{\alpha}$ 
and identified with $\operatorname{Irr}\left(\Lambda\right)$ with the crystal $\mathcal{B}(\infty)$.\\
Given a Lusztig perverse sheaf, one may take its singular support inside of the cotangent bundle of the representation space, which lies in Lusztig's nilpotent variety.
The characteristic cycle refines the singular support by recording multiplicities of irreducible conormal components. 
The recent work \cite{hennecart2024Geometrica} shows that characteristic cycles can be made compatible with convolution and can identify Grothendieck group of Lusztig sheaves with top Borel-Moore homology of nilpotent varieties.

For curves, the analogous Lagrangian object is the global nilpotent cone. 
The cotangent stack $T^* \bcoh_{\alpha}$ is known to be the stack of Higgs sheaves on $X$, which classifies data of coherent sheaves of class $\alpha$ on $X$ and Higgs fields, i.e. a twisted endomorphisms of those sheaves.
The global nilpotent cone $\bsym{\Lambda_{\alpha}} \subseteq T^* \bcoh_{\alpha}$, introduced by Laumon in \cite{laumon1988analogue}, is the substack cut out by the condition that the Higgs field is nilpotent.
It was proved in \cite{ginzburg2001global} that the global nilpotent cone $\bgn_{\alpha}$ is Lagrangian in $T^* \bcoh_{\alpha}$ and thus 
it can be viewed as the counterpart of Lusztig's nilpotent variety in the curve setting. \\
The global nilpotent cone also has a deep meaning in geometric Langlands program. If one works with constructible sheaves on $\bbun_G$, 
the correct automorphic category is not usually the whole category, but a subcategory constrained by nilpotent singular support condition, 
which motivated by Laumon's conjecture that Hecke eigensheaves should have singular supports in the global nilpotent cone.
Our second main result (based on a Conjecture \ref{conj:k0-ct-inj}) in part I is to show that the canonical basis of spherical Hall algebra constructed from Eisenstein sheaves is reflected in the top Borel-Moore homology of the global nilpotent cone, 
via characteristic cycle map.
\begin{athm} [=Theorem \ref{thm:cc-isom}] \label{intro:thm-cb-cc}
There is a bialgebraic structure on $H_{\operatorname{top}}^{\operatorname{BM}} \left(\bgn\right)$ so that the morphism $\operatorname{CC}^{\mathsf{ind}}: K_0 \left(\mathsf{Q}^{\coh}\right) \longrightarrow H_{\operatorname{top}}^{\operatorname{BM}} \left(\bgn\right)$ is an isomorphism of bialgebras. 
\end{athm}

\subsubsection{Categorified Hall algebras}
In \cite{porta2022Twodimensional}, Porta and Sala provide a construction of Hall algebras in a very general categorical context. 
Let $\mathcal{X}$ be a smooth projective scheme or more generally a derived stack with good properties, 
we denote by $\bcoh(\mathcal{X})$ the moduli stack of objects in the derived category $\mathsf{Coh}(\mathcal{X})$ of coherent sheaves on $\mathcal{X}$. 
They suggest to replace the vector space of functions on the moduli stack $\bcoh(\mathcal{X})$ by category of sheaves on $\bcoh(\mathcal{X})$ itself, i.e $\mathsf{Coh} \left(\bcoh(\mathcal{X})\right)$. 
They consider the diagram of extensions 
\begin{equation*}
	\bcoh(\mathcal{X}) \times \bcoh(\mathcal{X}) \xleftarrow{\mathsf{q}} \widetilde{\bcoh}(\mathcal{X}) \xrightarrow{\mathsf{p}} \bcoh(\mathcal{X})
\end{equation*}
They show if the maps $\mathsf{p}, \mathsf{q}$ satisfy good geometric properties, e.g. $\mathsf{p}$ is representable and $\mathsf{q}$ is quasi-smooth,
then the algebra structure of the previous paragraphs can be replaced by a monoidal structure given by the functor $\mathsf{p}_! \mathsf{q}^*$ on the category $\mathsf{Coh} \left(\bcoh(\mathcal{X})\right)$. 
Starting from this categorified Hall algebra, one can apply various motivic functors, such as $K$-theory or $G$-theory, to recover the so-called K-theoretical Hall algebra.
In our context, we consider the category of constructible sheaves or $\mathcal{D}$-modules.
Let us denote by $\mathrm{D}\left(\bcoh_{\alpha}\right)$ one of $\dmod \left(\bcoh_{\alpha}\right)$ or $\mathsf{Shv} \left(\bcoh_{\alpha}\right)$,  depending on the choice of the sheaf setup.
We may endow the categories $\mathrm{D}\left(\bcoh\right)$ with a monoidal structure by considering the functor $\eis^{\coh}:= \left(\mathsf{p}^{\coh}\right)_! \left(\mathsf{q}^{\coh}\right)^*$,
this provides a categorification of the \textit{entire} Hall algebra of the curve.  
Furthermore, as the Hall algebra of a curve is a Hopf algebra, one may expect more algebraic structure on $\mathrm{D}\left(\bcoh\right)$. 
The comonoidal structure on $\mathrm{D}\left(\bcoh\right)$ can be endowed by the functor $\ct^{\coh}:= \left(\mathsf{q}^{\coh}\right)_! \left(\mathsf{p}^{\coh}\right)^*$. 
We need to show $\ct^{\coh}$ is well-defined for both choice of sheaf theory. The idea of proof is parallel to the one \cite{drinfeld2016Geometric}, we can show the \textit{second adjunction} result for the functor $\ct^{\coh}$: it is isomorphic to the following opposite coherent constant term functor
$$\ct^{\coh,-}_*:= \left(\mathsf{q}^{\coh,-}\right)_* \left(\mathsf{p}^{\coh,-}\right)^!$$
where the maps $\mathsf{q}^{\coh,-}$ and $\mathsf{p}^{\coh,-}$ come from the opposite extension correspondence 
$$\bcoh_r \times \bcoh_s \xleftarrow{\mathsf{q}^{\coh,-}} \widetilde{\bcoh}_{r,s}^{-} \xrightarrow{\mathsf{p}^{\coh,-}} \bcoh_{r+s}$$ 
the stack $\widetilde{\bcoh}_{r,s}^{-}$ in the middle classifies the extensions in a reverse way. 
As a result, $\ct^{\coh}$ can be regarded as the right adjoint functor of $\eis^{\coh,-}$. 
To compare with $\bbun$, the generic part of $\widetilde{\bcoh}_{r,s}$ is given by $\bbun_{P}$ while the generic part of $\widetilde{\bcoh}_{r,s}^-$ is given by $\bbun_{P^-}$, where $P^-$ is the opposite parabolic of $P$. 
To warp up, the functors $\eis^{\coh}$ and $\ct^{\coh}$ endow $\mathrm{D}\left(\bcoh\right)$ a monoidal and a comonoidal structure respectively. 
We call $\mathrm{D} \left(\bcoh\right)$ the Hall category of the curve $X$, 
Proposition \ref{prop:alg-coalg-cat} reveals that $\mathrm{D} \left(\bcoh\right)$ is an $\mathbb{E}_1$-algebraic (as well as a co-algebraic) object in $\mathsf{DGCat}$, the category of DG categories. 

From the categorical perspective, the duality of Hall algebras of curves is related to the miraculous duality as in \ref{sect:intro-cat-dual}. 
For the case of $\bbun_G$, it is shown in \cite{gaitsgory2017strange} that $\bbun_G$ is miraculous and that the equivalence functor $\operatorname{Ps-Id}_{\bbun_G, !}$ is related with a 'strange' functional equation of Eisenstein series. 
In the case of $\bcoh_{\alpha}$, our third main result in part I concerns various categorical properties of $\dmod \left(\bcoh\right)$ and $\mathsf{Shv}\left(\bcoh\right)$, in analogy to those of $\bbun_G$:
\begin{athm} \label{intro:thm-mira}
(=Theorem \ref{thm:coh-mira}) The stack $\bcoh_{\alpha}$ is miraculous.
\end{athm}

\subsection{Auxiliary results and sketches of proofs} 
In this section of the introduction, we are going to sketch some ideas of proofs and outline some auxiliary constructions and results.
\subsubsection{Sketch of the proof of Theorem \ref{intro:thm-cb-fq}} \label{sect:intro-pr-thma}
Along the diagram \ref{diag:intro-coh}, we define two functors 
\begin{equation*}
\eis^{\coh}:= \left(\mathsf{p}^{\coh}\right)_! \left(\mathsf{q}^{\coh}\right)^* \text{ and } 
\ct^{\coh}:= \left(\mathsf{q}^{\coh}\right)_! \left(\mathsf{p}^{\coh}\right)^*
\end{equation*} 
Laumon's Eisenstein sheaves are defined to be of the form $\eis^{\coh}_{\underline{\alpha}} \left(\mathbf{1}_{\underline{\alpha}}\right)$, where $\underline{\alpha}=(\alpha_1,...,\alpha_s)$ is a tuple such that each $\alpha_i$ has rank $\leqslant 1$. 
Let $\mathsf{P}^{\coh}$ be the collection of perverse sheaves on $\bcoh$ that appear as a direct summand, up to a shift, in Eisenstein sheaves;
the elements in $\mathsf{P}^{\coh}$ are called Lusztig's perverse sheaves. 
Define $\mathsf{Q}^{\coh}_{\oplus}$ to be the category of semisimple complexes that is additively generated (i.e. under direct sums and degree shifts) by $\mathsf{P}^{\coh}$.
We construct a category $\mathsf{Q}^{\coh}$ by taking the locally finite completion of $\mathsf{Q}^{\coh}_{\oplus}$. 
The space of Frobenius trace $\bux:= \operatorname{Tr} \left(\operatorname{Frob}, K_0 \left(\mathsf{Q}^{\coh}\right)\right)$ is then a completion of $\bsym{\mathfrak{U}}_X:= \operatorname{Tr} \left(\operatorname{Frob}, K_0 \left(\mathsf{Q}^{\coh}_{\oplus}\right)\right)$. 
The functor $\eis^{\coh}$ preserves $\mathsf{Q}^{\coh}$  in a natural sense and induces an algebra structure on $\bux$. 
We obtain an inclusion $\widehat{\mathbf{H}}_{X}^{\operatorname{sph}} \subseteq \operatorname{Tr} \left(\operatorname{Frob}, K_0 \left(\mathsf{Q}^{\coh}\right)\right)$, as algebra structures on both sides are given by $\eis^{\coh}$ and the generators of $\widehat{\mathbf{H}}_{X}^{\operatorname{sph}}$ belong to $\bux$. 
Theorem \ref{intro:thm-cb-fq} amounts to showing the inclusion in the reverse direction. 
We proceed by induction on rank, assuming that the isomorphism in Theorem \ref{intro:thm-cb-fq} holds for functions in $\widehat{\mathbf{H}}_{X_0}^{\operatorname{sph}}$ which are supported on stacks $\bcoh_{\alpha}$ with $\operatorname{rk}(\alpha)<r$. 
By an elementary calculation of $\operatorname{Ext}$-groups, we see that functions in $\operatorname{Tr} \left(\operatorname{Frob}, K_0 \left(\mathsf{Q}^{\coh}\right)\right)$ that are supported on 'sufficiently unstable' Harder-Narasimhan strata occur in the image of the Eisenstein product for lower rank functions. 
To wit, we need to clarify how the functors $\eis^{\coh}$ and $\ct^{\coh}$ talk to each other. 
In fact, the functor $\ct^{\coh}$ yields a coalgebra structure on $\widehat{\mathbf{H}}_X$ and we prove the following compatibility between $\eis^{\coh}$ and $\ct^{\coh}$ called the \textit{coherent Langlands formula}, which makes $\widehat{\mathbf{H}}_X$ a bialgebra. 
\begin{athm} [=Theorem \ref{thm:lan-for-coh}] \label{intro:thm-lang}
The composition of functor $\ct^{\coh}_{r,s} \circ \eis^{\coh}_{p,q}$ admits a filtration whose graded pieces are of the form
\begin{equation*}
\left(\eis_{a,c}^{\coh} \times \eis_{b,d}^{\coh} \right) \circ 
\mathcal{R}_b^c \circ \left(\ct^{\coh}_{a,b} \times \ct^{\coh}_{c,d}\right)
\end{equation*}
where the functor $\mathcal{R}_b^c$ is the equivalence induced by the swapping isomorphism $\bcoh_{b,c} \xrightarrow{\cong} \bcoh_{c,b}$. The indexing set of the filtration is the set of contingency matrices $\mathbb{M}= \left(\begin{array}{cc} 
a & b \\
c & d
\end{array}\right)$ with nonnegative entries that sum horizontally to $[p,q]$ and vertically to $[r,s]$. 
\end{athm}
Note that Theorem \ref{thm:lan-for-coh} can be stated in a more general form using the associativity of $\eis^{\coh}$ and coassociativity of $\ct^{\coh}$.
The proof provides a geometric counterpart of Green's theorem \ref{intro:thm-green}.

We are thus reduced to considering functions whose support consists only of a finite union of certain Harder-Narasimhan strata that we call \textit{almost stable}. 
For a fixed class $\alpha$, the subspace 
\begin{equation*}
\hat{\bsym{\mathfrak{U}}}_X^{+, \mathsf{as}}[\alpha]:= \bux[\alpha] \big/ \widehat{\mathbf{H}}_X^{\operatorname{sph},\mathsf{vus}}[\alpha] \subseteq \bux[\alpha]
\end{equation*}
of functions over $\bcoh_{\alpha}$ supported on the almost stable strata is finite dimensional and carries a non-degenerate inner product $\left<-,-\right>$. 
To show the desired isomorphism, it suffices to find for each $f \in \hat{\bsym{\mathfrak{U}}}_X^{+, \mathsf{as}}$ an element in $g \in \widehat{\mathbf{H}}_X^{\operatorname{sph}}$ such that $\left<f,g\right> \neq 0$. 
Using the adjointness of operators $\eis^{\coh}, \ct^{\coh}$ with respect to the inner product and induction hypothesis, 
the problem can be further reduced to showing that the strictly parabolic part of the map $\ct^{\coh}$ is injective on $\hat{\bsym{\mathfrak{U}}}_X^{+}$. In other words, we have to show that $\hat{\bsym{\mathfrak{U}}}_X^{+}$ contains no cuspidal function. For this, we use some recent results in the restricted form of the geometric Langlands conjecture, see \cite{arinkin2022stack}.
Note that such a conservativity statement is known for geometric constant term functors over the Eisenstein generated part in the automorphic sheaf category. 
To make the precise link with our case, we prove that the restriction of $\eis^{\coh}$ to the vector bundle part is identical to Braverman-Gaitsgory's \textit{compactified Eisenstein series} defined in \cite{braverman2002Geometric}. 
We further show that $\mathsf{P}^{\coh}$ can be decomposed as a product $\mathsf{P}^{\bun} \times \mathsf{P}^{\tor}$ (see Theorem \ref{thm:coh-bun-tor}), where elements in $\mathsf{P}^{\bun}$ are Lusztig's perverse sheaves obtained from compactified Eisenstein and $\mathsf{P}^{\tor}$ contains the Lusztig sheaves supported on $\bcoh_0$. 
We then conclude using a comparison between compactified and geometric Eisenstein series functors as in \cite{braverman2008Deformations}. \\
Furthermore, we need to show that elements in $\left\{f_{\mathbf{P}}=\operatorname{Tr}\left(\operatorname{Frob}, \mathbf{P}\right)\right\}_{\mathbf{P} \in \mathsf{P}^{\coh}[\alpha]}$ are linearly independent. 
Based on the isomorphism $\bux \cong \widehat{\mathbf{H}}^{\operatorname{sph}}_{X_0}$, we reduce to find an open exhaustion $\mathcal{U}_i$ of $\bcoh_{\alpha}$ such that $\left\{f_{\mathbf{P}}|_{\mathcal{U}_i}\right\}_{\mathbf{P} \in \mathsf{P}^{\coh}[\alpha]}$
are linearly independent. 
We show this by considering the \textit{Shuffle algebra} $\mathbf{A}_{X_0}$ of the curve, whose rank $r$-graded piece is a subspace of Laurent polynomials of $r$-variables. 
On one hand, it is known \cite{schiffmann2012Hall} that there is an algebraic isomorphism $\widehat{\mathbf{H}}^{\operatorname{sph},\bun}_{X_0} \cong \mathbf{A}_{X_0}$ for any curve $X_0$.  
On the other hand, in \cite{negut2022Shuffle}, Negut associates elements in $\mathbf{A}_{X_0}$ a polygon and defines a slope function on $\mathbf{A}_{X_0}$. It is moreover proved in \textit{loc. cit.} that there is an isomorphism of vector spaces:
\begin{thm}
The ordered multiplication induces isomorphism
\begin{equation*}
	\overleftarrow{\bigotimes}_{\nu \in \mathbb{Q}} \mathbf{S}^{\nu}_{X_0} \cong \mathbf{A}_{X_0}
\end{equation*}
where $\mathbf{S}^{\nu}_{X_0}$ is certain subalgebra of $\mathbf{A}_{X_0}$ that contains elements with slope $\leqslant \nu$, whose $r$-graded piece is finite dimensional for any $r$. The ordered multiplication means the slopes are selected in an increasing order.
\end{thm}
This theorem can be viewed as giving a PBW-basis for $\mathbf{A}_{X_0}$ as well as $\widehat{\mathbf{H}}_{X_0}^{\operatorname{sph},\bun}$.
As an application, we prove a refined version of the above theorem: for a fixed class $\alpha = (r,d) \in \mathbf{Z}^{++}$, consider a concave function $\mathcal{P}: [0,r] \to \mathbb{R}$ with $\mathcal{P}(0)=0, \mathcal{P}(r)=d$, 
let $\operatorname{HN}(\alpha)[\mathcal{P}]$ be the set of HN-types of $\alpha$ whose HN-polygons are below $\mathcal{P}$. 
Let $\mathbf{A}_{X_0}^{\leqslant \mathcal{P}}[\alpha]$ be subspace of $\mathbf{A}_{X_0}[\alpha]$ contains elements whose associated polygon is below $\mathcal{P}$. 
Then we prove:
\begin{prop}
For $\alpha, \mathcal{P}$ as above, there is a refined isomorphism 
\begin{equation*}
	\bigoplus_{\underline{\alpha} \in \operatorname{HN}(\alpha)[\mathcal{P}]} \overleftarrow{\bigotimes}_{\nu(\alpha_i)} \mathbf{S}^{\nu(\alpha_i)}_{X_0}[\operatorname{rk}(\alpha_i)] \cong 
	\mathbf{A}_{X_0}^{\leqslant \mathcal{P}}[\alpha]
\end{equation*}
\end{prop} 
On the other hand, let $\bbun_{\alpha}^{\mathcal{P}} \subseteq \bbun_{\alpha}$ be the substack containing $\mathcal{E}$ such that the HN-polygon $\operatorname{Pol}(\mathcal{E})$ of $\mathcal{E}$ is below $\mathcal{P}$. 
And let $\widehat{\mathbf{H}}_{X_0}^{\operatorname{sph},\leqslant \mathcal{P}}[\alpha] \subseteq \widehat{\mathbf{H}}_{X_0}^{\operatorname{sph},\bun}[\alpha]$ be the subspace containing functions whose support locates in $\bbun_{\alpha}^{\leqslant \mathcal{P}}$, 
then we have: 
\begin{thm}
(1) For $\mathcal{P}$ concave enough, there is an isomorphism 
\begin{equation*}
	\widehat{\mathbf{H}}_{X_0}^{\operatorname{sph},\leqslant \mathcal{P}}[\alpha] \cong \mathbf{A}_{X_0}^{\leqslant \mathcal{P}} [\alpha]
\end{equation*}
(2) The dimension of the finite dimensional subspace $\mathbf{S}^{\nu}_{X_0}[r]$ is invariant under base change. Namely for $e \geqslant 1$, $\operatorname{dim} \left(\mathbf{S}^{\nu}_{X_0}[r]\right) = \operatorname{dim} \left(\mathbf{S}^{\nu}_{X_0 \times_{\mathbb{F}_q} \mathbb{F}_{q^e}}[r]\right)$. 
\end{thm}
Combine Theorem and Proposition, we can deduce that for any concave enough $\mathcal{P}$, the dimension $\operatorname{dim} \left(\widehat{\mathbf{H}}_{X_0}^{\operatorname{sph},\leqslant \mathcal{P}}[\alpha]\right)$ is invariant under base change, 
which leads to the consequence that $\left\{f_{\mathbf{P}}\right\}_{\mathbf{P} \in \mathsf{P}^{\coh}_{\alpha}}$ are linearly independent. 

\subsubsection{Sketch of the proof of Theorem \ref{intro:thm-cb-cc}}

In \cite{hennecart2024Geometrica}, Hennecart showed that for a fixed quiver $\overrightarrow{Q}$, the characteristic cycle map induces an algebra isomorphism
\begin{equation*}
\operatorname{CC}: K_0 \left(\mathsf{Q}_{\overrightarrow{Q}}\right) \longrightarrow H_{\operatorname{top}}^{\operatorname{BM}} \left(\Lambda_{\overrightarrow{Q}}\right)
\end{equation*}
where $\mathsf{Q}_{\overrightarrow{Q}}$ is the category generated by Lusztig's perverse sheaves of quiver representations and $\Lambda_{\overrightarrow{Q}}$ is Lusztig's nilpotent stack in the moduli stack of preprojective representations.

In our case, we consider a complex curve $X$. The category $\mathsf{Q}^{\coh}$ can be similarly defined as in \ref{sect:intro-pr-thma}. 
Unlike the stacks of representations of a quiver, the stacks $\bcoh_{\alpha}$ are not quasi-compact. 
We first introduce an inductive version of characteristic cycle for Eisenstein sheaves, 
based on the fact that locally $\bcoh_{\alpha}$ can be written as quasi-compact quotient stacks. 
This gives a so-called \textit{inductive characteristic cycle} map: $\operatorname{CC}^{\mathsf{ind}}: K_0 \left(\mathsf{Q}^{\coh}\right) \longrightarrow H_{\operatorname{top}}^{\operatorname{BM}} \left(\bgn\right)$, 
where the right hand side is the top degree Borel-Moore homology of the global nilpotent cone in $\bhi = T^* \bcoh$.  
We show that $\operatorname{CC}^{\mathsf{ind}}$ is an algebra morphism, where the algebraic structure on $H_{\operatorname{top}}^{\operatorname{BM}} \left(\bgn\right)$ comes from extension diagram of Higgs sheaves (see for example \cite{sala2020Cohomological}).

From the explicit description of irreducible components in $\bgn$ obtained by Bozec \cite{bozec2022Irreducible}, one can see easily the surjectivity of the morphism $\operatorname{CC}^{\mathsf{ind}}$, thanks to the fact that it is compatible with $\eis^{\coh}$. 
However, unlike the quiver cases in which one can use a graded dimension argument, the compatibility of $\operatorname{CC}^{\mathsf{ind}}$ with the algebra structures on both sides alone does not imply the fact that it is an isomorphism.
The crucial step in the proof of Theorem \ref{intro:thm-cb-cc} is to show the injectivity of $\operatorname{CC}^{\mathsf{ind}}$, by exploiting the existence of a nontrivial coalgebra structure $\mathbf{H}_{\operatorname{top}}^{\operatorname{BM}}\left(\bgn\right)$. Such a coalgebra structure was defined very recently in \cite{davison2026Hecke}. It is inherited from a coalgebra structure on the full Borel-Moore homology of Higgs stacks $H_*^{\operatorname{BM}} \left(\bhi\right)$ whose construction is inspired by Donaldson-Thomas theory. \\
More concretely, note that the (-1)-shifted cotangent space $\mathbf{T}^*[-1]\bhi$ can be identified with $\bsym{\mathfrak{M}}_{T^* X \times \mathbb{A}^1}$, the derived stack of coherent sheaves with proper support on the $3$ Calabi-Yau variety $T^* X \times \mathbb{A}^1$. 
This equips $\mathbf{T}^*[-1]\bhi_{\alpha}$ with a $(-1)$-\textit{shifted symplectic structure}. 
For a stack $\mathcal{X}$ which is $(-1)$-shifted symplectic, there exists a so-called \textit{DT-sheaf} or \textit{Joyce sheaf} $\bsym{\varphi}$, which is a perverse sheaf over $\mathcal{X}$ with favorable properties. The construction of DT-sheaves has been introduced in \cite{ben-bassat2015Darboux, brav2018Darboux}. 
Moreover, it is proved by Kinjo in \cite{kinjo2022Dimensional} that there is a \textit{dimensional reduction} phenomena: 
let $\pi: \mathbf{T}^*[-1]\bhi \to \bhi$ be the natural projection, then we have 
$$(\pi)_* \left(\bsym{\varphi}\right) = \mathbb{D} \mathbb{C}_{\bhi} [\mathbf{shift}]$$
where the shift equals to $\operatorname{dim}\left(\bhi_{\alpha}\right)$ on each $\bhi_{\alpha}$. As a result, the entire Borel-Moore homology $H_{*}^{\operatorname{BM}} \left(\bhi\right)$ can be recovered from cohomology of the complex $R \Gamma \left(\mathbf{T}^*[-1]\bhi, \bsym{\varphi}\right)$. \\
The appearance of $\mathbb{A}^1$ yields a co-factorization structure: 
we can pass to $\bsym{\mathfrak{M}}_{T^* X \times \mathbb{A}^1}^{\operatorname{an}}$, the analytification of the stack $\bsym{\mathfrak{M}}_{T^* X \times \mathbb{A}^1}$. 
For $U_1, U_2$ two disconnected convex open set in $\mathbb{C}$, 
there is an open substack $\bsym{\mathfrak{M}}_{T^* X \times U_1}^{\operatorname{an}} \times \bsym{\mathfrak{M}}_{T^* X \times U_2}^{\operatorname{an}}$ in $\bsym{\mathfrak{M}}_{T^* X \times \mathbb{A}^1}^{\operatorname{an}}$. 
Moreover, the DT-sheaf $\bsym{\varphi}$ restricts to an exterior product $\bsym{\varphi}_{U_1} \boxtimes \bsym{\varphi}_{U_2}$ on $\bsym{\mathfrak{M}}_{T^* X \times U_1}^{\operatorname{an}} \times \bsym{\mathfrak{M}}_{T^* X \times U_2}^{\operatorname{an}}$. 
Over each piece $\bsym{\mathfrak{M}}_{T^* X \times U_i}^{\operatorname{an}}$, there is an equivalence of complexes 
$$R \Gamma \left(\bsym{\mathfrak{M}}_{T^* X \times U_i}^{\operatorname{an}}, \bsym{\varphi}_{U_i}\right) \cong R \Gamma \left(\bsym{\mathfrak{M}}_{T^* X \times \mathbb{A}^1}^{\operatorname{an}}, \bsym{\varphi}\right)$$
Thus, there is an induced co-factorization structure over $H_{*}^{\operatorname{BM}} \left(\bhi\right) \cong H_* \left(\bhi^{\operatorname{an}}\right)$ 
with respect to the restriction 
from $\left(\bsym{\mathfrak{M}}_{T^* X \times \mathbb{A}^1}^{\operatorname{an}}, \bsym{\varphi}\right) $ to 
$\left(\bsym{\mathfrak{M}}_{T^* X \times (U_1 \cup U_2)}^{\operatorname{an}}, \bsym{\varphi}_{U_1} \boxtimes \bsym{\varphi}_{U_2} \right)$.
We show the coalgebraic structure on $H_*^{\operatorname{BM}}\left(\bhi\right)$ descends to $H_{\operatorname{top}}^{\operatorname{BM}} \left(\bgn\right)$. 
On the another side, the coalgebraic structure on $K_0 \left(\mathsf{Q}^{\coh}\right)$ is given by $\ct^{\coh}$, and we show there is a compatibility between coproducts on both sides and the inductive characteristic cycle maps.
This compatibility, in turn, leads to the injectivity of $\operatorname{CC}^{\mathsf{ind}}$, in combining with the conservativity of $\ct^{\coh}$ on $\mathsf{Q}^{\coh}$. 

\subsubsection{Sketch of the proof of Theorem \ref{intro:thm-mira}}
For a stack $\mathcal{X}$ such that $\dmod(\mathcal{X})$ is dualizable (which is not true in general if $\mathcal{X}$ is not quasicompact), 
we have 
\begin{equation*}
\operatorname{LFunc}_{\mathsf{DGCat}} \left(\dmod(\mathcal{X})^{\vee}, \dmod(\mathcal{X})\right) \cong \dmod \left(\mathcal{X} \times \mathcal{X}\right)
\end{equation*}
Thus an element $\mathbf{F} \in \dmod \left(\mathcal{X} \times \mathcal{X}\right)$ induces a functor from the dual category $\dmod(\mathcal{X})^{\vee}$ to $\dmod(\mathcal{X})$. 
We say $\mathcal{X}$ is \textit{miraculous} if the functor $\operatorname{Ps-Id}_{\mathcal{X},!}: \dmod(\mathcal{X})^{\vee} \to \dmod(\mathcal{X})$ induced by the element $\Delta_! \left(\mathbb{C}_{\mathcal{X}}\right)$ is an equivalence, 
where $\Delta: \mathcal{X} \to \mathcal{X} \times \mathcal{X}$ is the diagonal map.

The proof of the first part of Theorem \ref{intro:thm-mira} follows Drinfeld-Gaitsgory: the stack $\bcoh_{\alpha}$ can be stratified by Harder-Narasimhan filtration such that any quasicompact open in $\bcoh_{\alpha}$ is contained in a union of Harder-Narasimhan strata, each of them is \textit{truncative}. 
For the second part, the equivalence of the functor $\operatorname{Ps-Id}_{\bcoh_{\alpha},!}$ can be reduced to the existence of continuous right adjoint. 
As a coherent sheaf can be decomposed non-canonically into a direct sum of vector bundle and torsion part, 
the stack $\bcoh_{\alpha}$ can be separated into $\bbun_{\operatorname{rk}(\alpha)}$ part and torsion part.
To prove the miraculousity, we already had the result for $\bbun_n$ as a special case of the theorem in \cite{gaitsgory2017strange}.
We still need to prove the miraculousity for $\bcoh_0$, the stack of torsion sheaves. 
To wit, we first prove the following result 
\begin{athm} [=Theorem \ref{thm:mira-ch}] \label{intro:thm-mira-g}
For reductive group $G$ with Lie algebra $\mathfrak{g}$, the stack $\left[\mathfrak{g}\big/G\right]$ is miraculous.
\end{athm}
The Theorem \ref{intro:thm-mira-g} describes the Deligne-Lusztig duality for Lie algebras and the proof of Theorem \ref{intro:thm-mira-g} involves wonderful compactification of $\overline{G}$, following the idea in \cite{yomdin2019Deligne}. 
When we take $\alpha$ to be $(0,d)$, the stack $\bcoh_{(0,d)}$ classifies torsion sheaves of degree $d$ on $X$, if we take $X$ to be affine line $\mathbb{A}^1$, then $\bcoh_{(0,d)}(\mathbb{A}^1) = \left[\mathfrak{gl}_d \big/\mathrm{GL}_d\right]$, which is miraculous by Theorem \ref{intro:thm-mira-g}. 
To conclude, we show that the miraculousity of $\bcoh_{(0,d)}(X)$ can be deduced by a gluing argument from that on $\mathbb{A}^1$'s. 
For general class $\alpha$, the stack $\bcoh_{\alpha}$ admits an open exhausion given by torsion degree. For each part with fixed torsion degree, its miraculousity is provided by both $\bbun_{\mathrm{GL}_n}$ and $\bcoh_{(0,d)}$ and this leads to the miraculousity of the whole stack $\bcoh_{\alpha}$.

In addition, it was shown in \cite{arinkin2022Automorphica} that the space of automorphic forms can be realized as categorical trace of Frobenius over $\mathsf{Shv}_{\mathsf{Nilp}} \left(\bbun_G\right)$, namely 
\begin{equation*}
\operatorname{Tr} \left(\operatorname{Frob}, \mathsf{Shv}_{\mathsf{Nilp}} \left(\bbun_G\right)\right) \cong 
\operatorname{Funct}_c \left(\bbun_G(\mathbb{F}_q), \overline{\mathbb{Q}_{\ell}}\right)
\end{equation*}
One may wonder if such equivalence holds for $\bcoh_{\alpha}$. Unfortunately it is not true in general. Instead, we prove the following trace result for character sheaves. 
\begin{athm}[=Theorem \ref{thm:cs-decom}] \label{intro:thm-cs-decom}
Let $\mathfrak{g}$ be the Lie algebra of a connected reductive group $G$ defined over $\bar{\mathbb{F}}_q$. 
Denote $\mathsf{Shv}^{\operatorname{ch}} \left(\mathfrak{g}\big/G\right)$ the category of character sheaves on $\mathfrak{g}$, then we have
\begin{equation*}
\operatorname{Tr} \left(\operatorname{Frob}, \mathsf{Shv}^{\operatorname{ch}} \left(\mathfrak{g}\big/G\right)\right) \cong 
\operatorname{Funct}_c \left(\mathfrak{g}\big/G(\mathbb{F}_q), \overline{\mathbb{Q}_{\ell}}\right)
\end{equation*}
\end{athm}
\subsection{Structure of the paper}
The paper is organized as follows: \\
In Section \ref{sect:coh-pre} we recall definition of stacks of coherent sheaves on curve $\bcoh_{\alpha}$ and basic properties, we also introduce categorical properties for sheaves on $\bcoh_{\alpha}$. \\
In Section \ref{sect:hall} we introduce the (variation of) Hall algebras on a curve and the Hall category. We also prove the coherent Langlands formula (Theorem \ref{intro:thm-lang}). \\
In Section \ref{sect:cb} we recall the construction of Lusztig perverse sheaves and give the definition of Laumon-Lusztig category, in the end of this Section, we prove Theorem \ref{intro:thm-cb-fq}. \\
In Section \ref{sect:ss-eis} we recall the stack of Higgs sheaves, global nilpotent cone and DT-sheaves. We give the construction of inductive characteristic cycles and prove Theorem \ref{thm:cc-isom}. \\
In the Appendix \ref{sect:app-a}, we recall the notion of second adjunction and Deligne-Lusztig involution, and we put the proof of Theorem \ref{intro:thm-mira}, Theorem \ref{intro:thm-mira-g} and Theorem \ref{intro:thm-cs-decom} there. 
In the Appendix \ref{sect:app-b}, we recall some basic notions and properties of analytification and DT-sheaves that we used in Section \ref{sect:ss-eis}.
\subsection{Acknowledgement} This work forms part of my thesis. I am deeply grateful to my thesis supervisor Olivier Schiffmann for his guidance and encouragement throughout this project, and without whose ideas and insights this work would not have been possible, from whom I have learned a great deal of mathematics, much of which has gone into this paper.
I would also like to thank Dennis Gaitsgory for his interest in this work, for patiently guiding me through many aspects of the geometric Langlands program, and for pointing out many errors in an earlier draft.
I am also grateful to Lin Chen for suggesting a crucial strategy to prove the miraculousity, and to Tasuki Kinjo for pointing out the Fourier transform method in an email exchange with Schiffmann. 
Besides, I would also like to thank Alexis Bouthier, Chenjing Bu, Benjamin Hennion, Hyungseop Kim, Marius Kjærsgaard, Kevin Lin, Raphaël Picovschi, Sam Raskin, Wyatt Reeves and Nicolas Seroux for their helpful discussions and comments.
The work was supported by the École Doctorale de Mathématique Hadamard (EDMH). I would also like to thank the Max-Planck-Institut für Mathematik for its hospitality during my visit.
\subsection{AI disclosure} 
The writings and proofs are human generated. The manuscript was carried out in May 2026 and was subsequently revised in October 2026, AI tools were used solely for reference searches until that point. GPT-6 was later used for a proofread, in particular the mistakes in the original texts of Proposition 3.27, Lemma 3.56, Proposition A.19 and other typos were found by GPT-6.

\clearpage
\addtocontents{toc}{\protect\setcounter{tocdepth}{2}}
\section{Stacks and categories of coherent sheaves on curves} \label{sect:coh-pre}
This section is divided into three parts. 
The first part reviews the basic properties of coherent sheaves and vector bundles on curves that we will need, as well as the corresponding moduli stacks of coherent sheaves. 
The second part is devoted to introducing stacks of filtrations, namely Harder-Narasimhan strata. 
Finally, in the third part, we fix conventions concerning categories of constructible sheaves and $\mathcal{D}$-modules on the stacks introduced above, we study also properties of these categories.  
\subsection{Coherent sheaves and vector bundles on curves} \label{sect:coh-ab}
The purpose of this section is to fix the notation concerning the stacks of coherent sheaves on
a smooth projective curve. 
Throughout, we let $\mathbf{k}= \overline{\mathbb{F}}_q$ or $\mathbb{C}$ be an algebraically closed field.
\subsubsection{The curve}
Let $X$ be a smooth projective connected curve over $\mathbf{k}$ with genus $g_X$. 
We denote by $\mathsf{Coh}(X)$ the abelian category of coherent sheaves on $X$ over $\mathbf{k}$ and write
\begin{equation*}
\left(\operatorname{rk}, \operatorname{deg}\right): K_0 \left(\mathsf{Coh}(X)\right) \to \mathbb{Z}^2 
\end{equation*}
the rank and degree functions. We put
$$\mathbf{Z}^+ := \left\{(r,d) \in \mathbb{Z}^2 \longmid r\geqslant 1 \text{ or } r=0, d\geqslant 0\right\} \subseteq \mathbb{Z}^2, \qquad  
\mathbf{Z}^{++}:= \mathbb{Z}_{\geqslant 1} \times \mathbb{Z} \subseteq \mathbf{Z}^+ $$
Then $\mathbf{Z}^+$ is the image of the map $(\operatorname{rk},\operatorname{deg})$. 
To an object $\mathcal{F} \in \mathsf{Coh}(X)$, we associate its \textit{numerical class}  $\left(\operatorname{rk}(\mathcal{F}), \operatorname{deg}(\mathcal{F})\right) \in \mathbf{Z}^+$ and write for $[\mathcal{F}]$ its class in $K_0 \left(\mathsf{Coh}(X)\right)$. 
Also, we denote by $\mathsf{Bun}(X), \mathsf{Tor}(X)$ the full subcategories in $\mathsf{Coh}(X)$ of vector bundles, i.e. locally free coherent sheaves and torsion coherent sheaves on $X$ respectively. 
The Euler form $$K_0(\mathsf{Coh}(X))^{\otimes 2} \to \mathbb{Z}, \quad
[\mathcal{F}] \otimes [\mathcal{G}] \mapsto \left<[\mathcal{F}],[\mathcal{G}]\right>:= \sum_{i=0}^1 (-1)^{i}\operatorname{dim} \operatorname{Ext}^i \left(\mathcal{F}, \mathcal{G}\right)$$ is given explicitly by 
\begin{equation*}
\left<[\mathcal{F}],[\mathcal{G}]\right> = (1-g_X) \operatorname{rk}(\mathcal{F}) \operatorname{rk}(\mathcal{G}) + \left| \begin{array}{cc}
\operatorname{rk}(\mathcal{F}) & \operatorname{rk}(\mathcal{G}) \\ 
\operatorname{deg}(\mathcal{F}) & \operatorname{deg}(\mathcal{G})
\end{array}\right| 
\end{equation*}
For coherent sheaves on a smooth curve, the condition of being locally free is the same as being torsion free and any $\mathcal{F} \in \mathsf{Coh}(X)$ fits into a canonical short exact sequence 
\begin{equation}
0 \longrightarrow \mathcal{F}^{\tor} \longrightarrow \mathcal{F} \longrightarrow \mathcal{F}^{\bun} \longrightarrow 0 
\label{eq:coh-split}
\end{equation} 
where $\mathcal{F}^{\tor} \in \mathsf{Tor}(X)$ and $\mathcal{F}^{\bun} \in \mathsf{Bun}(X)$. 
Moreover, \ref{eq:coh-split} splits non-canonically.  
\subsubsection{Harder-Narasimhan filtration} 
Next, we introduce the Harder-Narasimhan filtration of coherent sheaves on $X$. 
Recall that the \textit{slope} of $\mathcal{F} \in \mathsf{Coh}(X)$ is defined as 
\begin{equation*}
\mu(\mathcal{F}) = \frac{\operatorname{deg}(\mathcal{F})}{\operatorname{rk}(\mathcal{F})} \in \mathbb{Q} \cup \left\{\infty\right\}
\end{equation*}
The slope depends only on the numerical class, we also write $\mu(\alpha)$ for $\alpha \in \mathbf{Z}^+$. In particular $\mu(\mathcal{F})=\infty$ if and only if $\mathcal{F} \in \mathsf{Tor}(X)$. \\
A coherent sheaf $\mathcal{F} \in \mathsf{Coh}(X)$ is said to \textit{semistable} if the slope of any subsheaf $\mathcal{F}' \subseteq \mathcal{F}$ satisfies $\mu(\mathcal{F}') \leqslant \mu(\mathcal{F})$.
For any $\mu \in \mathbb{Q} \cup \left\{\infty\right\}$, let $\mathsf{Coh}^{\mu-\mathsf{ss}}$ be the full subcategory of semistable coherent sheaves with slope $\mu$, it is an abelian subcategory of $\mathsf{Coh}(X)$.
We have the following Lemma:
\begin{lma}\label{lma:ext-unstable}
Let $\mathcal{F}_1 \in \mathsf{Coh}^{\mu_1-\mathsf{ss}}$ and $\mathcal{F}_2 \in \mathsf{Coh}^{\mu_2-\mathsf{ss}}$ be semistable sheaves of slope $\mu_1$, $\mu_2$ respectively,\\
(1) If $\mu_2 > \mu_1$, then $\operatorname{Hom}\left(\mathcal{F}_2, \mathcal{F}_1\right) = 0$; \\
(2) If $\mu_1 + 2g_X -2 < \mu_2$, then $\operatorname{Ext}^1 \left(\mathcal{F}_1, \mathcal{F}_2\right) = 0$.
\end{lma}
Any coherent sheaf $\mathcal{F} \in \mathsf{Coh}(X)$ admits a unique strict filtration by sub-coherent sheaves $$0=\mathcal{F}_0 \subsetneq \mathcal{F}_1 \subsetneq \mathcal{F}_2 \subsetneq ... \subsetneq \mathcal{F}_s = \mathcal{F}$$
such that $\mu \left(\mathcal{F}_i\big/\mathcal{F}_{i-1}\right) > \mu \left(\mathcal{F}_{i+1}\big/\mathcal{F}_{i}\right)$ holds for any $i=1,...,k-1$ and 
each quotient $\mathcal{F}_i \big/\mathcal{F}_{i-1}$ is semistable. 
This filtration is called the \textit{Harder-Narasimhan filtration} (HN-filtration in short) of $\mathcal{F}$.
It is known that the HN filtration exists for coherent sheaves of curves defined over $\mathbb{F}_q$ and is stable under field extension. 
For any $\alpha \in \mathbf{Z}^+$, we put 
\begin{equation*}
\operatorname{HN}(\alpha) = \left\{\left(\alpha_1,...,\alpha_s\right) | \alpha_i \in \mathbf{Z}^+, \sum_i \alpha_i = \alpha, \mu(\alpha_i) > \mu(\alpha_{i+1}), \forall i\right\} 
\end{equation*}
Then $\operatorname{HN}(\alpha)$ contains certain partitions of $\alpha$ in $\mathbf{Z}^+$ and we call elements in $\operatorname{HN}(\alpha)$ partitions of $\alpha$ of Harder-Narasimhan type. 
Let $\operatorname{HN}: \mathsf{Coh}_{\alpha}(X) \to \operatorname{HN}(\alpha)$ be the function which associates a coherent sheaf $\mathcal{F} \in \mathsf{Coh}_{\alpha}(X)$ with the tuple $(\alpha_1,...,\alpha_s)$, where $\alpha_i$ is numerical class of $\mathcal{F}_{i}\big/ \mathcal{F}_{i-1}$ and $\mathcal{F}_{\bullet}=(0 \subsetneq \mathcal{F}_1 \subsetneq ... \subsetneq \mathcal{F}_s=\mathcal{F})$ is a HN-filtration of $\mathcal{F}$.
Graphically, any partition $\underline{\alpha}$ can be represented by the polygon $\operatorname{Pol}(\underline{\alpha})$ in $\mathbb{Q}^2$ connecting the points $0,\alpha_1, \alpha_1 + \alpha_2, ..., \sum_{k=1}^{i} \alpha_k$. 
Then $\underline{\alpha} = \left(\alpha_1, ..., \alpha_s\right)$ is of HN-type if and only if the corresponding polygon is convex, in which case we call it an HN polygon. \\ 
There is a partial order on $\operatorname{HN}(\alpha)$: for $\underline{\alpha_1}, \underline{\alpha_2} \in \operatorname{HN}(\alpha)$, 
we say $\underline{\alpha_1} \preceq \underline{\alpha_2}$ if the convex hull of the HN polygon $\operatorname{Pol}(\underline{\alpha_1})$ contains $\operatorname{Pol}(\underline{\alpha_2})$. 
\subsubsection{Stacks of coherent sheaves and \texorpdfstring{$G$}{Lg}-torsors on curve} \label{sect:coh-bun}
For $\alpha = (r,d) \in \mathbf{Z}^+$, we define the stack of coherent sheaves on $X$ of class $\alpha$ to be the functor: 
\begin{equation*}
\mathbf{Coh}_{\alpha}: S\in \mathsf{Sch}_{\mathbf{k}} \mapsto \left<\mathcal{F} \in \mathsf{Coh}(X \times S) \longmid 
\begin{array}{ll}
	\mathcal{F} \text{ flat over }S, \\
	\left[\mathcal{F}|_{X_s}\right]  = \alpha, \forall s:\operatorname{Spec}\mathbf{k} \to S
\end{array} 
\right> \in \mathsf{Gpd}
\end{equation*}
When $\alpha \in \mathbf{Z}^{++}$, we can also consider $\bbun_{\alpha}$ the stack classifying the vector bundles of class $\alpha$ on $X$:
\begin{equation*}
\bbun_{\alpha}: S\in \mathsf{Sch}_{\mathbf{k}} \mapsto \left<\mathcal{E} \in \mathsf{Fib}(X \times S) \longmid 
\begin{array}{ll}
\mathcal{E} \in \mathsf{Bun}_n(X \times S) \\
\operatorname{deg}(E|_{X_s}) = d 
\end{array} \right> \in \mathsf{Gpd}
\end{equation*}
In particular, $\bbun_{\alpha}$ is an irreducible open substack of $\bcoh_{\alpha}$
and we denote by $\jmath_{\alpha}: \mathbf{Bun}_{\alpha} \hookrightarrow \mathbf{Coh}_{\alpha}$ the open inclusion. 
We likewise define stack of coherent sheaves/vector bundles of rank $r$ on $X$, denoted by $\bcoh_r$ and $\bbun_r$ respectively. 
They decompose into connected components
\begin{equation*}
\bcoh_r= \bbigsqcup_{\alpha \in \mathbf{Z}^+, \operatorname{rk}(\alpha)=r} \bcoh_{\alpha}; \quad
\bbun_r= \bbigsqcup_{\alpha \in \mathbf{Z}^{++}, \operatorname{rk}(\alpha)=r} \bbun_{\alpha}.  
\end{equation*}
Let $\mathcal{E}_{\alpha} \in \mathsf{Coh} \left(\bcoh_{\alpha} \times X\right)$ be the universal sheaf, the tangent complex of $\bcoh_{\alpha}$ is given by 
$$\mathbb{T}_{\bcoh_{\alpha}}=(p_1)_* \mathcal{H}\mathrm{om}\left(\mathcal{E}_{\alpha}, \mathcal{E}_{\alpha}\right)[1]$$
where $p_1: \bcoh_{\alpha} \times X \to \bcoh_{\alpha}$ is the projection. 
The fiber of $\mathbb{T}_{\bcoh_{\alpha}}$ at a point $\mathcal{F} \in \bcoh_{\alpha}$ is concentrated in two degrees and can be computed to be 
$H^{-1}\left(\mathbb{T}_{\bcoh_{\alpha}}|_{\mathcal{F}}\right)= \operatorname{End}(\mathcal{F}), 
H^{0}\left(\mathbb{T}_{\bcoh_{\alpha}}|_{\mathcal{F}}\right)= \operatorname{Ext}^1(\mathcal{F}, \mathcal{F})$. 
We can deduce that both stacks $\bcoh_{\alpha}$ and $\bbun_{\alpha}$ are smooth algebraic stacks. 
Also, the dimension of $\bcoh_{\alpha}$ as well as $\bbun_{\alpha}$ can be calculated using characteristic formula, which is $(g_X-1)\left(\operatorname{rk}(\alpha)\right)^2$ and does not depend on the degree of $\alpha$, this gives the equi-dimensionality of the stacks $\bcoh_r$ and $\bbun_r$. \\
Also, it is convenient to write $\tau = (0,1) \in \mathbf{Z}^+$ and denote 
$\bcoh_{\tau d}$ the stack parametrize rank $0$, degree $d$ torsion sheaves on $X$. 
The stack $\bcoh_0 = \bbigsqcup_{d \geqslant 0} \bcoh_{\tau d}$ is of dimension zero.   
\begin{rmk}
(1) Later, we will need derived stacks of coherent sheaves/vector bundles on general schemes.
The stacks $\bcoh_{\alpha}$ and $\bbun_{\alpha}$ match with derived ones, due to the fact that $X$ is smooth projective of dimension $1$ and we have seen thus the cotangent complexes concentrate in degree $[-1,0]$. \\
(2) A vector bundle of rank $r$ on $X$ is the same as a $\mathrm{GL}_r$-torsor on $X$. 
For an affine group scheme $H$, we denote by $\bbun_H$ the mapping stack 
$\mathbf{Maps}(X,\operatorname{pt}\big/H)=\mathbf{Maps}(X, \mathbf{B}H)$,
it is known to be an algebraic stack that parametrize $H$-torsors on $X$. 
For $r \geqslant 1$, the stack $\bbun_{\mathrm{GL}_{r}}$ coincides with $\bbun_r =\bbigsqcup_{d\in \mathbb{Z}} \bbun_{(r,d)}$.  
\end{rmk}

\subsubsection{Two open exhaustions of \texorpdfstring{$\bcoh$}{Lg}} 
We consider the complement of $\bbun_{\alpha}$ in $\bcoh_{\alpha}$. 
Recall any coherent sheaf $\mathcal{F}$ on $X$ can be decomposed into torsion and torsion-free parts, 
For $\alpha \in \mathbf{Z}^+, d\geqslant 0$, we denote by $\bcoh_{\alpha}^{\operatorname{tor.deg}=d}$ the locally closed substack of 
$\bcoh_{\alpha}$ which classifies coherent sheaves $\mathcal{F}$ of class $\alpha$ such that $\operatorname{deg} \left(\mathcal{F}^{\operatorname{tor}}\right) = d$. We get:
\begin{equation*}
\bcoh_{\alpha} = \bbigsqcup_{d\geqslant 0} \bcoh_{\alpha}^{\operatorname{tor.deg}=d}
\end{equation*}
and we set $\bcoh_{\alpha}^{\operatorname{tor.deg}\leqslant d} = \bbigsqcup_{0\leqslant d' \leqslant d} \bcoh_{\alpha}^{\operatorname{tor.deg}=d'}$ that parametrizes $\mathcal{F}$ such that $\operatorname{deg} \left(\mathcal{F}^{\operatorname{tor}}\right) \leqslant d$. 

\begin{prop} \cite[Section 3]{heinloth2012Cohomology}\label{prop:coh-exhau}
For any torsion degree $d\geqslant 0$, we have \\
(1) The substack $\bcoh_{\alpha}^{\operatorname{tor.deg}\leqslant d}$ is open in $\bcoh_{\alpha}$ and there is a series of open exhaustion:
\begin{equation*}
\bbun_{\alpha}= \bcoh_{\alpha}^{\operatorname{tor.deg}=0} \hooklongrightarrow \bcoh_{\alpha}^{\operatorname{tor.deg}\leqslant 1} \hooklongrightarrow ... \hooklongrightarrow
\bcoh_{\alpha}
\end{equation*}
(2) The canonical map $\bcoh_{\alpha}^{\operatorname{tor.deg}=d} \to \bbun_{\alpha-\tau d} \times \bcoh_{\tau d}$ is a gerbe of unipotent group of rank $\operatorname{rk}(\alpha)\cdot d$. 
\end{prop}
The open substack $\bcoh_{\alpha}^{\operatorname{tor.deg}\leqslant d}$ is in general not quasicompact. 
There is another open exhaustion of $\bcoh_{\alpha}$ given by quasicompact global quotient stack of the form $\left[\mathcal{X}\big/\mathcal{G}\right]$. \\
For a fixed line bundle $\mathcal{L} \in \operatorname{Pic}_X$, we say that a coherent sheaf $\mathcal{F} \in \mathsf{Coh}(X)$ is \textit{strongly generated} by $\mathcal{L}$ if 
\begin{equation*}
\operatorname{Hom}(\mathcal{L}, \mathcal{F}) \otimes \mathcal{L} \rightarrow \mathcal{F} \text{ is surjective, and } \operatorname{Ext}^1(\mathcal{L}, \mathcal{F}) = \left\{0\right\}
\end{equation*}
Consider the substack $\bcoh_{\alpha}^{> \mathcal{L}} \subseteq \bcoh_{\alpha}$ that parametrizes coherent sheaves strongly generated by $\mathcal{L}$:
\begin{equation*}
\bcoh_{\alpha}^{>\mathcal{L}}: S \mapsto 
\left<\mathcal{F} \in \bcoh_{\alpha}(S) \longmid 
\mathcal{F}|_{X_s} \text{ strongly generated by } \mathcal{L}, \forall s:\operatorname{Spec} \mathbf{k} \to S\right>
\end{equation*}
We have the following result:
\begin{prop} \cites[Lemma 6.1]{schiffmann2016Indecomposable} \label{prop:cohL}
(1)	Let $\mathcal{L}$ be a line bundle on $X$ with numerical class $c(\mathcal{L})$.
Then $\bcoh_{\alpha}^{>\mathcal{L}}$ is an open quasicompact substack in $\bcoh_{\alpha}$ which is isomorphic to a quotient stack $ \left[\mathcal{Q}_{\alpha}^{\mathcal{L}}\big/ \mathrm{G}_{\alpha}^{\mathcal{L}} \right]$,
where $\mathcal{Q}_{\alpha}^{\mathcal{L}}$ is a smooth and reduced scheme and 
$\mathrm{G}_{\alpha}^{\mathcal{L}} \cong \mathrm{GL}_{\left<c(\mathcal{L}), \alpha\right>}$. \\
(2) Given $\mathcal{L}'$ strongly generated by $\mathcal{L}$, there is an open inclusion
$j^{\mathcal{L}', \mathcal{L}}:\bcoh_{\alpha}^{>\mathcal{L}'} \hookrightarrow 
\bcoh_{\alpha}^{>\mathcal{L}}$ and 
$\bcoh_{\alpha}$ can be exhibited as $\operatorname{colim}_{\mathcal{L} \in \operatorname{Pic}_X} \bcoh_{\alpha}^{>\mathcal{L}}$ 
where the partial order on $\operatorname{Pic}_X$ is given by strong generation. 
\end{prop} 

\begin{proof}
For (1), we consider the Quot scheme $\mathrm{Quot}_{\alpha}^{\mathcal{L}}:= \mathrm{Quot}_{X}\left( \mathcal{L} \otimes \mathbf{k}^{\left<\mathcal{L}, \alpha\right>}, \alpha\right)$ 
that classifies surjections 
$\phi:\mathcal{L} \otimes \mathbf{k}^{\left<c(\mathcal{L}), \alpha\right>} \twoheadrightarrow \mathcal{F}$ with $\mathcal{F} \in \bcoh_{\alpha}$ and $\phi, \phi'$ are in the same equivalence class if $\operatorname{Ker}(\phi) = \operatorname{Ker}(\phi')$. 
We define an open subscheme $\mathcal{Q}_{\alpha}^{\mathcal{L}} \subseteq \mathrm{Quot}_{\alpha}^{\mathcal{L}}$ so that
\begin{equation*}
\begin{aligned}
\mathcal{Q}_{\alpha}^{\mathcal{L}}(\mathbf{k}) = \left\{\left[ \phi:\mathcal{L} \otimes \mathbf{k}^{\left<c(\mathcal{L}), \alpha\right>} \twoheadrightarrow \mathcal{F} \right] \in \mathrm{Quot}_{\alpha}^{\mathcal{L}}
\mid \phi_*: \mathbf{k}^{\left<c(\mathcal{L}), \alpha\right>} \stackrel{\cong}{\longrightarrow} \operatorname{Hom}(\mathcal{L}, \mathcal{F})\right\}.
\end{aligned}
\end{equation*}
There is a natural action of $\mathrm{G}_{\alpha}^{\mathcal{L}}:= \mathrm{GL}_{\left<c(\mathcal{L}), \alpha\right>}$ on $\mathbf{k}^{\left<c(\mathcal{L}), \alpha\right>}$ 
that gives rise to an action of $\mathrm{G}_{\alpha}^{\mathcal{L}}$ on $\mathcal{Q}_{\alpha}^{\mathcal{L}}$.
In particular, it follows from the construction that $\bcoh_{\alpha}^{> \mathcal{L}} \cong \left[\mathcal{Q}_{ \alpha}^{\mathcal{L}} / \mathrm{G}_{\alpha}^{\mathcal{L}}\right]$. 
Moreover, $\mathcal{Q}_{\alpha}^{\mathcal{L}}$ is smooth as for any $\phi \in \mathcal{Q}_{\alpha}^{\mathcal{L}}$,
we have the vanishing $\operatorname{Ext}^1 (\operatorname{Ker}(\phi), \mathcal{F})=0$. \\
For (2), it is not hard to see if given $\mathcal{L}'$ is strongly generated by $\mathcal{L}$, 
then a coherent sheaf $\mathcal{F}$ strongly generated by $\mathcal{L}'$ is strongly generated by $\mathcal{L}$. 
We can consider subscheme $\mathcal{Q}_{\alpha}^{\mathcal{L}, \mathcal{L}'} \subseteq \mathcal{Q}_{\alpha}^{\mathcal{L}}$ parametrizing those $\left[ \phi:\mathcal{L} \otimes \mathbf{k}^{\left<c(\mathcal{L}), \alpha\right>} \twoheadrightarrow \mathcal{F} \right]$ with $\mathcal{F} \in \bcoh_{\alpha}^{> \mathcal{L}'}$; 
this is open since being strongly generated is an open condition. 
Then we have $\bcoh^{> \mathcal{L}'}_{\alpha} \cong \left[\mathcal{Q}_{\alpha}^{\mathcal{L}, \mathcal{L}'}\big/\mathrm{G}_{\alpha}^{\mathcal{L}}\right] \subseteq 
\left[\mathcal{Q}_{\alpha}^{\mathcal{L}}\big/\mathrm{G}_{\alpha}^{\mathcal{L}}\right]$. 
Moreover, by \cite[Lemma 2.2]{sala2020Cohomological}, there is a canonical isomorphism 
$\left[\mathcal{Q}_{\alpha}^{\mathcal{L}, \mathcal{L}'}/\mathrm{G}_{\alpha}^{\mathcal{L}}\right] \stackrel{\cong}{\rightarrow} \left[\mathcal{Q}_{\alpha}^{\mathcal{L}'}/\mathrm{G}_{\alpha}^{\mathcal{L}'}\right]$ and thus we get an open inclusion $j^{\mathcal{L}, \mathcal{L}'}: \bcoh_{\alpha}^{>\mathcal{L}'} \hookrightarrow \bcoh_{\alpha}^{>\mathcal{L}}$. 
\end{proof}
The above Proposition establishes $\bcoh_{\alpha}$ as the following ind-algebraic stack 
\begin{equation*}
\bcoh_{\alpha} = \colim_{\mathcal{L} \in \operatorname{Pic}_X } \bcoh_{\alpha}^{>\mathcal{L}}
\end{equation*}
\vspace{-\baselineskip}
\subsection{Stacks of filtrations} \label{sect:st-fil}
\subsubsection{Harder-Narasimhan stratification}
The Harder-Narasimhan filtration defines a weak stratification on $\bcoh_{\alpha}$, which is labelled by the set $\left(\operatorname{HN}(\alpha), \preceq\right)$.
We denote by $\bcoh_{\alpha}^{\mathsf{ss}} \subseteq \bcoh_{\alpha}$ the open substack of $\bcoh_{\alpha}$ parametrizing semistable sheaves. 
Notice when $\alpha = \tau d$, $\bcoh_{\tau d}^{\mathsf{ss}} = \bcoh_{\tau d}$ and 
for $\alpha \in \mathbf{Z}^{++}$, $\bcoh_{\alpha}^{\mathsf{ss}} \subseteq \bbun_{\alpha}$.
For each $\underline{\alpha} \in \operatorname{HN}(\alpha)$, 
we denote by $\bsym{\operatorname{HN}}_{\underline{\alpha}}\subseteq \bcoh_{\alpha}$ the locally closed substack classifying coherent sheaves in $\bcoh_{\alpha}$ whose HN-filtration has underlying type $\underline{\alpha}$, namely 
\begin{equation*}
\bhn_{\underline{\alpha}}: S \in \mathsf{Sch}_{\mathbf{k}} \mapsto \left<\mathcal{F} \in \mathsf{Coh}(X \times S) 
\longmid 
\begin{array}{ll}
\mathcal{F} \text{ flat over }S,
\left[\mathcal{F}|_{X_s}\right]  = \alpha\\ 
\operatorname{HN}\left(\mathcal{F}|_{X_s}\right) = \underline{\alpha}, \forall s:\operatorname{Spec}\mathbf{k} \to S  
\end{array} 
\right>
\end{equation*}
Then for any $\alpha \in \mathbf{Z}^+$ and $\underline{\alpha} \in \operatorname{HN}(\alpha)$, we have:
\begin{prop}
(1) The canonical map $\bhn_{\underline{\alpha}} \to \prod_{i} \bcoh_{\alpha_i}^{\mathsf{ss}}$ is an iterated vector bundle of rank $-\sum_{i<j} \left<\alpha_{j}, \alpha_i \right>$. \\
(2) The locally closed substacks $\bhn_{\underline{\alpha}}$ give a weak stratification of $\bcoh_{\alpha}$, in the sense that $\bcoh_{\alpha} = \bbigsqcup_{\underline{\alpha} \in \operatorname{HN}(\alpha)} \bhn_{\underline{\alpha}}$ and 
$\bhn_{\preceq \underline{\alpha}}:= \bbigsqcup_{\underline{\beta} \preceq \underline{\alpha} \in \operatorname{HN}(\alpha)} \bhn_{\underline{\beta}}$
is a closed substack in $\bcoh_{\alpha}$. 
\end{prop}
\subsubsection{Very unstable and almost stable sheaves}
For later use, we single out two special kinds of Harder-Narasimhan types. 
According to Lemma \ref{lma:ext-unstable}, if $\underline{\alpha}=(\alpha_1,...,\alpha_s) \in \operatorname{HN}(\alpha)$ satisfies $\mu(\alpha_i)-\mu(\alpha_{i+1})>2(g_X-1)$ for some $i$, 
the Harder-Narasimhan filtration splits at the position $i$, namely
any $\mathcal{F} \in \bhn_{\underline{\alpha}}(\mathbf{k})$ can be written as direct sum
$\mathcal{F}^{\leqslant i} \oplus \mathcal{F}^{\geqslant i+1}$ 
such that $\mathcal{F}^{\leqslant i} \in \bhn_{\underline{\beta}}(\mathbf{k}), \mathcal{F}^{\geqslant i+1} \in \bhn_{\underline{\gamma}} (\mathbf{k})$, 
where $\underline{\beta} = \left(\alpha_1,...,\alpha_i\right)$ and $\underline{\gamma} = \left(\alpha_{i+1},...,\alpha_s\right)$. 
The HN-type $\underline{\alpha} \in \operatorname{HN}(\alpha)$ is said to be \textit{naïvely very unstable} if
\begin{enumerate}
	\item[($\mathsf{vu}$)] $\mu(\alpha_i) > \mu(\alpha_{i+1}) + 2(g_X-1)$ \textit{ for some $i$}.
\end{enumerate}
We call $\underline{\alpha} \in \operatorname{HN}(\alpha)$ \textit{naïvely almost stable} if it satisfies
\begin{enumerate}
\item[($\mathsf{as}$)] $\mu(\alpha_i) \leqslant \mu(\alpha_{i+1}) + 2(g_X-1)$ \textit{ for all $i$}.
\end{enumerate}
\begin{rmk}
Let $\operatorname{HN}(\alpha)^{\operatorname{vu}}$ (resp. $\operatorname{HN}(\alpha)^{\operatorname{as}}$) be the set of naïvely very unstable (resp. naïvely almost stable) HN-types,
then they are not closed under $\preceq$: for $\underline{\beta} \preceq \underline{\alpha}$ and $\underline{\alpha}$ being naïvely very unstable, it is in general not true that $\underline{\beta}$ is also very unstable.
\end{rmk}
Instead, we consider the saturation 
\begin{equation*}
\begin{aligned}
\operatorname{HN}(\alpha)^{\operatorname{as-sat}}&:= \left\{\underline{\gamma} \in \operatorname{HN}(\alpha) \longmid
\exists \underline{\alpha} \in \operatorname{HN}(\alpha)^{\operatorname{as}} \text{ such that } \underline{\alpha} \preceq \underline{\gamma} \right\} \\
\operatorname{HN}(\alpha)^{\operatorname{vu-sat}}&:= \operatorname{HN}(\alpha) \backslash\operatorname{HN}(\alpha)^{\operatorname{as-sat}} 
\end{aligned}
\end{equation*}
Then $\underline{\alpha} \in \operatorname{HN}(\alpha)$ is said to be \textit{almost stable} (resp. \textit{very unstable}) if it belongs to $\operatorname{HN}(\alpha)^{\operatorname{as-sat}}$ (resp. $\operatorname{HN}(\alpha)^{\operatorname{vu-sat}}$).
We denote the locus of very unstable sheaves and almost stable sheaves by $\bcoh_{\alpha}^{\mathsf{vu}}$ and $\bcoh_{\alpha}^{\mathsf{as}}$ respectively
\begin{equation*}
\bcoh_{\alpha}^{\mathsf{vu}} = 
\bbigsqcup_{\substack{\underline{\alpha} \in \operatorname{HN}(\alpha) \\ \underline{\alpha} \text{ very unstable}}} \bhn_{\underline{\alpha}}
\qquad \bcoh_{\alpha}^{\mathsf{as}} = \bbigsqcup_{\substack{\underline{\alpha} \in \operatorname{HN}(\alpha) \\ \underline{\alpha} \text{ almost stable}}} \bhn_{\underline{\alpha}}
\end{equation*}
In particular, $\bcoh_{\alpha}^{\mathsf{ss}} \subseteq \bcoh_{\alpha}^{\mathsf{as}}$ is a quasicompact open substack. Moreover, since there are finitely many almost stable HN-types, the stack $\bcoh_{\alpha}^{\mathsf{as}}$ is also quasicompact.
We thus decompose $\bcoh_{\alpha}$ into two parts 
\begin{equation*}
	\bcoh_{\alpha}= \bcoh_{\alpha}^{\mathsf{vu}} \bigcup \bcoh_{\alpha}^{\mathsf{as}}
\end{equation*}

\subsubsection{Stacks of filtration} Let $\underline{\alpha}=\left(\alpha_1,...,\alpha_s\right)$ be an arbitrary partition of $
\alpha$, 
not necessarily of HN-type. Consider the stack of filtration $\widetilde{\bcoh}_{\underline{\alpha}}$ that parametrizes flags of coherent sheaves of type $\underline{\alpha}$: 
\begin{equation*}
\widetilde{\bcoh}_{\underline{\alpha}}: S \in \mathsf{Sch}_{\mathbf{k}} \mapsto \left<\mathcal{F}_{1} \subseteq \mathcal{F}_2 \subseteq ... \subseteq \mathcal{F}_s \longmid \begin{array}{ll}
\mathcal{F}_i \text{ flat over }S,\quad\left[\mathcal{F}_i |_{X_s}\right] =\sum_{k=s+1-i}^s \alpha_k, \\
\left[\mathcal{F}_i/\mathcal{F}_{i-1}|_{X_s}\right] = \alpha_{s+1-i}, \forall i, \forall s:\operatorname{Spec} \mathbf{k} \to S
\end{array}\right> \in \mathsf{Gpd}
\end{equation*}
where morphisms in the above groupoid are given by isomorphisms of flags. 
We have following:
\begin{equation}
	\bcoh_{\alpha_s} \times ... \times \bcoh_{\alpha_1} \xleftarrow{\mathsf{q}_{\underline{\alpha}}^{\coh}} 
	\widetilde{\bcoh}_{\underline{\alpha}} \xrightarrow{\mathsf{p}_{\underline{\alpha}}^{\coh}} \bcoh_{\alpha}
\label{eq:ext-coh-diag}
\end{equation}
where 
$\mathsf{p}^{\coh}_{\underline{\alpha}}: 
\left(\mathcal{F}_{1} \subseteq ... \subseteq \mathcal{F}_s\right) \mapsto \mathcal{F}_s$ 
and $\mathsf{q}^{\coh}_{\alpha}:
\left(\mathcal{F}_{1} \subseteq ... \subseteq \mathcal{F}_s\right) \mapsto (\mathcal{F}_{s}/\mathcal{F}_{s-1},...,\mathcal{F}_2/\mathcal{F}_1,\mathcal{F}_1)$. 
We have 
\begin{prop} \label{prop:vb-prop-coh}
(1) The morphism $\mathsf{q}^{\coh}_{\underline{\alpha}}$ is a vector bundle stack of relative dimension $-\sum_{j<i} \left<\alpha_j, \alpha_i\right>$. \\
(2) The morphism $\mathsf{p}^{\coh}_{\underline{\alpha}}$ is schematic and proper. 
\end{prop}

When $\alpha_1,..., \alpha_s \in \mathbf{Z}^{++}$, we have similar stacks of filtration $\bbun_{P_{\underline{\alpha}}}$ for vector bundles, which is an open substack of $\widetilde{\bcoh}_{\underline{\alpha}}$ determined by condition that each $\mathcal{E}_i\big/\mathcal{E}_{i-1}$ is locally free for any $i$:
\begin{equation*}
S \in \mathsf{Sch}_{\mathbf{k}} \mapsto \left<\mathcal{E}_{1} \subseteq \mathcal{E}_2 ... \subseteq \mathcal{E}_s\longmid 
\begin{array}{ll}
\mathcal{E}_i \in \mathsf{Bun}\left(X \times S\right), \quad
\left[\mathcal{E}|_{X_s}\right] =\sum_{k=1}^i \alpha_i, \\
\mathcal{E}_i/\mathcal{E}_{i-1} \text{ locally free}, 
\left[\left(\mathcal{E}_i/\mathcal{E}_{i-1}\right)|_{X_s}\right] = \alpha_i, 
\forall i, \forall s:\operatorname{Spec}\mathbf{k}\to S
\end{array}\right> \in \mathsf{Gpd}
\end{equation*}

Similarly, we have diagram:
$\bbun_{\alpha_1} \times ... \times \bbun_{\alpha_s} \xleftarrow{\mathsf{q}^{\bun}_{\underline{\alpha}}} \bbun_{P_{\underline{\alpha}}} \xrightarrow{\mathsf{p}^{\bun}_{\underline{\alpha}}} \bbun_{\sum_{k=1}^s \alpha_k}$
where $$\mathsf{p}^{\bun}_{\underline{\alpha}}: 
\left(\mathcal{E}_{1} \subseteq ... \subseteq \mathcal{E}_s\right) \mapsto \mathcal{E}_s \qquad \mathsf{q}^{\bun}_{\underline{\alpha}}:
\left(\mathcal{E}_{1} \subseteq ... \subseteq \mathcal{E}_s\right) \mapsto (\mathcal{E}_1,\mathcal{E}_2/\mathcal{E}_1,...,\mathcal{E}_{s}/\mathcal{E}_{s-1})$$
\vspace{-\baselineskip}
\begin{rmk}
(1) Set $r_i= \operatorname{rk}(\alpha_i)$ with $\underline{r}=(r_1,...,r_s)$, and let 
$M_{\underline{r}}$ (resp. $P_{\underline{r}}$) be the standard Levi (resp. parabolic subgroup) of $\mathrm{GL}_{\sum_{k=1}^s r_k}$.
Then $\prod_{i=1}^s \bbun_{\alpha_i}$ is an irreducible component of $\bbun_{M_{\underline{r}}}$  and $M_{\underline{r}}$ the standard Levi subgroup of 
$\mathrm{GL}_{\sum_{k=1}^s r_k}$. 
Also, the stack of filtration $\bbun_{P_{\underline{\alpha}}}$ is an irreducible component of $\bbun_{P_{\underline{r}}} = 
\mathbf{Maps}\left(X, \mathbf{B}P_{\underline{r}}\right)$. \\
(2) Similar to the Proposition \ref{prop:vb-prop-coh}, the map $\mathsf{q}^{\bun}_{\underline{\alpha}}$ is a vector bundle, 
however, the schematic map $\mathsf{p}_{\underline{\alpha}}^{\bun}$ is not proper in general since we have imposed the subbundle condition. 
\end{rmk}

Now let $\underline{\alpha} \in \operatorname{HN}(\alpha)$ be an HN-type of weight $\alpha$. 
We denote by 
$$\jmath_{\underline{\alpha}}^{\operatorname{HN}}: \bhn_{\underline{\alpha}} \longrightarrow \widetilde{\bcoh}_{\underline{\alpha}}; \qquad \mathcal{F} \mapsto \left(\mathcal{F}_1 \subseteq ... \subseteq  \mathcal{F}_s\right)$$ 
the map that sends $\mathcal{F} \in \bhn_{\underline{\alpha}}$ to the HN-filtration of $\mathcal{F}$.  
Due to the properties of Harder-Narasimhan filtration, each $\mathcal{F}_i/ \mathcal{F}_{i-1}$ is semistable, 
thus the image of the composition $\mathsf{q}^{\coh}_{\underline{\alpha}} \circ \jmath_{\underline{\alpha}}^{\operatorname{HN}}$ 
lies in the open substack $\prod_{k=1}^{s} \bcoh_{\alpha_k}^{\mathsf{ss}} \subseteq \prod_{k=1}^{s}\bcoh_{\alpha_k}$. 
Conversely, given a filtration $\mathcal{F}_{\bullet}= \mathcal{F}_1 \subseteq ... \subseteq \mathcal{F}_s$ in $\widetilde{\bcoh}_{\underline{\alpha}}$,
if each $\mathcal{F}_i\big/\mathcal{F}_{i-1}$ is semistable, then $\mathcal{F}_{\bullet}$ is the unique HN-filtration of $\mathcal{F}_s$.
We conclude that $\widetilde{\bcoh}_{\underline{\alpha}}$ and $\bhn_{\underline{\alpha}}$ are related via the following diagram:
\begin{equation}
\begin{tikzcd}
	{\prod_{k=1}^s \bcoh_{\alpha_k}} && {\widetilde{\bcoh}_{\underline{\alpha}}} && {\bcoh_{\alpha}} \\
	{\prod_{k=1}^s \bcoh_{\alpha_k}^{\mathsf{ss}}} && {\widetilde{\bcoh}_{\underline{\alpha}} \underset{\prod_{k=1}^s \bcoh_{\alpha_k}}{\times} \prod_{k=1}^s \bcoh_{\alpha_k}^{\mathsf{ss}}} && {\bhn_{\underline{\alpha}}}
	\arrow[""{name=0, anchor=center, inner sep=0}, "{{\mathsf{q}^{\coh}_{\underline{\alpha}}}}"', from=1-3, to=1-1]
	\arrow["{{\mathsf{p}^{\coh}_{\underline{\alpha}}}}", from=1-3, to=1-5]
	\arrow[hook, from=2-1, to=1-1]
	\arrow["{\jmath_{\underline{\alpha}}^{\operatorname{HN}}}"', from=2-3, to=1-3]
	\arrow[from=2-3, to=2-1]
	\arrow["\cong", from=2-3, to=2-5]
	\arrow["{\mathsf{p}^{\coh}_{\underline{\alpha}}\circ \jmath_{\underline{\alpha}}^{\operatorname{HN}}}"', from=2-5, to=1-5]
	\arrow["\ulcorner"{anchor=center, pos=0.125, rotate=180}, draw=none, from=2-3, to=0]
\end{tikzcd}
\label{eq:hn-ext}
\end{equation}
In particular, $\bhn_{\underline{\alpha}}$ is isomorphic to the fiber product $\widetilde{\bcoh}_{\underline{\alpha}} \underset{\prod_{k=1}^s \bcoh_{\alpha_k}}{\times} \prod_{k=1}^s \bcoh_{\alpha_k}^{\mathsf{ss}}$ 
and the locally-closed immersion $\bhn_{\underline{\alpha}} \subseteq  \bcoh_{\alpha}$ coincides with the composition $\mathsf{p}^{\coh}_{\underline{\alpha}} \circ \jmath_{\underline{\alpha}}^{\operatorname{HN}}$. 
\subsection{Categories of sheaves and dualities} \label{sect:shv-dual}
In this section, we recall the notions of categories of sheaves that we are interested in: 
\subsubsection{Constructible sheaves and \texorpdfstring{$\mathcal{D}$}{Lg}-modules} \label{subsect:cat-shv}
As in \cite{arinkin2022stack} (to which we refer for details), for a quasi-compact scheme $Y$ over $\mathbf{k}$, we use the notation
$\mathsf{Shv}_{\operatorname{constr}}(Y)$ for one of the following:
\begin{itemize}
\item Constructible sheaves on the topological space $Y(\mathbb{C})$ (only when $\mathbf{k}=\mathbb{C}$). 
\item Holonomic $\mathcal{D}$-modules on $Y$ (only when $\operatorname{char}(\mathbf{k})=0$). 
\item Constructible $\ell$-adic sheaves on $Y$, only for $\ell \neq \operatorname{char}(\mathbf{k})>0$. 
\end{itemize}
There is a perverse $t$-structure on $\mathsf{Shv}_{\operatorname{constr}}(Y)$, whose heart $\mathsf{Shv}_{\operatorname{constr}}(Y)^{\heartsuit}$ is the category of perverse sheaves on $Y$, denoted by $\mathsf{Perv}(Y)$.
By a theorem of Beilinson, there is a canonical equivalence $\mathrm{D}^b \left(\mathsf{Perv}(Y)\right)\cong \mathsf{Shv}_{\operatorname{constr}}(Y)$. \\
We denote by $\mathsf{Shv}(Y)$ the ind-completion $\mathsf{Shv}(Y):= \mathsf{Ind} \left(\mathsf{Shv}_{\operatorname{constr}}(Y)\right)$. 
The DG-category $\mathsf{Shv}(Y)$ is self-dual, i.e. it is dualizable in $\mathsf{DGCat}_{\operatorname{cont}}$ and is equivalent to its dual category. 
In fact, since $Y$ is supposed to be quasicompact, the Verdier duality establishes an equivalence: 
$\mathbb{D}: \mathsf{Shv}_{\operatorname{constr}}(Y)^{\operatorname{op}} \stackrel{\cong}{\longrightarrow} \mathsf{Shv}_{\operatorname{constr}}(Y)$ and the counit map 
$\mathsf{Shv}(Y) \otimes \mathsf{Shv}(Y) \to \mathbf{Vect}$ is given by $$\mathcal{F}_1 \otimes \mathcal{F}_2 \mapsto C^{\bullet} \left(Y, \mathcal{F}_1 \overset{!}{\otimes} \mathcal{F}_2\right)$$
where $C^{\bullet}\left(Y, \mathcal{F}_1 \overset{!}{\otimes} \mathcal{F}_2\right)$ is the chain complex with values in $\mathcal{F}_1 \overset{!}{\otimes} \mathcal{F}_2$.
The perverse $t$-structure of $\mathsf{Shv}_{\operatorname{constr}}(Y)$ 
can be extended compatibly with filtered colimits to $\mathsf{Shv}(Y)$. 
One can see that the heart $\mathsf{Shv}(Y)^{\heartsuit}$ of the extended perverse $t$-structure on $\mathsf{Shv}(Y)$ is $\mathsf{Ind}\left(\mathsf{Perv}(Y)\right)$, 
the ind-completion of $\mathsf{Perv}(Y) \subseteq \mathsf{Shv}_{\operatorname{constr}}(Y)$. 

Now for any prestack $\mathcal{X}$, we define $\mathsf{Shv}_{\operatorname{constr}}(\mathcal{X})$ and $\mathsf{Shv}(\mathcal{X})$ respectively as 
\begin{equation*}
\mathsf{Shv}_{\operatorname{constr}}(\mathcal{X}) = \lim_{S \to \mathcal{X}} \mathsf{Shv}_{\operatorname{constr}}(S); \qquad 
\mathsf{Shv}(\mathcal{X}) = \lim_{S \to \mathcal{X}} \mathsf{Shv}(S)
\end{equation*}
where the limit is taken over $\mathsf{Sch}_{\operatorname{ft}\big/\mathcal{X}}$ with $!$-pullback. 
Thanks to the existence of six functor formalism on $\mathsf{Shv}$,
$\mathsf{Shv}(\mathcal{X})$ is equivalent to the colimit $\colim_{S \to \mathcal{X}} \mathsf{Shv}(S)$ with transition functors being $!$-pushforward.  
The category $\mathsf{Shv}(\mathcal{X})$ is compactly generated and thus dualizable, with dual category being
$$\mathsf{Shv}(\mathcal{X})^{\vee} = \colim_{S \to \mathcal{X}} \mathsf{Shv}(S)$$ where the transition functors in the colimit are $*$-pushforward. 
When $Y$ is a quasi-compact scheme, the subcategory of compact objects $\mathsf{Shv}(Y)^c$ is exactly $\mathsf{Shv}_{\operatorname{constr}}(Y)$;
this is false if we replace $Y$ by an arbitrary prestack $\mathcal{X}$ and thus the category $\mathsf{Shv}(\mathcal{X})$ is no longer self-dual in general.  
Note that the category of perverse sheaves is not always defined, due to the lack of perverse $t$-structure in general. 
However, when $\mathcal{X}$ is an Artin stack locally of finite type, there does exist a perverse $t$-structure on $\mathsf{Shv}(\mathcal{X})$ and we denote by $\mathsf{Perv}(\mathcal{X})$ its heart. 

For $\mathcal{X}$ a prestack over $\mathbb{C}$, we can also consider $\dmod(\mathcal{X})$, the category of all $\mathcal{D}$-modules (not necessarily holonomic) on $\mathcal{X}$, 
which can be exhibited as a limit $$\dmod(\mathcal{X}) = \lim_{S \to \mathcal{X}} \dmod(S)$$
where the transition functors are taken over $\mathsf{Sch}_{\operatorname{ft}\big/ \mathcal{X}}$ with respect to the $!$-pullback.
We need to be cautious here about the difference between $\dmod$ and $\mathsf{Shv}$: unlike the case of constructible sheaves, 
we do not have a six functor formalism for $\dmod(\mathcal{X})$ in general; as a consequence $\dmod(\mathcal{X})$ is neither compactly generated nor dualizable in general. 
In \cite{drinfeld2015Compact}, Drinfeld and Gaitsgory single out the class of \textit{QCA stacks}, i.e. those stacks which are \textit{quasicompact with affine stabilizers}. 
\begin{lma} \label{lma:qca-cpt}
The category $\dmod(\mathcal{Y})$ is compactly generated if $\mathcal{Y}$ is a QCA stack. 
\end{lma}
We will mostly deal with stack $\mathcal{X}$ which is locally QCA, namely that the automorphism groups of its field-valued points are affine. 
In this situation, we can refine the index of limit in defining $\dmod(\mathcal{X})$:
$$\dmod(\mathcal{X}) = \lim_{U \in \operatorname{op-qc}(\mathcal{X})} \dmod(U)$$ 
where $\operatorname{op-qc}(-)$ denotes the collection of quasi-compact open substacks of $\mathcal{X}$ and the limit is taken over $*$-pullback with respect to open inclusion in $\operatorname{op-qc}(\mathcal{X})$. \\
It is also shown in \cite{drinfeld2015Compact} that $\dmod(\mathcal{X})$ is compactly generated if $\mathcal{X}$ satisfies a geometric property called \textit{truncatable}, see Appendix \ref{sect:recoll-trun}. 
For the stacks $\bcoh_{\alpha}$ and $\bbun_G$ that we are mostly interested in, we have the following result, whose proof is given in Appendix \ref{sect:app-a} (see Proposition \ref{prop:coh-trunc}).
\begin{thm} \label{thm:cpt-gene-cat}
(1) Let $G$ be a reductive group, then the category $\dmod \left(\bbun_G\right)$ is compactly generated. \\
(2) Let $\alpha \in \mathbf{Z}^+$ be any class, then the category$\dmod \left(\bcoh_{\alpha}\right)$ is also compactly generated.
\end{thm}

The compact generation of $\dmod (\bbun_G)$ is a main result of \cite{drinfeld2015Compact}. 
When $\alpha = \tau d$, we can deduce from Proposition \ref{prop:cohL} that the stack $\bcoh_{\tau d}$ is a QCA stack, hence Lemma \ref{lma:qca-cpt} immediately applies. 
For general $\alpha \in \mathbf{Z}^+$, we use the HN-stratification to prove that $\bcoh_{\alpha}$ satisfies the geometric condition of being truncatable,
which implies the compact generation. 

\subsubsection{Miraculous dualities} \label{subsect:mira-intro} 
Next we discuss the dualities of the categories introduced above. 
To simplify the notation, we use $\mathrm{D}\left(\mathcal{X}\right)$ for either $\mathsf{Shv}(\mathcal{X})$ or $\dmod(\mathcal{X})$. 
Recall that if $\mathsf{C}=\mathsf{Ind}(\mathsf{C}^c)$ is a compactly generated DG category, then it is dualizable in $\mathsf{DGCat}_{\operatorname{cont}}$ and its dual category can be identified with 
$\mathsf{C}^{\vee}=\mathsf{Ind}\left((\mathsf{C}^c)^{\operatorname{op}}\right)$.
There is a canonical equivalence $\left(\mathsf{C}^c\right)^{\operatorname{op}} \cong \left(\mathsf{C}^{\vee}\right)^c: \mathbf{c} \mapsto \mathbf{c}^{\vee}$. 
Denote by $\operatorname{ev}_{\mathsf{C}}: \mathsf{C} \otimes \mathsf{C}^{\vee} \to \mathbf{Vect}$ the counit map given by 
$$\operatorname{ev}_{\mathsf{C}}(\mathbf{c} \otimes \xi)= \operatorname{Hom}_{\mathsf{C}^{\vee}}(\mathbf{c}^{\vee}, \xi), \quad \mathbf{c} \in \mathsf{C}^c, \xi \in \mathsf{C}^{\vee}$$
\indent Thanks to Theorem \ref{thm:cpt-gene-cat}, both $\mathrm{D}(\bbun_G)$ resp. $\mathrm{D}(\bcoh_{\alpha})$ are thus dualizable. 
We now proceed to describe their dual categories in $\mathsf{DGCat}_{\operatorname{cont}}$.
We denote by $\mathrm{D}(\bbun_G)_{\operatorname{co}}$ and $\mathrm{D}(\bcoh_{\alpha})_{\operatorname{co}}$ the $*$-generated category of constructible sheaves/$\mathcal{D}$-modules on $\bbun_G$ and $\bcoh_r$ respectively. 
More precisely, 
they are the colimits taken in cocomplete DG categories and continuous functors as follows
\begin{equation*}
\begin{aligned}
\mathrm{D}\left(\bbun_G\right)_{\operatorname{co}}:= \colim_{U \in \operatorname{op-qc}(\bbun_G)} \mathrm{D}(U); \qquad
\mathrm{D}\left(\bcoh_r\right)_{\operatorname{co}}:= \colim_{U \in \operatorname{op-qc}(\bcoh_{\alpha})} \mathrm{D}(U)
\end{aligned}
\end{equation*}
where the colimits are taken over $*$-pushforward with respect to open inclusion in $\operatorname{op-qc}$. 
Since for any quasi-compact $U$, we have the equivalence $\mathrm{D}(U)\cong \left(\mathrm{D}(U)\right)^{\vee}$ given by Verdier dualities, we have 
\begin{equation*}
\begin{aligned}
&\operatorname{Maps}_{\mathsf{DGCat}_{\operatorname{cont}}} \left(\mathrm{D}(\bbun_G)_{\operatorname{co}}, \mathbf{Vect}\right) = 
\operatorname{Maps}_{\mathsf{DGCat}_{\operatorname{cont}}} \left(\operatorname{colim}_{U \in \operatorname{op-qc}(\bbun_G)} \mathrm{D}(U), \mathbf{Vect}\right) \\
=&\operatorname{lim}_{U \in \operatorname{op-qc}} 
\operatorname{Maps}_{\mathsf{DGCat}_{\operatorname{cont}}} \left(\mathrm{D}(U), \mathbf{Vect}\right) 
\cong \operatorname{lim}_{U \in \operatorname{op-qc}} \mathrm{D}(U)^{\vee} \cong \mathrm{D}(\bbun_G)
\end{aligned}
\end{equation*}
and the same argument works for $\bcoh_{\alpha}$. We deduce that
\begin{equation*}
\mathrm{D}(\bbun_G)_{\operatorname{co}}\cong \mathrm{D}(\bbun_G)^{\vee}, \qquad
\mathrm{D}(\bcoh_{\alpha})_{\operatorname{co}}\cong \mathrm{D}(\bcoh_{\alpha})^{\vee}
\end{equation*}
The above identification also gives us the canonical pairings (the counit maps)
\begin{equation*}
\left<-,-\right>_{\bbun_G}: \mathrm{D}(\bbun_G) \times \mathrm{D}(\bbun_G)_{\operatorname{co}} \longrightarrow \mathbf{Vect}; \quad 
\left<-,-\right>_{\bcoh_{\alpha}}: \mathrm{D}(\bcoh_{\alpha}) \times \mathrm{D}(\bcoh_{\alpha})_{\operatorname{co}} \longrightarrow \mathbf{Vect}
\end{equation*}

In general, for $\mathsf{C}_1, \mathsf{C}_2 \in \mathsf{DGCat}$ with $\mathsf{C}_1$ is dualizable, there is an equivalence 
\begin{equation*}
\operatorname{Maps}_{\mathsf{DGCat}_{\operatorname{cont}}} \left(\mathsf{C}_1, \mathsf{C}_2\right) \cong \mathsf{C}_1^{\vee} \otimes \mathsf{C}_2: \mathsf{F} \mapsto \left(\operatorname{Id}_{\mathsf{C}_1^{\vee}} \otimes \mathsf{F}\right) \left(\mathbf{u}_{\mathsf{C}_1}\right)
\end{equation*}
where $\mathbf{u}_{\mathsf{C}_1} \in \mathsf{C}_1^{\vee} \otimes \mathsf{C}_1$ is the image under unit map $\operatorname{unit}_{\mathsf{C}_1}: \mathbf{Vect} \to \mathsf{C}_1^{\vee} \otimes \mathsf{C}_1$. 
Given an object $\mathbf{x} \in \mathsf{C}_1^{\vee} \otimes \mathsf{C}_2$, the corresponding functor is given by the composition
$$\mathsf{F}_{\mathbf{x}}: \mathsf{C}_1 \xrightarrow{\operatorname{Id}_{\mathsf{C}_1} \otimes \mathbf{x}} 
\mathsf{C}_1 \otimes \mathsf{C}_1^{\vee} \otimes \mathsf{C}_2 \xrightarrow{\operatorname{ev}_{\mathsf{C}_1} \otimes \operatorname{Id}_{\mathsf{C}_2}} \mathsf{C}_2$$
The element $\mathbf{x}$ is called the \textit{kernel} of the functor $\mathsf{F}_{\mathbf{x}}$. 
For a stack $\mathcal{Y}$ such that $\mathrm{D}(\mathcal{Y})$ is dualizable, we have $\operatorname{Maps}_{\mathsf{DGCat}}\left(\mathrm{D}(\mathcal{Y})^{\vee}, \mathrm{D}(\mathcal{Y})\right) \cong \mathrm{D}(\mathcal{Y}) \otimes \mathrm{D}(\mathcal{Y})$.
In the setup $\mathrm{D}(\mathcal{Y}) = \dmod(\mathcal{Y})$, by the Künneth formula 
\begin{equation}
\dmod(\mathcal{Y}) \otimes \dmod(\mathcal{Y}) \cong \dmod(\mathcal{Y} \times \mathcal{Y})
\label{eq:kunneth}
\end{equation}
an element in $\dmod(\mathcal{Y} \times \mathcal{Y})$ give rise to a functor $\mathrm{D}(\mathcal{Y})^{\vee} \longrightarrow \mathrm{D}(\mathcal{Y})$. 
The unit $\mathbf{u}_{\dmod(\mathcal{Y})^{\vee}}$ corresponds to $(\Delta_{\mathcal{Y}})_{*, \operatorname{dR}}(\omega_{\mathcal{Y}})$, where $\Delta: \mathcal{Y} \to \mathcal{Y}\times \mathcal{Y}$ is the diagonal.
We denote by $\operatorname{Ps-Id}_{\mathcal{Y},*}$ the functor that corresponds to the kernel $\mathbf{u}_{\dmod(\mathcal{Y}^{\vee})}$. 
If $\mathcal{Y}$ is quasi-compact, then $\operatorname{Ps-Id}_{\mathcal{Y},*}$ is an equivalence. 
In fact, in this case, $(\Delta_{\mathcal{Y}})_{*, \operatorname{dR}}(\omega_{\mathcal{Y}})$ is a compact object, which implies that $\operatorname{Ps-Id}_{\mathcal{Y}, *}$ admits a continuous right adjoint. 
The functor $\operatorname{Ps-Id}_{\mathcal{Y},*}$ fails to be an equivalence when $\mathcal{Y}$ is no longer quasi-compact. 
Instead, we can consider another functor $\operatorname{Ps-Id}_{\mathcal{Y},!}: \dmod(\mathcal{Y})^{\vee} \longrightarrow \dmod(\mathcal{Y})$ defined by kernel $(\Delta_{\mathcal{Y}})_! (\mathbf{e}_{\mathcal{Y}})$.\\
\noindent In the setup that $\mathrm{D}(\mathcal{Y}) = \mathsf{Shv}(\mathcal{Y})$, the Künneth formula \ref{eq:kunneth} no longer holds, but we can still consider the functor 
$\operatorname{Ps-Id}_{\mathcal{Y},!}: \mathsf{Shv}(\mathcal{Y})^{\vee} \longrightarrow \mathsf{Shv}(\mathcal{Y})$ given by the kernel $(\Delta_{\mathcal{Y}})_! (\mathbf{e}_{\mathcal{Y}})$. 
\begin{define}
Assuming $\mathrm{D}(\mathcal{Y})$ is dualizable, we say that $\mathcal{Y}$ is \textbf{miraculous} if $\operatorname{Ps-Id}_{\mathcal{Y},!}$ is an equivalence.
\end{define}
\begin{thm} \label{thm:coh-mira}
(1) Let $G$ be a reductive group, then $\bbun_G$ is miraculous. \\
(2) Let $\alpha\in \mathbf{Z}^+$, then $\bcoh_{\alpha}$ is miraculous. 
\end{thm}
\noindent For the stack $\bbun_G$, this is the main theorem proved in \cite{gaitsgory2017strange}. 
We will give the proof for $\bcoh_{\tau d}$ in the Appendix \ref{sect:sec-mira-tor}. The combination of Theorem \ref{thm:cpt-gene-cat} with 
the open exhaustion introduced in Proposition \ref{prop:coh-exhau} yields the rest cases in Theorem \ref{thm:coh-mira}(2).

\section{Hall algebras and Hall categories of curves} \label{sect:hall}
\subsection{Hall algebras of curves} \label{sect:hall-alg-curve}
In this section, we discuss the Hall algebra associated with the smooth projective curve $X_0$ defined over $\mathbb{F}_q$, 
which can be viewed as an algebra built from everywhere unramified automorphic forms on $X_0$ for general linear groups.
\subsubsection{Hall algebras of abelian categories}
We briefly recall the definition of Hall algebra of an abelian category $\mathsf{A}$, and refer to \cite{schiffmann2009Lectures} for more details. 
We assume that $\mathsf{A}$ has finite global dimension and is finitary, namely that 
\begin{equation*}
\left|\operatorname{Ext}^i(\mathcal{M}, \mathcal{N})\right| < \infty, \forall i\geqslant 0, \forall \mathcal{M}, \mathcal{N} \in \mathsf{A}
\end{equation*}  
For $\mathcal{M} \in \operatorname{Obj}(\mathsf{A})$, let $\overline{\mathcal{M}}$ be its class in the Grothendieck group $K_0 (\mathsf{A})$.
As a vector space, the \textbf{Hall algebra} $\mathbf{H}_{\mathsf{A}}$ of $\mathsf{A}$ 
is the space of functions with compact support on the isomorphism classes of $\mathsf{A}$, which is graded by $K_0(\mathsf{A})$:  
\begin{equation*}
\operatorname{Funct}_c \left( \bigoplus_{\mathcal{M} \in \operatorname{Obj}(\mathsf{A})/\sim} [\mathcal{M}], \mathbb{C}\right) 
= \bigoplus_{\gamma \in K_0(\mathsf{A})} \mathbf{H}_{\mathsf{A}}[\gamma]
\end{equation*}
where $\mathbf{H}_{\mathsf{A}}[\gamma]:= \bigoplus_{\overline{\mathcal{M}} = \gamma} \mathbb{C}\left[\mathcal{M}\right]$.
The space of $\mathbf{H}_{\mathsf{A}}$ has a basis given by characteristic functions $\mathbf{1}_{[\mathcal{M}]}$ of the isomorphism classes $\mathcal{M} \in \operatorname{Obj}(\mathsf{A})/\sim$, 
and is endowed with an associative algebra structure given by
\begin{equation*}
f \star g (\mathcal{R}) = 
\sum_{\mathcal{N} \subseteq \mathcal{R}} \left<\mathcal{R}/\mathcal{N}, \mathcal{N}\right> f \left(\mathcal{R}/\mathcal{N}\right) g(\mathcal{N})
\end{equation*}
where $\left<\mathcal{M}, \mathcal{N}\right>
=\left(\prod_{i=0}^{\infty} \left|\operatorname{Ext}^i(\mathcal{M}, \mathcal{N})\right|^{(-1)^i} \right)^{\frac{1}{2}}$,  
which depends only on the class $[\mathcal{M}], [\mathcal{N}]$ in $K_0(\mathsf{A})$. 
We equip $\mathbf{H}_{\mathsf{A}}$ with a non-degenerate bilinear form 
\begin{equation*}
\left(\bullet \longmid \bullet\right): \mathbf{H}_{\mathsf{A}} \otimes \mathbf{H}_{\mathsf{A}} \longrightarrow \mathbb{C}; f \otimes g \mapsto 
\int_{[\mathsf{A}]} f \cdot g \mathrm{d}\mu_{\mathsf{A}} 
:= \sum_{\mathcal{M} \in \operatorname{Obj}(\mathsf{A})\big/\sim} \frac{f(\mathcal{M}) g(\mathcal{M})}{\left|\operatorname{Aut}_{\mathsf{A}}(\mathcal{M})\right|}
\end{equation*}
and we define a comultiplication $\Delta: \mathbf{H}_{\mathsf{A}} \to \mathbf{H}_{\mathsf{A}} \hat{\otimes} \mathbf{H}_{\mathsf{A}}$
as the adjoint of the multiplication with respect to the pairing $\left(\bullet \longmid \bullet\right)$,
where $\mathbf{H}_{\mathsf{A}} \hat{\otimes} \mathbf{H}_{\mathsf{A}}$ is the topological completion of 
$\mathbf{H}_{\mathsf{A}} \otimes \mathbf{H}_{\mathsf{A}}$. 
More concretely, 
\begin{equation*}
\begin{aligned}
	\mathbf{H}_{\mathsf{A}} \hat{\otimes} \mathbf{H}_{\mathsf{A}} &= 
\prod_{\alpha, \beta \in K_0(\mathsf{A})} \mathbf{H}_{\mathsf{A}}[\alpha] \hat{\otimes} \mathbf{H}_{\mathsf{A}}[\beta] \\
	\mathbf{H}_{\mathsf{A}}[\alpha] \hat{\otimes} \mathbf{H}_{\mathsf{A}}[\beta] &= \prod_{\overline{\mathcal{M}}= \alpha, \overline{\mathcal{N}} = \beta} \mathbb{C}[\mathcal{M}] \otimes \mathbb{C}[\mathcal{N}]
\end{aligned}
\end{equation*}

\begin{rmk}
For $\mathcal{L} \in \operatorname{Obj}(\mathsf{A})/\sim$, put $\mathbf{a}_{\mathcal{L}}= \left|\operatorname{Aut}_{\mathsf{A}} (\mathcal{L})\right|$ 
and $\mathbf{1}_{[\mathcal{L}]}$ the characteristic functions on isomorphism classes. 
Then the multiplication and comultiplication in $\mathbf{H}_{\mathsf{A}}$ can be expressed in terms of $\left\{\mathbf{1}_{[\mathcal{L}]}\right\}$ as
\begin{equation*}
\begin{aligned}
\mathbf{1}_{[\mathcal{M}]} \star \mathbf{1}_{[\mathcal{N}]} &= \left<\mathcal{M}, \mathcal{N}\right> 
\sum_{\mathcal{R}} \frac{\mathbf{a}_{\mathcal{M},\mathcal{N}}^{\mathcal{R}}}{\mathbf{a}_{\mathcal{M}} \mathbf{a}_{\mathcal{N}}} 
\mathbf{1}_{[\mathcal{R}]} \\
\Delta \left(\mathbf{1}_{[\mathcal{R}]}\right) &=
\sum_{\mathcal{M}, \mathcal{N}} \frac{\left<\mathcal{M}, \mathcal{N}\right>  
\mathbf{a}_{\mathcal{M}, \mathcal{N}}^{\mathcal{R}}}{\left|\operatorname{Aut}_{\mathsf{A}}(\mathcal{R})\right|} \mathbf{1}_{[\mathcal{M}]} \otimes \mathbf{1}_{[\mathcal{N}]} \in \mathbf{H}_{\mathsf{A}} \hat{\otimes} \mathbf{H}_{\mathsf{A}}
\end{aligned}
\end{equation*}
where $\mathbf{a}_{\mathcal{M},\mathcal{N}}^{\mathcal{R}} = \left|\left\{x \in \operatorname{Ext}^1 \left(\mathcal{M},\mathcal{N}\right)
\longmid \xi_{x} \cong \mathcal{R}\right\}\right|$,
here $\xi_x$ denotes the middle term of the short exact sequence associate to $\xi \in \operatorname{Ext}^1 \left(\mathcal{M}, \mathcal{N}\right)$.
Note also $\Delta$ takes value in a graded completion of $\mathbf{H}_{\mathsf{A}} \otimes \mathbf{H}_{\mathsf{A}}$ since an object $\mathcal{R} \in \mathsf{A}$ 
may have infinitely many subobjects.
\end{rmk}
To equip $\mathbf{H}_{\mathsf{A}}$ with a bialgebra structure, we need to consider an extended version of the Hall algebra. 
Put $\widetilde{\mathbf{H}}_{\mathsf{A}}= \mathbf{H}_{\mathsf{A}} \otimes \mathbb{C}\left[K_0(\mathsf{A})\right]$. 
We write $\boldsymbol{\kappa}_{\alpha}$ or $\boldsymbol{\kappa}_{[\mathcal{M}]}$ for elements in $\mathbb{C}[K_0(\mathsf{A})]$ and set $\operatorname{deg}\left(\boldsymbol{\kappa}_{\alpha}\right)=0$. 
The extended multiplication in $\widetilde{\mathbf{H}}_{\mathsf{A}}$ is subject to relations 
\begin{equation*}
\boldsymbol{\kappa}_{\alpha_1} \boldsymbol{\kappa}_{\alpha_2} = \boldsymbol{\kappa}_{\alpha_1 + \alpha_2}; \quad
\boldsymbol{\kappa}_{\alpha} \mathbf{1}_{[\mathcal{M}]} \boldsymbol{\kappa}_{\alpha}^{-1} = \left<\alpha, \mathcal{N}\right> \mathbf{1}_{[\mathcal{M}]}
\end{equation*} 
and the extended comultiplication is defined as 
\begin{equation*}
\begin{aligned}
\Delta \left(\boldsymbol{\kappa}_{\alpha}\right)= \boldsymbol{\kappa}_{\alpha} \otimes \boldsymbol{\kappa}_{\alpha}; \qquad
\Delta \left(\mathbf{1}_{[\mathcal{R}]} \boldsymbol{\kappa}_{\alpha}\right) = 
\sum_{\mathcal{M}, \mathcal{N}} \frac{\left<\mathcal{M}, \mathcal{N}\right>  \mathbf{a}_{\mathcal{M}, \mathcal{N}}^{\mathcal{R}}}{\left|\operatorname{Aut}_{\mathsf{A}}(\mathcal{R})\right|} \mathbf{1}_{[\mathcal{M}]} \boldsymbol{\kappa}_{[\mathcal{N}]+\alpha}\otimes \mathbf{1}_{[\mathcal{N}]} \boldsymbol{\kappa}_{\alpha}
\end{aligned}
\end{equation*}
Endowing $\widetilde{\mathbf{H}}_{\mathsf{A}} \hat{\otimes} \widetilde{\mathbf{H}}_{\mathsf{A}}$ with canonical multiplication $(x_1 \otimes x_2) \star (y_1 \otimes y_2) = (x_1 \star y_1) \otimes (x_2 \star y_2)$,
we have the following fundamental theorem:
\begin{thm}[Ringel, Green] \label{thm:hall-abcat}
Let $\mathsf{A}$ be a finitary abelian category. Then: \\
(1) $\left(\mathbf{H}_{\mathsf{A}}, \star\right)$ is associative and 
$\left(\mathbf{H}_{\mathsf{A}}, \Delta\right)$ is co-associative, the same holds for $\left(\widetilde{\mathbf{H}}_{\mathsf{A}}, \star\right)$ and $\left(\widetilde{\mathbf{H}}_{\mathsf{A}}, \Delta\right)$. \\
(2) Assume that $\operatorname{gl.dim}(\mathsf{A}) \leqslant 1$, then 
$\left(\widetilde{\mathbf{H}}_{\mathsf{A}}, \star, \Delta\right)$ is a bi-algebra, namely $\Delta(f \star g) = \Delta(f) \star \Delta(g), \forall f,g \in \widetilde{\mathbf{H}}_{\mathsf{A}}$.
\end{thm}
\begin{rmk}
In the sense of \cite{dyckerhoff2019Higher}, the Hall algebra of $\mathsf{A}$ keeps track of the algebraic structure of the $2$-Segal space built from Waldhausen's $\mathcal{S}_{\bullet}$-construction. 
\end{rmk}

\subsubsection{Hall algebras of curves} We can take our finitary abelian category $\mathsf{A}$ to be either $\mathsf{Coh}(X_0)$ the category of coherent sheaves on $X_0$,
or $\mathsf{Tor}(X_0) \subseteq \mathsf{Coh}(X_0)$ the sub-abelian category of torsion sheaves on $X_0$.
Both abelian categories are of global dimension $\leqslant 1$ and finitary. 
Applying Theorem \ref{thm:hall-abcat}, we obtain two Hall algebras $\widetilde{\mathbf{H}}_{\mathsf{Coh}(X_0)}$ and $\widetilde{\mathbf{H}}_{\mathsf{Tor}(X_0)}$. 
We abbreviate $\widetilde{\mathbf{H}}_{\mathsf{Coh}(X_0)}$ as $\mathbf{H}_{X_0}$ and call it the \textbf{Hall algebra} of $X_0$. 
Similarly, we abbreviate $\widetilde{\mathbf{H}}_{\mathsf{Tor}(X_0)}$ as $\mathbf{H}_{X_0}^{\tor}$. \\
By definition, there is an isomorphism of vector spaces 
\begin{equation*}
\mathbf{H}_{X_0} \cong \left(\bigoplus_{\mathcal{F} \in \mathsf{Coh}(X_0)} \mathbb{C} \cdot \mathbf{1}_{\left[\mathcal{F}\right]} \right) \otimes \mathbb{C}[\boldsymbol{\kappa}_{\alpha}]_{\alpha \in \mathbf{Z}^+}
\end{equation*} 
Let us denote by $^0 \bcoh$ the stack of coherent sheaves on $X_0$; 
it is the $\mathbb{F}_q$-form of the stack $\bcoh$ of coherent sheaves on $X=X_0 \times_{\mathbb{F}_q} \overline{\mathbb{F}}_q$.
Then there is an identification
\begin{equation*}
\mathbf{H}_{X_0}= \left(\bigoplus_{\alpha\in \mathbf{Z}^+} \operatorname{Funct}_c\left({}^0 \bcoh_{\alpha}(\mathbb{F}_q), \mathbb{C}\right)\right) \otimes \mathbb{C}[\boldsymbol{\kappa}_{\beta}]_{\beta \in \mathbf{Z}^+}
\end{equation*}
The algebra $\mathbf{H}_{X_0}^{\tor}$ is a sub-bialgebra of $\mathbf{H}_{X_0}$ with underlying vector space 
\begin{equation*}
\mathbf{H}_{X_0}^{\tor}=\left(\bigoplus_{\mathcal{T} \in \mathsf{Tor}(X_0)} \mathbb{C} \cdot \mathbf{1}_{[\mathcal{T}]} \right) \otimes \mathbb{C}[\boldsymbol{\kappa}_{\tau d}]= 
\left(\stackrel{\prime}{\bigotimes}_{x\in \left|X\right|} \mathbf{H}_{\mathsf{Tor}(X_0)_x}\right) \otimes \mathbb{C}[\boldsymbol{\kappa}_{\tau d}]
\end{equation*}
where the second equality is a restricted tensor product over Hall algebras of $\mathsf{Tor}(X_0)_x$, the category of torsion sheaves supported at $x \in \left|X\right| $. 
The subcategory $\mathsf{Tor}(X_0)_x$ carries with indecomposable objects $\mathcal{O}_{r \cdot x}:= \mathcal{O}_{X_0}\big/\mathfrak{m}_x^r$
and the algebra $\mathbf{H}_{\mathsf{Tor}(X_0)_x}$ is isomorphic to the classical Hall algebra. 
We refer $\mathbf{H}_{X_0}^{\tor}$ as the \textbf{algebra of Hecke operators}. 
For $n\geqslant 1$, consider 
\begin{equation*}
\mathbf{Aut}^{\operatorname{unr}}_n:= \operatorname{Funct} \left(\bbun_n (\mathbb{F}_q), \mathbb{C}\right)
\end{equation*} 
the space of unramified automorphic forms of rank $n$ over $X_0$.
There is a (left) action of $\mathbf{H}_{X_0}^{\tor}$ on $\mathbf{Aut}^{\operatorname{unr}}_n$ given by the Hecke operators
\begin{equation*}
\mathbf{1}_{[\mathcal{T}]} \cdot f = T_{[\mathcal{T}]} f: \left(\mathcal{E} \mapsto \sum_{\substack{\mathcal{E}' \subseteq \mathcal{E}\\ \mathcal{E}\big/\mathcal{E}\cong \mathcal{T}}} f(\mathcal{E}')\right)
\end{equation*}
and this is the actual Hecke action on the space of automorphic forms. 
Note that for fixed $\alpha \in \mathbf{Z}^{++}$ and $d \geqslant 1$, we have the Hecke stack $\mathbf{Hk}_{\alpha}^{d}$ that classifies short exact sequences
\begin{equation*}
0 \to \mathcal{E}' \to \mathcal{E} \to \mathcal{T} \to 0, \quad \text{where } \mathcal{E}' \in \bbun_{\alpha}, \mathcal{E} \in \bbun_{\alpha+\tau d}
\end{equation*}
The degree $d$ Hecke action takes a function on $\bbun_{\alpha}$ to a function on $\bbun_{\alpha+\tau d}$, given by $\left(h^{\rightarrow}\right)_* \left(h^{\leftarrow}\right)^!$,
where the maps $h^{\leftarrow}, h^{\rightarrow}$ fit in the following diagram: 
\begin{equation*}
\begin{tikzcd}
	{\bcoh_{\tau d} \times \bbun_{\alpha}} && {\mathbf{Hk}_{\alpha}^{d}} && {\bbun_{\alpha+ \tau d}} \\
	{\bcoh_{\tau d} \times \bcoh_{\alpha}} && {\widetilde{\bcoh}_{\alpha, \tau d}} && {\bcoh_{\alpha+ \tau d}}
	\arrow[hook', from=1-1, to=2-1]
	\arrow["{h^{\leftarrow}}"', from=1-3, to=1-1]
	\arrow["{h^{\rightarrow}}", from=1-3, to=1-5]
	\arrow[hook', from=1-3, to=2-3]
	\arrow[hook', from=1-5, to=2-5]
	\arrow["{\mathsf{q}^{\coh}_{\alpha,\tau d}}"', from=2-3, to=2-1]
	\arrow["{\mathsf{p}^{\coh}_{\alpha,\tau d}}", from=2-3, to=2-5]
\end{tikzcd}
\end{equation*}
the bottom line is the extension diagram as \ref{eq:ext-coh-diag}.
\begin{rmk} \label{rmk:af-eis}
In section \ref{sect:st-fil}, we have seen a version of extension diagram for $\bbun_{\mathrm{GL}_n}$. 
For $n_1, n_2 \geqslant 1$ and $n=n_1+n_2$, we have a map
$$\eis_{n_1, n_2}^{\bun}:=(\mathsf{p}_{n_1, n_2}^{\bun})_! (\mathsf{q}_{n_1, n_2}^{\bun})^*: \mathbf{Aut}^{\operatorname{unr}}_{n_1} \times \mathbf{Aut}^{\operatorname{unr}}_{n_2} \longrightarrow \mathbf{Aut}^{\operatorname{unr}}_{n}$$ 
that is given explicitly as 
$$(f_1, f_2) \mapsto f: \left(\mathcal{E} \mapsto \sum_{\substack{\mathcal{E}' \subseteq \mathcal{E} \\ \text{subbundle of rank } n_2}} f_1(\mathcal{E}') f_2(\mathcal{E}/\mathcal{E}')\right)$$
This is known as the (pseudo-)Eisenstein series map for $\mathrm{GL}_{n}$ and endows $\mathbf{Aut}_{X_0}:=\left(\bigoplus_{n\geqslant 1} \mathbf{Aut}_n, \eis^{\bun}\right)$ with a graded algebra structure. 
Moreover, $\eis^{\bun}_{n_1,n_2}$ sends $\mathbf{Aut}^{\operatorname{unr}}_{n_1,c} \times \mathbf{Aut}^{\operatorname{unr}}_{n_2,c}$ to $\mathbf{Aut}^{\operatorname{unr}}_{n,c}$, 
and makes $\mathbf{Aut}^{\operatorname{unr}}_c = \bigoplus_{n \geqslant 1} \mathbf{Aut}^{\operatorname{unr}}_{n,c}$ a subalgebra of $\mathbf{H}_{X_0}$,
here $\mathbf{Aut}^{\operatorname{unr}}_{n,c} \subseteq  \mathbf{Aut}^{\operatorname{unr}}_{n}$ is the space of compactly supported functions.
There is a dual operator to $\eis^{\bun}$ known as the constant term map, given by  
$$\ct^{\bun}_{n_1, n_2}:= (\mathsf{q}_{n_1, n_2}^{\bun})_* (\mathsf{p}_{n_1, n_2}^{\bun})^!: \mathbf{Aut}^{\operatorname{unr}}_n \longrightarrow \mathbf{Aut}^{\operatorname{unr}}_{n_1} \times \mathbf{Aut}^{\operatorname{unr}}_{n_2}$$
We say that an element in $\mathbf{Aut}^{\operatorname{unr}}_n$ is a \textit{cuspidal form} if it lies in the intersection of kernels of $\ct^{\bun}_{n_1, n_2}$ for any proper partition $(n_1, n_2)$ of $n$, 
we denote $\mathbf{Aut}^{\operatorname{unr},\operatorname{cusp}}_n$ the space of cuspidal forms for $\mathrm{GL}_n$. We have
\begin{prop}
	The space of automorphic forms $\mathbf{Aut}^{\operatorname{unr}}_{n}$ of rank $n$ is spanned by $\mathbf{Aut}^{\operatorname{unr, cusp}}$ and the part generated by cuspidal forms of lower rank under $\eis^{\bun}$. 
\end{prop}
\end{rmk}
\subsubsection{Spherical Hall algebras} For $\alpha \in \mathbf{Z}^+$, we denote by $\mathbf{H}_{X_0}[\alpha]$ the graded piece of $\mathbf{H}_{X_0}$ of functions supported on $^0 \bcoh_{\alpha}$.
For a tuple $\underline{\alpha} = (\alpha_1,...,\alpha_s) \in (\mathbf{Z}^+)^s$, 
we set 
\begin{equation*}
\mathbf{H}_{X_0}\left[\underline{\alpha}\right]:= \mathbf{H}_{X_0}[\alpha_1] \widehat{\otimes} ... \widehat{\otimes} \mathbf{H}_{X_0}[\alpha_s] \subseteq 
\mathbf{H}_{X_0} \widehat{\otimes} ... \widehat{\otimes} \mathbf{H}_{X_0}
\end{equation*}
We also put
\begin{equation*}
\mathbf{1}_{\tau d} = \sum_{\substack{\mathcal{T} \in \mathsf{Tor}(X_0)\\ \operatorname{deg}(\mathcal{T})= d}} \mathbf{1}_{[\mathcal{T}]} \in \mathbf{H}_{X_0}^{\tor} \quad \text{and} \quad 
\mathbf{1}^{\bun}_{(1,d)}= \sum_{\substack{\mathcal{F} \in \operatorname{Pic}(X_0)\\ \operatorname{deg}(\mathcal{\mathcal{F}})= d}} \mathbf{1}_{[\mathcal{F}]} \in \mathbf{H}_{X_0}
\end{equation*}

\begin{define}
The \textbf{spherical Hall algebra} $\mathbf{H}^{\operatorname{sph}}_{X_0}$ of $X_0$ is the subalgebra of $\mathbf{H}_{X_0}$ generated by 
\begin{equation*}
\left\{\mathbf{1}_{\tau d}, \mathbf{1}^{\bun}_{(1,d')}\right\}_{\substack{d \geqslant 0 \\ d' \in \mathbb{Z}}} \quad \text{and } \left\{\boldsymbol{\kappa}_{\alpha}\right\}_{\alpha\in \mathbf{Z}^+}
\end{equation*}
Denote $\mathbf{H}_{X_0}^{\operatorname{sph}, \bun}$ the subalgebra of $\mathbf{H}_{X_0}^{\operatorname{sph}}$ generated by $\left\{\mathbf{1}^{\bun}_{(1,d)}\right\}$.
Denote also $\mathbf{H}_{X_0}^{\operatorname{sph}, \tor}$ the subalgebra of $\mathbf{H}_{X_0}^{\tor}$ that generated by $\left\{\mathbf{1}_{\tau d}\right\}$. 
\end{define}
\begin{rmk}
According to Remark \ref{rmk:af-eis}, $\mathbf{H}_{X_0}^{\operatorname{sph}, \bun}$ can be regarded as the algebra of principal series in $\mathbf{Aut}^{\operatorname{unr}}_{X_0}$. 
The underlying vector space of rank one graded piece $\mathbf{H}_{X_0}^{\operatorname{sph},\bun}[1]$ can be identified with $\mathbb{C}\left[x^{\pm 1}\right]$ by putting 
$\mathbf{1}_{(1,d)} \mapsto x^d$. 
We can see 
\begin{equation*}
\left(\mathbf{H}_{X_0}^{\operatorname{sph},\bun}[1]\right)^{\widehat{\otimes} r} \cong 
\mathbb{C}\left[x_1^{\pm 1},...,x_r^{\pm 1}\right] [\![\frac{x_{i}}{x_{i+1}} ]\!]_{i=1,...,r-1}
\end{equation*}
\end{rmk}
It will be useful to consider a formal completion of 
$\mathbf{H}_{X_0}$: 
Let $n \in \mathbb{Z}$ be an integer, for $\alpha \in \mathbb{Z}^+$, set 
\begin{equation*}
\left(^0 \bcoh_{\alpha}\right)^{\leqslant n} = \bbigsqcup_{\substack{\underline{\alpha} \\ \mu\text{-min}(\underline{\alpha}) \leqslant n}} 
\mathbf{HN}_{\underline{\alpha}} \subseteq  {^{0} \bcoh_{\alpha}}
\end{equation*}
where $\mu\text{-min}\left(\alpha_1,..., \alpha_s\right) = \mu \left(\alpha_s\right)$ is the minimal slope in the HN-filtration.
The union above involves all but a finite set of HN types of weight $\alpha$, hence 
${^{0}\bcoh_{\alpha}} \left(\mathbb{F}_q\right) \backslash {^{0}\bcoh_{\alpha}^{\leqslant n}} \left(\mathbb{F}_q\right)$ is a finite set. 
We consider the profinite completion of $\mathbf{H}_{X_0}[\alpha]$ to be 
\begin{equation*}
	\widehat{\mathbf{H}}_{X_0} [\alpha]:= \varprojlim_{n \to -\infty} \mathbf{H}_{X_0}[\alpha] \big/ \operatorname{Funct}_c \left({^{0} \bcoh_{\alpha}^{\leqslant n}} \left(\mathbb{F}_q\right)\right)
\end{equation*}
For example if for $\alpha \in \mathbf{Z}^{++}$, put
$$\mathbf{1}_{\alpha}:= \sum_{\mathcal{F} \in {^{0} \bcoh_{\alpha}\left(\mathbb{F}_q\right)}} \mathbf{1}_{[\mathcal{F}]}$$
then it is a typical element of $\widehat{\mathbf{H}}_{X_0}[\alpha]$, but not of $\mathbf{H}_{X_0}[\alpha]$.
Moreover, one can show that the bialgebra structure on $\mathbf{H}_{X_0}$
extends to $\widehat{\mathbf{H}}_{X_0} := \bigoplus_{\alpha} \widehat{\mathbf{H}}_{X_0}[\alpha]$,  
see for example \cite[Section 10.1]{schiffmann2006Canonical}. \\
One can likewise define completion of $\mathbf{H}^{\operatorname{sph}}_{X_0}, \mathbf{H}^{\operatorname{sph},\bun}_{X_0}, \mathbf{H}^{\operatorname{sph},\tor}_{X_0}$, we denote respectively by 
\begin{equation*}
\widehat{\mathbf{H}}_{X_0}^{\operatorname{sph}}; \qquad
\widehat{\mathbf{H}}_{X_0}^{\operatorname{sph}, \bun}; \qquad
\widehat{\mathbf{H}}_{X_0}^{\operatorname{sph}, \tor}
\end{equation*}
For $\alpha \in \mathbf{Z}^{++}$, let us put
\begin{equation*}
	\mathbf{1}_{\alpha}^{\mathsf{ss}} = \sum_{{^{0}\bcoh_{\alpha}^{\mathsf{ss}}}(\mathbb{F}_q)} \mathbf{1}_{[\mathcal{F}]}; \qquad 
\mathbf{1}_{\alpha}^{\bun} = \sum_{\mathcal{V} \in {^{0}\bbun_{\alpha}}(\mathbb{F}_q)} \mathbf{1}_{\mathcal{V}}
\end{equation*}
From the unicity of HN filtration, we see that
\begin{equation*}
	\mathbf{1}_{\alpha}^{\bun} = \sum_{\underline{\alpha} \in \operatorname{HN}^{\bun}(\alpha)} q^{\frac{-\sum_{i<j} \left<\alpha_j, \alpha_i\right>}{2}} \mathbf{1}_{\alpha_s}^{\mathsf{ss}} \star ... \star \mathbf{1}_{\alpha_1}^{\mathsf{ss}}
\end{equation*}
where $\operatorname{HN}^{\bun}(\alpha) \subseteq \operatorname{HN}(\alpha)$ is the (infinite) subset of HN types with no $\infty$ slope. 
Each $\mathbf{1}_{\alpha_i}^{\mathsf{ss}}$ lives in the closure of $\mathbf{H}_{X_0}^{\operatorname{sph}}$ in $\widehat{\mathbf{H}}_{X_0}$, 
as a consequence, the constant function $\mathbf{1}_{\alpha}^{\bun}$ on $\bbun_{\alpha}$ lives in 
$\widehat{\mathbf{H}}_{X_0}^{\operatorname{sph}, \bun}$. \\
The action of $\mathbf{H}_{X_0}^{\operatorname{sph},\tor}$ on $\mathbf{H}_{X_0}^{\operatorname{sph},\bun}$ can be lifted to
an action of $\widehat{\mathbf{H}}_{X_0}^{\operatorname{sph}, \tor}$ on $\widehat{\mathbf{H}}^{\operatorname{sph}, \bun}_{X_0}$. 
In particular, $\widehat{\mathbf{H}}_{X_0}^{\operatorname{sph},\tor}$ can be regarded as \textit{global spherical Hecke algebra}. 
\begin{rmk}
As is studied in \cite{negut2025Shuffle}, the algebra $\widehat{\mathbf{H}}_{X_0}^{\operatorname{sph}}$ is generated by $\widehat{\mathbf{H}}_{X_0}^{\operatorname{sph}, \tor}$ and $\widehat{\mathbf{H}}_{X_0}^{\operatorname{sph}, \bun}$ modulo Rankin-Selberg relation,
see \cite[Theorem 7.2]{negut2025Shuffle}. 
\end{rmk}
\subsection{Geometric construction of Hall algebras} \label{sect:geom-hall}
In this section, we assume $X$ is a smooth connected projective curve over $\mathbf{k}=\overline{\mathbb{F}}_q$ or $\mathbb{C}$. We develop a geometric formalism of Hall algebra (and more generally Hall category) associated with curve $X$.
\subsubsection{Coherent Eisenstein series/constant term functors}
Recall for $\alpha, \beta \in \mathbf{Z}^+$, we have the following diagram of extensions:
\begin{equation*}
\begin{tikzcd}
	{\bcoh_{\alpha,\beta}=\bcoh_{\alpha} \times \bcoh_{\beta}} && {\widetilde{\bcoh}_{\alpha,\beta}} && {\bcoh_{\alpha+\beta}}
	\arrow["{\mathsf{q}_{\alpha,\beta}^{\coh}}"', from=1-3, to=1-1]
	\arrow["{\mathsf{p}_{\alpha,\beta}^{\coh}}", from=1-3, to=1-5]
\end{tikzcd}
\end{equation*}
where $\widetilde{\bcoh}_{\alpha, \beta}$ is the stack of filtration introduced in section \ref{sect:st-fil}. 
In analogy with the bi-algebraic structure of $\mathbf{H}_{X_0}$, we consider the following two functors between $\mathrm{D} \left(\bcoh_{\alpha, \beta}\right)$ and $\mathrm{D} \left(\bcoh_{\alpha + \beta}\right)$: 
\begin{equation*}
	\mathsf{Eis}^{\coh}_{\alpha,\beta}=\left(\mathsf{p}^{\coh}_{\alpha, \beta}\right)_! \left(\mathsf{q}^{\coh}_{\alpha, \beta}\right)^* \left[-\left<\alpha, \beta\right>\right]; \qquad 
	\mathsf{CT}^{\coh}_{\alpha,\beta}=\left(\mathsf{q}^{\coh}_{\alpha, \beta}\right)_! \left(\mathsf{p}^{\coh}_{\alpha, \beta}\right)^* \left[- \left<\alpha, \beta\right>\right]
\end{equation*}
\noindent where the cohomological shift comes from the relative dimension of $\mathsf{q}_{\alpha, \beta}^{\coh}$ as in Proposition \ref{prop:vb-prop-coh}. 
In general, for a sequence of classes $\underline{\alpha}=\left(\alpha_1,...,\alpha_s\right)$, 
we define $\eis_{\underline{\alpha}}^{\coh} = \left(\mathsf{p}^{\coh}_{\underline{\alpha}}\right)_! \left(\mathsf{q}^{\coh}_{\underline{\alpha}}\right)^* \left[-\sum_{j<i} \left<\alpha_j, \alpha_i\right>\right]$ via 
\begin{equation*}
\begin{tikzcd}
	{\bcoh_{\underline{\alpha}}=\bcoh_{\alpha_1} \times ...\times\bcoh_{\alpha_s}} && {\widetilde{\bcoh}_{\underline{\alpha}}} && {\bcoh_{\sum_{i=1}^s \alpha_i}}
	\arrow["{\mathsf{q}_{\underline{\alpha}}^{\coh}}"', from=1-3, to=1-1]
	\arrow["{\mathsf{p}_{\underline{\alpha}}^{\coh}}", from=1-3, to=1-5]
\end{tikzcd}
\end{equation*}
Similarly, we define $\ct_{\underline{\alpha}}^{\coh}$ to be $\left(\mathsf{q}^{\coh}_{\underline{\alpha}}\right)_! \left(\mathsf{p}^{\coh}_{\underline{\alpha}}\right)^* \left[-\sum_{j<i} \left<\alpha_j, \alpha_i\right> \right]$. \\
In the set-up of $\dmod \left(\bcoh_{\alpha}\right)$, since $\mathsf{q}^{\coh}_{\underline{\alpha}}$ is not proper and $\mathsf{p}^{\coh}_{\underline{\alpha}}$ is not smooth in general, the functor $\left(\mathsf{q}^{\coh}_{\underline{\alpha}}\right)_! \circ \left(\mathsf{p}^{\coh}_{\underline{\alpha}}\right)^*$
is not \textit{a priori} globally defined. 
It turns out that the functor $\ct^{\coh}$ is well-defined for $\dmod \left(\bcoh_{\alpha}\right)$ using hyperbolic localization, see Corollary \ref{cor:2nd-aaj-any} in the Appendix. 

By Proposition \ref{prop:vb-prop-coh}, $\mathsf{q}^{\coh}_{\underline{\alpha}}$ is smooth and $\mathsf{p}^{\coh}_{\underline{\alpha}}$ is proper, thus we have adjoint pairs:
\begin{equation*}
\begin{aligned}
\left(\mathsf{q}_{\underline{\alpha}}^{\operatorname{Coh}}\right)^! = \left(\mathsf{q}_{\underline{\alpha}}^{\operatorname{Coh}}\right)^* \dashv \left(\mathsf{q}_{\underline{\alpha}}^{\operatorname{Coh}}\right)_* \qquad
\left(\mathsf{p}_{\underline{\alpha}}^{\operatorname{Coh}}\right)_* = 
\left(\mathsf{p}_{\underline{\alpha}}^{\operatorname{Coh}}\right)_! \dashv 
\left(\mathsf{p}_{\underline{\alpha}}^{\operatorname{Coh}}\right)^!
\end{aligned}
\end{equation*}
and we can deduce that $\eis^{\coh}_{\underline{\alpha}}$
is left adjoint to $\ct^{\coh}_{\underline{\alpha},*}:=\left(\mathsf{q}^{\coh}_{\underline{\alpha}}\right)_* \left(\mathsf{p}^{\coh}_{\underline{\alpha}}\right)^! \left[-\sum_{j<i>} \left<\alpha_j, \alpha_i\right>\right] $.
Put $\eis^{\coh}_{\underline{\alpha},*}:= \left(\mathsf{p}^{\coh}_{\underline{\alpha}}\right)_* \left(\mathsf{q}^{\coh}_{\underline{\alpha}}\right)^! \left[-\sum_{j<i>} \left<\alpha_j, \alpha_i\right>\right]$, 
then by Corollary \ref{cor:2nd-aaj-any}, we have a sequence of adjunctions: 
\begin{equation} \label{diag:series-ct-eis-coh}
	\eis^{\coh}_{\underline{\alpha}} \dashv 
	\ct^{\coh}_{\underline{\alpha},*} \cong \ct^{\coh,-}_{\underline{\alpha}} \dashv 
	\eis^{\coh,-}_{\underline{\alpha},*}
\end{equation}
where the minus sign denotes opposite partition.
As an analogue to Theorem \ref{thm:hall-abcat}(1), we have
\begin{prop} \cite[Lemma 3.1]{schiffmann2006Canonical}\label{prop:func-asso}
The functor $\eis^{\coh}$ is associative, namely for $\underline{\alpha}= \left(\alpha_1, \alpha_2, \alpha_3\right)$, 
we have equivalences:
\begin{equation*}
\eis^{\coh}_{\alpha_1 + \alpha_2, \alpha_3} \circ \left(\eis^{\coh}_{\alpha_1, \alpha_2} \otimes \operatorname{Id}_{\alpha_3}\right)
= \eis^{\coh}_{\alpha_1, \alpha_2+ \alpha_3} \circ \left(\operatorname{Id}_{\alpha_1} \otimes \eis^{\coh}_{\alpha_2, \alpha_3} \right) = \eis^{\coh}_{\underline{\alpha}}
\end{equation*}
Similarly, the functor $\ct^{\coh}$ is co-associative, namely: 
\begin{equation*}
\left(\ct^{\coh}_{\alpha_1, \alpha_2} \otimes \operatorname{Id}_{\alpha_3}\right) \circ \ct^{\coh}_{\alpha_1 + \alpha_2, \alpha_3} = 
\left(\operatorname{Id}_{\alpha_1} \otimes \ct^{\coh}_{\alpha_2, \alpha_3} \right) \circ \ct^{\coh}_{\alpha_1, \alpha_2 + \alpha_3} = \ct^{\coh}_{\underline{\alpha}}
\end{equation*}
\end{prop}

\subsubsection{Coherent Eisenstein series on charts} 
Recall that $\bcoh_{\alpha}$ can be exhibited as $\colim \bcoh_{\alpha}^{\mathcal{L}}$. In \cite{sala2020Cohomological}, they give a description of $\eis^{\coh}$ over local charts $\bcoh_{\alpha}^{\mathcal{L}}$, 
which would be useful in the proof of 
Proposition \ref{prop:eis-ct-ss} and in Section \ref{sect:cc-stack}. 
For later use, we give a quick review here.
\begin{lma} \label{lma:eis-loc}
For fixed $\mathcal{L}'$, there exists small enough $N \ll 0$ such that in $\widetilde{\bcoh}_{\alpha, \beta}$, for any $\operatorname{deg}(\mathcal{L}) \leqslant N$, we have
\begin{equation*}
\left(\mathsf{p}^{\coh}_{\alpha, \beta}\right)^{-1} \left(\bcoh_{\alpha+ \beta}^{>\mathcal{L}'} \right) \subseteq 
\left(\mathsf{q}^{\coh}_{\alpha, \beta}\right)^{-1}\left(\bcoh_{\alpha}^{>\mathcal{L}} \times \bcoh_{\beta}^{>\mathcal{L}}\right)
\end{equation*}
\end{lma}
The Lemma allows us to reformulate functor $\eis^{\coh}$ on charts. 
For a fixed pair of line bundles $(\mathcal{L}, \mathcal{L}')$ that satisfy the above lemma,
we can start with $\bcoh_{\alpha}^{>\mathcal{L}} \times \bcoh_{\beta}^{>\mathcal{L}} \cong \left[\mathcal{Q}_{\alpha}^{\mathcal{L}} \times \mathcal{Q}_{\beta}^{\mathcal{L}} \big/ \mathrm{G}_{\alpha}^{\mathcal{L}} \times \mathrm{G}_{\beta}^{\mathcal{L}} \right] $ and 
arrive at $\bcoh_{\alpha + \beta}^{>\mathcal{L}'} \cong \left[\mathcal{Q}_{\alpha+ \beta}^{\mathcal{L},\mathcal{L}'}\big/ \mathrm{G}_{\alpha+\beta}^{\mathcal{L}}\right]$. 
The group $\mathrm{G}_{\alpha}^{\mathcal{L}} \times \mathrm{G}_{\beta}^{\mathcal{L}}$ is a Levi in $\mathrm{G}_{\alpha+ \beta}^{\mathcal{L}}$. 
We can consider 
$$\widetilde{\mathcal{Q}}_{\alpha, \beta}^{\mathcal{L}, \mathcal{L}'}:= \widetilde{\mathcal{Q}}_{\alpha, \beta}^{\mathcal{L}} \bigcap \mathcal{Q}_{\alpha + \beta}^{\mathcal{L}, \mathcal{L}'}$$
where $\widetilde{\mathcal{Q}}_{\alpha, \beta}^{\mathcal{L}}$ is a subscheme of $\mathcal{Q}^{\mathcal{L}}_{\alpha+ \beta}$ that classifies 
\begin{equation*}
\left\{\left[\phi: \mathcal{L} \otimes \mathbf{k}^{\left<c(\mathcal{L}), \alpha+\beta\right>} \twoheadrightarrow \mathcal{F}\right] \in \operatorname{Quot}_{\alpha}^{\mathcal{L}} \longmid
\operatorname{Im}\left(\phi \mid_{\mathcal{L} \otimes\mathbf{k}^{\left<c(\mathcal{L}), \beta\right>}}\right) \text{ strongly generated by }\mathcal{L}\right\}
\end{equation*}
then $\widetilde{\mathcal{Q}}_{\alpha, \beta}^{\mathcal{L}, \mathcal{L}'}$ is closed in $\mathcal{Q}_{\alpha+\beta}^{\mathcal{L}, \mathcal{L}'}$ and
carries an action of the parabolic $\mathrm{P}_{\alpha, \beta}^{\mathcal{L}}= \left(\mathrm{G}_{\alpha}^{\mathcal{L}} \times \mathrm{G}_{\beta}^{\mathcal{L}}\right) \times U_{\alpha,\beta}^{\mathcal{L}}$.
We denote by $\widetilde{\bcoh}_{\alpha, \beta}^{\mathcal{L},\mathcal{L}'}:= \left[\widetilde{\mathcal{Q}}_{\alpha, \beta}^{\mathcal{L}, \mathcal{L}'}\big/ \mathrm{P}_{\alpha,\beta}^{\mathcal{L}}\right]$
the global quotient, then it is the stack classifying extensions 
\begin{equation*}
0 \to \mathcal{E}' \to \mathcal{E}'' \to \mathcal{E} \to 0; \quad \text{ where } 
(\mathcal{E}, \mathcal{E}') \in \bcoh_{\alpha}^{>\mathcal{L}} \times \bcoh_{\beta}^{>\mathcal{L}}, \text{ and } \mathcal{E}'' \in 
\bcoh_{\alpha + \beta}^{>\mathcal{L}'}
\end{equation*}
In conclusion, we have the following commutative diagram:
\begin{equation}
\begin{tikzcd}
	{\bcoh_{\alpha}^{>\mathcal{L}} \times \bcoh_{\beta}^{>\mathcal{L}}} && {\widetilde{\bcoh}_{\alpha, \beta}^{\mathcal{L},\mathcal{L}'}} && {\bcoh_{\alpha + \beta }^{>\mathcal{L}'}} \\
	{\bcoh_{\alpha} \times \bcoh_{\beta}} && {\widetilde{\bcoh}_{\alpha, \beta}} && {\bcoh_{\alpha + \beta }}
	\arrow[hook', from=1-1, to=2-1]
	\arrow["{\mathsf{q}^{\coh, \mathcal{L}, \mathcal{L}'}_{\alpha, \beta}}"', from=1-3, to=1-1]
	\arrow["{\mathsf{p}^{\coh, \mathcal{L}, \mathcal{L}'}_{\alpha, \beta}}", from=1-3, to=1-5]
	\arrow[hook', from=1-3, to=2-3]
	\arrow[hook', from=1-5, to=2-5]
	\arrow["{\mathsf{q}^{\coh}_{\alpha, \beta}}"', from=2-3, to=2-1]
	\arrow["{\mathsf{p}^{\coh}_{\alpha, \beta}}", from=2-3, to=2-5]
\end{tikzcd}
\end{equation}
where the vertical arrows are open immersions. For $\mathbf{F} \in \mathrm{D} \left(\bcoh_{\alpha} \times \bcoh_{\beta}\right)$, we have 
\begin{equation*}
\eis_{\alpha, \beta}^{\coh}(\mathbf{F}) = \lim_{\mathcal{L}, \mathcal{L}'} 
\left(\mathsf{p}_{\alpha,\beta}^{\coh, \mathcal{L}, \mathcal{L}'}\right)_! \left(\mathsf{q}_{\alpha,\beta}^{\coh, \mathcal{L}, \mathcal{L}'}\right)^* \left(\mathbf{F}|_{\bcoh_{\alpha}^{>\mathcal{L}}\times \bcoh_{\beta}^{>\mathcal{L}}}\right)
\end{equation*}
\subsection{The Hall categories of curves} \label{sect:hall-cat}
\subsubsection{Monoidal and comonoidal structures}
Let us denote $\bcoh = \bbigsqcup_{\alpha\in \mathbf{Z}^+} \bcoh_{\alpha}$ the entire stack of coherent sheaves on $X$. We can view 
$\mathrm{D}\left(\bcoh\right) = \prod_{\alpha \in \mathbf{Z}^+} \mathrm{D} \left(\bcoh_{\alpha}\right)$ as the categorical version of $\mathbf{H}_{X_0}$
and the functors $\eis^{\coh}, \ct^{\coh}$ play the role of multiplication and co-multiplication respectively.   
We refer the category $\mathrm{D}(\bcoh)$ equipped with functor $\eis^{\coh}$ and $\ct^{\coh}$ as the \textbf{Hall category} associated with curve $X$. 

\begin{prop} \label{prop:alg-coalg-cat}
The category $\mathrm{D}\left(\bcoh\right)$ equipped with $\eis^{\coh}$ is $\mathbb{E}_1$-monoidal, i.e. 
$\left(\mathrm{D}\left(\bcoh\right), \eis^{\coh}\right)\in \operatorname{Alg}_{\mathbb{E}_1} \left(\mathsf{DGCat}_{\operatorname{cont}}\right)$.
Also, $\mathrm{D}\left(\bcoh\right)$ equipped with $\ct^{\coh}$ is an $\mathbb{E}_1$-comonoidal object, i.e. $\left(\mathrm{D}\left(\bcoh\right), \ct^{\coh}\right)\in \operatorname{coAlg}_{\mathbb{E}_1} \left(\mathsf{DGCat}_{\operatorname{cont}}\right)$. 
\end{prop}
\begin{proof}
The proof is similar to that of \cite[Theorem 4.9]{porta2022Twodimensional}. 
For any presentable $\infty$-category $\mathcal{T}$, it is proved in \cite{dyckerhoff2019Higher} that there exists a canonical functor $2\mathchar`-\mathsf{Segal}\left(\mathcal{T}\right) \to 
\operatorname{Alg}_{\mathbb{E}_1} \left(\mathsf{Corr}^{\times} (\mathcal{T})\right)$ 
from the category of $2$-Segal objects in $\mathcal{T}$ to $\mathbb{E}_1$-monoidal objects in the $(\infty,2)$-category of correspondences in $\mathcal{T}$. 
Taking $\mathcal{T}$ to be $\mathsf{dGeom}$, the category of derived geometric stacks,
each choice of sheaf theories as in \ref{subsect:cat-shv} gives a monoidal functor from a subcategory $\mathsf{Corr}^{\times} \left(\mathsf{dGeom}\right)$ to $\mathsf{DGCat}_{\operatorname{cont}}$.
More precisely, for the case of quasi-coherent sheaves, $\mathsf{QCoh}$ defines a lax monoidal functor $\mathsf{Corr}^{\times}_{\operatorname{rep}, \operatorname{all}}\left( \mathsf{dGeom} \right) \to \mathsf{DGCat}_{\operatorname{cont}}$, 
for the case of $\mathcal{D}$-modules, $\dmod$ defines a lax monoidal functor $\mathsf{Corr}^{\times}_{\operatorname{sm}, \operatorname{proper}}\left(\mathsf{dGeom}\right) \to \mathsf{DGCat}_{\operatorname{cont}}$ 
and finally for constructible sheaves, we have a lax monoidal functor $\mathsf{Shv}: \mathsf{Corr}^{\times}_{\operatorname{all}} \left(\mathsf{dGeom}\right) \to \mathsf{DGCat}_{\operatorname{cont}}$. 
We can consider $\mathcal{S}_{\bullet} \bcoh(X): \bsym{\Delta}^{\operatorname{op}} \to \mathsf{dSt}$ given by the Waldhausen $\mathcal{S}_{\bullet}$-construction, which is a simplicial object in derived stacks,
the contruction is given in \cite[Section 4.1]{porta2022Twodimensional}. 
In particular, $\mathcal{S}_1 \bcoh(X) = \bcoh(X)$ and $\mathcal{S}_2 \bcoh(X) = \widetilde{\bcoh}(X)$. 
As is proved in \cite[Lemma 4.1]{porta2022Twodimensional}, $\mathcal{S}_{\bullet} \bcoh(X)$ is a $2$-Segal object in $\mathsf{dGeom}$. 
The Proposition 
\ref{prop:func-asso} tells us that the correspondence 
$\bcoh \times \bcoh \xleftarrow{\mathsf{q}^{\coh}} \widetilde{\bcoh} \xrightarrow{\mathsf{p}^{\coh}} \bcoh$ which is the image of $\mathcal{S}_{\bullet}\bcoh(X)$, lies in $\mathsf{Corr}^{\times}_{\operatorname{sm}, \operatorname{proper}}\left(\mathsf{dGeom}\right)$.
Applying each sheaf theory, we get the desired result. 
\end{proof}

\begin{rmk}
A notion of Hall categories or categorified Hall algebras has been proposed in \cite{porta2022Twodimensional}. 
Let $\mathcal{X}$ be a smooth proper scheme of dimension either $1$ or $2$, set $\bcoh(\mathcal{X})$ to be the derived stack of coherent sheaves on $\mathcal{X}$ and $\widetilde{\bcoh}(\mathcal{X})$ the stack classifies the extensions, we have natural maps $$\bcoh(\mathcal{X}) \times \bcoh(\mathcal{X}) \xleftarrow{\mathsf{q}_{\mathcal{X}}} \widetilde{\bcoh}(\mathcal{X}) \xrightarrow{\mathsf{p}_{\mathcal{X}}} \bcoh(\mathcal{X})$$
The Proposition \ref{prop:alg-coalg-cat} can be viewed as a generalization of the following Theorem in \cite{porta2022Twodimensional}.
\begin{thm} \label{thm:qcoh-asso}
The composition of functors 
\begin{equation*}
\mathsf{QCoh} (\bcoh(\mathcal{X})) \otimes \mathsf{QCoh} (\bcoh(\mathcal{X})) \xrightarrow{\boxtimes} 
\mathsf{QCoh} (\bcoh(\mathcal{X}) \times \bcoh(\mathcal{X})) \xrightarrow{(\mathsf{p}_{\mathcal{X}})_! (\mathsf{q}_{\mathcal{X}})^*} 
\mathsf{QCoh} (\bcoh(\mathcal{X}))
\end{equation*}
endows $\mathbb{E}_1$-monoidal structure on $\mathsf{QCoh} (\bcoh(\mathcal{X}))$, namely we have $\mathsf{QCoh} (\bcoh(\mathcal{X})) \in \operatorname{Alg}_{\mathbb{E}_1} \left(\mathsf{DGCat}_{\operatorname{cont}}\right)$. 
\end{thm}
Take $\mathcal{X}=X_{\mathsf{Dol}}$ to be the Dolbeault shape of curve $X$, the stack $\bcoh(\mathcal{X})$ is the stack of Higgs sheaves $\bhi$ (see Section \ref{sect:ss-eis} for more details). 
As motivated by the classical limit argument $$\dmod(\bcoh) \stackrel{\hbar \to 0}{\rightsquigarrow} \mathsf{QCoh} \left(\bhi\right)$$
it is natural to expect that $\dmod \left(\bcoh\right)$ is also an $\mathbb{E}_1$-monoidal. 
\end{rmk}
\subsubsection{The Hopf pairing} We now consider the categorical analogue of the Hopf pairing in Theorem \ref{thm:hall-abcat}(3). 
As we have seen in \label{subsect:mira-intro}, for $\mathrm{D}(\bcoh_{\alpha}) $ or $\mathrm{D}(\bbun_G)$, there is a categorical pairing given by the counit 
\begin{equation*}
\left<-,-\right>:= \operatorname{ev}_{\mathrm{D}\left(\bcoh_{\alpha}\right)}: \mathrm{D}(\bcoh_{\alpha})_{\operatorname{co}} \otimes \mathrm{D}(\bcoh_{\alpha}) \to \mathbf{Vect}
\end{equation*}
We want to see the pairing is compatible with the monoidal and comonoidal structures of the Hall category,
in other words, we want to establish the adjointness of operators $\eis$ and $\ct$ with respect to the pairing. 

\begin{prop} \label{prop:dual-ev-lma}
Let $\mathsf{C}$ and $\mathsf{D}$ be compactly generated DG-categories, with dual categories $\mathsf{C}^{\vee}$ and $\mathsf{D}^{\vee}$.
Assume given an adjoint pair 
$\begin{tikzcd}
	{F:\mathsf{C}} & {\mathsf{D}:G}
	\arrow[""{name=0, anchor=center, inner sep=0}, shift left, from=1-1, to=1-2]
	\arrow[""{name=1, anchor=center, inner sep=0}, shift left, from=1-2, to=1-1]
	\arrow["\dashv"{anchor=center, rotate=-90}, draw=none, from=0, to=1]
\end{tikzcd}$ whose dual is 
$\begin{tikzcd}
	{G^{\vee}:\mathsf{C}^{\vee}} & {\mathsf{D}^{\vee}:F^{\vee}}
	\arrow[""{name=0, anchor=center, inner sep=0}, shift left, from=1-1, to=1-2]
	\arrow[""{name=1, anchor=center, inner sep=0}, shift left, from=1-2, to=1-1]
	\arrow["\dashv"{anchor=center, rotate=-90}, draw=none, from=0, to=1]
\end{tikzcd}$
Then we have 
\begin{equation*}
\operatorname{ev}_{\mathsf{D}}\left(F(\mathbf{c}) \otimes \mathbf{d}^{\vee}\right) =
\operatorname{ev}_{\mathsf{C}}\left(\mathbf{c} \otimes F^{\vee}(\mathbf{d}^{\vee})\right) \quad \text{and} \quad
\operatorname{ev}_{\mathsf{D}}\left(G^{\vee}(\mathbf{c}^{\vee}) \otimes \mathbf{d}\right) =
\operatorname{ev}_{\mathsf{C}}\left(\mathbf{c}^{\vee} \otimes G(\mathbf{d})\right)
\end{equation*}
\end{prop}
\begin{proof}
By definition and adjunction we have 
$$\operatorname{ev}_{\mathsf{C}}\left(\mathbf{c} \otimes F^{\vee}(\mathbf{d}^{\vee})\right) = 
\operatorname{Hom}_{\mathsf{C}^{\vee}} \left(\mathbf{c}^{\vee}, F^{\vee}(\mathbf{d}^{\vee})\right)
= \operatorname{Hom}_{\mathsf{D}^{\vee}}\left(G^{\vee}\left((\mathbf{c})^{\vee}\right), \mathbf{d}^{\vee}\right)
= \operatorname{ev}_{\mathsf{D}}
\left(\left(G^{\vee}(\mathbf{c}^{\vee})\right)^{\vee} \otimes \mathbf{d}^{\vee}\right)$$
So it remains to show that $\left(G^{\vee}(\mathbf{c}^{\vee})\right)^{\vee}= F(\mathbf{c})$, 
which is proved in \cite[Lemma 1.5.6]{gaitsgory2016Functors}.
\end{proof}
To apply Proposition \ref{prop:dual-ev-lma}, we need to consider the duals of the functors $\eis$ and $\ct$.
Notice that by Theorem \ref{thm:cpt-gene-cat}, the adjunctions $\eis_{M,!}^G \dashv \ct_{G,*}^M$ and $\eis^{\coh} \dashv \ct^{\coh}_*$ are adjunctions between compactly generated categories. 
Taking the dual categories and dual functors, we obtain: 
\begin{equation*}
\begin{gathered}
\begin{tikzcd}
	{\eis_{\operatorname{co},*}:= (\ct_*)^{\vee}: \mathrm{D}(\bbun_M)_{\operatorname{co}}} && {\mathrm{D}(\bbun_G)_{\operatorname{co}}:(\eis_{!})^{\vee}=: \ct_{\operatorname{co},?}}
	\arrow[""{name=0, anchor=center, inner sep=0}, shift left, from=1-1, to=1-3]
	\arrow[""{name=1, anchor=center, inner sep=0}, shift left, from=1-3, to=1-1]
	\arrow["\dashv"{anchor=center, rotate=-90}, draw=none, from=0, to=1]
\end{tikzcd} \\
\begin{tikzcd}
	{\eis_{\operatorname{co},*}^{\coh}:= (\ct^{\coh}_*)^{\vee}: \mathrm{D}(\bcoh_{\alpha, \beta})_{\operatorname{co}}} && {\mathrm{D}(\bcoh_{\alpha+\beta})_{\operatorname{co}}:(\eis^{\coh})^{\vee}=: \ct^{\coh}_{\operatorname{co},?} } 
	\arrow[""{name=0, anchor=center, inner sep=0}, shift left, from=1-1, to=1-3]
	\arrow[""{name=1, anchor=center, inner sep=0}, shift left, from=1-3, to=1-1]
	\arrow["\dashv"{anchor=center, rotate=-90}, draw=none, from=0, to=1]
\end{tikzcd}
\end{gathered}
\end{equation*}
where we identify $\mathrm{D}(\bbun_G)^{\vee}$ with $\mathrm{D}(\bbun_G)_{\operatorname{co}}$ 
and $\mathrm{D}(\bcoh_{\alpha})^{\vee}$ with $\mathrm{D}(\bcoh_{\alpha})_{\operatorname{co}}$,
the lower-script $?$ is to denote the mysterious right adjoint to $*$-pushforward. 
We conclude the following Lemma from the construction of $\ct_{\operatorname{co},?}$ and $\ct^{\coh}_{\operatorname{co},?}$ (see \cite[Corollary 4.1.4]{gaitsgory2017strange} and section \ref{sect:sec-mira-tor} for more details)
\begin{lma} \label{lma:ps-id-?}
There are canonical isomorphism: 
\begin{equation*}
\begin{aligned}
	\operatorname{Ps-Id}_{\bbun_M, !} \circ \ct_{\operatorname{co}, ?} &\cong 
	\ct_*^- \circ \operatorname{Ps-Id}_{\bbun_G, !} \\
	\operatorname{Ps-Id}_{\bcoh_{\alpha, \beta}, !} \circ \ct_{\operatorname{co}, ?}^{\coh} &\cong 
	\ct_*^{\coh, -} \circ \operatorname{Ps-Id}_{\bcoh_{\alpha+\beta}, !} \\
\end{aligned}
\end{equation*}
\end{lma}
As a corollary of Proposition \ref{prop:dual-ev-lma}, we have the categorical version of Theorem \ref{thm:hall-abcat}(3),
which we state directly for an arbitrary reductive group $G$.
\begin{prop} \label{prop:strange-pairing}
(1) For any reductive group $G$ with pairing $\left<-,-\right>_{\mathrm{D}(\bbun_G)}$ and $\mathbf{P} \in \mathrm{D}(\bbun_M), \mathbf{Q}\in \mathrm{D}(\bbun_G)_{\operatorname{co}}$,
we have 
\begin{equation*}
\left<\eis_{M,!}^G (\mathbf{P}), \mathbf{Q}\right>_{\mathrm{D}(\bbun_G)} = \left<\mathbf{P}, \ct_{\operatorname{co},G,?}^M(\mathbf{Q})\right>_{\mathrm{D}(\bbun_M)}
\end{equation*}
(2) For $\mathbf{P}\in \mathrm{D}(\bcoh_{\alpha} \times \bcoh_{\beta}), \mathbf{Q} \in \mathrm{D}(\bcoh_{\alpha+\beta})_{\operatorname{co}}$, we have
\begin{equation*}
\left<\eis^{\coh}_{\alpha, \beta,!}(\mathbf{P}), \mathbf{Q}\right>_{\mathrm{D}(\bcoh_{\alpha+\beta})} = \left<\mathbf{P}, \ct_{\operatorname{co},\alpha, \beta, ?}^{\coh}(\mathbf{Q})\right>_{\mathrm{D}(\bcoh_{\alpha}\times \bcoh_{\beta})}
\end{equation*}
\end{prop}

Combine Lemma \ref{lma:ps-id-?} with Theorem \ref{thm:coh-mira}, we conclude that 
\begin{equation*}
\begin{aligned}
\ct_{\operatorname{co},?} &\cong 
\left(\operatorname{Ps-Id}_{\bbun_{M},!}\right)^{-1} \circ \ct_*^- \circ \operatorname{Ps-Id}_{\bbun_G, !} \\
\ct_{\operatorname{co},?}^{\coh} &\cong 
\left(\operatorname{Ps-Id}_{\bcoh_{\alpha,\beta},!}\right)^{-1} \circ \ct_*^{\coh,-} \circ \operatorname{Ps-Id}_{\bcoh_{\alpha+\beta}, !}
\end{aligned}
\end{equation*}
As a corollary, we have the following "strange" adjointness: 
\begin{equation}
\begin{aligned}
\left<\eis_{M,!}^G (\mathbf{P}), \mathbf{Q}\right>_{\mathrm{D}(\bbun_G)} &=
\left<\mathbf{P}, \left(\operatorname{Ps-Id}_{M,!}\right)^{-1} \circ \ct_*^- \circ \operatorname{Ps-Id}_{\bbun_G,!}(\mathbf{Q})\right>_{\mathrm{D}(\bbun_M)} \\
\left<\eis^{\coh}_{\alpha, \beta,!}(\mathbf{P}), \mathbf{Q}\right>_{\mathrm{D}(\bcoh_{\alpha+\beta})} &=
\left<\mathbf{P}, 
\left(\operatorname{Ps-Id}_{\bcoh_{\alpha, \beta},!}\right)^{-1} \circ
\ct^{\coh,-}_{\alpha,\beta,*} \circ \operatorname{Ps-Id}_{\bcoh_{\alpha+\beta},!}(\mathbf{Q})\right>_{\mathrm{D}(\bcoh_{\alpha}\times \bcoh_{\beta})}
\end{aligned}
\end{equation}

\subsection{The Langlands formula and adjunctions}
\subsubsection{The coherent Langlands formula}
Our aim is to explain a categorical analogue of Theorem \ref{thm:hall-abcat}(2) in the Hall category, 
i.e. describe the compatibility between Eisenstein series and constant term functors.\\
The classical Langlands formula (see for example \cite{moeglin1995Spectral}) computes the constant term of Eisenstein series.
Namely for a reductive group $G$, $M, L \subseteq G$ Levi subgroups of $G$ and $f$ an automorphic form for $L$, we have
\begin{equation} \label{eq:lang-form-gps}
	\ct_G^M \circ \eis_L^G (f) = \sum_{w \in W_L \big\backslash W\big/W_M} \eis_{M \bigcap w\cdot L \cdot w^{-1}}^M \circ \mathcal{R}_w \circ \ct_{L}^{L \bigcap w^{-1} \cdot M \cdot w} (f)
\end{equation}
Here $W_L, W_M$ are the Weyl groups of $L$ and $M$ respectively, which are subgroups of $W$, the Weyl group of $G$;
for each representative $w$ in $W_L \backslash W/W_M$, the groups $w\cdot M \cdot w^{-1}$ and $w^{-1}\cdot L \cdot w$ are Levi subgroups of $M$ and $L$ respectively that conjugate by $w$.
The middle term $\mathcal{R}_w$ on the right hand side is the induced conjugation by $w$ on automorphic forms.

We then move to the geometric version, for the case of $\mathrm{D}\left(\bcoh_{\alpha}\right)$.
Let $\underline{\alpha}=(\alpha_1,...,\alpha_{s_1})$ and $\underline{\beta}=(\beta_1,...,\beta_{s_2})$ be two tuples with the same sum $\alpha$, 
we say a matrix $\mathbb{M} \in \operatorname{Mat}_{s_1 \times s_2} \left(\mathbf{Z}^+\right)$ 
is a \textit{contingency matrix} from tuple $\underline{\alpha}$ to tuple $\underline{\beta}$ if 
its $i$-th row sums to $\alpha_i$ and its $j$-th column sums to $\beta_j$.
\begin{eg}
Let $\alpha=\alpha_1 + \alpha_2=\beta_1+ \beta_2$, then $M = \left(
	\begin{array}{cc}
		a & b \\
		c & d
\end{array}\right)$ is a contingency matrix from tuple $\underline{\alpha}= (\alpha_1,\alpha_2)$ to $\underline{\beta}=(\beta_1, \beta_2)$ if 
$a+b = \alpha_1, c+d =\alpha_2$ and $a+c =\beta_1, b+d=\beta_2$.
\end{eg}

\begin{thm}[Langlands formula for $\bcoh$] \label{thm:lan-for-coh}
Let $\underline{\alpha}=(\alpha_1,...,\alpha_{s_1}), \underline{\beta}=(\beta_1,...,\beta_{s_2})$ be two tuples with the same sum,
the composition of functors $\ct^{\coh}_{\underline{\beta}} \circ \eis^{\coh}_{\underline{\alpha}}$ admits a filtration whose graded pieces are classified by contingency matrices from $\underline{\alpha}$ to $\underline{\beta}$. \\
In particular, let $\mathbb{M}= \left(a_{i,j}\right)_{s_1 \times s_2} \in \operatorname{Mat}_{s_1 \times s_2}\left(\mathbf{Z}^+\right)$ be such a contingency matrix, 
with
$\sum_{j=1}^{s_2} a_{i,j} = \alpha_i$ and $\sum_{i=1}^{s_1} a_{i,j} = \beta_j$,
Then $\mathbb{M}$-graded piece of $\ct^{\coh}_{\underline{\beta}} \circ \eis^{\coh}_{\underline{\alpha}}$ is of the form
\begin{equation*}
\left(\eis^{\coh}_{\underline{\beta_1}} \times ...\times \eis^{\coh}_{\underline{\beta_{s_2}}} \right) \circ 
\mathcal{R}_{\mathbb{M}} \circ \left(\ct^{\coh}_{\underline{\alpha_1}} \times ... \times \ct^{\coh}_{\underline{\alpha_{s_1}}}\right)
\end{equation*}
where $\underline{\alpha_i}= (a_{i,j})_{j=1,...,s_1}$, $\underline{\beta_j}= (a_{i,j})_{i=1,...,s_2}$ 
and $\mathcal{R}_{\mathbb{M}}$ is the intertwining operator associated with $\mathbb{M}$ that permutes the index $\bcoh_{a_{i,j}}$, with degree shift.
\end{thm}

\begin{rmk}
(1) To compare Theorem \ref{thm:lan-for-coh} with the classical Langlands formula \ref{eq:lang-form-gps}, 
we notice that the rank of tuples $(\alpha_1,...,\alpha_{s_1})$ and $(\beta_1',...,\beta_{s_2}')$ determines respectively two Levi subgroups 
$$L=\mathrm{GL}_{r_1} \times ... \times \mathrm{GL}_{r_{s_1}} \text{ and } M= \mathrm{GL}_{r_1'} \times \mathrm{GL}_{r_{s_2}'} \text{ in } \mathrm{GL}_{\operatorname{rk}(\alpha)}$$
There could be infinitely many choices of contingency matrices, however considering the rank of entries $\operatorname{rk}(a_{i,j})$ can classify them into families that in bijection with the 
finite double coset $W_L\big\backslash W\big/ W_M$.
which admits an order given by the reduced length in the double coset.\\
(2) In the group case, the intertwining operators keep track of information of Hecke modification, in the $\bcoh$-case, the Hecke action is contributed by torsion entries in contingency matrices.
\end{rmk}

\begin{proof}[Proof of Theorem \ref{thm:lan-for-coh}]
By associativity and coassociativity, we reduce to prove for the case when $s_1=s_2=2$. 
Let $\underline{\alpha}= (\alpha_1, \alpha_2), \underline{\beta}=(\beta_1,\beta_2) \in (\mathbf{Z}^+)^2$ with $\alpha_1 + \alpha_2 = \beta_1 + \beta_2 = \alpha$. \\
We begin by briefly recalling the main steps in Green's proof of Theorem \ref{thm:hall-abcat}(2).  
Put $$\widetilde{\mathcal{E}}_{\underline{\alpha}}^{\underline{\beta}} = 
\widetilde{\bcoh}_{\alpha_1, \alpha_2} \times_{\bcoh_{\alpha}} \widetilde{\bcoh}_{\beta_1, \beta_2}$$
For any affine scheme $S$, $\widetilde{\mathcal{E}}_{\underline{\alpha}}^{\underline{\beta}}$ classifies crosses as in Figure \ref{diag:cr-diag} below:
\vspace{1em}
\begin{center}
	\adjustbox{width=0.7\textwidth, center}{%
	\begin{minipage}{0.45\textwidth}
	\begin{tikzcd}
		&& 0 \\
		&& {\mathcal{J}} \\
		0 & {\mathcal{F}} & {\mathcal{M}} & {\mathcal{G}} & 0 \\
		&& {\mathcal{K}} \\
		&& 0
		\arrow[from=1-3, to=2-3]
		\arrow["g", from=2-3, to=3-3]
		\arrow[from=3-1, to=3-2]
		\arrow["f", from=3-2, to=3-3]
		\arrow["{f'}", from=3-3, to=3-4]
		\arrow["{g'}", from=3-3, to=4-3]
		\arrow[from=3-4, to=3-5]
		\arrow[from=4-3, to=5-3]
	\end{tikzcd}
	\captionof{figure}{The cross diagram}
        \label{diag:cr-diag}
    \end{minipage}
	\quad
	\begin{minipage}{0.45\textwidth}
	\begin{tikzcd}
		& 0 && 0 \\
		0 & {\mathcal{J}_1} & {\mathcal{J}} & {\mathcal{J}_2} & 0 \\
		& {\mathcal{F}} && {\mathcal{G}} \\
		0 & {\mathcal{K}_1} & {\mathcal{K}} & {\mathcal{K}_2} & 0 \\
		& 0 && 0
		\arrow[from=1-2, to=2-2]
		\arrow[from=1-4, to=2-4]
		\arrow[from=2-1, to=2-2]
		\arrow["u", from=2-2, to=2-3]
		\arrow["{u'}"', from=2-2, to=3-2]
		\arrow["v", from=2-3, to=2-4]
		\arrow[from=2-4, to=2-5]
		\arrow["x", from=2-4, to=3-4]
		\arrow["{v'}"', from=3-2, to=4-2]
		\arrow["y", from=3-4, to=4-4]
		\arrow[from=4-1, to=4-2]
		\arrow["{x'}"', from=4-2, to=4-3]
		\arrow[from=4-2, to=5-2]
		\arrow["{y'}"', from=4-3, to=4-4]
		\arrow[from=4-4, to=4-5]
		\arrow[from=4-4, to=5-4]
	\end{tikzcd}
	\captionof{figure}{The square diagram}
        \label{diag:sq-diag}
    \end{minipage}}
\end{center}
so that at every geometric point $s$, the class of $\mathcal{F}, \mathcal{G}, \mathcal{J}, \mathcal{K} \in \mathsf{Coh}(X_S)$ at $s$ are respectively equal to $\alpha_2, \alpha_1, \beta_2, \beta_1$. 
Given a cross in $\widetilde{\mathcal{E}}_{\underline{\alpha}}^{\underline{\beta}}$, 
we could canonically associate it with a square, as in Figure \ref{diag:sq-diag}, by setting
\begin{equation}
\mathcal{K}_1:= \operatorname{Im}(g'f); \quad \mathcal{K}_2:= \operatorname{Coker}(g'f); \quad \mathcal{J}_1:= \operatorname{Ker}(f'g); \quad \mathcal{J}_2:= \operatorname{Im}(f'g)
\label{eq:cr-sq-ker}
\end{equation}
We can deduce from the exactness of both sequences in the cross that 
$$\operatorname{Ker}(g'f) \cong \operatorname{Ker}(f'g) \text{ and } 
\operatorname{Coker}(g'f) \cong \operatorname{Coker}(f'g)$$
and thus starting from the cross we get the above square diagram of short exact sequences (see Figure \ref{diag:sq-diag}).
Then collecting the respective fiberwise classes of $\mathcal{J}_1, \mathcal{J}_2, \mathcal{K}_1, \mathcal{K}_2$ gives a contingency matrix 
$\mathbb{M} = \left( \begin{array}{cc}
		a & b \\
		c & d
\end{array}\right)$ from $\underline{\alpha}$ to $\underline{\beta}$. 
This gives a stratification of $\widetilde{\mathcal{E}}_{\underline{\alpha}}^{\underline{\beta}}$ that indexed by contingency matrices:
$$\widetilde{\mathcal{E}}_{\underline{\alpha}}^{\underline{\beta}} = \bbigsqcup_{\mathbb{M}} \widetilde{\mathcal{E}}_{\mathbb{M}}$$ 
Given the contingency matrix $\mathbb{M}$, we consider the stack 
\begin{equation*}
\mathcal{Z}_{\mathbb{M}}:=\left(\widetilde{\bcoh}_{a,b} \times \widetilde{\bcoh}_{c,d}\right) \underset{\bcoh_{\mathbb{M}}}{\times} \left(\widetilde{\bcoh}_{a,c} \times \widetilde{\bcoh}_{b,d}\right)
\end{equation*}
where $\bcoh_{\mathbb{M}}$ stands for $\bcoh_{a,b,c,d} \cong \bcoh_{a,c,b,d}$.
Then the construction \ref{eq:cr-sq-ker} gives a map  $\gamma_{\mathbb{M}}: \widetilde{\mathcal{E}}_{\mathbb{M}} \to \mathcal{Z}_{\mathbb{M}}$. We claim that:
\begin{lma} \label{lma:con-mat-vb}
The map $\gamma_{\mathbb{M}}$ is a vector bundle stack with relative dimension $-\left<d, a\right>$.
\end{lma}
\begin{proof}[Proof of Lemma \ref{lma:con-mat-vb}]
We look at the fiber of $\gamma_{\mathbb{M}}$.
This amounts to associate each square diagram, as in the Figure \ref{diag:sq-diag}, with a cross diagram as in the Figure \ref{diag:cr-diag}.
Take an $S$-point $\operatorname{Sq}\in \mathcal{Z}_{\mathbb{M}}(S)$, i.e. a square diagram with fixed corners $\mathcal{J}_1, \mathcal{J}_2, \mathcal{K}_1, \mathcal{K}_2$, 
we need to fill in the middle term, that is, to find $\mathcal{M}$ which is simultaneously an extension of $\mathcal{G}$ by $\mathcal{F}$ as well as an extension of $\mathcal{K}$ by $\mathcal{J}$.\\
Take $\mathcal{M}_1$ to be the pushout of $(u,u')$ and 
$\mathcal{M}_2$ to be the fiber product $\mathcal{G} \times_{\mathcal{K}_2} \mathcal{K}$ given by $y,y'$.
Consider the direct sum of following two extensions 
\begin{equation*}
\sigma_1= \mathcal{K}_1 \stackrel{x'}{\longrightarrow} \mathcal{K} \stackrel{y'}{\longrightarrow} \mathcal{K}_2 
\text{ and }
\sigma_2= \mathcal{J}_2 \stackrel{x}{\longrightarrow} \mathcal{G} \stackrel{y}{\longrightarrow} \mathcal{K}_2
\end{equation*}
We get an extension $\sigma_1 \oplus \sigma_2 \in \operatorname{Ext}^1 (\mathcal{K}_2, \mathcal{K}_1 \oplus \mathcal{J}_2)$, 
denote the middle term to be $\mathcal{M}_2$. 
We can also construct $\mathcal{J}_1 \longrightarrow \mathcal{M}_1 \stackrel{\rho}{\longrightarrow} \mathcal{K}_1 \oplus \mathcal{J}_2$ in a similar manner. 
The filling of $\left(\mathcal{J}_1, \mathcal{J}_2, \mathcal{K}_1, \mathcal{K}_2\right)$ is the data of 
$\xi \in \operatorname{Ext}^1 \left(\mathcal{K}_2, \mathcal{M}_1\right)$ together with an isomorphism $\theta:\rho_*\xi \cong \sigma_1 \oplus \sigma_2$.
In other words, $(\xi, \theta)$ determines the following commutative octahedral diagram:
\begin{equation}
	\adjustbox{width=0.35\textwidth, center}{%
	\begin{tikzcd}
		& 0 & 0 \\
		0 & {\mathcal{K}_1 \oplus \mathcal{J}_2} & {\mathcal{M}_2} & {\mathcal{K}_2} & 0 \\
		0 & {\mathcal{M}_1} & {\mathcal{M}} & {\mathcal{K}_2} & 0 \\
		& {\mathcal{J}_1} & {\mathcal{J}_1} \\
		& 0 & 0
		\arrow[from=2-1, to=2-2]
		\arrow[from=2-2, to=1-2]
		\arrow[from=2-2, to=2-3]
		\arrow[from=2-3, to=1-3]
		\arrow[from=2-3, to=2-4]
		\arrow[from=2-4, to=2-5]
		\arrow[no head, from=2-4, to=3-4]
		\arrow[from=3-1, to=3-2]
		\arrow["{\rho}", from=3-2, to=2-2]
		\arrow[color={rgb,255:red,92;green,92;blue,214}, from=3-2, to=3-3]
		\arrow[color={rgb,255:red,92;green,92;blue,214}, from=3-3, to=2-3]
		\arrow[color={rgb,255:red,92;green,92;blue,214}, from=3-3, to=3-4]
		\arrow[shift left, no head, from=3-4, to=2-4]
		\arrow[from=3-4, to=3-5]
		\arrow[from=4-2, to=3-2]
		\arrow[no head, from=4-2, to=4-3]
		\arrow[shift left, no head, from=4-2, to=4-3]
		\arrow[color={rgb,255:red,92;green,92;blue,214}, from=4-3, to=3-3]
		\arrow[from=5-2, to=4-2]
		\arrow[from=5-3, to=4-3]
	\end{tikzcd} 
\label{diag:sq-cross}
	}
\end{equation}
the blue arrows in \ref{diag:sq-cross} thus recover a cross as in Figure \ref{diag:cr-diag}.
Write $\operatorname{pr}_2: X_S \to S$ the projection, then the complex $(\operatorname{pr}_2)_* \mathcal{H}\text{om}\left(\mathcal{K}_2, \mathcal{J}_1\right)$ is a perfect complex with Tor-amplitude $[0,1]$, which implies the vanishing of $\operatorname{Ext}^2 \left(\mathcal{K}_2, \mathcal{J}_1\right)$.
We can see that the data of filling is given by $$\left[\operatorname{Ext}^1 \left(\mathcal{K}_2, \mathcal{J}_1\right)\big/ \operatorname{Hom}(\mathcal{K}_2), \mathcal{J}_1\right]$$
The sheaves appearing in $\operatorname{Sq}$ are $S$-flat, we observe that $\gamma_{\mathbb{M}}$ locally has section of the form
$\left[\operatorname{Ext}^1\big/\operatorname{Hom}\right]$ and $\gamma_{\mathbb{M}}$ is a vector bundle stack of relative dimension $-\left<d, a\right>$.
\end{proof}

We now turn to the composition of functors $\eis^{\coh}$ and $\ct^{\coh}$. 
We have (up to shift)
\begin{equation*}
\begin{aligned}
\ct^{\coh}_{\beta_1, \beta_2} \circ \eis^{\coh}_{\alpha_1, \alpha_2} = &
(\mathsf{q}^{\coh}_{\beta_1, \beta_2})_! 
(\mathsf{p}^{\coh}_{\beta_1, \beta_2})^*
(\mathsf{p}^{\coh}_{\alpha_1, \alpha_2})_! 
(\mathsf{q}^{\coh}_{\alpha_1, \alpha_2})^* \\ 
\cong &
(\mathsf{q}^{\coh}_{\beta_1, \beta_2})_! 
(\pi_2)_!(\pi_1)^* 
(\mathsf{q}^{\coh}_{\alpha_1, \alpha_2})^* 
\end{aligned}
\end{equation*}
where $\pi_i$ is the projection of $\tilde{\mathcal{E}}_{p,q}^{r,s}$ along the following diagram
\begin{equation}
\begin{tikzcd}
{\bcoh_{\alpha_2} \times \bcoh_{\alpha_1}} & {\widetilde{\bcoh}_{\alpha_1, \alpha_2}} & {\bcoh_{\alpha}} \\
& {\bbigsqcup_{\mathbb{M}}\widetilde{\mathcal{E}}_{\mathbb{M}}=\widetilde{\mathcal{E}}_{\underline{\alpha}}^{\underline{\beta}}} & {\widetilde{\bcoh}_{\beta_1, \beta_2}} \\
	&& {\bcoh_{\beta_2} \times \bcoh_{\beta_1}}
	\arrow["{\mathsf{q}^{\coh}_{\alpha_1, \alpha_2}}"', from=1-2, to=1-1]
	\arrow["{\mathsf{p}^{\coh}_{\alpha_1, \alpha_2}}", from=1-2, to=1-3]
	\arrow["{\pi_1}", from=2-2, to=1-2]
	\arrow["{\pi_2}", from=2-2, to=2-3]
	\arrow["{\mathsf{p}^{\coh}_{\beta_1, \beta_2}}"', from=2-3, to=1-3]
	\arrow["{\mathsf{q}^{\coh}_{\beta_1, \beta_2}}", from=2-3, to=3-3]
\end{tikzcd}
\end{equation}
For each contingency matrix $\mathbb{M}$, we can complete the above diagram to a big diagram: 
\begin{equation}
\begin{tikzcd}
	{\bcoh_{\alpha_2} \times \bcoh_{\alpha_1}} && {\widetilde{\bcoh}_{\alpha_1, \alpha_2}} && {\bcoh_{\alpha}} \\
	{\widetilde{\bcoh}_{a,b}\times\widetilde{\bcoh}_{c,d}} & {\mathcal{Z}_{\mathbb{M}}} & {\widetilde{\mathcal{E}}_{\mathbb{M}}} && {\widetilde{\bcoh}_{\beta_1, \beta_2}} \\
	{\bcoh_{a,b,c,d}\cong\bcoh_{a,c,b,d}} && {\widetilde{\bcoh}_{a,c}\times\widetilde{\bcoh}_{b,d}} && {\bcoh_{\beta_2} \times \bcoh_{\beta_1}}
	\arrow["{\mathsf{q}^{\coh}_{\alpha_1, \alpha_2}}"', from=1-3, to=1-1]
	\arrow["{\mathsf{p}^{\coh}_{\alpha_1, \alpha_2}}", from=1-3, to=1-5]
	\arrow["{\mathsf{p}^{\coh}_{a,b} \times \mathsf{p}^{\coh}_{c,d}}", from=2-1, to=1-1]
	\arrow["{\mathsf{q}^{\coh}_{a,b} \times \mathsf{q}^{\coh}_{c,d}}"', from=2-1, to=3-1]
	\arrow["{\operatorname{pr}_1}"{description}, from=2-2, to=2-1]
	\arrow["\ulcorner"{anchor=center, pos=0.125, rotate=-90}, draw=none, from=2-2, to=3-1]
	\arrow["{\operatorname{pr}_2}"{description}, from=2-2, to=3-3]
	\arrow["{\pi_1^{\mathbb{M}}}"', from=2-3, to=1-3]
	\arrow["{\tilde{\pi}_1^{\mathbb{M}}}"{description}, shift right, color={rgb,255:red,214;green,92;blue,92}, curve={height=12pt}, from=2-3, to=2-1]
	\arrow["{\gamma_{\mathbb{M}}}"{description}, from=2-3, to=2-2]
	\arrow["{\pi_2^{\mathbb{M}}}", from=2-3, to=2-5]
	\arrow["{\tilde{\pi}_2^{\mathbb{M}}}", color={rgb,255:red,214;green,92;blue,92}, from=2-3, to=3-3]
	\arrow["{\mathsf{p}^{\coh}_{\beta_1, \beta_2}}"', from=2-5, to=1-5]
	\arrow["{\mathsf{q}^{\coh}_{\beta_1, \beta_2}}", from=2-5, to=3-5]
	\arrow["{\mathsf{q}^{\coh}_{a,c} \times \mathsf{q}^{\coh}_{b,d}}", from=3-3, to=3-1]
	\arrow["{\mathsf{p}^{\coh}_{a,c} \times \mathsf{p}^{\coh}_{b,d}}"', from=3-3, to=3-5]
\end{tikzcd}
\end{equation}
where $\pi_i^{\mathbb{M}}$ is the composition 
$\widetilde{\mathcal{E}}_{\mathbb{M}} \stackrel{\iota_{\mathbb{M}}}{\hookrightarrow} \widetilde{\mathcal{E}}_{p,q}^{r,s}$
with $\pi_i$. 
Also by Lemma \ref{lma:con-mat-vb}, 
the stack $\tilde{\mathcal{E}}_{\mathbb{M}}$ is a vector bundle over the fiber product 
In the above diagram, $\tilde{\pi}_1^{\mathbb{M}}$ to denote the composition $\operatorname{pr}_1: \mathcal{Z}_{\mathbb{M}} \to \widetilde{\bcoh}_{a,b} \times \widetilde{\bcoh}_{c,d}$ with the projection $\widetilde{\mathcal{E}}_{\mathbb{M}} \to \mathcal{Z}_{\mathbb{M}}$, likewise for $\tilde{\pi}_2^{\mathbb{M}}$.
We have 
\begin{equation*}
\mathsf{q}^{\coh}_{\alpha_1, \alpha_2} \circ \pi_1^{\mathbb{M}} \cong \left(\mathsf{p}^{\coh}_{a,b} \times \mathsf{p}^{\coh}_{c,d}\right) \circ \tilde{\pi}_1^{\mathbb{M}}
\end{equation*}
Let $\mathcal{R}_b^c$ be the swapping functor $\left(\sigma_{b,c}\right)_!$, which is induced by 
$\sigma_{b,c}: \bcoh_{a,b,c,d} \to \bcoh_{a,c,b,d}$, then
for each contingency matrix $\mathbb{M}$, we can consider the following functor: 
\begin{equation}
\begin{aligned}
&(\eis^{\coh}_{a,c} \times \eis^{\coh}_{b,d}) \circ 
\mathcal{R}_b^c \circ (\ct^{\coh}_{a,b} \times \ct^{\coh}_{c,d})\\
\cong &
\left(\mathsf{p}^{\coh}_{a,c} \times \mathsf{p}^{\coh}_{b,d}\right)_! 
\left(\operatorname{pr}_2\right)_!
\left(\operatorname{pr}_1\right)^* 
\left(\mathsf{p}^{\coh}_{a,b} \times \mathsf{p}^{\coh}_{c,d}\right)^* \\
\cong &
\left(\mathsf{p}^{\coh}_{a,c} \times \mathsf{p}^{\coh}_{b,d}\right)_! 
\left(\operatorname{pr}_2\right)_!
\left(\gamma_{\mathbb{M}}\right)_! \left(\gamma_{\mathbb{M}}\right)^*
\left(\operatorname{pr}_1\right)^* 
\left(\mathsf{q}^{\coh}_{a,b} \times \mathsf{q}^{\coh}_{c,d}\right)^* \left[2\left<a,d\right>\right] \\
\cong &
\left(\mathsf{q}^{\coh}_{\beta_1, \beta_2}\right)_!  
\left(\pi_2^{\mathbb{M}}\right)_!
\left(\pi_1^{\mathbb{M}}\right)^* 
\left(\mathsf{q}^{\coh}_{\alpha_1, \alpha_2}\right)^* \left[2\left<a,d\right>\right]  \\
\cong &
\left(\mathsf{q}^{\coh}_{\beta_1, \beta_2}\right)_!  
(\pi_2)_!
\left(\iota_{\mathbb{M}}\right)_!
\left(\iota_{\mathbb{M}}\right)^*
\left(\pi_1\right)^* 
\left(\mathsf{q}^{\coh}_{\alpha_1, \alpha_2}\right)^* \left[2\left<a,d\right>\right]  
\end{aligned}
\label{eq:geom-int-coh}
\end{equation}
Then we see that $\left(\iota_{\mathbb{M}}\right)_!\left(\iota_{\mathbb{M}}\right)^*$ makes \ref{eq:geom-int-coh} the $\mathbb{M}$-graded piece of 
$\ct^{\coh}_{\beta_1, \beta_2} \circ \eis^{\coh}_{\alpha_1, \alpha_2}$.
\end{proof}

\section{Canonical bases associated with a curve} \label{sect:cb}
The Section \ref{sect:cb} is devoted to describe a categorification of the spherical Hall algebra $\widehat{\mathbf{H}}_{X_0}^{\operatorname{sph}}$ 
as well as construct the \textit{canonical bases} of $\widehat{\mathbf{H}}_{X_0}^{\operatorname{sph}}$ via so-called Eisenstein sheaves. 
The categories of sheaves that we work with in this part would be $\mathsf{Shv}(\bcoh)$. 
\subsection{Lusztig perverse sheaves for \texorpdfstring{$\bcoh$}{Lg}}
\subsubsection{Lusztig sheaves and Laumon-Lusztig categories}
In this section, we are going to introduce the sheaf candidates to categorify the spherical Hall algebra $\widehat{\mathbf{H}}_{X_0}^{\operatorname{sph}}$, 
though the algebra $\widehat{\mathbf{H}}_{X_0}^{\operatorname{sph}}$ is defined only for $X_0$ over $\mathbb{F}_q$, the construction in this section works also for $X\big/\mathbb{C}$. \\
For each $\alpha \in \mathbf{Z}^+$, the stack $\bcoh_{\alpha}$ can be exhibited as colimit of smooth quasi-compact open substacks 
$\bcoh_{\alpha}^{>\mathcal{L}} \cong \left[\mathbf{Q}_{\alpha}^{\mathcal{L}}\big/\mathrm{G}_{\alpha}^{\mathcal{L}}\right]$. 
When $X$ is over $\overline{\mathbb{F}}_q$, we denote $\mathbf{1}_{\alpha}$ the constant sheaf on $\bcoh_{\alpha}$, defined as 
\begin{equation*}
\mathbf{1}_{\alpha} = \colim_{\mathcal{L}} \overline{\mathbb{Q}_{\ell}}|_{\left[\mathbf{Q}_{\alpha}^{\mathcal{L}}\big/\mathrm{G}_{\alpha}\right]} [\operatorname{dim}(\bcoh_{\alpha})] 
\in \mathsf{Perv} \left(\bcoh_{\alpha}\right) \subseteq \mathsf{Shv}(\bcoh_{\alpha}) 
\end{equation*} 
For $X\big/\mathbb{C}$, the constant sheaf $\mathbf{1}_{\alpha}$ lies in 
$\mathsf{Perv}\left(\bcoh_{\alpha}\right) = \dmod_{\operatorname{reg.hol}}\left(\bcoh_{\alpha}\right)^{\heartsuit} \subseteq \dmod \left(\bcoh_{\alpha}\right)$ can be similarly defined.
\begin{lma} \label{lma:ss-eis}
Let $\underline{\alpha}= (\alpha_1, ...,\alpha_s)$ be a partition of $\alpha$, then $\eis^{\coh}_{\underline{\alpha}}$ preserves the subcategory of semisimple complexes. 
Moreover, $\eis^{\coh}_{\underline{\alpha}}$ commutes with Verdier duality.
\end{lma}
\begin{proof}
	See for example \cite[Section 3.3]{schiffmann2013elliptic}.
\end{proof}
As a consequence, apply $\eis^{\coh}$ to constant sheaf gives us a semisimple complex 
$$\eis^{\coh}_{\underline{\alpha}} \left(\mathbf{1}_{\alpha_1} \boxtimes... \boxtimes \mathbf{1}_{\alpha_s}\right) \in \mathsf{Shv}\left(\bcoh_{\alpha}\right)$$ 
We abbreviate the constant sheaf $\mathbf{1}_{\alpha_1} \boxtimes ... \boxtimes \mathbf{1}_{\alpha_s} \in \mathsf{Perv} \left(\bcoh_{\underline{\alpha}}\right)$ as $\mathbf{1}_{\underline{\alpha}}$. 
We refer to the sheaf $\eis_{\underline{\alpha}} \left(\mathbf{1}_{\underline{\alpha}}\right)$ as the \textit{Eisenstein sheaf}, which has been studied extensively by Laumon in \cite{laumon1990Faisceaux}. 
We define
\begin{define}
By a \textbf{Lusztig sheaf} on $\bcoh_{\alpha}$ we mean a simple perverse sheaf on $\bcoh_{\alpha}$ which appears as a direct summand (up to a shift) in Laumon's \textit{Eisenstein sheaf}
$\eis^{\coh}_{\underline{\alpha}} \left(\mathbf{1}_{\underline{\alpha}}\right)$,
for some $\underline{\alpha}=(\alpha_1,...,\alpha_k)$ with $\sum_{i=1}^k \alpha_i=\alpha$ and 
$\operatorname{rk}(\alpha_i)\leqslant 1$. \\
Denote $\mathsf{P}_{\alpha}^{\coh}$ the set of Lusztig sheaves on $\bcoh_{\alpha}$ 
and write $\mathsf{P}_r^{\coh}= \bbigsqcup_{\operatorname{rk}\alpha=r} \mathsf{P}_{\alpha}^{\coh}$.
When $r=0$, we also use $\mathsf{P}^{\tor}$ to denote $\mathsf{P}_0^{\coh}= \bbigsqcup_{d \geqslant 1} \mathsf{P}^{\coh}_{\tau d}$. 
\end{define}
For $\alpha \in \mathbf{Z}^+$, we denote by $\mathsf{Q}^{\coh}_{\alpha, \oplus}$ the category additively generated by $\mathsf{P}_{\alpha}^{\coh}$, i.e. generated under finite direct sums and degree shifts,
viewed as a full DG-subcategory of $\mathsf{Shv}_{\operatorname{constr}}\left(\bcoh_{\alpha}\right)$, 
the objects in $\mathsf{Q}_{\alpha, \oplus}^{\coh}$ are of the form 
$$\mathbf{F}=\bigoplus_{h=1}^N \mathbf{P}_h[n_h]; \quad \mathbf{P}_h \in \mathsf{P}^{\coh}_{\alpha}, n_h \in \mathbb{Z}, N< \infty$$
Let $\mathsf{Q}^{\coh}_{\alpha, \operatorname{loc.fin}}$ be the locally finite completion of $\mathsf{Q}^{\coh}_{\alpha,\oplus}$.
More precisely, objects in $\mathsf{Q}^{\coh}_{\alpha, \operatorname{loc.fin}}$ are semisimple complex of the form 
\begin{equation*}
\begin{aligned}
\mathbf{F}= \bigoplus_{h \in \mathcal{S}} \mathbf{P}_h [n_h]; \quad 
\begin{array}{ll}
	\mathbf{P}_h \in \mathsf{P}^{\coh}_{\alpha}, n_h \in \mathbb{Z}, \\
\text{for any quasicompact open} j:U \subseteq \bcoh_{\alpha}, \sharp\left\{h \in \mathcal{S} | j^* \mathbf{P}_h \neq 0\right\} < \infty
\end{array}
\end{aligned}
\end{equation*}
\begin{define}
We abbreviate $\mathsf{Q}^{\coh}_{\alpha, \operatorname{loc. fin}}$ as $\mathsf{Q}^{\coh}_{\alpha}$ 
and call it the \textbf{Laumon-Lusztig category} (of class $\alpha$).
\end{define}

For $\alpha, \beta \in \mathbf{Z}^+$ two classes, write 
$\mathsf{Q}^{\coh}_{\alpha, \oplus} \times \mathsf{Q}^{\coh}_{\beta, \oplus}$ 
and respectively $\mathsf{Q}^{\coh}_{\alpha} \times \mathsf{Q}^{\coh}_{\beta}$ for the
category of finite (respectively, locally finite) direct sum of objects of the form 
$\mathbf{P} \boxtimes \mathbf{Q}, \mathbf{P} \in \mathsf{Q}^{\coh}_{\alpha, \oplus}, \mathbf{Q} \in \mathsf{P}^{\coh}_{\beta, \oplus}$.

Although $\ct^{\coh}$ does not preserve arbitrary semisimple complexes, we can show that it preserves the Laumon-Lusztig category. 
More precisely, we have
\begin{prop}\label{prop:eis-qto-q}
$\eis_{\alpha, \beta}^{\coh}$ sends $\mathsf{Q}^{\coh}_{\alpha} \times \mathsf{Q}^{\coh}_{\beta}$ to $\mathsf{Q}_{\alpha+ \beta}^{\coh}$
and $\ct^{\coh}_{\alpha, \beta}$ sends 
$\mathsf{Q}_{\alpha+\beta}^{\coh}$ to $\mathsf{Q}_{\alpha}^{\coh} \times \mathsf{Q}_{\beta}^{\coh}$. 
\end{prop}

\begin{proof}
For the functor $\eis^{\coh}$, the argument follows directly from the definition of $\mathsf{P}^{\coh}$: 
For $\mathbf{P} \in \mathsf{P}_{\alpha}^{\coh}, \mathbf{Q} \in \mathsf{P}_{\beta}^{\coh}$, there exists 
$\mathbf{P}' \in \mathsf{Q}^{\coh}_{\alpha, \oplus}$ and $\mathbf{Q}' \in \mathsf{Q}^{\coh}_{\beta, \oplus}$ such that 
$\mathbf{P} \oplus \mathbf{P}' = \eis_{\underline{\alpha}}^{\coh} \left(\mathbf{1}_{\underline{\alpha}}\right)$ and 
$\mathbf{Q} \oplus \mathbf{Q}' = \eis_{\underline{\beta}}^{\coh} \left(\mathbf{1}_{\underline{\beta}}\right)$. 
Thus $\eis^{\coh}_{\alpha, \beta} \left(\mathbf{P} \boxtimes \mathbf{Q}\right) \subseteq 
\eis^{\coh}_{\underline{\alpha} \cup \underline{\beta}} \left(\mathbf{1}_{\underline{\alpha} \cup \underline{\beta}}\right)$ and Lemma \ref{lma:ss-eis} tells that 
$\eis^{\coh}_{\alpha, \beta} \left(\mathbf{P} \boxtimes \mathbf{Q}\right)$ is a finite semisimple complex contained in $\mathsf{Q}^{\coh}_{\alpha+\beta, \oplus}$. \\
For the functor $\ct^{\coh}$, we need to show the following refined version of the Langlands formula:
\begin{prop}\label{prop:eis-ct-ss}
Let $\underline{\gamma}=\left(\gamma_1,...,\gamma_r\right) \in \left(\mathbf{Z}^+\right)^r$ and $\alpha, \beta \in \mathbf{Z}^+$ such that $\gamma=\sum_{i=1}^r \gamma_i = \alpha + \beta$, 
then 
\begin{equation}
\ct^{\coh}_{\alpha, \beta} \left(\eis^{\coh}_{\underline{\gamma}}\left(\mathbf{1}_{\gamma_1} \boxtimes ... \boxtimes \mathbf{1}_{\gamma_r} \right)\right)
= \bigoplus_{\underline{\alpha}, \underline{\beta}} \eis^{\coh}_{\underline{\alpha}} \left(\mathbf{1}_{\alpha_1} \boxtimes ... \boxtimes \mathbf{1}_{\alpha_r}\right) \boxtimes 
\eis^{\coh}_{\underline{\beta}} \left(\mathbf{1}_{\beta_1} \boxtimes ... \boxtimes \mathbf{1}_{\beta_r}\right) [\mathbf{shift}]
\label{eq:lang-ct-eis-ss}
\end{equation}
where $\underline{\alpha} =(\alpha_1,...,\alpha_r), \underline{\beta} = (\beta_1,...,\beta_r)$ runs over $(\mathbf{Z}^+)^r$ such that 
$\sum_{i=1}^r \alpha_i = \alpha, \sum_{i=1}^r \beta_i = \beta$ and $\alpha_i+ \beta_i = \gamma_i$. 
\end{prop}
\begin{proof}[Proof of Proposition \ref{prop:eis-ct-ss}]
By Langlands formula \ref{thm:lan-for-coh}, we know the graded pieces of the complex 
$$\ct^{\coh}_{\alpha, \beta} \left(\eis^{\coh}\left(\mathbf{1}_{\gamma_1} \boxtimes ... \boxtimes \mathbf{1}_{\gamma_r} \right)\right)$$ 
match exactly with the right hand side of \ref{eq:lang-ct-eis-ss}.
It remains to show this complex is semisimple. 
Let us consider the composition $\ct^{\coh} \circ \eis^{\coh}$ under local charts. 
Fix a line bundle $\mathcal{L}' \in \operatorname{Pic}_X$, define $\widetilde{\mathcal{Q}}_{\alpha,\beta}^{\mathcal{L}'}$ to be a closed subvariety of $\mathcal{Q}_{\gamma}^{\mathcal{L}'}$ cut out by condition: 
\begin{equation*}
\widetilde{\mathcal{Q}}_{\alpha,\beta}^{\mathcal{L}'} = \left\{\phi \in \mathcal{Q}_{\gamma}^{\mathcal{L}'} \longmid 
\left[\phi \left(\mathcal{L}' \otimes \mathbf{k}^{\left<\alpha, c(\mathcal{L}')\right>}\right)\right] = \alpha\right\}
\end{equation*}
We have the following diagram of varieties 
\begin{equation*}
\mathcal{Q}_{\alpha}^{\mathcal{L}'} \times \mathcal{Q}_{\beta}^{\mathcal{L}'} \xleftarrow{\widetilde{\mathsf{q}}^{\mathcal{L}'}_{\alpha, \beta}}\widetilde{\mathcal{Q}}_{\alpha,\beta}^{\mathcal{L}'} 
\xrightarrow{\widetilde{\mathsf{p}}^{\mathcal{L}'}_{\alpha, \beta}} \mathcal{Q}_{\gamma}^{\mathcal{L}'}
\end{equation*} 
On the other hand, pick appropriate $\mathcal{L}$ as in Lemma \ref{lma:eis-loc}, $\eis_{\underline{\gamma}}^{\coh}$ locally factors through 
$$\mathcal{Q}_{\underline{\gamma}}^{\mathcal{L}} \xleftarrow{\widetilde{\mathsf{q}}^{\mathcal{L},\mathcal{L}'}_{\underline{\gamma}}}
\widetilde{\mathcal{Q}}_{\underline{\gamma}}^{\mathcal{L}, \mathcal{L}'} \xrightarrow{\widetilde{\mathsf{p}}^{\mathcal{L},\mathcal{L}'}_{\underline{\gamma}}} \mathcal{Q}_{\gamma}^{\mathcal{L}'}$$ 
where 
\begin{equation*}
\widetilde{\mathcal{Q}}_{\underline{\gamma}}^{\mathcal{L}, \mathcal{L}'}:= 
\widetilde{\mathcal{Q}}_{\underline{\gamma}}^{\mathcal{L}} \bigcap \mathcal{Q}_{\gamma}^{\mathcal{L}, \mathcal{L}'}
= \left\{\left(\phi, \mathcal{V}_{\bullet}\right)\longmid \begin{array}{ll}
\phi \in \mathcal{Q}_{\gamma}^{\mathcal{L}'}, \mathcal{V}_{\bullet} = \mathcal{V}_1 \subseteq \mathcal{V}_2 \subseteq ... \mathcal{V}_r= \mathcal{L} \otimes \mathbf{k}^{\left<\gamma, c(\mathcal{L}')\right>} \\
\mathcal{V}_{i} \big/ \mathcal{V}_{i-1} \cong \mathcal{L} \otimes \mathbf{k}^{\left<\gamma_i, c(\mathcal{L}')\right>}, 
\left[\phi(\mathcal{V}_i) \big/ \phi(\mathcal{V}_{i-1})\right] = \gamma_i 
\end{array}\right\} \bigcap \mathcal{Q}_{\gamma}^{\mathcal{L}, \mathcal{L}'}
\end{equation*}
and the map $\widetilde{\mathsf{q}}^{\mathcal{L},\mathcal{L}'}_{\underline{\gamma}}$ is smooth. 
Let $^{\alpha, \beta}\mathcal{E}_{\underline{\gamma}}^{\mathcal{L},\mathcal{L}'}$ be the fiber product $\widetilde{\mathcal{Q}}_{\underline{\gamma}}^{\mathcal{L}, \mathcal{L}'} \times_{\mathcal{Q}_{\gamma}^{\mathcal{L}'}} 
\widetilde{\mathcal{Q}}_{\alpha, \beta}^{\mathcal{L}'}$.
We have the following diagram 
\begin{equation}
\begin{tikzcd}
	{\mathcal{Q}_{\alpha}^{\mathcal{L}'} \times \mathcal{Q}_{\beta}^{\mathcal{L}'}} && {\widetilde{\mathcal{Q}}_{\alpha,\beta}^{\mathcal{L},\mathcal{L}'}} && {\mathcal{Q}_{\gamma}^{\mathcal{L}'}} \\
	&& {^{\alpha, \beta}\mathcal{E}_{\underline{\gamma}}^{\mathcal{L},\mathcal{L}'}} && {\widetilde{\mathcal{Q}}_{\underline{\gamma}}^{\mathcal{L},\mathcal{L}'}}
	\arrow["{\widetilde{\mathsf{q}}^{\mathcal{L}'}_{\alpha, \beta}}"', from=1-3, to=1-1]
	\arrow["{\widetilde{\mathsf{p}}^{\mathcal{L}'}_{\alpha, \beta}}", from=1-3, to=1-5]
	\arrow["{\widetilde{\mathsf{p}}^{\mathcal{L},\mathcal{L}'}_{\alpha,\beta}}", from=2-3, to=1-3]
	\arrow["{\pi_{\underline{\gamma}}}", from=2-3, to=2-5]
	\arrow["{\widetilde{\mathsf{p}}^{\mathcal{L},\mathcal{L}'}_{\underline{\gamma}}}"', from=2-5, to=1-5]
\end{tikzcd}
\end{equation}
To calculate $\ct^{\coh}_{\alpha, \beta} \left(\eis^{\coh}_{\underline{\gamma}}\left(\mathbf{1}_{\underline{\gamma}}\right)\right) |_{\bcoh_{\alpha}^{>\mathcal{L}'} \times \bcoh_{\beta}^{>\mathcal{L}'}}$, it suffices to consider the complex 
\begin{equation*}
\left(\widetilde{\mathsf{q}}^{\mathcal{L}'}_{\alpha, \beta}\right)_!
\left(\widetilde{\mathsf{p}}^{\mathcal{L}'}_{\alpha, \beta}\right)^* \left(\widetilde{\mathsf{p}}^{\mathcal{L},\mathcal{L}'}_{\underline{\gamma}}\right)_!\left(\overline{\mathbb{Q}_{\ell}}\right)
\cong \left(\widetilde{\mathsf{q}}^{\mathcal{L}'}_{\alpha, \beta} \circ \widetilde{\mathsf{p}}^{\mathcal{L},\mathcal{L}'}_{\alpha,\beta}\right)_! (\pi_{\underline{\gamma}})^* \left(\overline{\mathbb{Q}_{\ell}}\right)
\cong \left(\widetilde{\mathsf{q}}^{\mathcal{L}'}_{\alpha, \beta} \circ \widetilde{\mathsf{p}}^{\mathcal{L},\mathcal{L}'}_{\alpha,\beta}\right)_! \left(\overline{\mathbb{Q}_{\ell}}|_{^{\alpha, \beta}\mathcal{E}_{\underline{\gamma}}^{\mathcal{L},\mathcal{L}'}}\right)
\end{equation*} 
The same argument as in the proof of Theorem \ref{thm:lan-for-coh} implies that it admits a stratification given by $\underline{\alpha}, \underline{\beta}$, let us denote each stratum by $\mathbf{X}_{\underline{\alpha}, \underline{\beta}}$.
We have the following Lemma of Lusztig: 
\begin{lma}\label{lma:lusz-direct-sum}
For $f:Y \to Z$ a morphism between varieties such that there exists a finite stratification $Y=\bigsqcup_{\sigma} Y_{\sigma}$, 
restriction of $f$ on $Y_{\sigma}$ can be decomposed into $Y_{\sigma} \xrightarrow{f_{\sigma}} \tilde{Y}_{\sigma} \xrightarrow{g_{\sigma}} Z$ 
and that $f_{\sigma}$ is vector bundle, $g_{\sigma}$ is proper. 
Then we have $f_! \left(\overline{\mathbb{Q}_{\ell}}\right)= \bigoplus_{\sigma} \left(f|_{Y_{\sigma}}\right)_! \left(\overline{\mathbb{Q}_{\ell}}\right)$. 
\end{lma}
In our case, the restriction of $\widetilde{\mathsf{q}}^{\mathcal{L}'}_{\alpha, \beta} \circ \widetilde{\mathsf{p}}^{\mathcal{L},\mathcal{L}'}_{\alpha,\beta}$ 
onto each stratum $\mathbf{X}_{\underline{\alpha}, \underline{\beta}}$ factors as 
$$\mathbf{X}_{\underline{\alpha}, \underline{\beta}} \xrightarrow{\pi_{\underline{\alpha}, \underline{\beta}}} 
\widetilde{\mathcal{Q}}^{\mathcal{L},\mathcal{L}'}_{\underline{\alpha}} \times \widetilde{\mathcal{Q}}^{\mathcal{L},\mathcal{L}'}_{\underline{\beta}}
\xrightarrow{\widetilde{\mathsf{p}}^{\mathcal{L},\mathcal{L}'}_{\underline{\alpha}, \underline{\beta}}} 
\mathcal{Q}_{\alpha}^{\mathcal{L}'} \times \mathcal{Q}_{\beta}^{\mathcal{L}'}$$
where $\widetilde{\mathcal{Q}}_{\underline{\alpha}}^{\mathcal{L}, \mathcal{L}'}$ is defined similarly as $\widetilde{\mathcal{Q}}_{\underline{\gamma}}^{\mathcal{L}, \mathcal{L}'}$ by changing $\underline{\gamma}$ with $\underline{\alpha}$. 
And the map $\pi_{\underline{\alpha}, \underline{\beta}}$ is a vector bundle map, the map $\widetilde{\mathsf{p}}^{\mathcal{L},\mathcal{L}'}_{\underline{\alpha}, \underline{\beta}}$ is proper so that we can apply Lemma \ref{lma:lusz-direct-sum}. 
Take the equivariant version,
we get the desired formula as in the Proposition for $$\ct^{\coh}_{\alpha, \beta} \left(\eis^{\coh}_{\underline{\gamma}}\left(\mathbf{1}_{\underline{\gamma}}\right)\right) |_{\bcoh_{\alpha}^{>\mathcal{L}'} \times \bcoh_{\beta}^{>\mathcal{L}'}}$$ 
passing to the colimit, we prove the Proposition \ref{prop:eis-ct-ss}.
\end{proof}
Now for any $\mathbf{P} \in \mathsf{P}^{\coh}_{\alpha+\beta}$, its constant term
$\ct_{\alpha,\beta}^{\coh}(\mathbf{P})$ is a subcomplex of certain 
$\ct^{\coh} \circ \eis^{\coh} \left(\mathbf{1}_{\underline{\gamma}}\right)$, 
which is revealed to be semisimple. 
And this allows us to deduce $\ct_{\alpha,\beta}^{\coh}(\mathbf{P}) \in \mathsf{Q}^{\coh}_{\alpha, \oplus} \times \mathsf{Q}^{\coh}_{\beta, \oplus}$
for any $\mathbf{P} \in \mathsf{Q}^{\coh}_{\alpha + \beta}$, as we want. 
\end{proof}

\subsubsection{rank 0 Lusztig sheaves} \label{sect:rk-0-eg}
In this section, we consider the examples of rank $0$ Lusztig sheaves, which can be related with Springer theory. 
For fixed torsion degree $d \geqslant 1$, we have the following diagram of Abel-Jacobi maps and induction:
\begin{equation}
\begin{tikzcd}
	{\bcoh_{\tau 1} \times ... \times \bcoh_{\tau 1} } && {\widetilde{\bcoh}_{\underline{\tau 1}}} && {\bcoh_{\tau d}} \\
	&& {X^d} && {X^{(d)}}
	\arrow["{\operatorname{supp}_{\times d}}"', from=1-1, to=2-3]
	\arrow["{\mathsf{q}^{\coh}_{\underline{\tau 1}}}"', from=1-3, to=1-1]
	\arrow["{\mathsf{p}^{\coh}_{\underline{\tau 1}}}", from=1-3, to=1-5]
	\arrow["{\widetilde{\operatorname{supp}}_d}", shift left, from=1-3, to=2-3]
	\arrow["{\operatorname{supp}_d}", shift left, from=1-5, to=2-5]
	\arrow["{\widetilde{\operatorname{AJ}}^d}", shift left, from=2-3, to=1-3]
	\arrow["{\operatorname{Sym}}"', from=2-3, to=2-5]
	\arrow["{\operatorname{AJ}^d}", shift left, from=2-5, to=1-5]
\end{tikzcd}
\end{equation}
where $\underline{\tau 1}$ is $d$-copies of $\tau 1=(0,1)$. 
Inside of $X^d$ (resp. $X^{(d)}$), consider the open locus $X^d \backslash \Delta$ (resp. $X^{(d)} \backslash \Delta$) of points with multiplicities $1$. 
Then the Abel Jacobi map gives rise to an open inclusion $\left(X^{(d)}\backslash \Delta\right)\big/(\mathbb{G}_m)^d \rtimes \mathfrak{S}_d =:\bcoh_{\tau d}^{\operatorname{rss}} \subseteq \bcoh_{\tau d}$,
where the $(\mathbb{G}_m)^d$-action is trivial and the upper script $\operatorname{rss}$ refers to regular semisimple. 
In fact, recall when we take $X$ to be $\mathbb{A}^1$, $\bcoh_{\tau d} \cong \left[\mathfrak{gl}_d\big/\mathrm{GL}_d\right]$, 
the map $\mathsf{q}_{\underline{\tau 1}}^{\coh}$ is the Grothendieck-Springer resolution $\left[\widetilde{\mathfrak{gl}}_d\big/\mathrm{GL}_d\right] \longrightarrow \left[\mathfrak{gl}_d\big/\mathrm{GL}_d\right]$, 
the preimage of $\operatorname{supp}_d$ (resp. $\widetilde{\operatorname{supp}}_d$) corresponds to the regular semisimple part $\left[\mathfrak{gl}_d^{\operatorname{rss}}\big/\mathrm{GL}_d\right]$ (resp. $\left[\widetilde{\mathfrak{gl}}_d^{\operatorname{rss}}\big/\mathrm{GL}_d\right]$). 
The restriction of $\mathsf{q}_{\underline{\tau 1}}^{\coh}$ to $\left[\widetilde{\mathfrak{gl}}_d^{\operatorname{rss}}\big/\mathrm{GL}_d\right]$ is an étale $\mathfrak{S}_d$-cover. 
In general, for $X$ a smooth projective curve, the map $X^d\backslash \Delta \longrightarrow X^{(d)}\backslash \Delta$  is also a $\mathfrak{S}_d$-cover. 
A representation $\sigma$ of $\mathfrak{S}_d$ thus gives rise to a local system $\mathbf{L}_{\sigma}$ on $\bcoh_{\tau d}^{\operatorname{rss}}$. 
\begin{prop} \label{prop:basis-sph-tor}
For $X$ smooth projective curve, the simple objects in $\mathsf{P}^{\coh}_{\tau d}$ are in bijection with 
\begin{equation*}
\left\{\mathbf{IC}\left(\bcoh_{\tau d}^{\operatorname{rss}}, \mathbf{L}_{\sigma}\right) \mid \sigma: \text{irreducible representation of } \mathfrak{S}_d\right\}.
\end{equation*}
\end{prop}
In particular, we know irreducible representations of $\mathfrak{S}_d$ are classified by Young diagrams of size $d$. 
We use $\operatorname{Part}(d)$ to denote the set of Young diagrams of size $d$ and $\sigma_{\lambda}$ for the irreducible representation that is associated with $\lambda \in \operatorname{Part}(d)$. 
We abbreviate $\mathbf{L}_{\lambda}$ the object $\mathbf{IC}\left(\bcoh_{\tau d}^{\operatorname{rss}}, \mathbf{L}_{\sigma_{\lambda}}\right)$ that corresponds to irreducible representation $\sigma_{\lambda}$. 
Now for $d_1, d_2 \geqslant 1$ and $d=d_1 + d_2$, 
we have the following relation
\begin{equation*}
\eis^{\coh}_{\tau d_1, \tau d_2} \left(\mathbf{L}_{\lambda_1} \boxtimes \mathbf{L}_{\lambda_2}\right) \cong 
\bigoplus_{\lambda \in \operatorname{Part}(d)} \mathbb{V}_{\lambda} \otimes \mathbf{L}_{\lambda} [\mathbf{shift}]
\end{equation*}
where $\mathbb{V}_{\lambda}$ is vector space $\mathbb{C}^{c_{\lambda_1, \lambda_2}^{\lambda}}$ of dimension 
$c_{\lambda_1, \lambda_2}^{\lambda}$, which equals the multiplicity of $\sigma_{\lambda}$ that appears in the induced representation $\operatorname{Ind}_{\mathfrak{S}_{d_1} \times \mathfrak{S}_{d_2}}^{\mathfrak{S}_d} \left(\sigma_{\lambda_1} \boxtimes \sigma_{\lambda_2} \right)$.
\subsection{Compactified Eisenstein and Lusztig perverse sheaves for \texorpdfstring{$\bbun$}{Lg}} 
\subsubsection{Compactified Eisenstein series}
We have seen a description of Lusztig perverse sheaves for torsion case, 
one may wonder if there is similar construction of Lusztig perverse sheaves for vector bundle part, namely over the stacks $\bbun_{\mathrm{GL}_r}$. 
And it is natural to ask if there is a decomposition of $\mathsf{P}^{\coh}_r$ into vector bundle part and torsion part. 
Unfotunately, unlike Proposition \ref{prop:vb-prop-coh}, the morphism 
$\mathsf{p}^{\bun}_{\alpha,\beta}$ or more generally $\mathsf{p}_{P}$, is not proper, 
which means $\eis_!$ does not commute with Verdier duality.
To fix, we need to modify the Eisenstein series functor. 
We recall the method is given by Braverman and Gaitsgory in \cite{braverman2002Geometric}, via so-called Drinfeld compactification. \\

For $\accentset{\circ}{\mathcal{Y}} \stackrel{\text{open}}{ \subseteq} \mathcal{Y}$ an open substack, 
set $\mathbf{Maps}_{\operatorname{gen}}(X, \mathcal{Y} \supseteq \accentset{\circ}{\mathcal{Y}})$ to be a subsheaf in groupoids of $\mathbf{Maps}(X, \mathcal{Y})$, defined as:
\begin{equation*}
\begin{aligned}
\mathbf{Maps}_{\operatorname{gen}}(X, \mathcal{Y}\supseteq \accentset{\circ}{\mathcal{Y}}) :
&\operatorname{Sch}_{\mathbf{k}} \longrightarrow \operatorname{Gpd}; \\
&S \mapsto 
\left<f\in \mathbf{Maps}(X, \mathcal{Y})(S) \middle\vert\
\begin{aligned}
&\text{for } \forall \bar{s} \to S \text{ geometric point, }\text{there exists } \\
& U \stackrel{\text{open}}{ \subseteq} X \times \bar{s} \text{ so that } 
f\mid_{U} \text{ factors through } \accentset{\circ}{\mathcal{Y}} 
\end{aligned}\right>
\end{aligned}
\end{equation*}

\begin{define}
Let $Y$ be a scheme over $\mathbf{k}$, we say that $Y$ is \textit{strongly quasi-affine} if 
its global section is a finitely generated $\mathbf{k}$-algebra and 
there is an open embedding $Y \hookrightarrow \operatorname{Spec}\left( \Gamma(Y, \mathcal{O}_Y)\right)=: \overline{Y}$.
Call $\overline{Y}$ the \textit{affine closure} of $Y$.
\end{define}

\begin{lma} \cite{braverman2002Geometric}
Let $U_P$ be the unipotent locus of $P$, then both $G/U_P$ and $G/[P,P]$ are strongly quasi-affine. 
\end{lma}

We define the (variations of) compactification of $\operatorname{Bun}_P$ to be
\begin{equation*}
	\begin{aligned}
	\widetilde{\operatorname{Bun}}_P&:= \mathbf{Maps}_{\operatorname*{gen}}\left(X, G\backslash \overline{G/U}/M 
\supseteq \mathbf{B}P \right) \quad 
\textit{Drinfeld's Compactification} \\
	\overline{\operatorname{Bun}}_P&:= \mathbf{Maps}_{\operatorname*{gen}}\left(X,G\backslash \overline{G/\left[P,P\right]}/\left(P/\left[P,P\right]\right)
\supseteq \mathbf{B}P \right) \quad 
\textit{Naive Compactification}
	\end{aligned}
\end{equation*}

For $S \in \operatorname*{Sch}_{\mathbf{k}}$, we know that 
$\operatorname{Bun}_P (S)$ is the groupoid of triples $\left(\mathcal{F}_G, \mathcal{F}_M, \kappa \right)$,
where $\kappa$ is a family of subbundles 
$\kappa^{\mathcal{V}}: (\mathcal{V}^{U(P)})_{\mathcal{F}_M} \hookrightarrow \mathcal{V}_{\mathcal{F}_G}$ 
associated with $\mathcal{V} \in \operatorname*{Rep}G$ (finite dimensional $G$-representations). 
And the \textit{Plucker relation} (i.e. the following commutative diagram)
\[\begin{tikzcd}
	{ \left(\mathcal{V}_1^U\right)_{\mathcal{F}_{M}} \otimes\left(\mathcal{V}_2^U\right)_{\mathcal{F}_{M}}} && { \left(\mathcal{V}_1 \otimes \mathcal{V}_2\right)_{\mathcal{F}_{G}}} \\
	{\left(\mathcal{V}_3^U\right)_{\mathcal{F}_{M}}} && { \left(\mathcal{V}_3\right)_{\mathcal{F}_{G}}}
	\arrow[from=1-3, to=2-3]
	\arrow[from=1-1, to=2-1]
	\arrow["{\kappa^{\mathcal{V}_3}}"', from=2-1, to=2-3]
	\arrow["{\kappa^{\mathcal{V}_1} \otimes \kappa^{\mathcal{V}_2}}", from=1-1, to=1-3]
\end{tikzcd}\]
holds for every $G$-module map $\mathcal{V}_1 \otimes \mathcal{V}_2 \to \mathcal{V}_3$.
In fact, by definition $\operatorname*{Bun}_P (S)$ classifies the data of 
\begin{equation*}
	\left( \mathcal{F}_G, \mathcal{F}_M, \kappa: \mathcal{F}_G= \mathcal{F}_M \overset{M}{\times} G \longrightarrow \mathcal{F}_M \overset{M}{\times} G/U(P) \right)
\end{equation*}
We can thus easily see by Tannakian the equivalence of two definitions of 
$\operatorname*{Bun}_P$. \\
Now let $H$ be either $U$ or $[P,P]$, then 
$\mathbf{Maps}_{\operatorname*{gen}}\left( G\backslash \overline{G/H}/\left(P/H\right) 
\supseteq \mathbf{B}P \right) (S)$ is the groupoid of triples:
$$
\left(\mathcal{F}_G, \mathcal{F}_{P/H}, \kappa\right)
$$
where as above, $\kappa$ is a family of maps of coherent sheaves 
\begin{equation*}
	\kappa^{\mathcal{V}}: \left(\mathcal{V}^H\right)_{\mathcal{F}_{P/H}} \to \mathcal{V}_{\mathcal{F}_G}
\end{equation*}
so that the restriction of $\kappa^{\mathcal{V}}$ on $X \times \bar{s}$ is injective for any geometric point $\bar{s} \to S$.

\begin{thm} \label{properness}
The natural maps $\widetilde{\mathsf{p}}_P: \widetilde{\operatorname{Bun}}_P \to \operatorname{Bun}_G$
and $\overline{\mathsf{p}}_P:\overline{\operatorname{Bun}}_P \to \operatorname{Bun}_G$
are schematic and proper.
\end{thm}
\begin{define}
We define the \textbf{compactified Eisenstein series functor} $\widetilde{\eis}_M^G: \mathsf{Shv}\left(\bun_M\right) \longrightarrow \mathsf{Shv}\left(\bun_G\right)
$
\begin{equation*}
\widetilde{\eis}_M^G:\mathbf{F} \mapsto (\widetilde{\mathsf{p}}_{P})_*
\left(\mathbf{IC}_{\widetilde{\operatorname{Bun}}_P} \otimes
\widetilde{\mathsf{q}}_P^*(\mathbf{F})
\otimes \left(\overline{\mathbb{Q}_{\ell}}[1]\right)^{- \otimes \operatorname{dim}(\operatorname{Bun}_M)}\right)
\end{equation*}
\end{define}
\begin{rmk}
Notice that when $P=B$ is Borel, we have $\widetilde{\bun}_B = \overline{\bun}_B$. 
We will call the associated Eisenstein series functor the \textit{principal series} and denote it by 
$\overline{\eis}_T^G$. For convenience, we will abbreviate compactified Eisenstein series as $\widetilde{\eis}$ or $\overline{\eis}$ when there is no ambiguity in the choice of groups. \\
The notion of principal series goes also for $\eis^{\coh}_{\underline{\alpha}}$, 
we say it is \textit{principal series} if $\operatorname{rk}(\alpha_i) \leqslant 1$ for any $\alpha_i$ appears in $\underline{\alpha}$. 
\end{rmk}
It is easy to see that $\eis_M^G \circ \eis_L^M = \eis_L^G$ for Levis $L \subseteq M \subseteq G$, however it is highly non-trivial that 
\begin{thm} \cite[Theorem 2.3.10]{braverman2002Geometric}\label{thm:eis-cpt-compo}
For any Levis $L \subseteq M \subseteq G$, we have a canonical isomorphism 
\begin{equation*}
\widetilde{\eis}_M^G \circ \widetilde{\eis}_L^M \cong \widetilde{\eis}_L^G
\end{equation*}
\end{thm}
The Theorem is proved in \cite{braverman2002Geometric} for $\widetilde{\eis} \circ \overline{\eis} \cong \widetilde{\eis}$. The same method can be adapted to obtain proof for general parabolic subgroups. 
\begin{rmk} \label{rmk:geom-eis-ss}
The sheaf $\overline{\eis}_{\underline{\alpha}}\left(\mathbf{1}_{\underline{\alpha}}\right)$ is a priori not a perverse sheaf. 
In the situation of group $\mathrm{GL}_n$, a theorem (see \cite[Conjecture 2.1.10]{braverman2002Geometric} and \cite[Theorem 10.2]{braverman2008Deformations}) says if apply $\overline{\eis}$ to \textit{strongly regular} local system, one would get a perverse sheaf, however the constant sheaf is not of this type.
However, the $\overline{\eis}_{\underline{\alpha}}\left(\mathbf{1}_{\underline{\alpha}}\right)$ is always semisimple.
We can similarly define $\mathsf{Q}^{\bun}_{\alpha}$ as in $\mathsf{Q}^{\coh}$ case.
\end{rmk}
Similar to the $\bcoh$ case, for $\alpha \in \mathbf{Z}^{++}$, we define Lusztig perverse sheaves over $\bbun_{\alpha}$ to be 
\begin{define}
A \textbf{Lusztig perverse sheaf} on $\bbun_{\alpha}$ for $\alpha \in \mathbf{Z}^{++}$ is a perverse sheaf that appears as a direct summand (up to shift) in the principal series 
$\overline{\eis}_{\underline{\alpha}} 
\left(\mathbf{1}_{\alpha_1} \boxtimes ... \boxtimes \mathbf{1}_{\alpha_k}\right)$,
where $\sum_{i=1}^l \alpha_i = \alpha$ and $\operatorname{rk}(\alpha_i)=1$. 
We denote by $\mathsf{P}_{\alpha}^{\bun}$ the set of Lusztig perverse sheaves on $\bbun_{\alpha}$ and write 
$\mathsf{P}_r^{\bun}= \bbigsqcup_{\operatorname{rk}\alpha=r} \mathsf{P}_{\alpha}^{\bun}$. 

Also similar to the case of $\mathsf{Q}^{\coh}_{\alpha}$, set $\mathsf{Q}^{\bun}_{\alpha, \oplus}$ to be the category finitely additively generated by $\mathsf{P}_{\alpha}^{\bun}$ and define $\mathsf{Q}_{\alpha}^{\bun}$ 
to be the locally finite completion of $\mathsf{Q}^{\bun}_{\alpha, \oplus}$.
\end{define}

\begin{prop} \label{prop:eis-bun-coh-comp}
The compactified Eisenstein series $\widetilde{\eis}_{\alpha, \beta}$ sends 
$\mathsf{Q}^{\bun}_{\alpha} \times \mathsf{Q}^{\bun}_{\beta}$ to $\mathsf{Q}_{\alpha+ \beta}^{\bun}$. 
\end{prop}
\begin{proof}
Theorem \ref{thm:eis-cpt-compo} implies $\widetilde{\eis}_{\operatorname{rk}(\alpha), \operatorname{rk}(\beta)} \circ \left(\overline{\eis}_{\underline{\alpha}} \boxtimes \overline{\eis}_{\underline{\beta}}\right) = 
\overline{\eis}_{\underline{\alpha} \cup \underline{\beta}}$. 
Also as is stated in the Remark \ref{rmk:geom-eis-ss}, $\overline{\eis}_{\underline{\alpha}}\left(\mathbf{1}_{\underline{\alpha}}\right)$ is semisimple, then the Proposition follows by construction. 
\end{proof}
\begin{prop} \label{prop:eis-bun-coh-comp}
The compactified principal Eisenstein series $\overline{\eis}$ for $\mathrm{GL}_r (r\geqslant 1)$ is compatible with $\eis^{\coh}$. 
To be precise, let $\jmath_{\alpha}: \bbun_{\alpha} \hookrightarrow \bcoh_{\alpha}$, then
for any $\underline{\alpha}=(\alpha_1,..., \alpha_r)$ with $\operatorname{rk}(\alpha_i)=1$, we have 
\begin{equation*}
\jmath_{\alpha}^* \circ \eis^{\coh}_{\underline{\alpha}} \circ (\jmath_{\underline{\alpha}})_{!*} \cong \overline{\eis}_{\underline{\alpha}}
\end{equation*}
\end{prop}
\begin{proof}
See \cite[Remark 2.3.5]{braverman2002Geometric}.
There is another compactification of $\bbun_B$ in the case of $\mathrm{GL}_r$, given by Laumon \cite{laumon1990Faisceaux}. 
Let $\overline{\bbun}^L_B$ be the Laumon's compactification that classifies flags $\mathcal{E}_1 \subseteq \mathcal{E}_2 \subseteq ... \subseteq \mathcal{E}_r$ such that $\mathcal{E}_{i-1} \subseteq \mathcal{E}_{i}$ is a subsheaf. 
We can see thus $\overline{\bbun}_B^L$ fits into the cartesian diagram
\begin{equation}
\begin{tikzcd}
	{\overline{\bbun}^L_{B, \alpha}} && {\bbun_{\alpha}} \\
	{\widetilde{\bcoh}} && {\bcoh_{\alpha}}
	\arrow[from=1-1, to=1-3]
	\arrow[from=1-1, to=2-1]
	\arrow[hook, from=1-3, to=2-3]
	\arrow["{\mathsf{p}^{\coh}}", from=2-1, to=2-3]
\end{tikzcd}
\end{equation}
It is proved in \cite{kuznetsov1997Laumons} that $\overline{\bbun}^L_B \to \overline{\bbun}_B$ is a small resolution, 
thus the functor $\overline{\eis}^L:= (\bar{\mathsf{p}}^L)_! (\bar{\mathsf{q}}^L)^*$ along 
$\bbun_T \xleftarrow{\bar{\mathsf{q}}^L} \overline{\bbun}^L_B \xrightarrow{\bar{\mathsf{p}}^L} \bbun_G$ is equivalent to $\overline{\eis}$ 
and the Proposition follows from a diagram chase. 
\end{proof}
We have the following Theorem comparing $\mathsf{P}^{\coh}$ with $\mathsf{P}^{\bun}$:
\begin{thm}\label{thm:coh-bun-tor}
	Let $\alpha \in \mathbf{Z}^{++}$, then we can parametrize the set of Lusztig perverse sheaves $\mathsf{P}_{\alpha}^{\coh}$ on $\bcoh_{\alpha}$ by two parts. Namely there is a bijection  
\begin{equation*}
\mathsf{P}^{\coh}_{\alpha}= \bbigsqcup_{l \geqslant 0} \mathsf{P}_{\alpha-\tau l}^{\bun} \times \mathsf{P}^{\tor}_{\tau l} 
\end{equation*}
\end{thm}
\begin{proof}
	For each $\alpha \in \mathbf{Z}^{++}$ and $l \geqslant 0$, we have 
$\bcoh_{\alpha}^{\operatorname{tor.deg}=l} \stackrel{\imath^{l}_{\alpha}}{\hooklongrightarrow} 
\bcoh_{\alpha}^{\operatorname{tor.deg}\leqslant l} \stackrel{\jmath_{\alpha}^{\leqslant l}}{\hooklongrightarrow} \bcoh_{\alpha}$,
where $\imath_\alpha^l$ is closed and $\jmath_{\alpha}^{\leqslant l}$ is open.
We have the following Lemma: 
\begin{lma}
The stack $\bcoh_{\alpha}^{\operatorname{tor.deg}=l}$ can be identified with the fiber product 
\begin{equation*}
\left(\bbun_{\alpha - \tau l} \times \bcoh_{\tau l} \right)\underset{{\bcoh_{\alpha - \tau l} \times \bcoh_{\tau l}}}{\times}
\widetilde{\bcoh}_{\alpha-\tau l, \tau l}
\end{equation*}
and the following diagram commutes
\begin{equation}
\begin{tikzcd}
	{\bbun_{\alpha - \tau l} \times \bcoh_{\tau l}} && {\bcoh_{\alpha}^{\operatorname{tor.deg}=l}} && {\bcoh_{\alpha}^{\operatorname{tor.deg}\leqslant l}} \\
	{\bcoh_{\alpha - \tau l} \times \bcoh_{\tau l}} && {\widetilde{\bcoh}_{\alpha-\tau l, \tau l}} && {\bcoh_{\alpha}}
	\arrow["{{\jmath_{\alpha -\tau l} \times \operatorname{Id}}}", hook, from=1-1, to=2-1]
	\arrow["{\pi_{\alpha}^{l}}"', from=1-3, to=1-1]
	\arrow["{{\iota^l_{\alpha}}}", hook, from=1-3, to=1-5]
	\arrow["{\pi'}", from=1-3, to=2-3]
	\arrow["{{\jmath_{\alpha}^{\leqslant l}}}", hook, from=1-5, to=2-5]
	\arrow[""{name=0, anchor=center, inner sep=0}, "{{\mathsf{q}^{\coh}}}"', from=2-3, to=2-1]
	\arrow["{{\mathsf{p}^{\coh}}}", from=2-3, to=2-5]
	\arrow["\ulcorner"{anchor=center, pos=0.125, rotate=-90}, draw=none, from=1-3, to=0]
\end{tikzcd}
\label{diag:tor-bun-pull}
\end{equation}
\end{lma}
Starting with a pair $(\mathbf{P}, \mathbf{T})$ of Lusztig sheaves, 
where $\mathbf{P} \in \mathcal{P}^{\bun}_{\alpha-\tau l}, \mathbf{T} \in \mathcal{P}^{\tor}_{\tau l}$. 
We define: 
\begin{equation*}
\left(\mathbf{P} \boxtimes \mathbf{T}\right)^{\coh}:= 
\left(\jmath_{\alpha}^{\leqslant l}\right)_{!*} 
\left(\jmath_{\alpha}^{\leqslant l}\right)^* 
\eis^{\coh} \left((\jmath_{\alpha-\tau l} \times \operatorname{Id})_{!*} \left(\mathbf{P} \boxtimes \mathbf{T}\right)\right) \in \mathsf{Shv}\left(\bcoh_{\alpha}\right)
\end{equation*}
We claim that $\left(\mathbf{P} \boxtimes \mathbf{T}\right)^{\coh}$ is a simple perverse sheaf. 
By proper base change, we have 
\begin{equation*}
\left(\jmath_{\alpha}^{\leqslant l}\right)^* 
\eis^{\coh} \left((\jmath_{\alpha-\tau l} \times \operatorname{Id})_{!*} \left(\mathbf{P} \boxtimes \mathbf{T}\right)\right) = 
\left(\imath_{\alpha}^l\right)_* \left(\pi_{\alpha}^l\right)^* 
\left(\jmath_{\alpha-\tau l} \times \operatorname{Id}\right)^*
\left(\left(\jmath_{\alpha-\tau l} \times \operatorname{Id}\right)_{!*} \left(\mathbf{P} \boxtimes \mathbf{T}\right)\right)[-\operatorname{rk}(\alpha) \cdot l]
\end{equation*}
We deduce that 
$$\left(\mathbf{P} \boxtimes \mathbf{T}\right)^{\coh} \cong 
\left(\jmath_{\alpha}^{\leqslant}\right)_{!*}
\left(\imath_{\alpha}^l\right)_* \left(\pi_{\alpha}^l\right)^* 
\left(\mathbf{P} \boxtimes \mathbf{T}\right)[-\operatorname{rk}(\alpha) \cdot l]$$
Recall that $\pi_{\alpha}^l$ is a unipotent gerbe of rank $-\operatorname{rk}(\alpha)\cdot l$, thus 
$(\pi_{\alpha}^l)^* [-\operatorname{rk}(\alpha) \cdot l]$ induces an equivalence $\mathsf{Perv}\left(\bcoh_{\alpha}^{\operatorname{tor.deg}=l}\right) \cong \mathsf{Perv} \left(\bbun_{\alpha-\tau l} \times \bcoh_{\tau l}\right)$. \\
Since $\imath_{\alpha}^l$ is closed, then $(\imath_{\alpha}^l)_*$ is $t$-exact and thus preserves simple perverse sheaves. 
Also as $\jmath_{\alpha}^{\leqslant l}$ is open, the intermediate extension $\left(\jmath_{\alpha}^{\leqslant l}\right)_{!*}$ preserves simple perverse sheaves. 
Thus the claim is proved. \\
Moreover, $\left(\mathbf{P} \boxtimes \mathbf{T}\right)^{\coh}$ is a Lusztig sheaf. 
By definition, there exist a principal partition $\underline{\alpha-\tau l}=(\alpha_1,...,\alpha_{\operatorname{rk}(\alpha)})$ with $\operatorname{rk}(\alpha_i)=1$, such that 
$\mathbf{P}$ is a simple direct summand of $\overline{\eis}_{\underline{\alpha-\tau l}} \left(\mathbf{1}_{\alpha-\tau l}\right)$. 
By Proposition \ref{prop:eis-bun-coh-comp}, we know $\left(\mathbf{P} \boxtimes \mathbf{T}\right)^{\coh}$ is a subcomplex of 
the semisimple complex $\eis^{\coh}_{\left(\underline{\alpha-\tau l}, \tau l\right)} \left(\mathbf{1}_{\underline{\alpha -\tau l}} \boxtimes \mathbf{1}_{\tau l}\right)$. 
In conclusion, $\left(\mathbf{P} \boxtimes \mathbf{T}\right)^{\coh}$ is a simple perverse sheaf in $\mathsf{P}_{\alpha}^{\coh}$. 

Conversely, start with a simple perverse sheaf $\mathbf{P} \in \mathsf{P}_{\alpha}^{\coh}$,
there exists a minimal integer $d \geqslant 0$ such that 
$\operatorname{Supp}(\mathbf{P}) \bigcap \bcoh_{\alpha}^{\operatorname{tor.deg}\leqslant d} \neq \emptyset$. \\
Due to the minimality of $d$, there exists a simple perverse sheaf $\widetilde{\mathbf{P}} \in \mathsf{Perv}\left(\bcoh_{\alpha}^{\operatorname{tor.deg}=d}\right)$ such that 
$$(\iota^d)_* (\widetilde{\mathbf{P}})\cong (\jmath_{\alpha}^{\leqslant d})^* (\mathbf{P}) \in \mathsf{Perv} \left(\bcoh^{\operatorname{tor.deg}\leqslant d}\right)$$
We consider the complex $\left(\jmath_{\alpha-\tau d} \times \operatorname{Id}\right)^* \ct^{\coh} \left(\mathbf{P}\right)$. By base change along the diagram \ref{diag:tor-bun-pull}, it is isomorphic to 
\begin{equation*}
	\left(\pi_{\alpha}^d\right)_! \left(\pi'\right)^* \left(\mathsf{p}^{\coh}\right)^* \left(\mathbf{P}\right) [-\operatorname{rk}(\alpha) \cdot d]
	\cong \left(\pi_{\alpha}^d\right)_! \left(\imath_{\alpha}^d\right)^* \left(\jmath_{\alpha}^{\leqslant d}\right)^* \left(\mathbf{P}\right)[-\operatorname{rk}(\alpha) \cdot d]
\cong \left(\pi_{\alpha}^d\right)_! \left(\widetilde{\mathbf{P}}\right)[-\operatorname{rk}(\alpha) \cdot d] 
\end{equation*}
In other words, $\left(\jmath_{\alpha-\tau d} \times \operatorname{Id}\right)^* \ct^{\coh} \left(\mathbf{P}\right)$ 
gives a simple perverse sheaf $\widetilde{\mathbf{P}}'$ on $\bbun_{\alpha-\tau d} \times \bcoh_{\tau d}$. 
Since $\ct^{\coh}$ preserves $\mathsf{Q}^{\coh}$, we know $\widetilde{\mathbf{P}}'$ is a semisimple complex whose direct summands (up to shift) are of the form $(\jmath_{\alpha-\tau d})^*\mathbf{P}_i' \boxtimes \mathbf{T}_i$ with $\mathbf{P}_i' \in \mathsf{P}^{\coh}$ and $\mathbf{T}_i \in \mathsf{P}^{\tor}$. 
As $\widetilde{\mathbf{P}}'$ is simple, then only one term $(\jmath_{\alpha-\tau d})^*\mathbf{P}' \boxtimes \mathbf{T}$ contributes. 
To see $\left(\jmath_{\alpha-\tau d}\right)^* \mathbf{P}' \in \mathsf{P}^{\bun}_{\alpha-\tau d}$, we have the following Lemma:
\begin{lma}\label{lma:rest-p-coh}
For any $\alpha \in \mathbf{Z}^{++}$, let $\mathbf{P} \in \mathsf{P}_{\alpha}^{\coh}$, then if $j_{\alpha}^* \mathbf{P} \neq 0$, it belongs to $\mathsf{P}_{\alpha}^{\bun}$.
\end{lma}

\begin{proof}[Proof of Lemma \ref{lma:rest-p-coh}]
For $\mathbf{P} \in \mathsf{P}_{(1,d)}^{\coh}$, it is clear. For any simple constituent in $\eis^{\coh} \left(\mathbf{1}_{(1,d)} \boxtimes \mathbf{T}\right)$ with $\mathbf{T} \in \mathsf{P}^{\tor}_{\tau m}$, by above argument, it occurs in some $\eis^{\coh} \left(\mathbf{T}' \boxtimes \mathbf{1}_{(1,d+m-l)}\right)$. 
Thus we can move the torsion part to the left, namely every $\mathbf{P} \in \mathsf{P}_{\alpha}^{\coh}$ occurs in a product $\eis^{\coh} \left(\mathbf{T} \boxtimes \mathbf{1}_{(1,d_1)} \boxtimes ... \boxtimes \mathbf{1}_{(1,d_r)}\right)$. 
If $j_{\alpha}^* \mathbf{P} \neq 0$, then $\mathbf{T}$ vanishes and we conclude with Proposition \ref{prop:eis-bun-coh-comp}.
\end{proof}
Finally, it is not hard to check that $\left(\left(\jmath_{\alpha-\tau d}\right)^* \mathbf{P}' \boxtimes \mathbf{T}\right)^{\coh} = \mathbf{P}$. In fact, by definition, the complex is equivalent to: 
\begin{equation*}
	\left(\jmath_{\alpha}^{\leqslant d}\right)_{!*} \left(\imath_{\alpha}^d\right)_* \left(\widetilde{\mathbf{P}}\right) 
\cong \left(\jmath_{\alpha}^{\leqslant d}\right)_{!*}
\left(\jmath_{\alpha}^{\leqslant d}\right)^* (\mathbf{P}) \cong \mathbf{P}
\end{equation*}
The last equality is provided if $\operatorname{Supp}(\mathbf{P}) \bigcap \bcoh_{\alpha}^{\operatorname{tor.deg}\leqslant d} \neq \emptyset$, which is our assumption.
\end{proof}
\subsection{Trace maps and canonical bases associated with curves}
In this section, we are going to relate algebras 
$\mathbf{H}_{X_0}^{\operatorname{sph}}$ (respectively $\widehat{\mathbf{H}}_{X_0}^{\operatorname{sph},\bun}$, $\widehat{\mathbf{H}}_{X_0}^{\operatorname{sph},\tor}$) 
and the Grothendieck group of categories $\mathsf{Q}^{\coh}$ (respectively $\mathsf{Q}^{\bun}$, $\mathsf{Q}^{\tor}$) via trace map
and we will state the construction of canonical bases of the spherical Hall algebra of $X_0$, in the spirit of Lusztig. \\
Throughout the whole section,  unless otherwise specified, we assume $X_0$ a smooth projective curve over $\mathbb{F}_q$, we write $X= X_0 \times_{\mathbb{F}_q} \overline{\mathbb{F}}_q$ 
and we always assume that $X_0(\mathbb{F}_q) \neq 0$.
\subsubsection{Trace of Lusztig sheaves} As before, we write $^0\bcoh_{\alpha}$ the stack of coherent sheaves of class $\alpha$ on $X_0$ and $\bcoh_{\alpha}$ is the notation for the stack of coherent sheaves on $X$,
then $^0 \bcoh_{\alpha} \times_{\operatorname{Spec}(\mathbb{F}_q)} \operatorname{Spec}(\overline{\mathbb{F}}_q) \cong \bcoh_{\alpha}$. 
We can consider the geometric Frobenius action on $\bcoh_{\alpha}$. 
In addition, over curve $X_0$, for any $\mathcal{L} \in \operatorname{Pic}(X_0)$, there is a representable Quot scheme ${}^0\operatorname{Quot}_{\alpha}^{\mathcal{L}}$ 
and its open ${}^0 \mathbf{Q}_{\alpha}^{\mathcal{L}}$ whose underlying functors are similarly defined as $\operatorname{Quot}_{\alpha}^{\mathcal{L}}$ and $\mathbf{Q}_{\alpha}^{\mathcal{L}}$, 
so that we can see the quasi-compact open covers $\bcoh_{\alpha}^{\mathcal{L}}$ are defined over $\mathbb{F}_q$,
namely we have 
$\mathcal{Q}_{\alpha}^{\mathcal{L}} \cong {}^0 \mathcal{Q}_{\alpha}^{\mathcal{L}} \times_{\mathbb{F}_q} \overline{\mathbb{F}}_q$. \\
Over each quasi-compact open substack $\bcoh_{\alpha}^{>\mathcal{L}} \cong \left[\mathcal{Q}_{\alpha}^{\mathcal{L}}\big/\mathrm{G}_{\alpha}^{\mathcal{L}}\right]$, 
for $\mathbf{F} \in \mathsf{Shv}_{\operatorname{constr}}\left(\left[\mathcal{Q}_{\alpha}^{\mathcal{L}}\big/\mathrm{G}_{\alpha}^{\mathcal{L}}\right]\right)$ with a Weil structure $\phi$,
by faisceaux-fonctions correspondence, its Frobenius trace is defined to be a function over $\left[{}^0\mathcal{Q}_{\alpha}^{\mathcal{L}}\big/{}^0 \mathrm{G}_{\alpha}^{\mathcal{L}}\right](\mathbb{F}_q)$: 
\begin{equation*}
\operatorname{Tr}\left(\operatorname{Frob}, \mathbf{F}\right): x\in \left[{}^0\mathcal{Q}_{\alpha}^{\mathcal{L}}\big/{}^0 \mathrm{G}_{\alpha}^{\mathcal{L}}\right](\mathbb{F}_q) \mapsto 
\operatorname{Tr}\left(\operatorname{Frob}_x, H^* (\mathbf{F})\right)
\end{equation*}
More concretely, assume the point $x$ is represented by $\mathcal{F} \in \mathsf{Coh}(X_0)$, then the value of $\operatorname{Tr}\left(\operatorname{Frob}, \mathbf{F}\right)$ at $x$ is 
$$q^{-\frac{1}{2}\operatorname{dim}(\mathrm{G}_{\alpha}^{\mathcal{L}})} \sum_i (-1)^i \operatorname{Tr}(\operatorname{Frob}, H^i(\mathbf{F}_{\mathcal{F}}))$$
In general, for any $e \geqslant 1$, we can take $e$-th power of Frobenius trace over $(\mathbf{F}, \phi)$.
We abbreviate $\operatorname{Tr}\left(\operatorname{Frob}, \mathbf{F}\right)$ as $f_{\mathbf{F}}$ 
and $\operatorname{Tr}(\operatorname{Frob}^e, \mathbf{F})$ as $f_{\mathbf{F}}^e$. \\
For $\mathbf{F} \in \mathsf{Shv}_{\operatorname{constr}} \left(\bcoh_{\alpha}\right)$ which is presented as colimit of  $\mathbf{F}^{\mathcal{L}} \in \mathsf{Shv}_{\operatorname{constr}} \left(\bcoh_{\alpha}^{>\mathcal{L}}\right)$
with compatible Weil structure,
we have
for $\mathcal{L}' \succ \mathcal{L}$,
$$f_{\mathbf{F}^{\mathcal{L}}}
|_{\left[{}^0\mathcal{Q}_{\alpha}^{\mathcal{L}'}\big/{}^0 \mathrm{G}_{\alpha}^{\mathcal{L}'}\right](\mathbb{F}_q)} = f_{\mathbf{F}^{\mathcal{L}'}} \in \operatorname{Funct} \left(\left[{}^0\mathcal{Q}_{\alpha}^{\mathcal{L}}\big/{}^0 \mathrm{G}_{\alpha}^{\mathcal{L}}\right](\mathbb{F}_q), \overline{\mathbb{Q}_{\ell}}\right)$$
We define the trace of Frobenius of $\mathbf{F}$ to be limit of $f_{\mathbf{F}^{\mathcal{L}}}$, which is in $\operatorname{Funct} \left({}^0\bcoh_{\alpha}(\mathbb{F}_q), \overline{\mathbb{Q}_{\ell}}\right)$, 
it lives in the formal completion $\widehat{\mathbf{H}}_{X_0}$ of the Hall algebra $\mathbf{H}_{X_0}$ (see section \ref{sect:hall-alg-curve}). \\
To ensure that the construction of Lusztig sheaves be nicely compatible with Trace of Frobenius, 
we work with the category of Weil sheaves, namely a subcategory of constructible sheaves whose objects admit Weil structure.  
It is not hard to see that Frobenius commutes with $\eis^{\coh}$, 
thus a Weil structure on constant sheaf $\mathbf{1}_{\underline{\alpha}}$ induces a Weil structure on $\eis^{\coh}_{\underline{\alpha}} \left(\mathbf{1}_{\underline{\alpha}}\right)$. 
Then $\eis^{\coh}_{\underline{\alpha}}\left(\mathbf{1}_{\underline{\alpha}}\right)$ is again a semisimple object in the category of Weil sheaves. 
For $\alpha \in \mathbf{Z}^+$, we define:
\begin{equation*}
	\mathsf{P}_{\alpha}^{\coh, \mathsf{W}}:= \left\{\mathbf{P} \text{ simple Weil sheaf} \longmid \begin{array}{ll}
\mathbf{P} \text{ equipped with one fixed pure Weil structure} \\
\mathbf{P} \text{ appears (up to shift) in } \eis^{\coh}_{\underline{\alpha}} \left(\mathbf{1}_{\underline{\alpha}}\right) \text{ for some } \underline{\alpha}
\end{array}\right\}.
\end{equation*}
Similarly, we can define $\mathsf{P}^{\bun,\mathsf{W}}_{\alpha}$, $\mathsf{P}^{\tor,\mathsf{W}}$ 
and the semisimple locally finite category $\mathsf{Q}^{\coh, \mathsf{W}}_{\alpha}$ that is additively generated by $\mathsf{P}_{\alpha}^{\coh, \mathsf{W}}$. 

\begin{rmk}
We notice that $\mathsf{P}^{\coh, \mathsf{W}}_{\alpha}$ could not be empty:
let $\underline{\alpha}$ be a partition of $\alpha$, then if every simple component is $\eis^{\coh}_{\underline{\alpha}}\left(\mathbf{1}_{\alpha}\right)$ has Frobenius permutation degree $>1$, we will have 
$\operatorname{Tr}\left(\operatorname{Frob}, \eis^{\coh} (\mathbf{1}_{\underline{\alpha}})\right) = 0$. \\
Some elements in $\mathsf{P}_{\alpha}^{\coh, \mathsf{W}}$ remains to be simple when forget Weil structure.
However, by explicit description of rank $0$ case as in Proposition \ref{prop:basis-sph-tor}, we see that any element in $\mathsf{P}^{\coh, \mathsf{W}}$ 
remains simple after forgetting Weil structure.\end{rmk}

Eventually, the trace of Frobenius extends to a map:
$$\operatorname{Tr}\left(\operatorname{Frob}^e,-\right): 
K_0^{\oplus} \left(\mathsf{Q}^{\coh,\mathsf{W}}_{\alpha}\right) \longrightarrow \widehat{\mathbf{H}}_{X/\mathbb{F}_{q^e}}[\alpha]$$
where $K_0^{\oplus}$ denotes the split Grothendieck group and $\widehat{\mathbf{H}}_{X/\mathbb{F}_{q^e}}$ stands for 
the Hall algebra associated with curve $X/\mathbb{F}_{q^e}= X_0 \times_{\mathbb{F}_q} \mathbb{F}_{q^e}$.
\begin{define}
We define a subspace of $\widehat{\mathbf{H}}_{X_0}[\alpha]$, denoted by $\bux[\alpha]$, to be the image of $\operatorname{Tr}\left(\operatorname{Frob},-\right)$ on $K_0^{\oplus} \left(\mathsf{Q}_{\alpha}^{\coh,\mathsf{W}}\right)$.
For $e>1$, we write $\hat{\boldsymbol{\mathfrak{U}}}_X^{+,e}[\alpha] \subseteq \widehat{\mathbf{H}}_{X/\mathbb{F}_{q^e}}[\alpha]$
the image of $\operatorname{Tr}\left(\operatorname{Frob}^e, -\right)$
on $K_0^{\oplus}\left(\mathsf{Q}_{\alpha}^{\coh, \mathsf{W}}\right)$.
We put 
\begin{equation*}
\bux := \bigoplus_{\alpha \in \mathbf{Z}^+} \bux[\alpha]  \subseteq \widehat{\mathbf{H}}_{X_0}; \qquad 
\hat{\boldsymbol{\mathfrak{U}}}_X^{+,e}:= \bigoplus_{\alpha \in \mathbf{Z}^+} \hat{\boldsymbol{\mathfrak{U}}}_X^{+,e} [\alpha] 
\subseteq \widehat{\mathbf{H}}_{X/\mathbb{F}_{q^e}}
\end{equation*}
\end{define}
\begin{prop} \label{prop:tr-eis-ct}
Over $K_0^{\oplus}\left(\mathsf{Q}^{\coh,\mathsf{W}}_{\alpha}\right)$, the functors $\eis^{\coh}$ and $\ct^{\coh}$ are compatible with trace of Frobenius. 
In particular, $\bux$ inherits Hall multiplication and comultiplication structure from $\widehat{\mathbf{H}}_{X_0}$.
\end{prop}
\begin{rmk}
The geometric Frobenius action on $\bcoh_{\alpha}$ also induces a categorical Frobenius trace on the category $\mathsf{Shv}\left(\bcoh_{\alpha}\right)$. 
One can take the categorical trace of Frobenius $$\operatorname{Tr}\left(\operatorname{Frob}, \mathsf{Q}^{\coh}_{\alpha}\right)$$ without passing to $\mathsf{Q}^{\coh, \mathsf{W}}_{\alpha}$.
This vector space contributes to compactly supported functions in $\bux[\alpha]$.
\end{rmk}

\subsubsection{The isomorphism}
We introduce the main Theorem of the section \ref{sect:cb}, the proof occupies the section \ref{sec:proof-sph} and the section \ref{sect:pf-ct-inj}. 
\begin{thm}\label{thm:sph-isom}
The inclusion $\bux \subseteq \widehat{\mathbf{H}}_{X_0}$ identifies $\bux$ with the subalgebra $\widehat{\mathbf{H}}^{\operatorname{sph}}_{X_0}$. 
For each $\alpha \in \mathbb{Z}^+$, we have
\begin{equation*}
	\bux [\alpha] = \widehat{\mathbf{H}}_{X_0}^{\operatorname{sph}}[\alpha]
\end{equation*}
Likewise, for any $e>1$, we have $\hat{\boldsymbol{\mathfrak{U}}}_X^{+,e} [\alpha] = \widehat{\mathbf{H}}_{X/\mathbb{F}_{q^e}}^{\operatorname{sph}}[\alpha]$.
\end{thm}
Based on Theorem \ref{thm:sph-isom}, we introduce: 
\begin{define}
We use the notation $\mathbf{B}_X:=\left\{\mathbf{b}_{\mathbf{P}}\right\}_{\mathbf{P} \in \mathsf{P}^{\coh, \mathsf{W}}}$ for the subset in $K_0^{\oplus}\left(\mathsf{Q}^{\coh, \mathsf{W}}\right)$ that is labelled by simple Eisenstein sheaves in $\mathsf{P}^{\coh, \mathsf{W}}$, 
we refer $\mathbf{B}_X$ as the set of \textbf{canonical bases} associated with $X$.
\end{define}
We will discuss in Section \ref{sect:quantum-bg} and \ref{sect:slope-subalg} about the reason calling $\mathbf{B}_X$ canonical bases. 
So far, for any $e\geqslant 1$, the trace of Frobenius (with $e$-th power) induces a map 
$\mathbf{B}_X \mapsto \left\{f_{\mathbf{P}}^e\right\}_{\mathbf{P} \in \mathsf{P}^{\coh}}$, 
where $f_{\mathbf{P}}^e$ is now a function in $\widehat{\mathbf{H}}_{X/\mathbb{F}_{q^e}}$: the Hall algebra associated with $X_0 \times_{\mathbb{F}_q} \mathbb{F}_{q^e}$.
Then Theorem \ref{thm:sph-isom} gives 
\begin{equation*}
\widehat{\mathbf{H}}_{X/\mathbb{F}_{q^e}}^{\operatorname{sph}} =
\widehat{\operatorname{span} \left\{f_{\mathbf{P}}^e\right\}_{\mathbf{P} \in \mathbf{B}_X}}
\end{equation*}

\subsection{Proof of Theorem \ref{thm:sph-isom}} \label{sec:proof-sph}
\subsubsection{Rank 0,1 cases}
Let $\alpha \in \mathbf{Z}^+$ with $\operatorname{rk}(\alpha) \leqslant 1$, then we have already isomorphism
$$\bux[\alpha]\cong \widehat{\mathbf{H}}_{X_0}^{\operatorname{sph}}[\alpha]$$ 

In fact, when $\alpha = (0,d)$ is the class of degree $d$ torsion sheaves, by Proposition \ref{prop:basis-sph-tor}, 
the finite dimensional vector space $\bux[(0,d)]$ is spanned by 
$\left\{f_{\mathbf{L}_{\lambda}}| \lambda \in \operatorname{Par}(d)\right\}$, which are linearly independent. 
Thus the dimension $\operatorname{dim} \left(\bux \left[(0,d)\right]\right)$ is the number of partitions $\left|\operatorname{Par}(d)\right|$.
On the other hand, for a point $x \in X_0$, the restriction of $\widehat{\mathbf{H}}_{X_0}^{\operatorname{sph}}[(0,d)]$ is the degree $d$ part in the classical Hall algebra of symmetric polynomials, 
which has dimension $\left|\operatorname{Par}(d)\right|$, this gives a lower bound of $\operatorname{dim} \left(\widehat{\mathbf{H}}_{X_0}^{\operatorname{sph}}[(0,d)]\right)$, 
and it suffices for our purpose, since we always have inclusion $\widehat{\mathbf{H}}_{X_0}^{\operatorname{sph}}[(0,d)] \subseteq \bux[(0,d)]$.

Next, for the case $\operatorname{rk}(\alpha)=1$, the isomorphism follows from the definition and the isomorphisms in rank $0$ cases.

\subsubsection{Higher rank induction} \label{sect:pf-rk-ind}
For higher ranks, it is clear that $\widehat{\mathbf{H}}_{X_0}^{\operatorname{sph}}[\alpha] \subseteq \bux[\alpha]$, we want to show the inclusion in the reverse way. 
We put induction hypothesis that the equivalence holds for lower ranks.

Let $j_{\underline{\beta}}: \mathbf{HN}\left(\underline{\beta}\right) \hookrightarrow \bcoh_{\alpha}$, 
denote 
$$f|_{\bcoh_{\alpha}^{\mathsf{vu}}}= \sum_{\underline{\beta} \text{ very unstable}} f|_{\mathbf{HN}(\underline{\beta})}
:= \sum_{\underline{\beta} \text{ very unstable}} (j_{\underline{\beta}})_! (j_{\underline{\beta}})^! (f)$$ 
Then we have for any $\alpha \in \mathbf{Z}^+$, the following holds:
\begin{prop} \label{prop:res-vu}
	Assume $f \in \bux[\alpha]$ (resp. $f \in \widehat{\mathbf{H}}_{X_0}^{\operatorname{sph}}[\alpha]$), then
	$f|_{\bcoh_{\alpha}^{\mathsf{vu}}} \in \bux[\alpha]$ (resp. $f|_{\bcoh_{\alpha}^{\mathsf{vu}}} \in \widehat{\mathbf{H}}_{X_0}^{\operatorname{sph}}[\alpha]$).
\end{prop}

\begin{proof}
Assume $\underline{\gamma}= \left(\gamma_1,...,\gamma_s\right)$ is very unstable type,
consider the HN-polygon $\operatorname{Pol}(\underline{\gamma})$ of $\underline{\gamma}$, there exists $i_0$ such that
\begin{equation*}
2\operatorname{Pol}(\underline{\gamma})(i_0) - \operatorname{Pol}(\underline{\gamma})(i_0-1) - \operatorname{Pol}(\underline{\gamma})(i_0+1) \geqslant 2g_X- 2
\end{equation*}
We have the following Lemma
\begin{lma} \label{lma:vu-split}
Consider a two-step partition of $\alpha$ given by $\left(\gamma^{\leqslant i_0}, \gamma^{> i_0}\right)$, where
$\gamma^{\leqslant i_0}=\sum_{j=1}^{i_0} \gamma_j, \gamma^{>i_0} = \sum_{k=i_0+1}^s \gamma_k$,
then for any $\mathcal{E} \in \mathbf{HN}\left(\underline{\gamma}\right)$, there is a split short exact sequence 
$0 \to \mathcal{E}' \to \mathcal{E} \to \mathcal{E}'' \to 0$
such that $\mathcal{E}' \in \bcoh_{\gamma^{\leqslant i_0}}, \mathcal{E}'' \in \bcoh_{\gamma^{> i_0}}$
and that $\mu_{\operatorname{min}}(\mathcal{E}') - \mu_{\operatorname{max}}(\mathcal{E}'') > 2g_X-2$. 
\end{lma}
\noindent Let $\mathbf{A}$ be $\bux[\alpha]$ or $\widehat{\mathbf{H}}_{X_0}^{\operatorname{sph}}[\alpha]$ accordingly and $\underline{\gamma}$ very unstable as in the Lemma \ref{lma:vu-split}, 
we abbreviate $\left(\gamma^{>i_0}, \gamma^{\leqslant i_0}\right)$ as $\underline{\widetilde{\gamma}}$, 
then the HN-type $\underline{\widetilde{\gamma}}^{\operatorname{op}}=\left(\gamma^{\leqslant i_0}, \gamma^{>i_0}\right)$ is again very unstable, with $\underline{\gamma} \preceq \underline{\widetilde{\gamma}}^{\operatorname{op}}$.
Moreover, we have the following Lemma that gives a bound for Eisenstein series:
\begin{lma} \label{lma:supp-eis-bound} \cite[Lemma 7.1]{schiffmann2006Canonical}
Let $\underline{\beta}=(\beta_1,...,\beta_m)$ be a tuple of HN-type, then for any $\mathcal{F} \in \bcoh_{\underline{\beta}}$, we have $$\mathsf{p}^{\coh}_{\underline{\beta}}\left(\mathsf{q}_{\underline{\beta}}^{\coh}\right)^{-1}(\mathcal{F})
\subseteq \bbigsqcup_{\underline{\gamma} \preceq \underline{\beta}} \bhn_{\underline{\gamma}}$$
as a consequence, 
for $\mathbf{Q} \in \mathsf{Q}^{\coh}_{\underline{\beta}}$, the support of Eisenstein series satisfies 
$$\operatorname{supp} \left(\eis^{\coh}_{\underline{\beta}}\left(\mathbf{Q}\right) \right)\subseteq \bbigsqcup_{\underline{\gamma} \preceq \underline{\beta}} \bhn_{\underline{\gamma}}$$
\end{lma}
\noindent Then combine Lemma \ref{lma:vu-split} and Lemma \ref{lma:supp-eis-bound}, we deduce that 
\begin{equation}
\eis^{\coh}_{\underline{\widetilde{\gamma}}} \circ \ct^{\coh}_{\underline{\widetilde{\gamma}}} \left(f\right) \in 
f|_{\mathbf{HN}\left(\underline{\widetilde{\gamma}}\right)} + \prod_{\underline{\beta} \prec \underline{\widetilde{\gamma}}} \operatorname{Funct} \left(\mathbf{HN}\left(\underline{\beta}\right)(\mathbb{F}_q), \mathbb{C}\right) 
\label{eq:ct-eis-vu}
\end{equation}
Since $\mathbf{A}$ is preserved by $\eis^{\coh}$ and $\ct^{\coh}$, then we know $\eis^{\coh}_{\underline{\widetilde{\gamma}}} \circ \ct^{\coh}_{\underline{\widetilde{\gamma}}} (f) \in \mathbf{A}$. 
We can pick a total order on $\operatorname{HN}(\alpha)^{\operatorname{vu}}$, the set of very unstable HN-types, 
such that it refines $\preceq$ and is isomorphic as a poset to $\left(-\mathbb{N}, <\right)$. 
We may thus write $\operatorname{HN}(\alpha)^{\operatorname{vu}}$ as $\left\{\underline{\alpha}_0, \underline{\alpha}_{-1}, ...\right\}$.
We will prove by induction that for any $f \in \mathbf{A}$ and any $l \in -\mathbb{N}$ there exists $f' \in \mathbf{A}$ such that  
we have $\operatorname{supp} \left(\left(f-f'\right)|_{\bcoh_{\alpha}^{\mathsf{vu}}}\right) \subseteq \bbigsqcup_{k \leqslant l} \mathbf{HN} \left(\underline{\alpha}_k\right)$.
Indeed, for a fixed $l$ that corresponds to $\underline{\gamma}$, 
we can construct $\underline{\widetilde{\gamma}}$ as above and take $f'$ to be $\eis^{\coh}_{\underline{\widetilde{\gamma}}} \circ \ct^{\coh}_{\underline{\widetilde{\gamma}}}(f)$ and 
\ref{eq:ct-eis-vu} gives the desired property.
\end{proof}

As a corollary of Proposition \ref{prop:res-vu}, we can write 
$$\bux[\alpha] = \left(\bux[\alpha] \cap \left\{f \in \bux[\alpha] \longmid \operatorname{supp}(f)|_{\bcoh_{\alpha}^{\mathsf{as}}}\right\}\right) 
\bigoplus \left\{f \in \widehat{\mathbf{H}}^{\operatorname{sph}}_{X_0}[\alpha] \longmid \operatorname{supp}(f) \subseteq \bcoh_{\alpha}^{\mathsf{vu}}\right\}$$
Indeed, for $f \in \bux[\alpha]$ such that $f|_{\bcoh_{\alpha}^{\mathsf{vu}}} \neq \emptyset$, by Proposition \ref{prop:res-vu}, 
we may replace $f$ by $f|_{\bcoh_{\alpha}^{\mathsf{vu}}} = \sum_{\underline{\gamma} \text{ very unstable}} f|_{\mathbf{HN}(\underline{\gamma})}$. 
Then for each $\underline{\gamma}$, 
$\eis^{\coh}_{\underline{\widetilde{\gamma}}} \circ \ct^{\coh}_{\underline{\widetilde{\gamma}}} \left(f|_{\mathbf{HN}(\underline{\gamma})}\right) \in \widehat{\mathbf{H}}_{X_0}^{\operatorname{sph}}[\alpha]$
by induction hypothesis on the rank, also 
$f|_{\mathbf{HN}(\underline{\gamma})} - \eis^{\coh}_{\underline{\widetilde{\gamma}}} \circ \ct^{\coh}_{\underline{\widetilde{\gamma}}} \left(f|_{\mathbf{HN}(\underline{\gamma})}\right) \in \widehat{\mathbf{H}}_{X_0}^{\operatorname{sph}}[\alpha]$
by induction on the very unstable HN-types. 
\subsubsection{Almost stable locus}
We write 
\begin{equation*}
\hat{\bsym{\mathfrak{U}}}_X^{+, \operatorname{as}}[\alpha]:= 
\bux[\alpha] \cap \left\{f \in \bux[\alpha] \longmid \operatorname{supp}(f)|_{\bcoh_{\alpha}^{\mathsf{as}}}\right\}; \quad 
\widehat{\mathbf{H}}_{X_0}^{\operatorname{sph},\operatorname{as}}[\alpha] = 
\left\{f \in \widetilde{\mathbf{H}}_{X_0}^{\operatorname{sph}}[\alpha] \longmid \operatorname{supp}(f)|_{\bcoh_{\alpha}^{\mathsf{as}}}\right\}.
\end{equation*}
As the stack $\bcoh_{\alpha}^{\mathsf{as}}$ is quasicompact, then it remains to show that there is an isomorphism between finite dimensional vector spaces 
$\hat{\bsym{\mathfrak{U}}}_X^{+, \operatorname{as}}[\alpha] \cong \widehat{\mathbf{H}}_{X_0}^{\operatorname{sph},\operatorname{as}}$. 

Also, $\hat{\bsym{\mathfrak{U}}}_X^{+, \operatorname{as}}[\alpha]$ admits a non-degenerate inner product inherit from $\bux[\alpha]$. 
To show the inclusion $\widehat{\mathbf{H}}_{X_0}^{\operatorname{sph},\operatorname{as}} \subseteq \buxas$ is indeed an isomorphism, 
it thus suffices to show for any $f \in \buxas[\alpha]$,
there exists $g \in \widehat{\mathbf{H}}_{X_0}^{\operatorname{sph},\operatorname{as}}$ such that the pairing
$\left<f, g\right>\neq 0$. 
For any $\mathbf{P} \in \mathsf{Q}^{\coh}_{\alpha}$ such that $\operatorname{supp}(\mathbf{P}) \bigcap \bhn_{\underline{\beta}} \neq \emptyset$ for some almost stable HN-type $\underline{\beta}$,
we want to construct $g$ such that $\left<f_{\mathbf{P}}, g\right>\neq 0$, it suffices to have:
\begin{prop} \label{prop:ct-cons}
	Let $\mathbf{P}_0 \in \mathsf{Q}_{\alpha}^{\coh, \mathsf{W}}$, write $\mathbf{P}:= \mathbf{P}_0 |_{\bcoh_{\alpha}^{\mathsf{as}}}$ its restriction to the almost stable locus. 
Write $f_{\mathbf{P}}$ the Frobenius trace of $\mathbf{P}$ and suppose it is nonzero, then 
there exists an almost stable HN-type $\underline{\beta} \in \operatorname{HN}(\alpha)$ such that $\ct^{\coh}_{\underline{\beta}} \left(f_{\mathbf{P}}\right) \neq 0$.
\end{prop}
Admitting the Proposition \ref{prop:ct-cons} and use induction hypothesis, 
we deduce that 
the function $\ct^{\coh}_{\underline{\beta}} \left(f_{\mathbf{P}}\right) \in \widehat{\mathbf{H}}_{X_0}^{\operatorname{sph}}\left[\underline{\beta}\right]$ and
there exists $g_0 \in \widehat{\mathbf{H}}_{X_0}^{\operatorname{sph}}\left[\underline{\beta}\right]$ such that the pairing 
$\left<g_0, \ct^{\coh}_{\underline{\beta}} \left(f_{\mathbf{P}}\right)\right> \neq 0$.
Take $g = \eis^{\coh}_{\underline{\beta}} \left(g_0\right)$, 
we have
\begin{equation*}
\left<f_{\mathbf{P}}, g\right> = 
\left<f_{\mathbf{P}}, \eis^{\coh}_{\underline{\beta}} \left(g_0\right)\right>
=\left<\ct^{\coh}_{\underline{\beta}} \left(f_{\mathbf{P}}\right), g_0\right> \neq 0
\end{equation*}
As the space $\widehat{\mathbf{H}}_{X_0}^{\operatorname{sph}}$ is stable under $\eis^{\coh}$, we know 
$g$ is also a function in $\widehat{\mathbf{H}}_{X_0}^{\operatorname{sph}}$. 
The image of $g$ in the quotient $\buxas[\alpha]$ is nonzero since $\underline{\beta}$ is taken to be almost stable. Thus we obtain the non-vanishing the pairing in $\buxas[\alpha]$, this completes the proof. 

\subsection{Proof of Proposition \ref{prop:ct-cons}} \label{sect:pf-ct-inj}
It remains to show Proposition \ref{prop:ct-cons}. 
The proof is divided into the following steps: 
\begin{enumerate}[label=(\alph*)]
	\item Show the injectivity of $\ct^{\coh}$ on $\buxas[\alpha]$ can be reduced to injectivity of $\ct^{\bun}$ on automorphic forms that generated by $\overline{\eis}$. 
	\item Show the injectivity of $\ct^{\bun}$ on the part that is generated by non-compactified Eisenstein series $\eis_!$.
	\item Compare $\overline{\eis}$ and $\eis_!$ generated parts. 
\end{enumerate}
\subsubsection{Step (a)} Let us assume $\operatorname{rk}(\alpha)=n >1$.
Let $\jmath_{\alpha}: \bbun_{\alpha} \hookrightarrow \bcoh_{\alpha}$.
For a partition $\alpha = \beta + \gamma$ with $\beta, \gamma \in \mathbb{Z}^{++}$, we deduce 
$\left(\jmath_{\beta} \times \jmath_{\gamma}\right)^* \ct^{\coh}_{\beta, \gamma} (\mathbf{F}) \cong \ct^{\bun} \left(\left(\jmath_{\alpha}\right)^* (\mathbf{F})\right)$. 
This implies on the function level, 
$$\ct^{\coh}_{\beta, \gamma}(f_{\mathbf{F}})|_{\bbun_{\beta} \times \bbun_{\gamma}} = \ct^{\coh}_{\beta, \gamma} \left(f_{\mathbf{F}}|_{\bbun_{\alpha}}\right)$$
Next, we consider the constant term with torsion. For a fixed $d \geqslant 0$ and $\mathbf{F} \in \mathsf{Q}^{\coh, \mathsf{W}}_{\alpha}$, 
consider 
$$T^{-1}_{d}(\mathbf{F}):= \left(\jmath_{\alpha-\tau d} \times \operatorname{Id}\right)^* \ct^{\coh}_{\alpha - \tau d, \tau d}\left(\mathbf{F}\right)$$
As a sheaf on $\bbun_{\alpha - \tau d} \times \bcoh_{\tau d}$, it belongs to the category that is generated by 
$\left(\jmath_{\alpha - \tau d}\right)^* \left(\mathbf{P}\right) \boxtimes \mathbf{Q}$, with $\mathbf{P} \in \mathsf{Q}^{\coh, \mathsf{W}}_{\alpha-\tau d}, \mathbf{Q} \in \mathsf{Q}^{\tor, \mathsf{W}}_{\tau d}$. 
We write the corresponding function on $\bbun_{\alpha-\tau d} \times \bcoh_{\tau d}$ of $T_d^{-1}(\mathbf{F})$ to be 
$$T_d^{-1}(f_{\mathbf{F}}):= \operatorname{Tr}\left(\operatorname{Frob}, T_d^{-1}(\mathbf{F})\right)
= \ct^{\coh}_{\alpha- \tau d, \tau d}(f_{\mathbf{F}})|_{\bbun_{\alpha -\tau d} \times \bcoh_{\tau d}} 
\in \widehat{\mathbf{H}}_{X_0}^{\bun}[\alpha-\tau d] \otimes
\widehat{\mathbf{H}}^{\tor}_{X_0}$$
We further denote $T_d^{-1}(f_{\mathbf{F}})$ as $\left(f_{\mathbf{F}}^{d, \bun}, f_{\mathbf{F}}^{d, \tor}\right)$. 
It is not hard to see $f_{\mathbf{F}}^{d, \tor} \in \widehat{\mathbf{H}}^{\operatorname{sph}, \tor}_{X_0}$.
If $\ct^{\bun}$ is injective, then the same induction argument as in \ref{sect:pf-rk-ind} on $\widehat{\mathbf{H}}^{\operatorname{sph},\bun}$ would yield that 
$f_{\mathbf{F}}^{d, \bun} \in \widehat{\mathbf{H}}_{X_0}^{\operatorname{sph},\bun}$. \\
Moreover, at the function level, we have 
\begin{equation*}
	f_{\mathbf{F}} =  \sum_{d \geqslant 0} f_{\mathbf{F}} |_{\bcoh_{\alpha}^{\operatorname{tor.deg}=d}}
\end{equation*}
To have $f_{\mathbf{F}} \in \widehat{\mathbf{H}}^{\operatorname{sph}}_{X_0}$, it is enough to have 
each summand $f_{\mathbf{F}} |_{\bcoh_{\alpha}^{\operatorname{tor.deg}=d}} \in \widehat{\mathbf{H}}^{\operatorname{sph}}_{X_0}$. 
We can verify that
\begin{equation*}
f_{\mathbf{F}} |_{\bcoh_{\alpha}^{\operatorname{tor.deg}=d}} = \eis^{\coh}_{\alpha-\tau d, \tau d} \left(T_d^{-1} (f_{\mathbf{F}})\right)|_{\bcoh_{\alpha}^{\operatorname{tor.deg}=d}} 
\end{equation*}
Since $\eis^{\coh}$ preserves $\widehat{\mathbf{H}}^{\operatorname{sph}}_{X_0}$ and we know 
$\left(f_{\mathbf{F}}^{d, \bun}, f_{\mathbf{F}}^{d, \tor}\right) \in \widehat{\mathbf{H}}^{\operatorname{sph}, \bun}_{X_0} \otimes \widehat{\mathbf{H}}^{\operatorname{sph}, \tor}_{X_0}$

\subsubsection{Step (b)} 
we notice that $$\buxas[\alpha] \subseteq \operatorname{Funct}_c \left(\bcoh_{\alpha}^{\mathsf{as}} (\mathbb{F}_q), \overline{\mathbb{Q}_{\ell}}\right)
\subseteq \operatorname{Funct}_c \left(\bcoh_{n} (\mathbb{F}_q), \overline{\mathbb{Q}_{\ell}}\right)$$ 
contains functions with compact support. 
For the complex $\mathbf{P}$ as in Proposition \ref{prop:ct-cons}, its Frobenius trace $f_{\mathbf{P}}$ lies in $\operatorname{Funct}_c \left(\bcoh_{n} (\mathbb{F}_q), \overline{\mathbb{Q}_{\ell}}\right)$.
Hence, we can reduce ourselves to compactly supported functions.
In that case, we can apply \textit{restricted geometric Langlands} and categorical trace of Frobenius.

Let $\lsr{G}$ be the prestack of $\check{G}$-local system over $X$, defined in \cite{arinkin2022stack}. For scheme $S$, 
\begin{equation*}
\lsr{G}(S) = \left<\text{right t-exact symmetric monoidal functors } \operatorname{Rep}(\check{G}) \to \mathsf{QCoh}(S) \otimes \mathsf{qLisse}(X)\right>
\end{equation*}
where $\mathsf{qLisse}(X)$ is the category of quasi-Lisse sheaves on $X$, namely whose objects have cohomologies being filtered colimit of lisse sheaves. 
The restricted version of geometric Langlands predicts there is an equivalence of categories
\begin{equation*}
\mathbb{L}_{G}^{\operatorname{restr}}: \mathsf{Shv}_{\mathsf{Nilp}} \left(\bbun_G\right) 
\stackrel{\cong}{\longrightarrow} \mathsf{IndCoh}_{\mathsf{Nilp}} \left(\lsr{G}\right) 
\end{equation*}
where on the left hand side $\mathsf{Shv}_{\mathsf{Nilp}} \left(\bbun_G\right)$ is subcategory of $\mathsf{Shv}\left(\bbun_G\right)$ whose objects are constructible sheaves with singular support contained in global nilpotent cone $\mathsf{Nilp} = \mathbf{Maps}(X, \frac{\mathcal{N}}{G})$. 
The equivalence should be compatible with Eisenstein series and constant term functors on both sides. 
Also, as a consequence of the equivalence, the categorical trace (see Section \ref{sect:cat-tr}) of two sides should match
\begin{equation*}
\operatorname{Tr}\left(\operatorname{Frob}, \mathsf{Shv}_{\mathsf{Nilp}} \left(\bbun_G\right)\right) \cong 
\operatorname{Tr}\left(\operatorname{Frob}, \mathsf{IndCoh}_{\mathsf{Nilp}} \left(\lsr{G}\right) \right)
\end{equation*}
The following results have been established in a series works on the restricted Langlands correspondence:
\begin{thm} \label{thm:glc-restr}
(1) \cite{gaitsgory2025Geometric} The restricted geometric Langlands holds for $G=\check{G} = \mathrm{GL}_n, \forall n \geqslant 1$. \\
(2) \cite{arinkin2022Automorphica}
The categorical trace of Frobenius on restricted local systems is given by
$$\operatorname{Tr}\left(\operatorname{Frob}, \mathsf{IndCoh}_{\mathsf{Nilp}} \left(\lsr{G}\right) \right) \cong \operatorname{Tr}\left(\operatorname{Frob}, \mathsf{IndCoh} \left(\lsr{G}\right) \right) = \Gamma \left(\lsa{G}, \omega_{\lsa{G}}\right)$$
on the another side, the trace of Frobenius reads as 
\begin{equation*}
\operatorname{Tr} \left(\operatorname{Frob}, \mathsf{Shv}_{\mathsf{Nilp}} \left(\bbun_G\right)\right) \cong \operatorname{Funct}_c \left(\bbun_G (\mathbb{F}_q), \overline{\mathbb{Q}_{\ell}}\right)
\end{equation*}
\end{thm}
It is known in \cite{arinkin2022stack} that $\lsr{G}$ is an algebraic stack
whose irreducible components are labelled by semisimple $\check{G}$-local systems. 
The Frobenius action on $\mathsf{qLisse}(X)$ gives rise to Frobenius action on the stack $\lsr{G}$, 
here $\lsa{G}$ in the Theorem is defined to be the stack of Frobenius fixed points of $\lsr{G}$. 

Our function $f_{\mathbf{P}^{\bun}}$ now lies in $\operatorname{Funct}_c \left(\bbun_G (\mathbb{F}_q), \overline{\mathbb{Q}_{\ell}}\right)$, we calculate its constant term by passing to local system side. 
For this purpose, we concentrate the component corresponds to trivial local system:\\
Let $\lsro{G} \subseteq \lsr{G}$ be the irreducible component that corresponds to the trivial local system, 
according to \cite[Proposition 3.7.2]{arinkin2022stack}, its field-valued points are $\check{G}$-local systems whose semi-simplification is the trivial $\check{G}$-local system.  
On the other hand, let $\mathsf{Shv}\left(\bbun_n\right)_{\operatorname{ps}} \subseteq \mathsf{Shv}\left(\bbun_n\right)$ be the category generated by 
$\eis_! \left(\mathbf{1}_{\underline{\alpha}}\right)$ under colimits, 
for $\underline{\alpha} = (\alpha_1,...,\alpha_n)$ with $\operatorname{rk}(\alpha_i)=1$.
As a consequence of class field theory or as a special case of Theorem \ref{thm:glc-restr}, we have the following equivalence: 
\begin{equation*}
\mathsf{Shv}\left(\bbun_{T}\right)_{\operatorname{ps}} \stackrel{\cong}{\longrightarrow} \mathsf{QCoh} \left(\lsro{T}\right)
\end{equation*}
for torus $T$ of any rank. In particular, $\mathsf{Shv}\left(\bbun_T\right)_{\operatorname{ps}} \subseteq \mathsf{qLisse}\left(\bbun_T\right) \cong \mathsf{Shv}_{\mathsf{Nilp}} \left(\bbun_T\right)$. 
Combining with the following Eisenstein compatibility:
\begin{equation}
\begin{tikzcd}
	{\mathsf{qLisse} \left(\bbun_{T} \right)} && {\mathsf{Shv}_{\mathsf{Nilp}} \left(\bbun_{G} \right)} \\
	{\mathsf{QCoh} \left(\lsr{G} \right)} && {\mathsf{IndCoh}_{\mathsf{Nilp}} \left(\lsr{G} \right)}
	\arrow["{\eis_{T,!}}", from=1-1, to=1-3]
	\arrow[from=1-1, to=2-1]
	\arrow[from=1-3, to=2-3]
	\arrow["{\eis^{\operatorname{spec}}_{\check{T}}}", from=2-1, to=2-3]
\end{tikzcd}
\end{equation}
We deduce an equivalence $\mathsf{Shv} \left(\bbun_n\right)_{\operatorname{ps}} \cong \mathsf{IndCoh}_{\mathsf{Nilp}} \left(\lsro{G}\right), \check{G}=\mathrm{GL}_n$, 
since the right hand side $\mathsf{IndCoh}_{\mathsf{Nilp}} \left(\lsro{G}\right)$ is generated under colimits by image of $\eis^{\operatorname{spec}}_{\check{T}}$ over 
$\mathsf{QCoh}\left(\lsro{T}\right)$. \\
The category $\mathsf{Shv}\left(\bbun_G\right)_{\operatorname{ps}}$ is orthogonal to the \textit{cuspidal} part:
we write $\mathsf{Shv}\left(\bbun_G\right)_{\operatorname{cusp}}$ the subcategory of $\mathsf{Shv}_{\mathsf{Nilp}} \left(\bbun_G\right)$ that contains objects $\mathbf{F}$ such that 
$\ct_P (\mathbf{F}) = 0$ for any proper parabolic $P$. We can see that
\begin{prop} \label{prop:ps-cusp-bun}
The intersection $\mathsf{Shv}\left(\bbun_n\right)_{\operatorname{ps}} \bigcap \mathsf{Shv} \left(\bbun_n\right)_{\operatorname{cusp}}$ is trivial.  
\end{prop}
\begin{proof}
In fact, under the restricted Langlands correspondence, we have 
$$\mathbb{L}_{\mathrm{GL}_n}^{\operatorname{restr}}: \mathsf{Shv} \left(\bbun_n\right)_{\operatorname{cusp}}
\stackrel{\cong}{\longrightarrow} \mathsf{QCoh} \left(\mathbf{LocSys}_{n}^{\operatorname{restr,irred}}\right)$$
By definition, the intersection $\mathbf{LocSys}_{n}^{\operatorname{restr,irred}} \bigcap \mathbf{LocSys}_{n}^{\operatorname{restr}, \circ}$ is trivial. 
\end{proof}
This result implies that restricted to $\mathsf{Shv}(\bbun_G)_{\operatorname{ps}}$, 
the functor $\ct^{\bun}:= \prod_{P} \ct_P$ is conservative.
At the level of functions, we have the following result due to L. Lafforgue and reformulated in \cite{arinkin2022stack}: 
Let $\operatorname{Funct}_c \left(\bbun_{n}\right)_{\operatorname{ps}}$ be the image of 
$$\operatorname{Tr}\left(\operatorname{Frob}, \mathsf{Shv}(\bbun_{G})_{\operatorname{ps}}\right)
\longrightarrow \operatorname{Funct}_c \left(\bbun_G(\mathbb{F}_q), \overline{\mathbb{Q}_{\ell}}\right)$$
induced by $\mathsf{Shv}(\bbun_{G})_{\operatorname{ps}} \subseteq \mathsf{Shv}_{\mathsf{Nilp}} \left(\bbun_G\right)$, 
then we have 
\begin{prop}
The space $\operatorname{Funct}_c \left(\bbun_{n}\right)_{\operatorname{ps}}$ has trivial intersection with 
$\operatorname{Funct}_c \left(\bbun_{n}\right)_{\operatorname{cusp}}$ for $n>1$.
\end{prop}
\begin{proof}
	Assume $f$ is a cuspidal form, then in \cite{lafforgue2002Chtoucas}, Lafforgue shows that one can associate $f$ with an irreducible Galois representation $\rho_f: \pi_1^{\operatorname{et}}\left(X_0, x\right) \to \mathrm{GL}(V)$ of dimension $n$.
	On the other hand, if $f$ is also in $\operatorname{Funct}_c(\bbun_n)_{\operatorname{ps}}$,
	then we know $\rho_{f} |_{\pi_1^{\operatorname{et}}\left(X,x\right)}$ has a trivial semi-simplification,
	which implies $V^{\pi_1^{\operatorname{et}}(X,x)}$ is non-empty. 
	Since $\rho_f$ is supposed to be irreducible, then the non-emptiness forces $V \cong V^{\pi_1^{\operatorname{et}}(X,x)}$
	and thus $\rho_f$ factors through $\operatorname{Gal}\left(\overline{\mathbb{F}}_q/\mathbb{F}_q\right) \cong \pi_1^{\operatorname{et}}\left(X_0,x\right)/\pi_1^{\operatorname{et}}\left(X,x\right)$, 
	which must be one-dimensional, a contradiction.
\end{proof}

\subsubsection{Step (c)}
It remains to compare $\mathsf{Q}^{\bun, \mathsf{W}}_n$ with $\mathsf{Shv}\left(\bbun_n\right)_{\operatorname{ps}}$ for $n \geqslant 2$. 
First, the singular support of constant sheaf $\mathbf{1}_{\underline{\alpha}}$ is just the zero section and the functor $\eis^{\coh}$ preserves nilpotent singular support. 
Thus we have $\mathsf{Q}^{\coh, \mathsf{W}}_n \subseteq \mathsf{Shv}_{\mathsf{Nilp}} \left(\bcoh_{n}\right)$ and the $*$-restriction of $\mathsf{Q}_n^{\coh, \mathsf{W}}$ to $\bbun_n$ satisfies:  
\begin{equation*}
\mathsf{Q}^{\coh, \mathsf{W}}_n \otimes_{\mathsf{Shv}\left(\bcoh_{n}\right)} \mathsf{Shv}\left(\bbun_n\right) \subseteq \mathsf{Shv}_{\mathsf{Nilp}} \left(\bbun_n\right)
\end{equation*}
Due to Theorem \ref{thm:coh-bun-tor}, the left hand side category is nothing but $\mathsf{Q}^{\bun}_n$. We obtain following diagram: 
\begin{equation}
\begin{tikzcd}
	{\mathsf{Q}_1^{\bun, \mathsf{W}} \times ... \times \mathsf{Q}_1^{\bun, \mathsf{W}}} && {\mathsf{Q}_n^{\bun, \mathsf{W}}} \\
	{\mathsf{Shv} \left(\bbun_{T} \right)_{\operatorname{ps}}} && {\mathsf{Shv}_{\mathsf{Nilp}} \left(\bbun_{n} \right)}
	\arrow["{\overline{\eis}}", from=1-1, to=1-3]
	\arrow[hook', from=1-1, to=2-1]
	\arrow[hook', from=1-3, to=2-3]
	\arrow["{\overline{\eis}}", from=2-1, to=2-3]
\end{tikzcd}
\end{equation}
We claim that one can replace $\mathsf{Shv}_{\mathsf{Nilp}} \left(\bbun_n\right)$ in the above diagram with $\mathsf{Shv}\left(\bbun_n\right)_{\operatorname{ps}}$. 
It suffices to show that the category generated under colimits by $\overline{\eis} \left(\mathbf{1}_{\underline{\alpha}}\right)$ is included in the category generated by $\eis_! \left(\mathbf{1}_{\underline{\alpha}}\right)$.
Via the open embedding $\bbun_B \hookrightarrow \overline{\bbun}_B$, we can extend the parabolic induction diagram into the following: 
\begin{equation*}
\begin{tikzcd}
	{\bbun_B} && {\overline{\bbun}_B} && \\
	{\bbun_T} &&&& {\bbun_G}
	\arrow["{\overline{\jmath}}", hook, from=1-1, to=1-3]
	\arrow["{\overline{\mathsf{p}}}", from=1-3, to=2-1]
	\arrow["{\overline{\mathsf{q}}}"', from=1-3, to=2-5]
\end{tikzcd}
\end{equation*}
such that $\mathsf{p}_B= \overline{\mathsf{p}} \circ \overline{\jmath}$ and $\mathsf{q}_B= \overline{\mathsf{q}} \circ \overline{\jmath}$.
To compare $\eis_!$ and $\overline{\eis}$, we need the following result
\begin{thm}
The complex $\overline{\jmath}_! \left(\mathbf{IC}_{\bbun_B}\right)$ and $\mathbf{IC}_{\widetilde{\bbun}_B}$ are universal locally acyclic.
\end{thm}
As a consequence of the above Theorem, we can write $\eis_! \left(\mathcal{F}\right)$ as $\overline{\mathsf{q}}_! \left((\overline{\mathsf{p}})^!(\mathcal{F}) \overset{!}{\otimes} 
\overline{\jmath}_! \left(\mathbf{IC}_{\bbun_B}\right) \right)$ and $\overline{\eis}(\mathcal{F})$ as 
$\overline{\mathsf{q}}_! \left((\overline{\mathsf{p}})^!(\mathcal{F}) \overset{!}{\otimes} 
\mathbf{IC}_{\widetilde{\bbun}_B}\right)$. 
There is a natural transformation 
$\eis_! \longrightarrow \overline{\eis}$ induced by 
$$\overline{\jmath}_! \left(\mathbf{IC}_{\bbun_B}\right) \to \mathbf{IC}_{\widetilde{\bbun}_B}$$
To compare $\eis_!\left(\mathbf{1}_{\underline{\alpha}}\right)$ and $\overline{\eis}\left(\mathbf{1}_{\underline{\alpha}}\right)$, we first consider a stratification of $\overline{\bbun}_B$:

Denote by $\check{\Lambda}_G$ the coweight lattice of $G$ and $\check{\Lambda}_G^{\operatorname{pos}}$ the positive coweights. Let $\check{\alpha}_{\mathfrak{i}}$ be the coroot where $\mathfrak{i} \in \mathcal{I}_G$ corresponds to vertices of Dynkin diagram. 
For $\check{\lambda} \in \gcow$, which can be written as $\sum_{\mathfrak{i} \in \mathcal{I}_G} n_{\mathfrak{i}} \check{\alpha}_{\mathfrak{i}}$, 
we can associate it with $X^{\check{\lambda}} = \prod_{\mathfrak{i} \in \mathcal{I}_G} X^{(n_{\mathfrak{i}})}$. 
In \cite[Proposition 1.2.7]{braverman2002Geometric}, the authors describe a locally closed embedding 
$$\iota_{\check{\lambda}}: X^{\check{\lambda}} \times \bbun_B \hookrightarrow \overline{\bbun}_B$$
given by
$\left(\prod_{\mathfrak{i}} \underline{x}_{\mathfrak{i}}, \mathcal{F}_G, \mathcal{F}_T, \kappa \right)
\mapsto \left(\mathcal{F}_G, \mathcal{F}_T', \kappa'\right)$.
More concretely, let $\mathcal{V}^{\theta}_{\mathcal{F}_G}$ (resp. $\mathcal{L}^{\theta}_{\mathcal{F}_G}$) be the associated vector bundle (resp. line bundle) of character $\theta$, then 
$\mathcal{F}_T', \kappa'$ in the image of embedding are
\begin{equation*}
\mathcal{F}_T' = \mathcal{F}_T \left(\sum_{\mathfrak{i}} - \check{\alpha}_{\mathfrak{i}} \cdot \underline{x}_{\mathfrak{i}}\right); \quad 
\kappa^{\prime, \theta}: \mathcal{L}^{\theta}_{\mathcal{F}_T'}
= \mathcal{L}^{\theta}_{\mathcal{F}_T} \left(-\sum_{\mathfrak{i}} \left<\check{\alpha}_{\mathfrak{i}}, \theta\right> \cdot \underline{x}_{\mathfrak{i}}\right)
\to \mathcal{L}^{\theta}_{\mathcal{F}_T} \xrightarrow{\kappa^{\theta}} \mathcal{V}^{\theta}_{\mathcal{F}_G}
\end{equation*}
Denote $\overline{\bbun}_{B}^{\check{\lambda}}$ the image of $\jmath_{\check{\lambda}}$, 
then $\overline{\bbun}_B$ is stratified by $\gcow$ such that $\overline{\bbun}_B^{\leqslant \check{\lambda}} = \bigcup_{\check{\theta} \leqslant \check{\lambda}}
\overline{\bbun}_B^{\check{\theta}}$ is an open substack. 
We denote $\operatorname{Ran}\left(X, \check{\Lambda}_G^{\operatorname{pos}}\right):=\operatorname{colim}_{\check{\lambda} \in \gcow} X^{\check{\lambda}}$ the $\check{\Lambda}_G^{\operatorname{pos}}$-colored Ran space of $X$. 
It carries a structure of addition, given by $\operatorname{add}_{\check{\lambda}_1, \check{\lambda}_2}: X^{\check{\lambda}_1} \times X^{\check{\lambda}_2} \to X^{\check{\lambda}_1 + \check{\lambda}_2}$, whose associated $*$-pushforward endows 
the category $\mathsf{Shv} \left(\operatorname{Ran}\left(X, \check{\Lambda}_G^{\operatorname{pos}}\right)\right)$ a monoidal structure $\star$:
for $\mathcal{F}_1, \mathcal{F}_2 \in \mathsf{Shv} \left(\operatorname{Ran}\left(X, \check{\Lambda}_G^{\operatorname{pos}}\right)\right)$ represented by $\left(\mathcal{F}_i^{\check{\lambda}} \in \mathsf{Shv} \left(X^{\check{\lambda}}\right)\right)_{\gcow}$ respectively, 
we set 
$$\mathcal{F}_1 \star \mathcal{F}_2 = \left(\bigoplus_{\check{\lambda}_1 + \check{\lambda}_2 = \check{\lambda}} (\operatorname{add}_{\check{\lambda}_1, \check{\lambda}_2})_* \left(\mathcal{F}_1^{\check{\lambda}_1} \boxtimes \mathcal{F}_2^{\check{\lambda}_2}\right)\right)$$
Then $\mathsf{Shv} \left(\operatorname{Ran}\left(X, \check{\Lambda}_G^{\operatorname{pos}}\right)\right)$ acts on $\mathsf{Shv} \left(\bbun_T\right)$ by $\mathsf{Shv} \left(\operatorname{Ran}\left(X, \check{\Lambda}_G^{\operatorname{pos}}\right)\right) \otimes 
\mathsf{Shv} \left(\bbun_T\right) \to \mathsf{Shv} \left(\bbun_T\right)$:
\begin{equation*}
\begin{aligned}
\left(\mathcal{F}=\left(\mathcal{F}^{\check{\lambda}}\right), \mathcal{S}\right) \mapsto
\mathcal{F} \star \mathcal{S}:= \bigoplus_{\check{\lambda}}
(\operatorname{pr}_{\bbun_T})_* \left(\operatorname{pr}_{X^{\check{\lambda}}}^! (\mathcal{F}^{\check{\lambda}}) \overset{!}{\otimes} \operatorname{mult}_{\check{\lambda}}^! (\mathcal{S})\right)
\end{aligned}
\end{equation*}
where $\operatorname{mult}_{\check{\lambda}}$ is the composition $X^{\check{\lambda}} \times \bbun_T \xrightarrow{\operatorname{AJ}^{\check{\lambda}} \times \operatorname{Id}} \bbun_T \times \bbun_T \xrightarrow{\operatorname{mult}} \bbun_T$ and $\operatorname{pr}_{X^{\check{\lambda}}}, \operatorname{pr}_{\bbun_T}$ are projections from $X^{\check{\lambda}} \times \bbun_T$.
And the action on $\mathsf{Shv} \left(\overline{\bbun}_B\right)$ is given by: 
\begin{equation*}
\begin{aligned}
\left(\mathcal{F}=\left(\mathcal{F}^{\check{\lambda}}\right), \mathcal{S}\right) \mapsto \mathcal{F} \star \mathcal{S}:=
\bigoplus_{\check{\lambda}} \overline{\iota}^{\check{\lambda}}_* \left(\mathcal{F}^{\check{\lambda}} \boxtimes \mathcal{S}\right)
\end{aligned}
\end{equation*}
where $\overline{\iota}^{\check{\lambda}}$ is the map $X^{\check{\lambda}} \times \overline{\bbun}_B \to \overline{\bbun}_B$ such that its composition with the inclusion $X^{\check{\lambda}} \times \bbun_B \hookrightarrow X^{\check{\lambda}} \times \overline{\bbun}_B$ is the strata $\iota^{\check{\lambda}}: X^{\check{\lambda}} \times \bbun_B \hookrightarrow \overline{\bbun}_B$. \\
We consider a commutative algebra object in $\mathsf{Shv} \left(\operatorname{Ran}\left(X, \check{\Lambda}_G^{\operatorname{pos}}\right)\right)$, constructed in \cite{gaitsgoryWHATa}: 
consider $\mathsf{Shv}(X)^{\check{\Lambda}^{\operatorname{pos}}}$ the category of $\gcow$-graded objects in $\mathsf{Shv}(X)$, the collection of $\Delta_*^{\check{\lambda}}$ along $\Delta^{\check{\lambda}}: X \mapsto X^{\check{\lambda}}$ gives a functor 
$\Delta_*^{\operatorname{Ran}}: \mathsf{Shv}(X)^{\check{\Lambda}^{\operatorname{pos}}} \to \mathsf{Shv} \left(\operatorname{Ran}\left(X, \check{\Lambda}_G^{\operatorname{pos}}\right)\right)$, 
which sends Lie co-algebra objects to Lie co-algebra objects (with respect to $\star$). 
Denote by $\check{\mathfrak{n}}^-_X = \check{\mathfrak{n}}^- \otimes \overline{\mathbb{Q}_{\ell}}_X$ be $\check{\Lambda}^{\operatorname{neg}}$-graded Lie $*$-algebra in $\mathsf{Shv}(X)$,
where $\check{\mathfrak{n}}^-$ is the Lie algebra of unipotent of dual group. The Verdier dual $\mathbb{D} \left(\check{\mathfrak{n}}^-_X\right) \cong (\check{\mathfrak{n}}^-)^{\vee} \otimes \overline{\mathbb{Q}_{\ell}}[2]$ is a Lie co-algebra. 
Take $\Omega \left(\check{\mathfrak{n}}_X^-\right)$ to be the associated Chevalley complex (or Koszul dual) of $\Delta_*^{\operatorname{Ran}} \left(\mathbb{D} \left(\check{\mathfrak{n}}^-_X\right)\right)$, this is a commutative factorization algebra in $\mathsf{Shv} \left(\operatorname{Ran}\left(X, \check{\Lambda}_G^{\operatorname{pos}}\right)\right)$. 
According to previous discussion on the strata, the sheaf $\overline{\jmath}_! \left(\mathbf{IC}_{\bbun_B}\right)$ is naturally $\Omega \left(\check{\mathfrak{n}}_X^-\right)$-module. We have: 

\begin{thm} \label{thm:bar-reso-ic}
The complex $\mathbf{IC}_{\widetilde{\bbun}_B}$ is Bar resolution to $\widetilde{\jmath}_! \left(\mathbf{IC}_{\bbun_B}\right)$.
Stratumwise, for each $\check{\lambda} \in \gcow$, we have following isomorphism in Grothendieck group 
\begin{equation*}
\left[\overline{\jmath}_! \left(\mathbf{IC}_{\bbun_B^{\check{\lambda}}}\right)\right] = \sum_{\check{\theta} \in \gcow} \left[\Omega \left(\check{\mathfrak{n}}_X^-\right)^{\check{\theta}} \star \mathbf{IC}_{\overline{\bbun}_B^{\check{\theta}+ \check{\lambda}}}\right] \in K_0 \left(\overline{\bbun}_B \right)
\end{equation*}
\end{thm} 
\noindent Now for $\mathcal{S} \in \mathsf{Shv} \left(\operatorname{Ran}\left(X, \check{\Lambda}_G^{\operatorname{pos}}\right)\right)$, its actions on $\mathsf{Shv} \left(\bbun_T\right)$ and $\mathsf{Shv} \left(\overline{\bbun}_B\right)$ are compatible in the following way: 
for $\left(\mathcal{F}_1, \mathcal{F}_2\right) \in \mathsf{Shv} \left(\bbun_T\right) \otimes \mathsf{Shv} \left(\overline{\bbun}_B\right)$, we have
\begin{equation*}
\overline{\mathsf{p}}_! \left(\overline{\mathsf{q}}^! \left(\mathcal{S} \star \mathcal{F}_1\right) \overset{!}{\otimes} \mathcal{F}_2 \right) \cong 
\overline{\mathsf{p}}_! \left(\overline{\mathsf{q}}^! \left(\mathcal{F}_1\right) \overset{!}{\otimes} \left(\mathcal{S} \star \mathcal{F}_2 \right)\right)
\end{equation*}
Combine with Theorem \ref{thm:bar-reso-ic}, we get the desired comparison result between $\eis_!$ and $\overline{\eis}$ generated cateogries, namely 
\begin{equation*}
\mathsf{Q}^{\bun, \mathsf{W}}_n \subseteq \mathsf{Shv}\left(\bbun_n\right)_{\operatorname{ps}}
\end{equation*}
\subsection{Quantum groups associated with curves and Canonical bases} \label{sect:quantum-bg}
\subsubsection{Quantum loop algebras associated with curves}
In this section, we investigate the (trace of) Lusztig sheaves as bases of the spherical Hall algebras and the relation with quantum loop algebras. 

When the genus $g_{X} \leqslant 1$, the quantum algebra structure is known for $\widehat{\mathbf{H}}_{X_0}^{\operatorname{sph}}$. 
\begin{thm}
(i) \cite{kapranov1996Eisenstein} When $g_X=0$ i.e. $X_0 = \mathbb{P}^1_{\mathbb{F}_q}$, put $v=q^{-\frac{1}{2}}$ and $[k]_v = \frac{v^k - v^{-k}}{v - v^{-1}}$.  
Write $E_n:= [\mathcal{O}(n)] \in \widehat{\mathbf{H}}_{\mathbb{P}^1}$ and $H_k \in \widehat{\mathbf{H}}_{\mathbb{P}^1}$ which satisfies the following generating relation: 
\begin{equation*}
1 + \sum_{d \geqslant 1} \mathbf{1}_{\tau d} z^d = \operatorname{exp} \left(\sum_{d\geqslant 1} \frac{H_d}{[d]_v} z^d\right)
\end{equation*}
Then there is an isomorphism between $\widehat{\mathbf{H}}^{\operatorname{sph}}_{\mathbb{P}^1}$ and $\mathbf{U}_v^+ \left(\hat{\mathfrak{sl}}_2\right)$, the positive half of quantum loop $\mathfrak{sl}_2$, such that $E_n$ and $H_k$ correspond to root and Cartan generators respectively. \\
(ii) When $g_X=1$, i.e. $X_0 = E$ is an elliptic curve with Weil number $\sigma, \bar{\sigma}$ there is an isomorphism between $\widehat{\mathbf{H}}^{\operatorname{sph}}_{E}$ and the (positive half of) quantum toroidal algebra of $\mathfrak{gl}_1$: 
\begin{equation*}
\widehat{\mathbf{H}}_{E}^{\operatorname{sph}} \cong \ddot{\mathbf{U}}_{\sigma, \bar{\sigma}, \sigma'}^+ \left(\mathfrak{gl}_1\right); \quad \sigma \bar{\sigma} \sigma' =1
\end{equation*}
\end{thm}

We also consider the space of principal series automorphic forms $$\widehat{\mathbf{H}}^{\operatorname{sph},\bun}_{X_0} \subseteq \widehat{\mathbf{H}}_{X_0}^{\operatorname{sph}}$$
We fix isomorphism $\mathbb{C} \cong \overline{\mathbb{Q}_{\ell}}$, let $\sigma_1, \bar{\sigma}_1,...,\sigma_g, \bar{\sigma}_g$ be the Weil numbers of $X_0$. Set 
\begin{equation*}
	h_{X_0}(z):= z^{g_X-1} \frac{1-qz}{1-z^{-1}} 
	\prod_{i=1}^g \left(1- \sigma_i z^{-1}\right) \left(1-\bar{\sigma}_i z^{-1}\right)
\end{equation*}
Let $\mathbb{C}(x_1,...,x_r)^{\mathfrak{S}_r}$ be the space of symmetric rational functions in $r$-variables. 
Put $\mathbf{A}_{X_0,r}$ to be the image of the following map 
\begin{equation*}
	\Psi_{r}: \mathbb{C} \left[x_1^{\pm 1},...,x_r^{\pm 1}\right] \longrightarrow \mathbb{C}(x_1,...,x_r)^{\mathfrak{S}_r}; \quad 
	P(x_1,...,x_r) \mapsto \operatorname{Sym}_r \left(\prod_{i<j} h_{X_0} \left(\frac{x_i}{x_j} \right)P(x_1,...,x_r)\right)
\end{equation*}
Define the \textit{Shuffle product} in the graded vector space 
$\mathbf{A}_{X_0}:= \mathbb{C}1 \oplus \bigoplus_{r\geqslant 1} \mathbf{A}_{X_0, r}$
to be
\begin{equation*}
	P_1(x_1,...,x_r) \star P_2(x_1,...,x_s) = \sum_{w \in \mathfrak{S}_{r+s}\big/\mathfrak{S}_r \times \mathfrak{S}_s} 
	w \cdot \left(\prod_{\substack{1 \leqslant i \leqslant r\\ r+1 \leqslant j \leqslant r+s}} h_{X_0}\left(\frac{x_i}{x_j}\right)P_1(x_1,...,x_r) P_2(x_{r+1},...,x_{r+s})\right)
\end{equation*}
This endows $\left(\mathbf{A}_{X_0}, \star\right)$ an associative algebra structure. 
Likewise, for $X\big/\mathbb{F}_{q^e}:=X_0 \times_{\mathbb{F}_q} \mathbb{F}_{q^e}$, by
changing $\left(q, \sigma_1, ..., \bar{\sigma}_g\right)$ to $\left(q^e, \sigma_1^e, ..., \bar{\sigma}_g^e\right)$, 
one can construct an associative algebra $\left(\mathbf{A}_{X/\mathbb{F}_{q^e}}, \star\right)$.
Moreover, the main Theorem in \cite{schiffmann2012Hall} shows  
\begin{thm} \cite[Theorem 1]{schiffmann2012Hall}
For any prime number $q$ and smooth projective curve $X_0$ over $\mathbb{F}_q$, there is an isomorphism of algebras
\begin{equation}
\Upsilon_{X_0}: \widehat{\mathbf{H}}_{X_0}^{\operatorname{sph},\bun} \stackrel{\cong}{\longrightarrow} \mathbf{A}_{X_0}; \quad 
\mathbf{1}_{(1,l)} \mapsto x_1^l
\label{eq:hall-shuf}
\end{equation}
\end{thm}
\begin{rmk}
The algebra $\widehat{\mathbf{H}}_{X_0}^{\operatorname{sph},\bun}$ as well as $\mathbf{A}_{X_0}$ has a quantum group nature.
Let $\overrightarrow{Q}_{g_X}^{\operatorname{Jor}}$ be the quiver with one vertex and $g_X$-loops.
It is shown in \cite[Theorem 1.7]{negut2025Shuffle} (see also \cite{negut2023Shuffleb}) that when $X_0$ is taken to be a \textit{generic curve}, namely when its Weil numbers are distinct,
the bundle part of spherical Hall algebra $\widehat{\mathbf{H}}_{X_0}^{\operatorname{sph}, \bun}$ is isomorphic to $\mathbf{U}^+_{\underline{\sigma}} \left(L\boldsymbol{\mathfrak{g}}_{\overrightarrow{Q}^{\operatorname{Jor}}_{g_X}}\right)$, 
the positive half of quantized enveloping algebra of the loop Borcherds-Bozec algebra associated with $\overrightarrow{Q}_{g_X}^{\operatorname{Jor}}$, specified at $\underline{\sigma}$, Weil numbers of $X_0$.
\end{rmk}
We have the following results of Schiffmann \cite{schiffmann2006Canonical} \cite{schiffmann2012Halla} concerning the set $\mathbf{B}_X$ as canonical basis for the case genus $0$ and $1$. 
\begin{thm} \label{thm:cb-0-1}
(i)  the set $\left\{f_{\mathbf{P}}\right\}_{\mathbf{P} \in \mathbf{B}_X}$ gives the canonical bases for the quantum loop algebra $\mathbf{U}_v^+\left(\hat{\mathfrak{sl}}_2\right)$, $v=q^{-\frac{1}{2}}$. \\
(ii) When $g_X=1$, there is \textit{universal elliptic Hall algebra} $\bsym{\mathcal{E}}_{R}^+$, where $\mathcal{R}= \mathbb{C}\left[\sigma^{\pm \frac{1}{2}}, \sigma^{'\pm \frac{1}{2}}\right]$.
For each elliptic curve $E$, specializing $\boldsymbol{\mathcal{E}}_{\mathcal{R}}^+$ at $\sigma_E, \bar{\sigma_E}$, the Weil numbers of $E$, we get $\widehat{\mathbf{H}}_E^{\operatorname{sph}}$. 
The set $\left\{f_{\mathbf{P}}\right\}_{\mathbf{P} \in \mathbf{B}_E}$ can be identified with $\mathbf{B}_{\mathcal{R}}$, which 
is an $\mathcal{R}$-basis of $\boldsymbol{\mathcal{E}}_{\mathcal{R}}^+$. \\
Moreover, in the above cases, the set $\left\{f_{\mathbf{P}}\right\}_{\mathbf{P} \in \mathbf{B}_X}$ shares the following properties with canonical bases of quantum algebra:
\begin{itemize}
\item (Involution) The Verdier duality induces a semi-linear involution such that 
$\overline{f_{\mathbf{P}}}:= f_{\mathbb{D}(\mathbf{P})} \cong f_{\mathbf{P}}$, for any $\mathbf{P} \in \mathsf{P}^{\coh, \mathsf{W}}$;
\item (Positivity) For $\mathbf{P}, \mathbf{P}' \in \mathsf{P}^{\coh,\mathsf{W}}$, we have 
$f_{\mathbf{P}} \star f_{\mathbf{P}'} \in \sum_{\mathbf{P}''} \mathcal{R}^+ f_{\mathbf{P}''}$, 
where $\mathcal{R}^+ = \left\{ \begin{array}{ll}
\mathbb{N} \left[v^{\pm 1}\right] \quad g_X=0; \\ 
\mathbb{N} \left[\sigma^{\pm \frac{1}{2}}, \sigma^{'\pm \frac{1}{2}}\right]  \quad g_X =1.
\end{array}\right.$
\end{itemize}
\end{thm}
The following Theorem will be proved in the next section.
\begin{thm} \label{thm:tr-inj-lusz}
The trace map $\operatorname{Tr}\left(\operatorname{Frob},-\right)$ 
from $K_0^{\oplus}\left(\mathsf{Q}_{\alpha}^{\coh, \mathsf{W}}\right)$ to $\widehat{\mathbf{H}}^{\operatorname{sph}}_{X_0}[\alpha]$	
is injective. 
In other words, the elements $\left\{f_{\mathbf{P}}\right\}_{\mathbf{P} \in \mathsf{P}_{\alpha}^{\coh, \mathsf{W}}}$ are all nonzero and linearly independent.
\end{thm}

\noindent Combine with Theorem \ref{thm:coh-bun-tor}, we obtain the canonical bases for quantum loop algebra $\widehat{\mathbf{H}}_{X_0}^{\operatorname{sph},\bun}$ via compactified Eisenstein series: 
\begin{cor}
The set $\left\{f_{\mathbf{P}}\right\}_{\mathbf{P} \in \bbigsqcup_{r}\mathsf{P}^{\bun, \mathsf{W}}_r}$ forms a canonical basis of the quantum affine algebra $\widehat{\mathbf{H}}^{\operatorname{sph},\bun}_{X_0}$. 
\end{cor}

\subsection{Shuffle and slope subalgebras} \label{sect:slope-subalg}
For fixed curve $X_0$ over $\mathbb{F}_q$, we would like to compare $\widehat{\mathbf{H}}_{X_0}^{\operatorname{sph},\bun}$ with 
$\widehat{\mathbf{H}}_{X/\mathbb{F}_{q^e}}^{\operatorname{sph},\bun}$ for $e>1$.
Note that all of those $\widehat{\mathbf{H}}_{X/\mathbb{F}_{q^e}}^{\operatorname{sph},\bun}$ admit a Shuffle algebra structure, 
upon which the basis can be described combinatorially. Although there are no natural morphisms between them, we can compare the dimension of their truncated subspaces. To motivate, we consider the following baby case
\begin{eg} \label{eg:rk-2-sphas}
Let $\alpha=(2,d)$ for any $d \in \mathbb{Z}$, consider the following subspace of $\widehat{\mathbf{H}}^{\operatorname{sph},\bun}_{X/\mathbb{F}_{q^e}} \left[\alpha\right]$ with almost stable support
\begin{equation}
\widehat{\mathbf{H}}^{\operatorname{sph},\bun, \operatorname{as}}_{X/\mathbb{F}_{q^e}} \left[\alpha\right] := 
\operatorname{Im}\left(\widehat{\mathbf{H}}^{\operatorname{sph},\bun}_{X/\mathbb{F}_{q^e}}[\alpha] 
\longrightarrow \operatorname{Funct}_c \left(\bbun_{\alpha}^{\mathsf{as}}(\mathbb{F}_{q^e})\right)\right).
\label{eq:res-hall-as}
\end{equation}
Then 
$\widehat{\mathbf{H}}^{\operatorname{sph},\bun, \operatorname{as}}_{X/\mathbb{F}_{q^e}} \left[\alpha\right]$
admits a basis given by 
\begin{equation*}
	\left\{\overline{\mathbf{1}_{(1,d-b)}^e \star \mathbf{1}_{(1,b)}^e} \longmid \frac{d}{2}-g_X \leqslant b \leqslant \frac{d}{2}+g_X-1\right\}
\end{equation*}
where $\mathbf{1}_{(1,c)}^e$ denotes 
$\operatorname{Tr}\left(\operatorname{Frob}^e, \mathbf{1}_{(1,c)}\right) \in \widehat{\mathbf{H}}^{\operatorname{sph},\bun}_{X/\mathbb{F}_{q^e}}$ and $\overline{f}$ means the image of $f$ under above restriction map \ref{eq:res-hall-as}.
In particular, the dimension
$\operatorname{dim}\left(\widehat{\mathbf{H}}^{\operatorname{sph},\bun, \operatorname{as}}_{X/\mathbb{F}_{q^e}} \left[\alpha\right]\right)= \left\{\begin{array}{ll}
		2g_X \quad d \text{ even};\\
		2g_X-1 \quad d \text{ odd}.
\end{array}\right.$ does not depend on $e$. \\
For example if $g_X =2, d=0$, then the basis of $\widehat{\mathbf{H}}^{\operatorname{sph},\bun, \operatorname{as}}_{X/\mathbb{F}_{q^e}} \left[(2,0)\right]$ is given by 
$$\left\{\overline{\mathbf{1}_{(1,2)}^e \star \mathbf{1}_{(1,-2)}^e }, \quad
\overline{\mathbf{1}_{(1,1)}^e \star \mathbf{1}_{(1,-1)}^e}, \quad
\overline{\mathbf{1}_{(1,0)}^e \star \mathbf{1}_{(1,0)}^e},\quad
\overline{\mathbf{1}_{(1,-1)}^e \star \mathbf{1}_{(1,1)}^e} \right\}$$
while for $g_X=3, d=0$, the basis of $\widehat{\mathbf{H}}^{\operatorname{sph},\bun, \operatorname{as}}_{X/\mathbb{F}_{q^e}} \left[(2,0)\right]$ is given by 
$$\left\{
\overline{\mathbf{1}_{(1,3)}^e \star \mathbf{1}_{(1,-3)}^e}, \quad
\overline{\mathbf{1}_{(1,2)}^e \star \mathbf{1}_{(1,-2)}^e }, \quad
\overline{\mathbf{1}_{(1,1)}^e \star \mathbf{1}_{(1,-1)}^e}, \quad
\overline{\mathbf{1}_{(1,0)}^e \star \mathbf{1}_{(1,0)}^e},\quad
\overline{\mathbf{1}_{(1,-1)}^e \star \mathbf{1}_{(1,1)}^e}, \quad
\overline{\mathbf{1}_{(1,-2)}^e \star \mathbf{1}_{(1,2)}^e}
\right\}$$
those elements can be checked to be linearly independent by taking different rank $2$ degree $0$ bundles with corresponding HN-filtration. \\
On the other hand, recall the isomorphism $\Upsilon_{X/\mathbb{F}_{q^e}}: \widehat{\mathbf{H}}_{X/\mathbb{F}_{q^e}}^{\operatorname{sph},\bun} \xrightarrow{\cong} \mathbf{A}_{X/\mathbb{F}_{q^e}}$ in \ref{eq:hall-shuf}. 
Write $z=\frac{x}{y}$, then in the entire $\mathbf{A}_{X/\mathbb{F}_{q^e}}$, the element 
$\Upsilon_{X/\mathbb{F}_{q^e}} \left(\mathbf{1}_{(1,d-b)}^e \star \mathbf{1}_{(1,b)}^e\right)$ is given by 
$$x^{d-b} y^b h_{X/\mathbb{F}_{q^e}}\left(\frac{x}{y}\right) + x^b y^{d-b}h_{X/\mathbb{F}_{q^e}}\left(\frac{y}{x}\right)
= y^d \left(z^{d-b} h_{X/\mathbb{F}_{q^e}}(z) + z^b h_{X/\mathbb{F}_{q^e}}(z^{-1})\right)$$
Write $b'=b+g_X$ and $m_u = x^{u}y^{d-u} + x^{d-u}y^u$.
For $b' \geqslant \frac{d}{2}$, the term of highest (with respect to $u$) symmetric Laurent monomial is contributed by $-q^{e\cdot g_X}m_{b'}$, then 
$$\Upsilon_{X/\mathbb{F}_{q^e}} \left(\mathbf{1}_{(1,d-b)}^e \star \mathbf{1}_{(1,b)}^e\right)= -q^{e \cdot g_X} m_{b'} + \sum_{\frac{d}{2} \leqslant u < b'}c_{b,u} m_{u}$$
Thus one choice of the basis of $\Upsilon_{X/\mathbb{F}_{q^e}} \left(\widehat{\mathbf{H}}_{X/\mathbb{F}_{q^e}}^{\operatorname{sph}, \bun, \operatorname{as}}\right)$ is given by 
$\left\{\overline{m_u} \longmid \frac{d}{2} \leqslant u \leqslant \frac{d}{2} + 2g_X -1\right\}$.
\end{eg}

\subsubsection{Slope subalgebras and PBW-Theorem}
We review the notion of slope for an element in the Shuffle algebra, introduced in \cite{negut2022Shuffle} for general quivers. We restrict our attention to the quiver $\overrightarrow{Q}_{g_X}^{\operatorname{Jor}}$. \\
Let $\nu \in \mathbb{Q}$ and $R \in \mathbf{A}_{X/\mathbb{F}_{q^e}}[r]$ be a Laurent polynomial of $r$-variables, then it is said to have slope $\leqslant \nu$ if 
\begin{equation*}
\lim_{\xi \to \infty} \frac{R \left(\xi x_1,..., \xi x_k, x_{k+1}, ..., x_r\right)}{\xi^{k \cdot \nu + g_X k\cdot(r-k)}}
\end{equation*}
is finite for any $0 \leqslant k \leqslant r$. 
We can write $R(x_1,...,x_r)$ as sum of monomials $R = \sum_{\mathbf{a} \in A} c_{\mathbf{a}} x^{\mathbf{a}}$, 
where for $\mathbf{a}=(a_1,...,a_r)$, $x^{\mathbf{a}}:= x_1^{a_1}...x_r^{a_r}$. 
Consider for any $0\leqslant k \leqslant r$, the following maximal exponent: 
\begin{equation*}
M_k(R):= \operatorname{max}_{\mathbf{a} \in A} \left(a_1 + ... + a_k\right), \quad M_0(R)=0
\end{equation*}
Then $R \left(\xi x_1,..., \xi x_k, x_{k+1}, ..., x_r\right) = \xi^{M_k(R)} \left(R_k^{\operatorname{top}}(x) + O(\xi^{-1})\right)$, for some $R_k^{\operatorname{top}} \neq 0$.
Thus $R$ has slope $\leqslant \nu$ is equivalent to that $M_k(R) \leqslant k \cdot \nu + g_X k\cdot(r-k)$ for any $0 \leqslant k \leqslant r$.
Equivalently, we define the slope of $R$ to be 
\begin{equation*}
	\nu(R):= \operatorname{max}_{1 \leqslant k \leqslant r} 
	\frac{M_k(R) - g_X k \cdot (r-k)}{k}, \quad \forall R \in \mathbf{A}_{X/\mathbb{F}_{q^e}}[r]
\end{equation*}
then $R$ has slope $\leqslant \nu$ if and only if $\nu(R) \leqslant \nu$.
\begin{define}
	We define the \textit{subalgebra} of $\mathbf{A}_{X/\mathbb{F}_{q^e}}$ with slope at most $\nu$ to be 
\begin{equation*}
\mathbf{A}_{X/\mathbb{F}_{q^e}}^{\leqslant \nu}= 
\bigoplus_{\alpha=(r,d) \in \mathbf{Z}^{++}} \mathbf{A}_{X/\mathbb{F}_{q^e}}^{\leqslant \nu}[\alpha]:=
\bigoplus_{\alpha=(r,d) \in \mathbf{Z}^{++}}\left\{R \in \mathbf{A}_{X/\mathbb{F}_{q^e}}[\alpha] \longmid \nu(R) \leqslant \nu \right\}
\end{equation*}
And we define the \textit{slope subalgebra} of $\mathbf{A}_{X/\mathbb{F}_{q^e}}$ with slope $\nu$ to be 
\begin{equation*}
	\mathbf{S}_{X/\mathbb{F}_{q^e}}^{\nu}= \bigoplus_{r, d=\nu r}\mathbf{S}_{X/\mathbb{F}_{q^e}}^{\nu}[r] 
	:= \bigoplus_{r, d=\nu r} \mathbf{A}_{X/\mathbb{F}_{q^e}}^{\leqslant \nu} \left[(r,d)\right] 
\end{equation*}
\end{define}
\begin{rmk}
Let $R \in \mathbf{A}_{X/\mathbb{F}_{q^e}}[(r,d)]$ with $r$-variables and of total degree $d$. Then $R$ is said to have \textit{naive slope} $\frac{d}{r}$. 
In this sense, the slope subalgebra $\mathbf{S}_{X/\mathbb{F}_{q^e}}^{\nu}$ contains those with naive slope $\nu$ and slope $\leqslant \nu$.
\end{rmk}
\begin{lma} \label{lma:basic-slope-subalg}
(1) For fixed $\alpha \in \mathbf{Z}^{++}$ and fixed slope $\nu \in \mathbb{Q}$, the subspace $\mathbf{A}_{X/\mathbb{F}_{q^e}}^{\leqslant \nu}[\alpha]$ is finite dimensional. \\
(2) For fixed slope $\nu \in \mathbb{Q}$, both $\mathbf{A}_{X/\mathbb{F}_{q^e}}^{\leqslant \nu}$ and $\mathbf{S}_{X/\mathbb{F}_{q^e}}^{\nu}$ are indeed subalgebra of $\mathbf{A}_{X/\mathbb{F}_{q^e}}$ with respect to the shuffle product. \\
(3) For $\nu \leqslant \nu'$, there is an inclusion 
$\mathbf{A}_{X/\mathbb{F}_{q^e}}^{\leqslant \nu} \subseteq \mathbf{A}_{X/\mathbb{F}_{q^e}}^{\leqslant \nu'}$.
\end{lma}

\begin{proof}
For (1), consider $R = \sum_{\mathbf{a} \in A} c_{\mathbf{a}} x^{\mathbf{a}}$, 
then $R \in \mathbf{A}_{X/\mathbb{F}_{q^e}}^{\leqslant \nu}[\alpha]$ gives the bounds for $a_i$ appears in $\mathbf{a} \in A$. 
In fact, by definition, for any $a_i$ appears in $\mathbf{a} \in A$, $a_i \leqslant M_1(R) \leqslant \nu + g_X (r-1)$ by symmetry. 
For $r \geqslant 2$, also by symmetry, we have $d-a_{i} \leqslant M_{r-1}(R) \leqslant \nu\cdot(r-1) + g_X (r-1)$, 
which gives the lower bound $a_i \geqslant d- (r-1)\nu- g_X(r-1)$.
Thus the finite choice of exponents gives that $\mathbf{A}_{X/\mathbb{F}_{q^e}}^{\leqslant \nu}[\alpha]$ is finite dimensional. \\
For (2), we need to calculate $M_k (R_1 \star R_2)$. Assume $R_i \in \mathbf{A}_{X/\mathbb{F}_{q^e}}^{\leqslant \nu}[r_i]$ has $r_i$ variables. 
Suppose $k_1$-variables in $R_1$ get multiplied by $\xi$ and $k_2:=k-k_1$-variables in $R_2$ get multiplied by $\xi$.\\
For $z \to \infty$, we have
\begin{equation*}
	h_{X/\mathbb{F}_{q^e}}(\xi z) \sim -q^{e} \xi^{g_X} z^{g_X}; \quad 
	h_{X/\mathbb{F}_{q^e}}(\xi^{-1} z) \sim -q^{e \cdot g_X} \xi^g z^{-g_X}
\end{equation*}
and the choice of $(k_1, k_2)$-variables multiplied by $\xi$ will give rise to $k_1 (r_2 - k_2)+ k_2 (r_1 - k_1)$-terms of the form $h_{X/\mathbb{F}_{q^e}}\left(\frac{\xi x_i}{x_j}\right)$ or $h_{X/\mathbb{F}_{q^e}}\left(\frac{x_i}{\xi x_j}\right)$. 
Thus, we can see that 
\begin{equation*}
	M_k \left(R_1 \star R_2\right) \leqslant \operatorname{max}_{\substack{
	k_1 + k_2 = k; \\
	k_i \leqslant r_i}} \left(M_{k_1}(R_1) + M_{k_2}(R_2) + g_X \cdot \left(k_1 (r_2 - k_2)+ k_2 (r_1 - k_1)\right)\right)
\end{equation*}
We know from the hypothesis $R_i$ has slope $\leqslant \nu$ that $M_{k_i}(R_i) \leqslant k_i \cdot \nu + g_X k_i \cdot (r_i-k_i)$, which implies 
$M_k(R_1 \star R_2) \leqslant k\cdot \nu + g_X k \cdot (r_1+r_2 -k)$, as we want. \\
Finally, (3) follows directly from definition.
\end{proof}

The main result in \cite{negut2022Shuffle} could be regarded as a PBW-theorem for the Shuffle algebra $\mathbf{A}_{X/\mathbb{F}_{q^e}}$.
\begin{thm}\cite[Theorem 1.1]{negut2022Shuffle} \label{thm:slop-full-thm}
The multiplication induces an isomorphism of vector spaces
\begin{equation}
\overleftarrow{\bigotimes_{\nu \in \mathbb{Q}}} \mathbf{S}_{X/\mathbb{F}_{q^e}}^{\nu} \stackrel{\cong}{\longrightarrow} \mathbf{A}_{X/\mathbb{F}_{q^e}}
\label{eq:slope-full-pbw}
\end{equation}
where the leftarrow means the multiplication according to ordered slopes $\nu_1 < \nu_2 < ...$
\end{thm}
\subsubsection{Coproduct on Shuffle algebras}
We need to consider the constant term maps for Shuffle algebras, given in \cite[(2.35)]{negut2022Shuffle}: \\
Let $R \in \mathbf{A}_{X/\mathbb{F}_{q^e}}[(r,d)]$ be with $r$-variables and total degree $d$, let also $1\leqslant s <r, a \in \mathbb{Z}$.
Write $\operatorname{Resi}$ for the residue, then the shuffle coproduct $\Delta_{(s,a),(r-s, d-a)}(R)$ is given by
\begin{equation*}
	\Delta_{(s,a),(r-s, d-a)}(R) (X,Y) = -\operatorname{Resi}_{\xi = \infty} \xi^{a-d-1} \frac{R (X, \xi Y)}{\prod_{\substack{1\leqslant i \leqslant s \\ 1 \leqslant j \leqslant r-s}} 
	h_{X_{\mathbb{F}_{q^e}}} \left(\frac{x_i}{\xi y_j}\right)} d\xi; \quad 
	X= (x_1,...,x_s), Y=(y_{1},...y_{r-s})
\end{equation*}
\vspace{-\baselineskip}
\begin{prop} \label{prop:shu-co-product}
	The algebra isomorphism $\Upsilon_{X/\mathbb{F}_{q^e}}$ intertwines the coproducts, namely for $\underline{\alpha}= (\alpha_1, \alpha_2)$:
$$\Delta_{\underline{\alpha}} \left(\Upsilon_{X/\mathbb{F}_{q^e}}(f)\right) = \Upsilon_{X/\mathbb{F}_{q^e}}^{\otimes 2}\left(\ct^{\bun}_{\underline{\alpha}}(f)\right)$$
\end{prop}

\begin{eg} \label{eg:coprod-shu}
We calculate for example the coproduct of $\Upsilon_{X/\mathbb{F}_{q^e}} \left(\mathbf{1}_{(1,a)}^e \star \mathbf{1}_{(1,b)}^e \right), a<b$, by definition: 
\begin{equation*}
	\frac{\Upsilon_{X/\mathbb{F}_{q^e}} \left(\mathbf{1}_{(1,a)}^e \star \mathbf{1}_{(1,b)}^e \right) (x, \xi y)}{h_{X/\mathbb{F}_{q^e}} \left(\frac{x}{\xi y}\right)} = 
x^a (\xi y)^b + x^b (\xi y)^a \cdot 
\frac{h_{X/\mathbb{F}_{q^e}} \left(\frac{\xi y}{x}\right)}{h_{X/\mathbb{F}_{q^e}} \left(\frac{x}{\xi y}\right)}
\end{equation*}
This shows $\Delta_{(1,b), (1,a)} \left(\Upsilon_{X/\mathbb{F}_{q^e}} \left(\mathbf{1}_{(1,a)}^e \star \mathbf{1}_{(1,b)}^e \right)\right) = x^a \otimes y^b$ and 
$\Delta_{(1,c), (1, b+a-c)} \left(\Upsilon_{X/\mathbb{F}_{q^e}} \left(\mathbf{1}_{(1,a)}^e \star \mathbf{1}_{(1,b)}^e \right)\right)$ vanishes for any $c>b$.
\end{eg}
In general, for any tuple $\underline{\alpha}=(\alpha_1,...,\alpha_s) \in (\mathbf{Z}^{++})^s$, one can define $\Delta_{\underline{\alpha}}$ to be the iterated coproduct.
We have the following Lemmas which are generalization of the Example \ref{eg:coprod-shu}:
\begin{lma} \label{lma:coprod-0-slope}
	Let $R \in \mathbf{A}_{X/\mathbb{F}_{q^e}}[r]$, then 
	$R \in \mathbf{A}_{X/\mathbb{F}_{q^e}}^{\leqslant \nu}[r]$ if and only if for any $1 \leqslant k \leqslant r$ and $a >\nu \cdot k$
\begin{equation*}
\Delta_{(k, a), (r-k, d - a)} (R)=0
\end{equation*}
\end{lma}
\begin{lma} \label{lma:ct-eis-shu}
	Let $\alpha=(r,d)$ and $\underline{\alpha}=(\alpha_1,...,\alpha_s) \in \operatorname{HN}(\alpha)$ be an HN-type, 
	then for $\left(R_1, ..., R_s\right) \in \mathbf{S}_{X/\mathbb{F}_{q^e}}^{\nu(\alpha_1)} \otimes ... \otimes \mathbf{S}_{X/\mathbb{F}_{q^e}}^{\nu(\alpha_s)}$ such that $R_i$ has $\operatorname{rk}(\alpha_i)$-variables. 
	We have 
	\begin{equation*}
	\Delta_{\underline{\alpha}}\left(R_s \star ... \star R_1\right)= R_s \otimes ... \otimes R_1
	\end{equation*}
\end{lma}
\subsubsection{Restricted PBW} we have a more refined version of \ref{eq:slope-full-pbw}. 
Fix $\alpha= (r,d)$ and let $\mathcal{P}:[0,r] \to \mathbb{R}$ be a concave function with $\mathcal{P}(0)=0$ and $\mathcal{P}(r) = d$.
Consider the following $\mathcal{P}$-truncated part of the Shuffle algebra: 
\begin{equation*}
\mathbf{A}_{X/\mathbb{F}_{q^e}}^{\leqslant \mathcal{P}}:= \left\{R \in \mathbf{A}_{X/\mathbb{F}_{q^e}}\left[\alpha\right] \longmid M_k(R) - g_X k\cdot (r-k) \leqslant \mathcal{P}(k) \right\}
\end{equation*}
\vspace{-\baselineskip}
\begin{rmk}
	As a corollary of Proposition \ref{prop:shu-co-product}, we can tell that the inverse image of the slope subalgebra $\mathbf{S}^{\nu}_{X/\mathbb{F}_{q^e}}[r]$ under $\Upsilon_{X/\mathbb{F}_{q^e}}^{-1}$ can be described as: 
	\begin{equation*}
\Upsilon_{X/\mathbb{F}_{q^e}}^{-1} \left(\mathbf{S}^{\nu}_{X/\mathbb{F}_{q^e}}[r]\right) := \left\{f \in \widehat{\mathbf{H}}_{X/\mathbb{F}_{q^e}}^{\operatorname{sph},\bun}[r]
\longmid \Delta(f) \subseteq \widehat{\mathbf{H}}_{X/\mathbb{F}_{q^e}}^{\operatorname{sph},\bun} \otimes \widehat{\mathbf{H}}_{X/\mathbb{F}_{q^e}}^{\operatorname{sph},\bun}[\leqslant \nu] \right\}
	\end{equation*}
where $\widehat{\mathbf{H}}_{X/\mathbb{F}_{q^e}}^{\operatorname{sph},\bun}[\leqslant \nu]$ contains the graded pieces whose underlying class $\alpha$ satisfies $\nu(\alpha) \leqslant \nu$.
\end{rmk}
To simplify the notion, we denote $N_k(R):= M_k(R) - g_X k \cdot (r-k)$, where $r$ is the number of variables in $R$, 
then being in $\mathbf{A}_{X/\mathbb{F}_{q^e}}^{\leqslant \mathcal{P}}$ means $N_k(R) \leqslant \mathcal{P}(k)$ at every $k$. \\
Denote following set of HN-polygons which are bounded above by $\mathcal{P}$:
\begin{equation*}
	\operatorname{HN}(\alpha)[\mathcal{P}]:= \left\{\underline{\alpha} \in \operatorname{HN}(\alpha) \longmid \operatorname{Pol}(\underline{\alpha}) \text{ below } \mathcal{P}\right\}
\end{equation*}
Then for any fixed $\alpha$ and concave function $\mathcal{P}$ as above, we have  
\begin{prop}
	The isomorphism \ref{eq:slope-full-pbw} restricts to the following isomorphism of vector spaces:
	\begin{equation}
\bigoplus_{\underline{\alpha} \in \operatorname{HN}(\alpha)[\mathcal{P}]} \overleftarrow{\bigotimes_{i}} \mathbf{S}^{\nu(\alpha_i)}_{X/\mathbb{F}_{q^e}}[\alpha_i]
\stackrel{\cong}{\longrightarrow} 
\mathbf{A}_{X/\mathbb{F}_{q^e}}^{\leqslant \mathcal{P}}[\alpha]
	\end{equation}
\end{prop}

\begin{proof}
	First, we need to check that the morphism is well-defined. Namely given $\underline{\alpha}= (\alpha_1,...,\alpha_s)$ with slope $(\nu_1,...,\nu_s)$ and $(R_1,..., R_s)$ in slope subalgebras, 
	the shuffle product $R_s \star... \star R_1 \in \mathbf{A}_{X/\mathbb{F}_{q^e}}^{\leqslant \mathcal{P}}[\alpha]$. 
	In the proof of Lemma \ref{lma:basic-slope-subalg} (2), we have shown that for $R_i \in \mathbf{A}_{X/\mathbb{F}_{q^e}}^{\leqslant \nu_i}$, the following inequality holds:
\begin{equation*}
	N_k (R_s \star ... \star R_1) \leqslant \operatorname{max}_{\substack{0\leqslant k_i \leqslant r_i \\ \sum k_i = k}} \left(\sum_{i} k_i \cdot \nu_i\right)
\end{equation*}
Thus $N_k(R_s \star ... \star R_1) \leqslant \mathcal{P}(k)$ as $\underline{\alpha}$ is below $\mathcal{P}$.
The injectivity of the map follows directly from Theorem \ref{thm:slop-full-thm}. 
Let $R \in \mathbf{A}_{X/\mathbb{F}_{q^e}}^{\leqslant \mathcal{P}}[\alpha]$, 
according to \ref{eq:slope-full-pbw}, we can write $R = \sum_{\underline{\alpha} \in A \subseteq \operatorname{HN}(\alpha)} R_{\underline{\alpha}}$,
where for each $\underline{\alpha}=(\alpha_1,...,\alpha_s)$ with rank $\operatorname{rk}(\alpha_i)=r_i$ and slope $\nu(\alpha_i)=\nu_i$, the notation $R_{\underline{\alpha}}$ is for the product $R_s \star ... \star R_1$, 
with $(R_1, ..., R_s) \in \mathbf{S}_{X/\mathbb{F}_{q^e}}^{\nu_1} \otimes ... \otimes \mathbf{S}_{X/\mathbb{F}_{q^e}}^{\nu_s}$
of rank $r_i$ respectively and the slopes satisfies $\nu_s < \nu_{s-1} <...< \nu_1$.
It remains to show that the HN-polygon of $\underline{\alpha}$ that appears in the index set $A$, is below $\mathcal{P}$. \\
To wit, take $\underline{\alpha} \in A$ to be the minimal (not necessarily unique) under the relation $\preceq$ of $\operatorname{HN}(\alpha)$. 
Then by minimality, for any other $\underline{\beta} \in A$, there exists a vertex of $\operatorname{Pol}(\underline{\beta})$ that below $\operatorname{Pol}(\underline{\alpha})$. 
Then Lemma \ref{lma:coprod-0-slope} implies $\Delta_{\underline{\alpha}}(R_{\underline{\beta}})=0$.
Combine with Lemma \ref{lma:ct-eis-shu}, we deduce that $\Delta_{\underline{\alpha}}(R) = R_s \otimes... \otimes R_1 \neq 0$ for minimal $\underline{\alpha}$.
Also, since $R \in \mathbf{A}_{X/\mathbb{F}_{q^e}}^{\leqslant \mathcal{P}}[\alpha]$, if $\operatorname{Pol}(\underline{\alpha})$ is not below $\mathcal{P}$, then $\Delta_{\underline{\alpha}}(R) = 0$ again by Lemma \ref{lma:coprod-0-slope}, a contradiction. 
Next, we can repeat the above arguments for $R'=R- R_{\underline{\alpha}}$, 
since the sum $R= \sum_{\underline{\alpha} \in A} R_{\underline{\alpha}}$ is finite, we end in finite steps and this shows every polygon corresponds to $R$ is below $\mathcal{P}$.
\end{proof}
On the other hand, for fixed concave function $\mathcal{P}$, one can naturally consider vector bundles with $\mathcal{P}$-bounded HN-polygons: 
\begin{equation*}
	\bbun_{\alpha}^{\leqslant \mathcal{P}} := \bbigsqcup_{\underline{\alpha} \in \operatorname{HN}(\alpha)[\mathcal{P}]}
	\mathbf{HN}_{\underline{\alpha}}
\end{equation*}
and the following quotient space of the spherical Hall algebra
\begin{equation*}
\widehat{\mathbf{H}}^{\operatorname{sph}, \leqslant \mathcal{P}}_{X/\mathbb{F}_{q^e}} [\alpha]:= 
\left\{f \in \widehat{\mathbf{H}}^{\operatorname{sph},\bun}_{X/\mathbb{F}_{q^e}}[\alpha] \longmid \operatorname{supp}(f) 
\subseteq \bbun_{\alpha}^{\leqslant \mathcal{P}}\right\}
\end{equation*}
In particular, if $\alpha=(2,d)$ and take $\mathcal{P}$ to be the HN-polygon of almost-stable polygon for $\alpha$, which is uniquely determined when $\operatorname{rk}(\alpha)=2$,
then $\bbun_{\alpha}^{\leqslant \mathcal{P}}= \bbun_{\alpha}^{\mathsf{as}}$. 
Also, put $\mathbf{A}_{X/\mathbb{F}_{q^e}}^{>\mathcal{P}}[\alpha]$ be the complement of $\mathbf{A}_{X/\mathbb{F}_{q^e}}^{\leqslant \mathcal{P}}[\alpha]$ in $\mathbf{A}_{X/\mathbb{F}_{q^e}}[\alpha]$.
For any $\alpha \in \mathbf{Z}^{++}$ and $\mathcal{P}$ enough concave, we have the following: 
\begin{prop} \label{prop:poly-inv-e}
	Let $\mathcal{P}$ be a concave function such that 
	$$\left(\mathcal{P}(k)-\mathcal{P}(k-1)\right) - \left(\mathcal{P}(k+1)-\mathcal{P}(k)\right) = 2 \mathcal{P}(k) - \mathcal{P}(k-1) - \mathcal{P}(k+1) > 2g_X -2, \forall 1\leqslant k <r$$
Then $\Upsilon_{X/\mathbb{F}_{q^e}}$ restricts to an equivalence between finite dimensional subspaces:
\begin{equation}
\Upsilon_{X/\mathbb{F}_{q^e}}^{\leqslant \mathcal{P}}: \widehat{\mathbf{H}}^{\operatorname{sph}, \leqslant \mathcal{P}}_{X/\mathbb{F}_{q^e}} [\alpha] 
\cong 
\mathbf{A}_{X/\mathbb{F}_{q^e}}^{\leqslant \mathcal{P}}[\alpha]
\end{equation}
In particular, their dimension can be expressed by
\begin{equation*}
\operatorname{dim}\left(\widehat{\mathbf{H}}^{\operatorname{sph}, \leqslant \mathcal{P}}_{X/\mathbb{F}_{q^e}} [\alpha]\right) 
= \sum_{\underline{\alpha} \in \operatorname{HN}(\alpha)[\mathcal{P}]} \prod_{i} \operatorname{dim}\left(\mathbf{S}^{\nu(\alpha_i)}_{X/\mathbb{F}_{q^e}}[\alpha_i]\right) 
\end{equation*}
\end{prop}

\begin{proof}
	First, recall in Proposition \ref{prop:shu-co-product}, we have 
$\Delta_{\underline{\alpha}} \left(\Upsilon_{X/\mathbb{F}_{q^e}}(f)\right) = \Upsilon_{X/\mathbb{F}_{q^e}}^{\otimes 2}\left(\ct^{\bun}_{\underline{\alpha}}(f)\right)$,
then for $f \in \widehat{\mathbf{H}}^{\operatorname{sph},\leqslant \mathcal{P}}_{X/\mathbb{F}_{q^e}}[\alpha]$, according to Lemma \ref{lma:coprod-0-slope}, 
	to show $\Upsilon_{X/\mathbb{F}_{q^e}}(f) \in \mathbf{A}_{X/\mathbb{F}_{q^e}}^{\leqslant \mathcal{P}}[\alpha]$, 
	it is enough to show that for all $1 \leqslant k\leqslant r$ with $a>\mathcal{P}(k)$, we have $\ct^{\bun}_{(k,a),(r-k, d-a)}(f)=0$.
	In fact, if $\ct^{\bun}_{(k,a),(r-k, d-a)}(f) \neq 0$, then it means there exists subbundle $\mathcal{E}' \subseteq \mathcal{E}$ such that $\mathcal{E} \in \operatorname{Supp}(f)$ and $\mathcal{E}'$ has class $(k,a)$ with 
	$\ct^{\bun}_{(k,a),(r-k, d-a)}(f) \left(\mathcal{E}', \mathcal{E}/\mathcal{E}'\right) \neq 0$.
	Let $\operatorname{Pol}(\mathcal{E})$ be the HN-polygon associated with $\mathcal{E}$, then we know $\mathcal{P}(k) < a \leqslant \operatorname{Pol}(\mathcal{E})$, 
	which contradicts to the hypothesis that $f \in \widehat{\mathbf{H}}^{\operatorname{sph},\leqslant \mathcal{P}}_{X/\mathbb{F}_{q^e}}$. \\
	Conversely, assume $\Upsilon_{X/\mathbb{F}_{q^e}}(f) \in \mathbf{A}_{X/\mathbb{F}_{q^e}}^{\leqslant \mathcal{P}}$ with $\mathcal{E} \in \operatorname{Supp}(f)$ such that $\operatorname{Pol}(\mathcal{E})$ lies above $\mathcal{P}$. 
In other words, consider the concave function given by $\operatorname{Pol}(\mathcal{E})$, we have 
	$$d':=\operatorname{max}_{1\leqslant k < r} \frac{\operatorname{Pol}(\mathcal{E})(k)- \mathcal{P}(k)}{k\cdot (r-k)} >0$$
	Let $k_0$ be such that the maximum is reached, then at vertex $k_0$, and define $\widetilde{\mathcal{P}} (x) = \mathcal{P}(x) + d' x \cdot (r-x)$, 
	then we have
\begin{equation*}
\begin{aligned}
\mu(k_0)- \nu(k_0 +1) &= 2\operatorname{Pol}(\mathcal{E})(k_0) - \operatorname{Pol}(\mathcal{E})(k_0-1) - \operatorname{Pol}(\mathcal{E})(k_0+1) 
\geqslant 2\widetilde{\mathcal{P}} (k_0) - \widetilde{\mathcal{P}} (k_0-1) - \widetilde{\mathcal{P}} (k_0+1)  \\
&\geqslant 2\mathcal{P}(k_0) - \mathcal{P}(k_0-1) - \mathcal{P}(k_0+1) >2g_X-2	
\end{aligned}
\end{equation*}
Then $\ct^{\bun}_{(k_0, \operatorname{Pol}(\mathcal{E})(k_0)), (r-k_0, d-\operatorname{Pol}(\mathcal{E})(k_0))}(f) \neq 0$ splits, 
contradicts to $\Upsilon_{X/\mathbb{F}_{q^e}}(f) \in \mathbf{A}_{X/\mathbb{F}_{q^e}}^{\leqslant \mathcal{P}}$.
\end{proof}

\subsubsection{Proof of Theorem \ref{thm:tr-inj-lusz}}
The results of slope subalgebras give the conclusion of the Theorem \ref{thm:tr-inj-lusz}. 
To show that the trace map $\operatorname{Tr}\left(\operatorname{Frob},-\right)$ is injective for $K_0^{\oplus} \left(\mathsf{Q}_{\alpha}^{\coh, \mathsf{W}}\right)$, 
it is enough to show it is injective for $K_0^{\oplus}\left(\mathsf{Q}^{\bun, \mathsf{W}}\right)$. 
Since we already proved the isomorphism $\hat{\boldsymbol{\mathfrak{U}}}_X^{+,e} [\alpha] \cong \widehat{\mathbf{H}}^{\operatorname{sph}}_{X/\mathbb{F}_{q^e}}$, it is enough to show 
$\left\{f_{\mathbf{P}}^e\right\}_{\mathbf{P}\in \mathsf{P}_{\alpha}^{\bun,\mathsf{W}}}$ are linearly independent, which amounts to say that for a quasi-compact exhaustion 
$\left\{\mathcal{U}_i\right\}$ of $\bbun_{\alpha}$, the restriction of $\left\{f_{\mathbf{P}}^e\right\}$ to each $\mathcal{U}_i$ are linearly independent. \\
We can take for example $$\mathcal{P}_i: x \mapsto \nu(\alpha)x + i x \cdot (r-x)$$ to be the concave parabola, in this case 
$2\mathcal{P}_i(k) - \mathcal{P}_{i}(k-1) - \mathcal{P}_i (k+1) = 2i$ for any $k$, thus the condition in Proposition \ref{prop:poly-inv-e} is satisfied as long as $i > g_X -1$.
It is clear that $\bbun_{\alpha}^{\leqslant \mathcal{P}_i}$ gives an exhaustion of $\bbun_{\alpha}$, with 
$\bbun_{\alpha}^{\leqslant \mathcal{P}_i} \subseteq \bbun_{\alpha}^{\leqslant \mathcal{P}_{i+1}}$.
We reduce to show that:
\begin{prop} \label{prop:slope-e-indp}
	For any $\nu$ and $(r,d) \in \mathbf{Z}^++$ such that $d=\nu r \in \mathbb{Z}$, the dimension of slope subalgebra $\operatorname{dim} \left(\mathbf{S}^{\nu}_{X/\mathbb{F}_{q^e}}[r]\right) \leqslant \operatorname{dim} \left(\mathbf{S}^{\nu}_{X_0}[r]\right)$ for sufficiently large $e$.
\end{prop}
\begin{proof}[Proof of Proposition \ref{prop:slope-e-indp}]
	The proof is based on an explicit description of Shuffle algebras established in  \cite{negut2023Shuffleb, negut2025Shuffle}. 
	Consider the Jordan quiver $\overrightarrow{Q}_{g_X}^{\operatorname{Jor}}$ with one vertex and $g_X$-loops, for each loop $i$, we attach it with a pair of number $t_i, \frac{q}{t_i}$, where $t_i, q$ are formal variables and define a quiver-zeta function: 
	\begin{equation*}
\zeta_{\overrightarrow{Q}_{g_X}^{\operatorname{Jor}}}(z):= 
z^{g_X-1}\frac{1-q z}{1-z^{-1}} \prod_{i=1}^g \left(1- t_i z^{-1}\right) \left(1-\frac{q}{t_i} z^{-1}\right)
	\end{equation*}
	And consider the ambient \textit{big Shuffle algebra} $\mathbf{V}_{\overrightarrow{Q}_{g_X}^{\operatorname{Jor}}}$ with underlying vector space
	\begin{equation*}
\mathbf{V}_{\overrightarrow{Q}_{g_X}^{\operatorname{Jor}}}:= \bigoplus_{k \in \mathbb{N}} \mathbb{C} \left[x_1^{\pm 1},...,x_k^{\pm 1}\right]^{\mathfrak{S}_k}
	\end{equation*}
And the algebraic structure given by
\begin{equation*}
	P_1(x_1,...,x_r) \star P_2(x_1,...,x_s) = \sum_{w \in \mathfrak{S}_{r+s}\big/\mathfrak{S}_r \times \mathfrak{S}_s} 
	w \cdot \left(\prod_{\substack{1 \leqslant i \leqslant r\\ r+1 \leqslant j \leqslant r+s}} \zeta_{\overrightarrow{Q}_{g_X}^{\operatorname{Jor}}} \left(\frac{x_i}{x_j}\right)P_1(x_1,...,x_r) P_2(x_{r+1},...,x_{r+s})\right)
\end{equation*}
For $X/\mathbb{F}_{q^e}=X_0 \times_{\mathbb{F}_q} \mathbb{F}_{q^e}$, with Weil numbers $\left(\sigma_i, \overline{\sigma}_i\right)_{i=1,...,g_X}$, consider 
$\widetilde{h}_{X/\mathbb{F}_{q^e}}(z):= \prod_{i=1}^{g} \left(z- \sigma_i\right)\left(z- \overline{\sigma}_i\right)$.
Then \cite[Theorem 7.2]{negut2025Shuffle} shows that the underlying vector space of $\mathbf{A}_{X/\mathbb{F}_{q^e}}$ can be identified with quotient of $\mathcal{V}_{\overrightarrow{Q}_{g_X}^{\operatorname{Jor}}}$ with relation: 
\begin{equation}
	R \in \mathbf{A}_{X/\mathbb{F}_{q^e}}[r] \Longleftrightarrow \widetilde{h}_{X/\mathbb{F}_{q^e}}(x_3) | \text{ }R \left(1, q^e, x_3,...,x_r\right)
\label{eq:rel-wheel}
\end{equation}
We fix a slope $\nu$ and $(r,d) \in \mathbf{Z}^{++}$ such that $d=\nu \cdot r$. 
For a tuple $\mathbf{a}=(a_1,...,a_r) \in \mathbb{Z}^r$ of polynomial degrees, 
write $m_{\mathbf{a}}(x)= \sum_{\substack{w \in \mathfrak{S}_r \\ w\cdot \mathbf{a}}} x^{\mathbf{a}}$. 
Then the ambient space of $\mathbf{S}^{\nu}_{X/\mathbb{F}_{q^e}}[r]$ in $\mathbf{V}_{\overrightarrow{Q}_{g_X}^{\operatorname{Jor}}}$ is given by 
\begin{equation*}
	\begin{aligned}
		\mathbf{V}^{\nu}_{\overrightarrow{Q}_{g_X}^{\operatorname{Jor}}}[r]&:= \bigoplus_{\mathbf{a} \in A^{\nu}} \mathbb{C} \cdot m_{\mathbf{a}}; \\
	A^{\nu}& := \left\{\mathbf{a} \in \mathbb{Z}^r \longmid 
	\begin{array}{ll}
a_1 \geqslant a_2 \geqslant ... \geqslant a_r, \sum_{i=1}^r a_i = \nu \cdot r; \nu- g_X(r-1) \leqslant a_i \leqslant \nu + g_X(r-1). \\
\sum_{i=1}^k a_i \leqslant k\cdot \nu + g_X k\cdot (r-k)
	\end{array}	
\right\}
\end{aligned}
\end{equation*}
And $\mathbf{S}^{\nu}_{X/\mathbb{F}_{q^e}}[r]= \mathbf{A}_{X/\mathbb{F}_{q^e}} \bigcap \mathcal{V}^{\nu}[r]$ is given by relation \ref{eq:rel-wheel}, 
where now $t_i$ is specified to be $\sigma_i$ and $q^e$ is the residue cardinal of $\mathbb{F}_{q^e}$. 
In general, let $\mathbb{T}=(\mathbb{G}_m)^{2g_X +1}$ be the algebraic torus, for a tuple $\underline{\sigma}= \left(t, \sigma_1,...,\sigma_{2g_X}\right) \in \mathbb{T}$, we can associate it with a quotient of $\mathbf{V}^{\nu}_{\overrightarrow{Q}_{g_X}^{\operatorname{Jor}}}[r]$:
\begin{equation*}
\mathbf{S}^{\nu}_{\underline{\sigma}}[r]:= \left\{R \in \mathbf{V}^{\nu}_{\overrightarrow{Q}_{g_X}^{\operatorname{Jor}}}[r] 
\longmid \widetilde{h}_{\underline{\sigma}}(x_3) | R(1, t, x_3,...,x_r)\right\}.
\end{equation*}
where $\widetilde{h}_{\underline{\sigma}}(z) = \prod_{i=1}^{2g_X} (z - \sigma_i)$.
We claim that 
\begin{lma} \label{lma:upper-semi-cont}
The dimension $\operatorname{dim}\left(\mathbf{S}^{\nu}_{\underline{\sigma}} [r]\right)$ is upper semicontinuous with respect to Zariski topology of $\underline{\sigma} \in \mathbb{T}$.
\end{lma}
\begin{proof}[Proof of Lemma \ref{lma:upper-semi-cont}]
In fact, for $1 \leqslant m \leqslant \operatorname{dim}\left(\mathbf{V}^{\nu}_{\overrightarrow{Q}_{g_X}^{\operatorname{Jor}}}\right)$, 
the variety $\left\{ \left(\underline{\sigma}, L\right) \longmid L \in \operatorname{Gr}\left(m, \mathbf{S}_{\underline{\sigma}}^{\nu}[r]\right)\right\}$ is closed in 
$\mathbb{T} \times \operatorname{Gr}\left(m, \mathbf{V}_{\overrightarrow{Q}_{g_X}^{\operatorname{Jor}}}^{\nu}[r]\right)$. 
Consider the proper projection $\operatorname{pr}_2: \mathbb{T} \times \operatorname{Gr}\left(m, \mathbf{V}_{\underline{\sigma}}^{\nu}[r]\right) \to \mathbb{T}$, its image can be identified with 
$\left\{\underline{\sigma} \in \mathbb{T} \longmid \operatorname{dim}\left(\mathbf{S}_{\underline{\sigma}}^{\nu}[r] \geqslant m\right)\right\} \subseteq \mathbb{T}$, 
which is again closed in $\mathbb{T}$, this proves the upper semi-continuity. 
\end{proof}

Thus, for $\underline{\sigma}$ fixed, there exists an open neighbourhood such that $\operatorname{dim} \left(\mathbf{S}^{\nu}_{\underline{\sigma'}}\right) \leqslant 
\operatorname{dim} \left(\mathbf{S}^{\nu}_{\underline{\sigma}}\right)$ for any $\underline{\sigma'}$ in this neighbourhood. 
We now take $\underline{\sigma}$ to be $\left(q, \sigma_1,\overline{\sigma}_1,...,\sigma_{g_X}, \overline{\sigma}_{g_X}\right)$, the residue along with Weil numbers of $X_0$. 
Also, for any open neighbourhood $\mathcal{U}_{\underline{\sigma}}$ of $\underline{\sigma}$, and $e \gg 0$ sufficiently large
$\underline{\sigma}^{e} = \left(q^{e}, \sigma_1^{e},\overline{\sigma}_1^{e},...,\sigma_{g_X}^{e}, \overline{\sigma}_{g_X}^{e}\right)$ is in $\mathcal{U}_{\underline{\sigma}}$. 
Indeed, let $f$ be such that $f(\underline{\sigma}) \neq 0$ and $D(f) \subseteq \mathcal{U}_{\underline{\sigma}}$. 
Assume for contradiction there exists $N$ such that $f \left(\underline{\sigma}^e\right) \notin \mathcal{U}_{\underline{\sigma}}$ for every $e \geqslant N$.
Then we can write $f \left(\underline{\sigma}^e\right) = \sum_{\lambda \in A} c_{\lambda} \lambda^e$ with index set $A \subseteq \mathbb{C}^{\times}$ and having distinct elements. 
The hypothesis would imply $c_{\lambda} = 0$ for any $\lambda$, which contradicts to $f(\underline{\sigma}) \neq 0$. \\
Note that for any $k \geqslant 1$, the space $\mathbf{S}^{\nu}_{\underline{\sigma}^{k}}[r]$ is exactly $\mathbf{S}^{\nu}_{X/\mathbb{F}_{q^{k}}}[r]$, and we deduce that for $e \gg 0$ such that $\underline{\sigma}^e \in \mathcal{U}_{\underline{\sigma}}$,
\begin{equation*}
\operatorname{dim} \left(\mathbf{S}^{\nu}_{X/\mathbb{F}_{q^{e}}}[r]\right) \leqslant 
\operatorname{dim} \left(\mathbf{S}^{\nu}_{X_0}[r]\right)
\end{equation*}
by upper semi-continuity. This shows the Proposition. 
\end{proof}
To prove the Theorem \ref{thm:tr-inj-lusz}, we then consider the following Lemma
\begin{lma} \label{lma:sub-quo-eq}
Let $\mathcal{P}$ be concave enough, for example take $\mathcal{P}= \mathcal{P}_i$ 
with $i >g_X-1$,
and let $\mathbf{1}_{\bbun_{\alpha}^{\leqslant \mathcal{P}}}$ be the characteristic function of 
$\bbun_{\alpha}^{\leqslant \mathcal{P}}$,
then $\mathbf{1}_{\bbun_{\alpha}^{\leqslant \mathcal{P}}} \cdot \widehat{\mathbf{H}}_{X_0}^{\operatorname{sph},\bun}[\alpha]
\subseteq \mathbf{H}_{X_0}^{\operatorname{sph},\bun}[\alpha]$.
\end{lma}
\begin{proof}[Proof of Lemma \ref{lma:sub-quo-eq}]
	Let us first consider $f \in \mathbf{H}_{X_0}^{\operatorname{sph},\bun}[\alpha]$.
	Suppose $\mathcal{E} \in \operatorname{Supp}(f)$ such that $\mathcal{E} \notin \bbun_{\alpha}^{\leqslant \mathcal{P}}$, we can take $k_0$ to be the first integer such that 
	$\frac{\operatorname{Pol}(\mathcal{E}) - \mathcal{P}(k)}{k(r-k)}$ touch the maximum, $d = \operatorname{Pol}(\mathcal{E})(k_0)$ be the degree and 
	$d'= \frac{\operatorname{Pol}(\mathcal{E})- \mathcal{P}(k_0)}{k_0 (r-k_0)}$.
	Let $\mathcal{E}' \subseteq \mathcal{E}$ (resp. $\mathcal{E}^{''} = \mathcal{E}/\mathcal{E}'$
be the corresponding subbundle (resp. quotient) of $\mathcal{E}$.
Then the constant term of $f$ splits at $k_0$, namely 
$\ct_{(k_0,a), (r-k_0, d-a)}(f)(\mathcal{E}', \mathcal{E}/\mathcal{E}') = c_{\mathcal{E}} f(\mathcal{E})$, 
for some nonzero scalar $c_{\mathcal{E}}$. 
By induction hypothesis: 
\begin{equation*}
\left(\mathbf{1}_{\mathcal{U}_{k_0}''} \boxtimes \mathbf{1}_{\mathcal{U}_{k_0}'}\right) \cdot \ct^{\bun}_{(k_0,a), (r-k_0, d-a)}(f)(\mathcal{E}', \mathcal{E}/\mathcal{E}') \in 
\mathbf{H}_{X_0}^{\operatorname{sph},\bun} \left[(k_0,a)\right] \otimes \mathbf{H}_{X_0}^{\operatorname{sph},\bun} \left[(r-k_0, d-a)\right] 
\end{equation*}
where $\mathcal{U}_{k_0}'$ (resp. $\mathcal{U}_{k_0}''$) is the quasicompact in $\bbun_{(k_0, a)}$ (resp. $\bbun_{(r-k_0, d-a)}$) that bounded by $\widetilde{\mathcal{P}}(j)= \mathcal{P}(j) + d' \cdot j(r-j)$, with $1 \leqslant j < k_0$ 
(resp. bounded by $\widetilde{\mathcal{P}}(j+k_0)$ with $1\leqslant j < r-k_0$). \\
As a consequence, we have 
\begin{equation*}
\begin{aligned}
\mathbf{1}_{\bbun_{\alpha}^{\leqslant \mathcal{P}}} \cdot f =
f- \sum_{k_0=1}^{r-1} \sum_{\substack{a \in \mathbb{Z} \\ a > \mathcal{P}(k_0)}} \eis_{(k_0, a), (r-k_0, d-a)}^{\bun}
\left(\left(\mathbf{1}_{\mathcal{U}_{k_0}''} \boxtimes \mathbf{1}_{\mathcal{U}_{k_0}'}\right) \cdot \ct^{\bun}_{(k_0,a), (r-k_0, d-a)}(f)\right)
\end{aligned}
\end{equation*}
There are finitely many choices of $(k_0, a)$ that contributes to nonzero summand in above.
Since $\mathbf{H}^{\operatorname{sph},\bun}_{X_0}$ is preserved by $\eis^{\bun}$,
we deduce that $\mathbf{1}_{\bbun_{\alpha}^{\leqslant \mathcal{P}}} \cdot f \in \mathbf{H}_{X_0}^{\operatorname{sph},\bun}[\alpha]$.
In general, for $f \in \widehat{\mathbf{H}}_{X_0}^{\operatorname{sph},\bun}[\alpha]$, there exists $\widetilde{f} \in \mathbf{H}_{X_0}^{\operatorname{sph},\bun}[\alpha]$ such that the cutoffs 
$\mathbf{1}_{\bbun_{\alpha}^{\leqslant \mathcal{P}}} \cdot f = \mathbf{1}_{\bbun_{\alpha}^{\leqslant \mathcal{P}}} \cdot \widetilde{f'}$.  
\end{proof}
Note that the Lemma also holds for $X/\mathbb{F}_{q^e}$, 
thus for any $e$ and $i > g_X-1$, the Lemma identifies $\widehat{\mathbf{H}}^{\operatorname{sph},\leqslant \mathcal{P}_i}_{X/\mathbb{F}_{q^e}}[\alpha]$ with the subspace 
$${}'\widehat{\mathbf{H}}^{\operatorname{sph},\leqslant \mathcal{P}_i}_{X/\mathbb{F}_{q^e}}[\alpha] :=
\operatorname{Im} \left(\widehat{\mathbf{H}}^{\operatorname{sph},\bun}_{X/\mathbb{F}_{q^e}} \to \operatorname{Funct}_c \left(\bbun_{\alpha}^{\leqslant \mathcal{P}} \left(\mathbb{F}_{q^e}\right), \mathbb{C}\right)\right)$$
For any $\left\{\mathbf{P}_1,...,\mathbf{P}_s\right\} \subseteq \mathsf{P}^{\bun, \mathsf{W}}_{\alpha}$, such that $\mathbf{P}_i$ distinct with nonzero image restricting to $\bbun_{\alpha}^{\leqslant \mathcal{P}_i}$.
We know $\left\{f_{\mathbf{P}_i}^e:= \operatorname{Tr}\left(\operatorname{Frob}^e, \mathbf{P}_i\right)\right\}$ 
are linearly independent on $\bbun_{\alpha}^{\leqslant \mathcal{P}_i}\left(\mathbb{F}_{q^e}\right)$ when $e \gg 0$. \\
There are finitely many $\mathbf{P} \in \mathsf{P}^{\bun, \mathsf{W}}_{\alpha}$ with $\mathbf{P}|_{\bbun_{\alpha}^{\leqslant \mathcal{P}_i}}$. 
Consider the finite set $\mathsf{P}^{\bun, \leqslant \mathcal{P}_i}_{\alpha}:= \left\{\mathbf{P} \in \mathsf{P}^{\bun, \mathsf{W}}_{\alpha} \longmid \mathbf{P}|_{\bbun_{\alpha}^{\leqslant \mathcal{P}_i}} \neq 0\right\}$, 
Consequently, 
$$\left|\mathsf{P}^{\bun, \leqslant \mathcal{P}_i}_{\alpha}\right| \geqslant 
\operatorname{dim} \left({}'\widehat{\mathbf{H}}^{\operatorname{sph},\leqslant \mathcal{P}_i}_{X_0}[\alpha]\right)$$
The above arguments yield for $e \gg 0$
\begin{equation*}
\left|\mathsf{P}^{\bun, \leqslant \mathcal{P}_i}_{\alpha}\right| \leqslant 
\operatorname{dim} \left({}'\widehat{\mathbf{H}}^{\operatorname{sph},\leqslant \mathcal{P}_i}_{X_{\mathbb{F}_{q^e}}}[\alpha]\right)
\end{equation*}
Then Proposition \ref{prop:slope-e-indp} yields for $e \gg 0$ sufficiently large 
$$\operatorname{dim} \left(\widehat{\mathbf{H}}^{\operatorname{sph},\leqslant \mathcal{P}_i}_{X/\mathbb{F}_{q^e}}[\alpha]\right)
\leqslant 
\operatorname{dim} \left(\widehat{\mathbf{H}}^{\operatorname{sph},\leqslant \mathcal{P}_i}_{X_0}[\alpha]\right)$$
Combine with Lemma \ref{lma:sub-quo-eq}, we have the following sequence of inequalities: 
\begin{equation*}
\left|\mathsf{P}^{\bun, \leqslant \mathcal{P}_i}_{\alpha}\right| \leqslant 
\operatorname{dim} \left({}'\widehat{\mathbf{H}}^{\operatorname{sph},\leqslant \mathcal{P}_i}_{X_{\mathbb{F}_{q^e}}}[\alpha]\right) = 
\operatorname{dim} \left(\widehat{\mathbf{H}}^{\operatorname{sph},\leqslant \mathcal{P}_i}_{X_{\mathbb{F}_q^e}}[\alpha]\right) 
\leqslant 
\operatorname{dim} \left(\widehat{\mathbf{H}}^{\operatorname{sph},\leqslant \mathcal{P}_i}_{X_0}[\alpha]\right) 
\leqslant 
\left|\mathsf{P}^{\bun, \leqslant \mathcal{P}_i}_{\alpha}\right|
\end{equation*}
This shows that elements in $\left\{f_{\mathbf{P}}|_{\bbun_{\alpha}^{\leqslant \mathcal{P}_i}}\right\}_{\mathbf{P}\in \mathsf{P}^{\bun}_{\alpha}}$ are linearly independent for any $i > g_X-1$ and form a basis for $\widehat{\mathbf{H}}_{X_0}^{\operatorname{sph}, \leqslant \mathcal{P}_i}$.
Take $i \to \infty$, this yields that elements in $\left\{f_{\mathbf{P}}\right\}_{\mathbf{P} \in \mathsf{P}^{\bun}_{\alpha}}$ are linearly independent, which concludes the proof.

\clearpage
\section{Singular support of Eisenstein sheaves} \label{sect:ss-eis}
Throughout the Section \ref{sect:ss-eis}, unless otherwise specified, the curve $X$ is taken to be a smooth projective curve over $\mathbb{C}$. 
We are going to study the microlocal behaviour of Eisenstein sheaves. 
\subsection{Stacks of Higgs sheaves and global nilpotent cones}
\subsubsection{Stacks of Higgs sheaves and global nilpotent cones}
Let us denote by $\bhi_{\alpha}$ the (underived) moduli stack of Higgs sheaves on $\bcoh_{\alpha}$, i.e. the functor given by 
\begin{equation*}
S \mapsto \left<(\mathcal{F}, \varphi) \longmid \mathcal{F} \in \bcoh_{\alpha}(S), \varphi \in H^0\left(X_S, \operatorname{End}\left(\mathcal{F}\right) \otimes \Omega_{X_S}^1\right)\right>
\end{equation*}
The map $\varphi$ in the above definition is called a Higgs field.  
Let $\mathbb{T}_{\bcoh_{\alpha}}$ be the tangent complex of $\bcoh_{\alpha}$, then the stack $\bhi_{\alpha}$ is classical truncation of the derived cotangent space of $\bcoh_{\alpha}$: 
\begin{equation*}
\bhi_{\alpha} = {}^{\mathsf{cl}} \mathbf{T}^* \bcoh_{\alpha} = {}^{\mathsf{cl}} \left(\operatorname{Spec}_{\bcoh_{\alpha}} \left(\operatorname{Sym} \left(\mathbb{T}_{\bcoh_{\alpha}}\right)\right)\right)
\end{equation*}
In using the Dolbeault shape of $X$, see \cite{porta2022Twodimensional} and Appendix \ref{sect:app-ana}, the derived stack $\mathbf{T}^* \bcoh= \bbigsqcup_{\alpha} \mathbf{T}^* \bcoh_{\alpha}$ can be identified with $\bcoh \left(X_{\mathsf{Dol}}\right)$. 
Let $\mathsf{r}_{\alpha}: \mathbf{Higgs}_{\alpha} \to \bcoh_{\alpha}$ be the projection map, then the local chart $\bcoh_{\alpha}^{>\mathcal{L}}$ gives rise to a local chart of $\bhi_{\alpha}$. 
Let $\bhi_{\alpha}^{> \mathcal{L}}$ be the following fiber product 
\begin{equation*}
\begin{tikzcd}
	{\bhi_{\alpha}^{> \mathcal{L}}} & {\bhi_{\alpha}} \\
	{\bcoh_{\alpha}^{> \mathcal{L}}} & {\bcoh_{\alpha}}
	\arrow[from=1-1, to=1-2]
	\arrow[from=1-1, to=2-1]
	\arrow[from=1-2, to=2-2]
	\arrow[from=2-1, to=2-2]
\end{tikzcd}
\end{equation*}
Then we have 
\begin{equation*}
\bhi_{\alpha}^{>\mathcal{L}} \cong {}^{\mathsf{cl}} \left(\operatorname{Spec}_{\bcoh_{\alpha}^{>\mathcal{L}}} \left(\operatorname{Sym} \left(\mathbb{T}_{\bcoh_{\alpha}^{> \mathcal{L}}}\right)\right)\right)
\end{equation*}
where the tangent complex $\mathbb{T}_{\bcoh_{\alpha}^{> \mathcal{L}}}$ could be computed explicitly as 
$\left[\mathfrak{g}_{\alpha}^{\mathcal{L}} \otimes \mathcal{O}_{\mathcal{Q}_{\alpha}^{\mathcal{L}}} \to \mathcal{T}_{\mathcal{Q}_{\alpha}^{\mathcal{L}}}\right]$, 
here $\mathfrak{g}_{\alpha}^{\mathcal{L}}= \operatorname{Lie} \left(\mathrm{G}_{\alpha}^{\mathcal{L}}\right)$ and 
$\mathcal{T}_{\mathcal{Q}_{\alpha}^{\mathcal{L}}}$ is the tangent sheaf of variety $\mathcal{Q}_{\alpha}^{\mathcal{L}}$.  
As a consequence, $\bhi_{\alpha}^{>\mathcal{L}}$ could be exhibited as a quotient stack 
$\left[T^*_{\mathrm{G}_{\alpha}^{\mathcal{L}}} \mathcal{Q}_{\alpha}^{\mathcal{L}}\Big/\mathrm{G}_{\alpha}^{\mathcal{L}}\right]$. 
Here for affine group scheme $H$ acting on $Y$, we use the notation $T^*_H Y \subseteq T^* Y$ for the zero of the moment map with respect to the natural Hamiltonian action of $H$ on $T^* Y$. 
Suppose $\mathcal{L}'$ is strongly generated by $\mathcal{L}$, then the open inclusion $j^{\mathcal{L}, \mathcal{L}'}: \bcoh_{\alpha}^{>\mathcal{L}'} \hookrightarrow \bcoh_{\alpha}^{>\mathcal{L}}$ induces an open inclusion 
$j^{\mathcal{L}, \mathcal{L}'}_H: \bhi_{\alpha}^{>\mathcal{L}'} \hookrightarrow \bhi_{\alpha}^{>\mathcal{L}}$, see \cite[(2.11)]{sala2020Cohomological}. 
This gives us an open exhaustion 
$\bhi_{\alpha} = \operatorname{colim}_{\mathcal{L}} \bhi_{\alpha}^{>\mathcal{L}}$.

For a Higgs field $\varphi: \mathcal{F} \to \mathcal{F} \otimes \Omega_X^1$, 
we denote by $\varphi^k$, the $k$-th power of Higgs field, to be the following composition 
$$\varphi^k: \mathcal{F} \xrightarrow{\varphi} \mathcal{F} \otimes \Omega_X^1 \xrightarrow{\varphi \otimes \operatorname{id}_{\Omega_X^1}} \mathcal{F} \otimes (\Omega_X^1)^{\otimes 2} 
\longrightarrow ... \xrightarrow{\varphi^{k-1} \otimes \operatorname{id}_{\Omega_X^1}} \mathcal{F} \otimes (\Omega_X^1)^{\otimes k}$$
And we say $\varphi$ is nilpotent if there exists some $k \geqslant 1$ such that $\varphi^k$ vanishes. 
Restrict to the locus where $\varphi$ is nilpotent, we get a closed substack
$\mathbf{\Lambda}_{\alpha} \subseteq \bhi_{\alpha}$, called the global nilpotent cone, which is first proposed by Laumon in \cite{laumon1988analogue}. 
Moreover, it is known that $\bgn_{\alpha}$ is a Lagrangian in $\bhi_{\alpha}$ (see \cite{ginzburg2001global}). 
The irreducible stack $\bcoh_{\alpha}$ can be regard as the locus in $\bhi_{\alpha}$ such that $\varphi$ is zero. 
However, the Lagrangian $\mathbf{\Lambda}_{\alpha}$ is not irreducible in general (for example $\bcoh_{\alpha}$ is one of the irreducible components).  
All irreducible components of $\bgn_{\alpha}$ can be arranged combinatorially via Jordan stratification, 
which is described explicitly in \cite{bozec2022Irreducible}, for later use, we briefly recall the description: 
\subsubsection{Irreducible components of global nilpotent cones} Let $(\mathcal{F}, \varphi) \in \bgn_{\alpha}$, then 
there exists $s \in \mathbb{N}$ such that $\varphi^s = 0$ and $\varphi^{s-1} \neq 0$.
We abbreviate $\Omega_X^{i}:= (\Omega_X^1)^{\otimes i}$ and $\mathcal{F}_i:= \operatorname{Im}(\varphi^i) \otimes \Omega_X^{-i}$. Put $\mathcal{F}_0:=\mathcal{F}$,
we get two series induced by $\varphi$:
\begin{equation*}
\begin{aligned}
&\mathcal{F}_0 \twoheadrightarrow \mathcal{F}_1 \otimes \Omega_X^1 \twoheadrightarrow \mathcal{F}_2 \otimes \Omega_X^2 \twoheadrightarrow ... \twoheadrightarrow
\mathcal{F}_s \otimes \Omega_X^s =0 \\
&\mathcal{F}_0 \hookleftarrow \mathcal{F}_1 \hookleftarrow \mathcal{F}_2 \hookleftarrow ... \hookleftarrow \mathcal{F}_s =0
\end{aligned}
\end{equation*}
The second series allows us to define $\mathcal{F}_k'':=\mathcal{F}_k\big/\mathcal{F}_{k+1}$ and the first series 
induces 
$$\mathcal{F}_0'' \twoheadrightarrow \mathcal{F}_1'' \otimes \Omega_X^1 \twoheadrightarrow \mathcal{F}_2'' \otimes \Omega_X^2 \twoheadrightarrow ... \twoheadrightarrow
\mathcal{F}_s'' \otimes \Omega_X^s =0$$
We abbreviate $\mathcal{F}_k'' \otimes \Omega_X^k$ as $\mathcal{F}_k''(k\Omega_X)$ and 
denote by $\alpha_k$ the class of $\operatorname{Ker}\left(\mathcal{F}_{k-1}''\left((k-1)\Omega_X\right) \twoheadrightarrow 
\mathcal{F}_k''(k \Omega_X)\right)$, 
we use $\alpha_k(m \Omega)$ to denote the class of $\operatorname{Ker}\left(\mathcal{F}_{k-1}''\left((k-1)\Omega\right) \twoheadrightarrow 
\mathcal{F}_k''(k \Omega_X)\right) \otimes \Omega_X^{m}$,
the series $\boldsymbol{\alpha} = (\alpha_1,..., \alpha_s)$ is called the \textit{Jordan type} of $(\mathcal{F}, \varphi)$,
corresponds to the outer blocks of the following Young tableau:
\begin{align*}
\scalebox{0.6}{
\ytableausetup
 {mathmode, boxsize=4.8em,centertableaux}
\begin{ytableau}
\alpha_{s}   \\
\alpha_{s}(-\Omega) & \alpha_{s-1} \\
\cdots & \cdots & \cdots & \ddots \\
\scriptstyle{\alpha_{s}((1-s) \Omega)} &\scriptstyle \alpha_{s-1}((2-s) \Omega) & ... & \alpha_2(-\Omega)&\alpha_1
\end{ytableau}}
\end{align*}
The sum of all blocks in the Young tableau equals to $\alpha$, 
thus the Jordan type $\bal = (\alpha_1,...,\alpha_s)$ corresponds to $(\mathcal{F}, \varphi)$ should satisfy the following relations:
\begin{equation*}
\sum_{k=1}^{s} k\cdot \operatorname{rk}(\alpha_k) = \operatorname{rk}(\alpha); \quad 
\sum_{k=1}^{s} k \cdot \operatorname{deg}(\alpha_k) - \operatorname{rk}(\alpha_k) \left(\sum_{j=1}^{k-1} j\cdot (2g-2)\right) = \operatorname{deg}(\alpha)
\end{equation*}
For any tuple with coordinates in $\mathbf{Z}^+$ which is potentially a Jordan type of nilpotent Higgs sheaf of class $\alpha$
should satisfy the above condition.
If $\bal$ is such, we say $\bal$ is a Jordan type of $\alpha$ and use the notation $\bal \dashv \alpha$ in \cite{bozec2022Irreducible}.
We have a map $\operatorname{JT}: \bgn_{\alpha} \longrightarrow \left\{\text{Jordan types of }\alpha\right\}$.
\begin{thm}\cite[Corollary 2.5]{bozec2022Irreducible}
For $\bal \dashv \alpha$, we denote by $\bgn_{\bal} \subseteq \bgn_{\alpha}$ the preimage $\operatorname{JT}^{-1}(\bal)$. 
Then this gives a cell decomposition 
$\bgn_{\alpha} = \bbigsqcup_{\bal \dashv \alpha} \bgn_{\bal}$. 
Moreover, the set of irreducible components of $\bgn_{\alpha}$ is given by 
\begin{equation*}
\left\{\overline{\bgn_{\bal}} \longmid \bal \dashv \alpha\right\}, \quad \text{where } \overline{\bgn_{\bal}} \text{ is the Zariski closure of } \bgn_{\bal}
\end{equation*}
\end{thm}
For Jordan type $\bal=(\alpha_1,...,\alpha_s)$, there is a projection 
$\pi_{\bal}: \bgn_{\bal} \longrightarrow \prod_{k=1}^s \bcoh_{\alpha_k}$ given by 
$$\pi_{\bal}:\left(\mathcal{F}, \varphi\right) \mapsto \left(
\operatorname{Ker}\left(\mathcal{F}_{k-1}''\left((k-1)\Omega_X\right) \twoheadrightarrow 
\mathcal{F}_k''(k \Omega_X)\right)\right)$$
which is an iterated vector bundle, hence $\bgn_{\bal}$ is irreducible, 
to show that $\overline{\bgn_{\bal}}$ is exactly the irreducible component of $\bgn_{\alpha}$, it is enough to calculate its dimension,
which is done in \cite{bozec2022Irreducible}. 
Moreover, we describe the closure $\overline{\bgn_{\bal}}$ via a partial order on Jordan type of $\alpha$.
For two Jordan types $\bal=(a_1,...,a_s)$ and $\bbe=(\beta_1,...,\beta_t)$ of $\alpha$, we say $\bbe \preceq \bal$ if the following holds: 
\begin{equation*}
\sum_{h=1}^k \sum_{j=h}^s \alpha_j \left((h-j)(2g-2)\right) \preceq 
\sum_{h=1}^k \sum_{j=h}^t \beta_j \left((h-j)(2g-2)\right)
\end{equation*}
where for each $k$, the sum is over blocks in the first $k$ rows (from bottom to top) in the Young tableau and the relation $\preceq$ is the one in $\mathbf{Z}^+$. 
Thus the minimal Jordan type of $\alpha$ is itself under this order, we denote this Jordan type by $(\alpha)$, in which case $(\mathcal{F}, \varphi) \in \bgn_{(\alpha)}$ is the zero section $\bcoh_{\alpha} \subseteq \mathbf{Higgs}_{\alpha}$.
In general, the closed irreducible components of $\bgn_{\alpha}$ can be described as 
$\overline{\bgn_{\bal}} = \bigsqcup_{\bbe \preceq \bal} \bgn_{\bbe}$.\\
The global nilpotent cone $\bhi$ can also be truncated from a derived substack of $\mathbf{T}^* \bcoh_{\alpha}$. 
Let $X_{\mathsf{Dol}}^{\mathsf{nil}}$ be the relative classifying space $\mathbf{B}_X TX$ with respect to $TX$-action on $X$. 
Then $\bgn=\bigsqcup_{\alpha} \bgn_{\alpha} = {}^{\mathsf{cl}}\bcoh\left(X_{\mathsf{Dol}}^{\mathsf{nil}}\right)$. 

\subsubsection{Parabolic induction/restriction for Higgs} Similar to the diagram over $\bcoh$ to construct $\eis^{\coh}$ and $\ct^{\coh}$, we have induction diagram for $\bhi$ and $\bgn$: 
\begin{equation}
\begin{tikzcd}
	{\bhi_{\alpha} \times \bhi_{\beta}} && {\widetilde{\bhi}_{\alpha, \beta}} && {\bhi_{\alpha+\beta}} \\
	{\bgn_{\alpha} \times \bgn_{\beta}} && {\widetilde{\bgn}_{\alpha, \beta}} && {\bgn_{\alpha + \beta}}
	\arrow["{\mathsf{q}_{\alpha, \beta}^{H}}"', from=1-3, to=1-1]
	\arrow["{\mathsf{p}_{\alpha, \beta}^{H}}", from=1-3, to=1-5]
	\arrow[hook, from=2-1, to=1-1]
	\arrow[hook, from=2-3, to=1-3]
	\arrow["{\mathsf{q}_{\alpha, \beta}^{\Lambda}}"', from=2-3, to=2-1]
	\arrow["{\mathsf{p}_{\alpha, \beta}^{\Lambda}}", from=2-3, to=2-5]
	\arrow[hook, from=2-5, to=1-5]
\end{tikzcd}
\end{equation}
where $\widetilde{\bhi}_{\alpha, \beta}$ is the derived stack classifying following commutative diagrams:
\begin{equation*}
\begin{aligned}
\left<\begin{tikzcd}
{\mathcal{E}'} && {\mathcal{E}''} && {\mathcal{E}} \\
{\mathcal{E}' \otimes \Omega_X^1} && {\mathcal{E}'' \otimes \Omega_X^1} && {\mathcal{E} \otimes \Omega_X^1}
	\arrow["{f}", from=1-1, to=1-3]
	\arrow["{{\varphi'}}", from=1-1, to=2-1]
	\arrow["{g}", from=1-3, to=1-5]
	\arrow["{{\varphi''}}"', from=1-3, to=2-3]
	\arrow["{{\varphi}}", from=1-5, to=2-5]
	\arrow["{f \otimes \Omega_X^1}", from=2-1, to=2-3]
	\arrow["{g \otimes \Omega_X^1}", from=2-3, to=2-5]
\end{tikzcd}
\longmid 
\begin{array}{lll}
\left(\mathcal{E}, \varphi \right)\in \mathbf{Higgs}_{\alpha}; 
\left(\mathcal{E}', \varphi' \right)\in \mathbf{Higgs}_{\beta}; \\
\\
(f, g) \in \operatorname{Ext}^1(\mathcal{E}, \mathcal{E}')
\end{array}\right>
\end{aligned}
\end{equation*}
and the maps $\mathsf{q}^H_{\alpha, \beta}$ (resp. $\mathsf{p}^H_{\alpha, \beta}$) are given by projection to the third and the first column (resp. the middle column). 
The stack $\widetilde{\bgn}_{\alpha, \beta}$ in the bottom is the substack of $\widetilde{\bhi}_{\alpha, \beta}$ by adding the condition that  
both end terms (equivalently, the middle term) of $\varphi', \varphi'', \varphi$ is nilpotent.

\begin{prop}
The maps $\mathsf{q}^H_{\alpha, \beta}$ and $\mathsf{q}^{\Lambda}_{\alpha, \beta}$ are quasi-smooth, the maps 
$\mathsf{p}^H_{\alpha, \beta}$ and $\mathsf{p}^{\Lambda}_{\alpha, \beta}$ are schematic and proper.
\end{prop}
\begin{proof}
For the first half, we need to compute the tangent complex with respect to $\mathsf{q}^H$ or $\mathsf{q}^{\Lambda}$. 
Since the moduli stack $\bhi_{\alpha}$ can also be regarded as stack of coherent sheaves on $T^* X$ with proper supports, 
it suffices to compute the tangent complex for extension diagram on $\bcoh(T^*X)$. In general, for $S$ smooth quasi-projective algebraic surface, we denote by $\overline{C}_S$ the universal coherent sheaf on $\bcoh \left(S\right) \times S$. 
Then the relative cotangent complex is given by 
\begin{equation*}
\mathbb{L}_{\mathsf{q}^H} = \left(\mathsf{q}^H\right)^* 
\left((p_{12})_* \mathcal{H}\mathrm{om}\left((p_{13})^* \overline{C}_S, (p_{23})^* \overline{\mathcal{C}_S} \right)[-1]\right)
\end{equation*}
where the morphisms are: 
\begin{equation*}
\begin{tikzcd}
	& {\bcoh(S) \times \bcoh(S) \times S} & {\bcoh(S) \times \bcoh(S)} && \widetilde{\bcoh}(S) \\
	{\bcoh(S) \times \bcoh(S)} && {\bcoh(S) \times S}
	\arrow["{p_{12}}", from=1-2, to=1-3]
	\arrow["{p_{13}}"', from=1-2, to=2-1]
	\arrow["{p_{23}}", from=1-2, to=2-3]
	\arrow["{\mathsf{q}^H}"', from=1-5, to=1-3]
\end{tikzcd}
\end{equation*}
In particular, for a point $x\in \bcoh(S)$ represented by $\mathcal{F}' \to \mathcal{F}'' \to \mathcal{F}$, the restriction of $x^* \mathbb{L}_{\mathsf{q}^H}$ is $\left(\mathcal{H}\mathrm{om}\left(\mathcal{F}, \mathcal{F}'\right)[1]\right)^{\vee}$.
Thus, we conclude fiberwise the Tor-amplitude of $\mathbb{L}_{\mathsf{q}^H}$ within $[-1, 1]$, which implies that $\mathsf{q}^H$ is quasi-smooth.
The properness is a consequence that the Quot scheme is proper. 
\end{proof}

\subsection{Cohomological Hall algebras} \label{sect:coha-higgs}
\subsubsection{Borel-Moore homologies} We constructed the Hall algebras for curve $X_0$ over $\mathbb{F}_q$, now for a curve $X$ over $\mathbb{C}$, 
the replacement for point-counting of $\bcoh_{\alpha}$ is the Borel-Moore homology of $\bhi$.

For scheme $Y \in \mathsf{Sch}_{\operatorname{ft}}$ of finite type over $\mathbf{k}=\mathbb{C}$, consider the complex
$C_{\bullet}^{\operatorname{BM}} \left(Y\right) = R\Gamma \left(Y, \pi^! \mathbb{C}\right)$ with $\pi: Y\to \operatorname{pt}$.
We denote by $H_{\bullet}^{\operatorname{BM}} \left(Y\right)$ the cohomology of the complex $C_{\bullet}^{\operatorname{BM}}\left(Y\right)$ and refer it as the Borel-Moore homology of $Y$. It has following properties: \\
(i) For $f: Y\to Z$ proper, the counit map $f_* f^! \to \operatorname{Id}$ induces proper pushforward on Borel-Moore homology: 
$f_*: H_{\bullet}^{\operatorname{BM}}(Y) \to H_{\bullet}^{\operatorname{BM}}(Z)$. \\
(ii) For $f: Y \to Z$ locally complete intersection (l.c.i in short) of relative dimension $d$, then the unit $\operatorname{Id} \to f_* f^!$ induces pullback on Borel-Moore homology: $f^!: H_{\bullet}^{\operatorname{BM}}(Z) \to H_{\bullet+2d}^{\operatorname{BM}}(Y)$. \\
Now let $\mathcal{X}$ be an Artin stack and $\mathsf{Sm}_{\mathcal{X}}$ be smooth cover of $\mathcal{X}$ with $(S,s) \in \mathsf{Sm}_{\mathcal{X}}$ contains $S \in \mathsf{Sch}_{\operatorname{ft}}, s:S \to X$ smooth of relative dimension $d_s$. 
Then the Borel-Moore complex for $\mathcal{X}$ is defined to be 
$\operatorname{lim}_{(S,s) \in \mathsf{Sm}_{\mathcal{X}}} C_{\bullet}^{\operatorname{BM}}(S)[2 d_s]$, 
the limit is taken over $*$-pullback among smooth translations. Write $H_{\bullet}^{\operatorname{BM}} \left(\mathcal{X}\right)$ the corresponding homology with same properties as schemes.

\subsubsection{CoHA for Higgs sheaves} Now we turn to $H_{\bullet}^{\operatorname{BM}} \left(\bhi\right):= \bigoplus_{\alpha} H_{\bullet}^{\operatorname{BM}} \left(\bhi_{\alpha}\right)$ and we want to endow it with a multiplication structure
given by pull-push along the extension diagram, analogous to that of the Hall algebra $\mathbf{H}_{X_0}$. 
The problem is that $\mathsf{q}^H$ is only quasi-smooth, but not l.c.i, so it is not clear that the pull-push functor $\eis^H_{\alpha, \beta}:= \left(\mathsf{p}^H_{\alpha, \beta}\right)_! \left(\mathsf{q}^H_{\alpha, \beta}\right)^*$
would induce a product on Borel-Moore homology. There are several approaches to define an associative algebra structure on $H_{\bullet}^{\operatorname{BM}} \left(\bhi\right)$, for example \cite{kapranov2022cohomological}, \cite{porta2022Twodimensional} and they turn out to be equivalent. 
We adopt here the method in \cite{minets2020Cohomological} and \cite{sala2020Cohomological} by defining the product on local charts. 
Recall we have $\bhi_{\alpha}^{> \mathcal{L}} \cong \left[T_{\mathrm{G}_{\alpha}^{\mathcal{L}}}^* \mathcal{Q}_{\alpha}^{\mathcal{L}}\big/\mathrm{G}_{\alpha}^{\mathcal{L}}\right]$. 
Let $\widetilde{\bhi}_{\alpha, \beta}^{\mathcal{L}, \mathcal{L}'} \subseteq \widetilde{\bhi}_{\alpha, \beta}$ be the substack that 
\begin{equation*}
\mathsf{p}^{H}_{\alpha, \beta} \left((\mathcal{E}, \mathcal{E}', \mathcal{E}'', \phi, \phi', \phi'')\right) 
\in \bhi_{\alpha+\beta}^{>\mathcal{L}'}
\text{ and }
\mathsf{q}^{H}_{\alpha, \beta} \left((\mathcal{E}, \mathcal{E}', \mathcal{E}'', \phi, \phi', \phi'')\right) 
\in \bhi_{\alpha,\beta}^{>\mathcal{L}}
\end{equation*}
The stacks appear in the extension diagram 
$$\bhi_{\alpha}^{>\mathcal{L}} \times \bhi_{\beta}^{>\mathcal{L}} \xleftarrow{\left(\mathsf{q}_{\alpha, \beta}^H\right)^{\mathcal{L}, \mathcal{L}'}} \widetilde{\bhi}_{\alpha, \beta}^{\mathcal{L}, \mathcal{L}'} 
\xrightarrow{\left(\mathsf{p}_{\alpha, \beta}^H\right)^{\mathcal{L}, \mathcal{L}'}} \bhi^{>\mathcal{L}'}_{\alpha+\beta}$$ 
are in fact quotient stacks. 
We use the notation in \cite{sala2020Cohomological}: 
\begin{equation*}
Y= \mathcal{Q}_{\alpha}^{\mathcal{L}} \times \mathcal{Q}_{\beta}^{\mathcal{L}}; \quad M= \mathrm{G}_{\alpha}^{\mathcal{L}} \times \mathrm{G}_{\beta}^{\mathcal{L}} \subseteq P=P_{\alpha,\beta}^{\mathcal{L}} \subseteq G=G_{\alpha+\beta}^{\mathcal{L}}; \quad 
X'= Y \overset{P}{\times} G; \quad X''= \mathcal{Q}_{\alpha+\beta}^{\mathcal{L}, \mathcal{L}'}; \quad W= \widetilde{\mathcal{Q}}_{\alpha, \beta}^{\mathcal{L}, \mathcal{L}'}
\end{equation*}
Then $\bhi_{\alpha}^{\mathcal{L}} \times \bhi_{\beta}^{>\mathcal{L}} \cong \left[T_G^* X' \big/G\right], \bhi_{\alpha+\beta}^{>\mathcal{L}'} \cong \left[T_G^* X'' \big/G\right]$ and 
$\widetilde{\bhi}_{\alpha, \beta}^{\mathcal{L}, \mathcal{L}'}$ is isomorphic to 
$$\left[T_W^*(X' \times X'') \cap \left(T_G^* X' \times T_G^* X''\right) \big/G\right]=: \left[Z\big/G\right]$$
where $T_W^* (X' \times X'')$ is the conormal bundle of smooth subscheme $W$ in $X' \times X''$.
Thus the local extension diagram of Higgs sheaves fits into the $G$-equivariant version following correspondence:
\begin{equation*}
\begin{tikzcd}
	{T_G^* X'} && Z && {T_G^* X''} \\
	{T^* X'} && {T_W^* (X' \times X'')} && {T^* X''}
	\arrow[from=1-1, to=2-1]
	\arrow["{\overline{\Phi}}"', from=1-3, to=1-1]
	\arrow["{\overline{\Psi}}", from=1-3, to=1-5]
	\arrow[from=1-3, to=2-3]
	\arrow[from=1-5, to=2-5]
	\arrow["\Phi"', from=2-3, to=2-1]
	\arrow["\Psi", from=2-3, to=2-5]
\end{tikzcd}
\end{equation*}
where the left square in the diagram is cartesian. Combine with the properties of (equivariant) Borel-Moore homology, we have the following Theorem in \cite{sala2020Cohomological}. 
\begin{thm}\label{thm:coha-loc-h}\cite[Theorem 3.3]{sala2020Cohomological}
(1) Let $\mathcal{L}, \mathcal{L}'$ be as above, the functor $\left(\left(\mathsf{p}_{\alpha, \beta}^H\right)^{\mathcal{L}, \mathcal{L}'}\right)_* \left(\left(\mathsf{q}_{\alpha, \beta}^H\right)^{\mathcal{L}, \mathcal{L}'}\right)^!$ induces a map $\mathsf{m}_{\alpha, \beta}^{\mathcal{L}, \mathcal{L}'}: 
H_{\bullet}^{\operatorname{BM}} \left(\bhi_{\alpha}^{\mathcal{L}} \times \bhi_{\beta}^{>\mathcal{L}}\right) \longrightarrow 
H_{\bullet}^{\operatorname{BM}} \left(\bhi_{\alpha+\beta}^{>\mathcal{L}'}\right)$. \\
(2) The collection of maps $\mathsf{m}_{\alpha, \beta}^{\mathcal{L}, \mathcal{L}'}$ for various $\mathcal{L}, \mathcal{L}'$ gives rise to a map $$\eis^H_{\alpha, \beta}: 
H^{\operatorname{BM}}_{\bullet} \left(\bhi_{\alpha} \times \bhi_{\beta}\right) \longrightarrow H^{\operatorname{BM}}_{\bullet} \left(\bhi_{\alpha+\beta}\right)$$
Moreover. $\eis^H_{\alpha,\beta}$ endows $H_{\bullet}^{\operatorname{BM}} \left(\bhi\right)$ structure of an associative algebra. 
\end{thm}
\noindent For Theorem \ref{thm:coha-loc-h}(1), one can show that restrict to the local chart, $\left(\mathsf{q}_{\alpha, \beta}^H\right)^{\mathcal{L}, \mathcal{L}'}$ is l.c.i and thus one has refined Gysin pullback. 
To prove (2), one need to check that if there is tuple $(\mathcal{L}_1, \mathcal{L}_2, \mathcal{L}_3)$ such that $\mathcal{L}_{i+1}$ is strongly generated by $\mathcal{L}_i$, then 
$\mathsf{m}_{\alpha, \beta}^{\mathcal{L}_1, \mathcal{L}_3} = \mathsf{m}_{\alpha, \beta}^{\mathcal{L}_2, \mathcal{L}_3} \circ \left(j^{\mathcal{L}_1, \mathcal{L}_2}_{H}\right)^!$ and 
$\mathsf{m}_{\alpha, \beta}^{\mathcal{L}_1, \mathcal{L}_3} = \left(j^{\mathcal{L}_2, \mathcal{L}_3}_{H}\right)^! \circ \mathsf{m}_{\alpha, \beta}^{\mathcal{L}_1, \mathcal{L}_2}$ hold.  
For the associativity, it suffices to show $\mathsf{m}^{\mathcal{L}, \mathcal{L}'}$ does not depend on the order of multiplication. The associativity is proved in \cite[Theorem 2.2]{minets2020Cohomological}. 
Also, let $\bgn_{\alpha}^{>\mathcal{L}}:= \bgn_{\alpha} \times_{\bhi_{\alpha}} \bhi_{\alpha}^{>\mathcal{L}}$ 
and $\widetilde{\bgn}_{\alpha, \beta}^{\mathcal{L}, \mathcal{L}'} \subseteq \widetilde{\bhi}_{\alpha, \beta}^{\mathcal{L}, \mathcal{L}'}$ such that $\phi, \phi'$ nilpotent. 
Then we have a commutative diagram: 
\begin{equation}
\begin{tikzcd}
	{\bhi_{\alpha}^{>\mathcal{L}} \times \bhi_{\beta}^{>\mathcal{L}}} && {\widetilde{\bhi}_{\alpha, \beta}^{\mathcal{L}, \mathcal{L}'}} && {\bhi^{>\mathcal{L}'}_{\alpha+\beta}} \\
	{\bgn_{\alpha}^{>\mathcal{L}} \times \bgn_{\beta}^{>\mathcal{L}}} && {\widetilde{\bgn}_{\alpha, \beta}^{\mathcal{L}, \mathcal{L}'}} && {\bgn^{>\mathcal{L}'}_{\alpha+\beta}}
	\arrow["{\left(\mathsf{q}_{\alpha, \beta}^H\right)^{\mathcal{L}, \mathcal{L}'}}"', from=1-3, to=1-1]
	\arrow["{\left(\mathsf{p}_{\alpha, \beta}^H\right)^{\mathcal{L}, \mathcal{L}'}}", from=1-3, to=1-5]
	\arrow["{i_{\alpha,\beta}^{\mathcal{L}}}", hook', from=2-1, to=1-1]
	\arrow["{\widetilde{i}_{\alpha,\beta}^{\mathcal{L}, \mathcal{L}'}}"', hook', from=2-3, to=1-3]
	\arrow["{\left(\mathsf{q}_{\alpha, \beta}^{\Lambda}\right)^{\mathcal{L}, \mathcal{L}'}}"', from=2-3, to=2-1]
	\arrow["{\left(\mathsf{p}_{\alpha, \beta}^{\Lambda}\right)^{\mathcal{L}, \mathcal{L}'}}", from=2-3, to=2-5]
	\arrow["{i_{\alpha+\beta}^{\mathcal{L}'}}"', hook', from=2-5, to=1-5]
\end{tikzcd}
\label{diag:loc-higgs-gn}
\end{equation}
such that the left square in the diagram \ref{diag:loc-higgs-gn} is cartesian. Apply the similar arguments in Theorem \ref{thm:coha-loc-h} gives the morphism for Borel-Moore homology on global nilpotent cone:
\begin{equation*}
\begin{aligned}
\eis^\Lambda_{\alpha, \beta}&: H^{\operatorname{BM}}_{\bullet} \left(\bgn_{\alpha} \times \bgn_{\beta}\right) \longrightarrow H^{\operatorname{BM}}_{\bullet} \left(\bgn_{\alpha+\beta}\right)
\end{aligned}
\end{equation*} 
There is also an associative algebra structure on $H_{\bullet}^{\operatorname{BM}} \left(\bgn\right):= \bigoplus_{\alpha} H_{\bullet}^{\operatorname{BM}} \left(\bgn_{\alpha}\right)$, 
and the proper pushforward with respect to $i_{\alpha}: \bgn_{\alpha} \hookrightarrow \bhi_{\alpha}$ induces algebra morphism 
$H_{\bullet}^{\operatorname{BM}} \left(\bgn\right) \longrightarrow H_{\bullet}^{\operatorname{BM}} \left(\bhi\right)$.
\begin{define}
We call the algebras $H_{\bullet}^{\operatorname{BM}} \left(\bhi\right)$ resp. $H_{\bullet}^{\operatorname{BM}} \left(\bgn\right)$ the \textbf{cohomological Hall algebra}(in short=CoHA) of Higgs sheaves (resp. nilpotent Higgs sheaves). 
\end{define}
The irreducible component $\bgn_{\bal}$ of $\bgn_{\alpha}$ corresponds to an element $\left[\bgn_{\bal}\right] \in H_{\operatorname{top}}^{\operatorname{BM}} \left(\bgn_{\alpha}\right) = H_{2\operatorname{dim}(\bgn_{\alpha})}^{\operatorname{BM}} \left(\bgn_{\alpha}\right)$. 
Also, we can calculate the relative dimension of 
$\left(\mathsf{q}_{\alpha, \beta}^{\Lambda}\right)^{\mathcal{L}, \mathcal{L}'}$, which is the same as 
$\left(\mathsf{q}_{\alpha, \beta}^{H}\right)^{\mathcal{L}, \mathcal{L}'}$. 
Use the quotient stack expression, it remains to look at the map $\overline{\Phi}: Z \to T_G^* X'$, 
since the square $(\overline{\Phi}, \Phi)$ is cartesian, 
we have 
\begin{equation*}
\begin{aligned}
\operatorname{rel.dim}(\overline{\Phi})&= \operatorname{rel.dim}(\Phi) = 
\operatorname{dim} \left(T_W^* \left(X' \times X''\right)\right) - \operatorname{dim} (T^* X') = \operatorname{dim} \left(X' \times X''\right) - \operatorname{dim} (T^* X') \\
&= \operatorname{dim} \left(\bcoh_{\alpha+\beta}^{\mathcal{L}, \mathcal{L}''}\right) - \operatorname{dim} \left(\bcoh_{\alpha}^{> \mathcal{L}} \times \bcoh_{\beta}^{> \mathcal{L}}\right)
= \operatorname{dim} \left(\bcoh_{\alpha+\beta}\right) - \operatorname{dim} \left(\bcoh_{\alpha} \times \bcoh_{\beta}\right)
\end{aligned}
\end{equation*}
Thus we deduce that $\eis_{\alpha+\beta}^{\Lambda}$ sends $H_{\operatorname{top}}^{\operatorname{BM}} \left(\bgn_{\alpha} \times \bgn_{\beta}\right) \longrightarrow H_{\operatorname{top}}^{\operatorname{BM}} \left(\bgn_{\alpha+\beta}\right)$ and 
$H_{\operatorname{top}}^{\operatorname{BM}} \left(\bgn\right)= \bigoplus_{\alpha} H_{\operatorname{top}}^{\operatorname{BM}} \left(\bgn_{\alpha}\right)$ is a subalgebra of $H_{\bullet}^{\operatorname{BM}} \left(\bgn\right)$. 

\subsection{Dimensional reduction and coproducts on CoHAs}
In this section we are going to construct product/coproduct on the Borel-Moore homology of Higgs sheaves via DT-sheaves. 
First, note that the construction of Borel-Moore homology can be generalized to derived Artin stacks, as well as derived analytic stacks, see \cite{khan2019Virtual}. Also it is proved \textit{loc. cit} that the Borel-Moore homology is insensitive to the derived structure:
\begin{lma}\cite[Theorem 2.19]{khan2019Virtual}
Let $\mathcal{X}$ be a derived stack and ${}^{\mathsf{cl}} \mathcal{X}$ the classical truncation, then there is an isomorphism $H_{\bullet}^{\operatorname{BM}} \left({}^{\mathsf{cl}} \mathcal{X}\right) \xrightarrow{\cong} H_{\bullet}^{\operatorname{BM}} \left(\mathcal{X}\right)$ induced by $*$-pushforward along ${}^{\mathsf{cl}} \mathcal{X} \hookrightarrow \mathcal{X}$.
\end{lma}
From the construction of analytification functor (see Appendix \ref{sect:app-ana}), we can detect an equivalence for derived Artin stack $\mathcal{X}$: $H_{\bullet}^{\operatorname{BM}} \left(\mathcal{X}\right) \cong H_{\bullet}^{\operatorname{BM}} \left(\mathcal{X}^{\operatorname{an}}\right)$. 
Combine Theorem \ref{thm:an-map-coh}, we deduce the following sequences of isomorphisms: 
\begin{equation*}
\begin{aligned}
H_{\bullet}^{\operatorname{BM}} \left(\bhi_{\alpha}\right) \cong H_{\bullet}^{\operatorname{BM}} \left(\bcoh_{\alpha} \left(X_{\mathsf{Dol}}\right)\right) 
\cong H_{\bullet}^{\operatorname{BM}} \left(\left(\bcoh_{\alpha}\left(X_{\mathsf{Dol}}\right)\right)^{\operatorname{an}}\right) 
\cong H_{\bullet}^{\operatorname{BM}} \left(\mathbf{AnCoh} \left(X_{\mathsf{Dol}}^{\operatorname{an}}\right)\right) 
\cong H_{\bullet}^{\operatorname{BM}} \left(\bhi_{\alpha}^{\operatorname{an}}\right) \\
H_{\bullet}^{\operatorname{BM}} \left(\bgn_{\alpha}\right) \cong H_{\bullet}^{\operatorname{BM}} \left(\bcoh_{\alpha} \left(X_{\mathsf{Dol}}^{\mathsf{nil}}\right)\right) 
\cong H_{\bullet}^{\operatorname{BM}} \left(\left(\bcoh_{\alpha}\left(X_{\mathsf{Dol}}^{\mathsf{nil}}\right)\right)^{\operatorname{an}}\right) 
\cong H_{\bullet}^{\operatorname{BM}} \left(\mathbf{AnCoh} \left((X_{\mathsf{Dol}}^{\mathsf{nil}})^{\operatorname{an}}\right)\right) 
\cong H_{\bullet}^{\operatorname{BM}} \left(\bgn_{\alpha}^{\operatorname{an}}\right)
\end{aligned}
\end{equation*}

\subsubsection{(-1)-shifted cotangent stack}  For any integer $n$ and a derived Artin stack $\mathfrak{X}$ we can consider the $n$-shifted cotangent stack $\mathbf{T}^*[n] \mathfrak{X} = \operatorname{Spec}_{\mathfrak{X}} \left(\operatorname{Sym} \left(\mathbb{T}_{\mathfrak{X}}[-n]\right)\right)$. 
When $\mathfrak{X}$ is moduli stack of objects of a 2-Calabi-Yau category, $\mathfrak{X}$ is quasi-smooth and $0$-shifted symplectic, 
its $(-1)$-shifted cotangent $\mathfrak{Y}:=\mathbf{T}^*[-1] \mathfrak{X}$ is $(-1)$-shifted symplectic
(see \ref{sect:s-symp} for the definition of shifted symplectic structures). 
Also, a point in $\mathfrak{Y}$ corresponds to a pair $\left(\mathcal{F}, \phi\right)$, where $\mathcal{F}$ is a point in $\mathfrak{X}$ and $\phi$ is an endomorphism of $\mathcal{F}$. \\
In particular, for the symplectic surface $T^* X$, we have an isomorphism $\omega_{T^* X} \cong \mathcal{O}_{T^* X}$ between the canonical sheaf and the structure sheaf, thus it is 2-Calabi-Yau. 
The total space satisfies $\operatorname{Tot}_{T^* X}\left(\omega_{T^* X}\right) \cong T^* X \times \mathbb{A}^1$, 
which is a Calabi-Yau threefold and we denote it by $Y$. 
We use $\boldsymbol{\mathfrak{M}}_{T^* X}$ (resp. $\boldsymbol{\mathfrak{M}}_{Y}$) to denote the derived moduli stack of coherent sheaves on $T^* X$ (resp. $Y$) with proper support on $T^* X$ direction. 

The quasi-smooth derived stack $\boldsymbol{\mathfrak{M}}_{T^* X}$ can be identified with $\bcoh \left(X_{\mathsf{Dol}}\right)$ via Beauville-Narasimhan-Ramanan correspondence 
and $\bsym{\mathfrak{M}}_Y \cong \mathbf{T}^*[-1] \bsym{\mathfrak{M}}_{T^* X}$ can be identified with the $(-1)$-shifted cotangent stack, which is $(-1)$-shifted symplectic. 
A point in $\bsym{\mathfrak{M}}_Y$ is thus given by data $(\mathcal{F}, \varphi, \phi)$, where $(\mathcal{F}, \varphi)$ is a Higgs sheaf and $\phi$ is an endomorphism on $\mathcal{F}$ which is compatible with $\varphi$.

Consider also an analytic version of above, 
we can regard $\bsym{\mathfrak{M}}_{T^* X}^{\operatorname{an}}$ as $\mathbf{AnCoh} \left(X_{\mathsf{Dol}}^{\operatorname{an}}\right)$ and
$\bsym{\mathfrak{M}}_{Y}^{\operatorname{an}}$ is the substack of $\mathbf{AnCoh} \left(T^*X^{\operatorname{an}} \times \mathbb{C}\right)$ with compact support condition on $T^* X^{\operatorname{an}}$ direction. \\
In the analytic setup, for $U \subseteq \mathbb{C}$ an open subset of $\mathbb{C}$, we define a substack 
$$\bsym{\mathfrak{M}}_{T^*X^{\operatorname{an}} \times U}^{\operatorname{an}} \subseteq \bsym{\mathfrak{M}}_{T^*X^{\operatorname{an}} \times \mathbb{C}}^{\operatorname{an}} = \bsym{\mathfrak{M}}_{Y}^{\operatorname{an}}$$
by requiring the eigenvalues of $\phi$ are contained in $U$, we abbreviate $\bsym{\mathfrak{M}}_{T^*X^{\operatorname{an}} \times U}^{\operatorname{an}}$ as $\bsym{\mathfrak{M}}_{U}^{\operatorname{an}}$. 
\begin{lma} \cite[Lemma 6.2]{davison2026Hecke}
The analytic substack $\bsym{\mathfrak{M}}_U^{\operatorname{an}}$ is open in $\bsym{\mathfrak{M}}_Y^{\operatorname{an}}$. 
\end{lma}

\subsubsection{canonical orientation} We refer to \ref{sect:d-crit} for the definition of d-critical structures, orientation and the notion of DT sheaves. 
Let $\mathfrak{X}$ be a derived Artin stack, for its $(-1)$-shifted cotangent stack $\mathfrak{Y} = \mathbf{T}^*[-1] \mathfrak{X}$, 
$\mathfrak{Y}$ carries a canonical d-critical structure $s^{\operatorname{std}}$. 
Moreover, there is a canonical orientation on $\mathfrak{Y}$. Let $\pi: \mathfrak{Y} \to \mathfrak{X}$ be the projection, then we have the following distinguished triangle: 
\begin{equation*}
\pi^* \mathbb{L}_{\mathfrak{X}} \longrightarrow \mathbb{L}_{\mathfrak{Y}} \to \pi^* \mathbb{T}_{\mathfrak{X}}
\end{equation*}
Denote $\mathcal{X} = {}^{\mathsf{cl}}\mathfrak{X}, \mathcal{Y} = {}^{\mathsf{cl}} \mathfrak{Y}$ and $\pi^{\operatorname{red}}: \mathcal{Y}^{\operatorname{red}} \to \mathcal{X}^{\operatorname{red}}$. 
Then we have a square root of $\widehat{\operatorname{det}\left(\mathbb{L}_{\mathfrak{Y}}\right)}:= \operatorname{det} \left(\mathbb{L}_{\mathfrak{Y}}|_{\mathcal{Y}^{\operatorname{red}}}\right)$, given by 
$\left(\pi^{\operatorname{red}}\right)^* \left(\widehat{\operatorname{det}\left(\mathbb{L}_{\mathfrak{X}}\right)}\right)$. 
In fact, we can consider the following composition 
\begin{equation*}
\begin{aligned}
\mathbf{o}_{\mathfrak{Y}}^{\operatorname{std}}: &\left(\left(\pi^{\operatorname{red}}\right)^* \left(\widehat{\operatorname{det}\left(\mathbb{L}_{\mathfrak{X}}\right)}\right) \right)^{\otimes 2} \longrightarrow 
\left(\pi^{\operatorname{red}}\right)^* \left(\widehat{\operatorname{det}\left(\mathbb{L}_{\mathfrak{X}}\right)}\right)  \otimes \left(\pi^{\operatorname{red}}\right)^* \left(\widehat{\operatorname{det}\left(\mathbb{T}_{\mathfrak{X}}\right)}\right)^{-1} \\
\longrightarrow &\left(\pi^{\operatorname{red}}\right)^* \left(\widehat{\operatorname{det}\left(\mathbb{L}_{\mathfrak{X}}\right)}\right) \otimes \left(\pi^{\operatorname{red}}\right)^* \left(\widehat{\operatorname{det}\left(\mathbb{T}_{\mathfrak{X}}[1]\right)}\right) 
\longrightarrow \widehat{\operatorname{det} \left(\mathbb{L}_{\mathfrak{Y}}\right)}  
\end{aligned}
\end{equation*}
all the arrows are isomorphisms, the last arrow is induced from the above distinguished triangle. 
For the first and the second arrow, we use the properties of determinants \cite[Lemma 2.14]{kinjo2022Dimensional} that 
\begin{equation*}
\widehat{\operatorname{det}(E)}^{-1} \cong \widehat{\operatorname{det}(E^{\vee})}
\cong \widehat{\operatorname{det}(E[1])}
\end{equation*}
We refer $\mathbf{o}_{\mathfrak{Y}}^{\operatorname{std}}$ as the canonical orientation on $(-1)$-shifted cotangent stacks. \\
In Theorem \ref{thm:dt-exist}, we see that for a given d-critical structure $s$ and a fixed orientation $\mathbf{o}$, one can construct the DT sheaf. 
In our case, we take the canonical d-critical structure and canonical orientation on $\mathfrak{Y}= \mathbf{T}^*[-1] \mathfrak{X}$ and abbreviate the corresponding DT-sheaf on it to be $\bsym{\varphi}$. 
\subsubsection{Dimensional reduction}
We have the following dimensional reduction result:
\begin{thm} \label{thm:-1-shift-dt}
\cite[Theorem 4.14]{kinjo2022Dimensional} 
Let $\mathfrak{X}$ be a quasi-smooth derived Artin stack, $\mathfrak{Y}=\mathbf{T}^*[-1] \mathfrak{X}$, denote $\pi_{\mathfrak{X}}: \mathfrak{Y} \to \mathfrak{X}$ the projection, then there are natural isomorphisms
\begin{equation*}
(\pi_{\mathfrak{X}})_* \left(\bsym{\varphi}\right) \cong \mathbb{D}\mathbb{C}_{\mathfrak{X}} \left[-\operatorname{vdim} \left({}^{\mathsf{cl}}\mathfrak{X}\right)\right]; \qquad 
(\pi_{\mathfrak{X}})_! \left(\bsym{\varphi}\right) \cong \mathbb{C}_{\mathfrak{X}} \left[\operatorname{vdim} \left({}^{\mathsf{cl}}\mathfrak{X}\right)\right] 
\end{equation*}
\end{thm}
In particular, take $\mathfrak{X}$ to be $\bsym{\mathfrak{M}}_{T^* X}$ and $\mathfrak{Y}$ to be $\bsym{\mathfrak{M}}_Y$,
the projection $\pi_{T^*X}: \mathbf{T}^*[-1] \bsym{\mathfrak{M}}_{T^* X} \to \bsym{\mathfrak{M}}_{T^* X}$ induces a natural isomorphism $\left(\pi_{T^* X}\right)_* \left(\bsym{\varphi}\right) \cong \mathbb{D}\mathbb{C}_{\bsym{\mathfrak{M}}_{T^* X}} \left[-\operatorname{vdim} \left({}^{\mathsf{cl}}\bsym{\mathfrak{M}}_{T^* X}\right)\right]$, which implies
\begin{equation*}
H^{\bullet} \left(\bsym{\mathfrak{M}}_Y, \bsym{\varphi}\right) \cong H_{\operatorname{vdim}(\bsym{\mathfrak{M}}_{T^*X}) - \bullet}^{\operatorname{BM}} \left(\bsym{\mathfrak{M}}_{T^* X}\right)
\cong H_{\operatorname{vdim}(\bsym{\mathfrak{M}}_{T^*X}) - \bullet}^{\operatorname{BM}} \left(\bhi\right)
\end{equation*}
Namely the Borel-Moore homology of Higgs sheaves can be recovered from the hypercohomology of the DT-sheaf. 
Denote by $\bsym{\varphi}^{\operatorname{an}}$ the analytic version of DT sheaf on $\bsym{\mathfrak{M}}_Y^{\operatorname{an}}$, we have similarly 
\begin{equation*}
H^{\bullet} \left(\bsym{\mathfrak{M}}_Y^{\operatorname{an}}, \bsym{\varphi}^{\operatorname{an}}\right) \cong H_{\operatorname{vdim}(\bsym{\mathfrak{M}}_{T^*X}^{\operatorname{an}}) - \bullet}^{\operatorname{BM}} \left(\bsym{\mathfrak{M}}_{T^* X}^{\operatorname{an}}\right)
\cong H_{\operatorname{vdim}(\bsym{\mathfrak{M}}_{T^*X}) - \bullet}^{\operatorname{BM}} \left(\bhi^{\operatorname{an}}\right)
\end{equation*}
For $U \subseteq \mathbb{C}$ convex open, let $\bsym{\varphi}^{\operatorname{an}}_U \in \mathsf{Perv} \left(\bsym{\mathfrak{M}}_U^{\operatorname{an}}\right)$ be the restriction of $\bsym{\varphi}^{\operatorname{an}}$ along the inclusion
$\bsym{\mathfrak{M}}_U^{\operatorname{an}} \subseteq \bsym{\mathfrak{M}}_Y^{\operatorname{an}}$. 

\begin{prop} \label{prop:open-dt-eq}
Let $U$ be a convex open subset in $\mathbb{C}$, then the restriction induces an isomorphism $$R\Gamma\left(\bsym{\mathfrak{M}}_Y^{\operatorname{an}}, \bsym{\varphi}^{\operatorname{an}}\right) \cong 
R\Gamma\left(\bsym{\mathfrak{M}}_U^{\operatorname{an}}, \bsym{\varphi}_U^{\operatorname{an}}\right)$$
\end{prop}
\subsubsection{The multiplication structure} 
The Hall multiplication $\eis^H$ on $H_{\bullet}^{\operatorname{BM}} \left(\bhi\right)$ can be reinterpreted in terms of DT-sheaf $\bsym{\varphi}$. \\
We let $\mathfrak{X}$ be the derived stack of a 2-CY category, with $\mathfrak{Y}=\mathbf{T}^*[-1]\mathfrak{X}$, 
let $\Gamma = \pi_0 \left(\mathfrak{X}\right) = \pi_0(\mathfrak{Y})$ and set 
\begin{equation*}
\operatorname{Grad} \left(\mathfrak{X}\right):= \mathbf{Maps} \left(\mathbf{B}\mathbb{G}_m, \mathfrak{X}\right); \quad 
\operatorname{Filt}(\mathfrak{X}):= \mathbf{Maps} \left(\mathbb{A}^1\big/\mathbb{G}_m, \mathfrak{X}\right). 
\end{equation*} 
correspond to the $\mathbb{G}_m$-fixed point and attractor of $\mathfrak{X}$ respectively. 
One can also define $\operatorname{Grad}(\mathfrak{Y})$ and $\operatorname{Filt}(\mathfrak{Y})$ in the same manner. 
The diagram $\mathbf{B}\mathbb{G}_m \to \mathbb{A}^1/\mathbb{G}_m \leftarrow \operatorname{pt}$ induces the following diagrams
\begin{equation}
\operatorname{Grad} \left(\mathfrak{X}\right) \stackrel{\operatorname{gr}}{\longleftarrow}
\operatorname{Filt}(\mathfrak{X}) \stackrel{\operatorname{ev}}{\longrightarrow} \mathfrak{X}; \quad 
\operatorname{Grad} \left(\mathfrak{Y}\right) \stackrel{\widetilde{\operatorname{gr}}}{\longleftarrow}
\operatorname{Filt}(\mathfrak{Y}) \stackrel{\widetilde{\operatorname{ev}}}{\longrightarrow} \mathfrak{Y}
\label{diag:theta-fil}
\end{equation}
\vspace{-\baselineskip}
\begin{rmk}
The connected components in $\operatorname{Grad}(\mathfrak{X})$ as well as $\operatorname{Filt}(\mathfrak{X})$ depend on how $\mathbb{G}_m$ acts on $\mathfrak{X}$. 
For example if $\mathfrak{X}$ is taken to be $\mathcal{R}\bhi_{G}$, then $\operatorname{Grad}(\mathfrak{X}) = \bbigsqcup_{\lambda \in X_*(T)/W} \mathcal{R}\bhi_{L_{\lambda}}, 
\operatorname{Filt}(\mathfrak{X}) = \bbigsqcup_{\lambda \in X_*(T)/W} \mathcal{R}\bhi_{P_{\lambda}}$ and the diagram \ref{diag:theta-fil} keeps track of possible parabolic inductions. 
However, since here we require $\mathfrak{X}$ to be moduli stack of objects, then 
\begin{equation*}
\operatorname{Grad}(\mathfrak{X}) \cong \bbigsqcup_{\tilde{\gamma}: \mathbb{Z} \to \Gamma} \left(\prod_{i \in \operatorname{supp}(\tilde{\gamma})} \mathfrak{X}_{\tilde{\gamma}(i)}\right); \quad 
\operatorname{Grad}(\mathfrak{Y}) \cong \bbigsqcup_{\tilde{\gamma}: \mathbb{Z} \to \Gamma} \left(\prod_{i \in \operatorname{supp}(\tilde{\gamma})} \mathfrak{Y}_{\tilde{\gamma}(i)}\right)
\end{equation*}
is the collection of finite product of connected components $\mathfrak{X}_{\gamma}$ in $\mathfrak{X}$, 
and $\operatorname{Filt}(\mathcal{X})$ as well as $\operatorname{Filt}(\mathfrak{Y})$ parametrizes ordered filtration of objects.  
\end{rmk}
We require that $\mathfrak{X}$ is $\Theta$\text{-reductive}, in other words, the map $\operatorname{ev}^{\mathsf{cl}}: \operatorname{Filt}({}^{\mathsf{cl}}\mathfrak{X}) \to {}^{\mathsf{cl}}\mathfrak{X}$ is proper. 
Since ${}^{\mathsf{cl}} \mathfrak{Y} \to {}^{\mathsf{cl}}\mathfrak{X}$ is affine, it will imply that $\mathfrak{Y}$ is also $\Theta$-reductive. 
We also require that $\mathfrak{X}$ is quasi-smooth, Artin and locally of finite type with affine diagonal. Then we have 
\begin{prop} \cite[Theorem 2.16]{davison2026Hecke} \label{prop:dt-res-eq}
Assume $\mathfrak{X}$ is $\Theta$-reductive, then there is an equivalence:
\begin{equation}
\bsym{\varphi}_{\operatorname{Grad}(\mathfrak{Y})} \cong 
\left(\widetilde{\operatorname{gr}}\right)_* \left(\widetilde{\operatorname{ev}}\right)^! \bsym{\varphi_{\mathfrak{Y}}} \left[-\operatorname{vdim}(\operatorname{Filt}(\mathfrak{Y}))\right] 
\label{eq:ct-dt}
\end{equation}
In particular, for a tuple $\underline{\gamma} = (\gamma_1,...,\gamma_l) \in \Gamma^l$, which corresponds to an irreducible component $\mathfrak{Y}_{\underline{\gamma}}$ in $\operatorname{Grad}\left(\mathfrak{Y}\right)$, we have
$\bsym{\varphi}_{\mathfrak{Y}_{\underline{\gamma}}} \cong 
\left(\widetilde{\operatorname{gr}}_{\underline{\gamma}}\right)_* \left(\widetilde{\operatorname{ev}}_{\underline{\gamma}}\right)^! \bsym{\varphi_{\mathfrak{Y}_{\gamma}}}
\left[-\operatorname{vdim}\left(\operatorname{Filt}_{\underline{\gamma}}(\mathfrak{Y})\right)\right]$, 
where $\gamma = \sum_{i=1}^l \gamma_i$
\end{prop}
\begin{eg}
The idea of the proof is to establish the equivalence on critical charts, then glue up the local equivalences. We refer to \cite{davison2026Hecke} for a complete proof.
We give here an example: take $U = \mathbb{A}^2$ with an action of $\mathbb{G}_m$ given by $t\cdot (x, y) = (tx, y)$.
Define $f: U \to \mathbb{A}^1$ to be $f(x,y) = y^3$ and $R=\mathbf{Crit}(f)$. We reduce to the following diagram:
\begin{equation*}
R^0 \xleftarrow{q} R^+ \xrightarrow{p} R
\end{equation*}
with $R^0 \cong \operatorname{Spec} \mathbb{C}[y]\big/(y^2)$ is the critical locus $\mathbf{Crit}(f^0)$, for $f^0= f|_{U^{\mathbb{G}_m}}=y^3$ and $R^+ \cong R$. 
It is not hard to see that $\bsym{\varphi}_{R^0}$ is the complex $\mathbb{C}^2$ in degree $0$ while $\bsym{\varphi}_{R} \cong \mathbb{C}^2[1]$. We see the equivalence in \ref{eq:ct-dt} holds.
Note that for chart $\left(\mathbf{Crit}(f), U, f\right)$ such that $U$ carries a $\mathbb{G}_m$-action, we always $\left(\mathbf{Crit}(f)\right)^{\mathbb{G}_m} \cong \mathbf{Crit}_{U^{\mathbb{G}_m}} \left(f|_{U^{\mathbb{G}_m}}\right)$. 
\end{eg}

For tuple $\underline{\gamma}=(\gamma_1, ...,\gamma_l)$, by Thom-Sebastiani, we have 
$\bsym{\varphi}_{\mathfrak{Y}_{\underline{\gamma}}} \cong \bsym{\varphi}_{\mathfrak{Y}_{\gamma_1}} \boxtimes ... \boxtimes \bsym{\varphi}_{\mathfrak{Y}_{\gamma_1}}$. 
Taking the left adjoint of $\left(\widetilde{\operatorname{gr}}\right)_* \left(\widetilde{\operatorname{ev}}\right)^!$ gives a map:
\begin{equation*}
\left(\widetilde{\operatorname{ev}}_{\underline{\gamma}}\right)_! \left(\widetilde{\operatorname{gr}}_{\underline{\gamma}}\right)^* \left(\bsym{\varphi}_{\underline{\gamma}}\right) 
\cong \left(\widetilde{\operatorname{ev}}_{\underline{\gamma}}\right)_! \left(\widetilde{\operatorname{gr}}_{\underline{\gamma}}\right)^* \left(\bsym{\varphi}_{\mathfrak{Y}_{\gamma_1}} \boxtimes ... \boxtimes \bsym{\varphi}_{\mathfrak{Y}_{\gamma_l}}\right)
\longrightarrow \bsym{\varphi}_{\gamma} 
\end{equation*}

For $\underline{\gamma} = (\gamma_1, \gamma_2)$, the component $\operatorname{Filt}(\mathfrak{Y})_{\underline{\gamma}}$ is $\mathfrak{Y}_{\underline{\gamma}}^{\operatorname{ext}}$, the stack classifies extensions of objects in $\mathfrak{Y}_{\gamma_2}$ by $\mathfrak{Y}_{\gamma_1}$. 
As we require $\widetilde{\operatorname{ev}}$ to be proper, combine with Künneth formula (see \cite[Proposition A.1]{davison2026Hecke}), we have  
\begin{equation}
\begin{aligned}
&R\Gamma \left(\mathfrak{Y}_{\gamma_1}, \bsym{\varphi_{\gamma_1}}\right) \widehat{\otimes} R\Gamma \left(\mathfrak{Y}_{\gamma_2}, \bsym{\varphi_{\gamma_2}}\right) \cong 
R \Gamma \left(\mathfrak{Y}_{\gamma_1} \times \mathfrak{Y}_{\gamma_2}, \bsym{\varphi_{\gamma_1}} \boxtimes \bsym{\varphi_{\gamma_2}}\right) \\
\xrightarrow{\left(\widetilde{\operatorname{gr}}_{\underline{\gamma}}\right)^*}&
R\Gamma \left(\operatorname{Filt}_{\underline{\gamma}}\left(\mathfrak{Y}\right), \left(\widetilde{\operatorname{gr}}_{\underline{\gamma}}\right)^* \left(\bsym{\varphi}_{\mathfrak{Y}_{\gamma_1}} \boxtimes \bsym{\varphi}_{\mathfrak{Y}_{\gamma_2}}\right)\right) 
\stackrel{\cong}{\longrightarrow} 
R\Gamma \left(\mathfrak{Y}_{\gamma}, \left(\widetilde{\operatorname{ev}}_{\underline{\gamma}}\right)_! \left(\widetilde{\operatorname{gr}}_{\underline{\gamma}}\right)^* \left(\bsym{\varphi}_{\mathfrak{Y}_{\gamma_1}} \boxtimes \bsym{\varphi}_{\mathfrak{Y}_{\gamma_2}}\right)\right) \\
\longrightarrow &
R \Gamma \left(\mathfrak{Y}_{\gamma}, \bsym{\varphi}_{\gamma}\right)
\end{aligned}
\label{eq:dt-mult}
\end{equation}

Here $R \Gamma$ is treated as pro-dg-vector space and $\widehat{\otimes}$ is the extended tensor product along $\mathsf{Vect} \to \mathsf{Pro} \left(\mathsf{Vect}\right)$ which preserves small filtered limits. 
Taking the hypercohomology of \ref{eq:dt-mult} and use the dimensional reduction result, 
we get the multiplication strucutre on $H_{\bullet}^{\operatorname{BM}}\left(\mathfrak{Y}\right)$: 
\begin{equation*}
H_{\bullet}^{\operatorname{BM}} \left(\mathfrak{X}\right) \widehat{\otimes} H_{\bullet}^{\operatorname{BM}} \left(\mathfrak{X}\right) \stackrel{\star_{\mathfrak{Y}}}{\longrightarrow} 
H_{\bullet}^{\operatorname{BM}} \left(\mathfrak{X}\right)
\end{equation*}
as topological graded algebra. 
To prove the associativity of the multiplication, one reduces to checking the associativity of the orientation, this is shown in \cite[Theorem 8.6]{kinjo2026Cohomological}. 
In particular, take $\mathfrak{X}$ to be $\bsym{\mathfrak{M}}_{T^* X}$ and $\mathfrak{Y} = \bsym{\mathfrak{M}}_{Y}$, we recover the CoHA multiplication $\eis^H$ as in \ref{sect:coha-higgs}. 

The equivalence \ref{eq:ct-dt} holds also for analytic version, 
moreover, for $U \subseteq \mathbb{C}$ open subset, we can define similarly the restriction of $\operatorname{Filt} \left(\bsym{\mathfrak{M}}_Y^{\operatorname{an}}\right)$ to $\operatorname{Filt} \left(\bsym{\mathfrak{M}}_U^{\operatorname{an}}\right)$ 
and the diagram \ref{diag:theta-fil} can be restricted to the following 
\begin{equation*}
\bsym{\mathfrak{M}}_{U}^{\operatorname{an}} \times \bsym{\mathfrak{M}}_{U}^{\operatorname{an}} \xleftarrow{\widetilde{\operatorname{gr}}_U} 
\bsym{\mathfrak{M}}_U^{\operatorname{an}, \operatorname{ext}} 
\xrightarrow{\widetilde{\operatorname{ev}}_U} \bsym{\mathfrak{M}}_{U}^{\operatorname{an}}
\end{equation*}
We have $\bsym{\varphi}_U^{\operatorname{an}} \boxtimes \bsym{\varphi}_U^{\operatorname{an}} \cong 
\left(\widetilde{\operatorname{gr}}_{U}\right)_* \left(\widetilde{\operatorname{ev}}_U\right)^! \bsym{\varphi}_U^{\operatorname{an}}$, 
which induces, in the same manner as \ref{eq:dt-mult}, the multiplication:
\begin{equation*}
R\Gamma \left(\bsym{\mathfrak{M}}_U^{\operatorname{an}}, \bsym{\varphi}_U^{\operatorname{an}}\right) \widehat{\otimes} 
R\Gamma \left(\bsym{\mathfrak{M}}_U^{\operatorname{an}}, \bsym{\varphi}_U^{\operatorname{an}}\right) \longrightarrow  R\Gamma \left(\bsym{\mathfrak{M}}_U^{\operatorname{an}}, \bsym{\varphi}_U^{\operatorname{an}}\right)
\end{equation*}

\subsubsection{The co-factorization structure}
We have seen that the Hall multiplication $\eis^H$ can be realized with the help of DT-sheaves $\bsym{\varphi}$. 
In fact, we will also construct a coproduct in using $\bsym{\varphi}$. 

Let $U_1, U_2,...,U_s$ be disjoint convex open subsets in $\mathbb{C}$, 
by definition, we have identification $$\bsym{\mathfrak{M}}_{U_1 \sqcup ... \sqcup U_s}^{\operatorname{an}} \cong \bsym{\mathfrak{M}}_{U_1}^{\operatorname{an}} \times ... \times \bsym{\mathfrak{M}}_{U_s}^{\operatorname{an}}$$ 
Moreover, one can show there is also an equivalence of orientation 
$$\mathbf{o}^{\operatorname{std}}_{\bsym{\mathfrak{M}}_{U_1 \sqcup ... \sqcup U_s}^{\operatorname{an}}} 
\cong \mathbf{o}^{\operatorname{std}}_{\bsym{\mathfrak{M}}_{U_1}^{\operatorname{an}}} \boxtimes ... \boxtimes 
\mathbf{o}^{\operatorname{std}}_{\bsym{\mathfrak{M}}_{U_s}^{\operatorname{an}}}$$
Under the above identifications, we deduce the following decomposition of DT-sheaves 
$$\bsym{\varphi}_{U_1 \sqcup ... \sqcup U_s}^{\operatorname{an}} \cong \bsym{\varphi}_{U_1}^{\operatorname{an}} \boxtimes ... \boxtimes \bsym{\varphi}_{U_s}^{\operatorname{an}}$$
For any convex open $U$ that contains $U_1 \sqcup ... \sqcup U_s$, the restriction of $\bsym{\mathfrak{M}}_U^{\operatorname{an}}$ to $\bsym{\mathfrak{M}}_{U_1 \sqcup ... \sqcup U_s}^{\operatorname{an}}$ gives a morphism 
\begin{equation*}
\Delta_{U, U_1 \sqcup ... \sqcup U_s}:
R\Gamma \left(\bsym{\mathfrak{M}}_U^{\operatorname{an}}, \bsym{\varphi}_U^{\operatorname{an}}\right) \longrightarrow R \Gamma \left(\bsym{\mathfrak{M}}_{U_1}^{\operatorname{an}}, \bsym{\varphi}_{U_1}^{\operatorname{an}}\right) \widehat{\otimes} ... \widehat{\otimes} 
R \Gamma \left(\bsym{\mathfrak{M}}_{U_s}^{\operatorname{an}}, \bsym{\varphi}_{U_s}^{\operatorname{an}}\right)
\end{equation*}
In combining with Proposition \ref{prop:open-dt-eq}, we see that after taking the hypercohomology, 
the above morphism gives rise to a map 
$$\Delta_{U, U_1 \sqcup ... \sqcup U_s}: 
H_{\bullet}^{\operatorname{BM}} \left(\bhi\right) \longrightarrow H_{\bullet}^{\operatorname{BM}} \left(\bhi\right) \widehat{\otimes} ... \widehat{\otimes} H_{\bullet}^{\operatorname{BM}} \left(\bhi\right)$$
To show that this coproduct is well-defined, we need to show the above morphism $\Delta_{U, U_1 \sqcup ... \sqcup U_s}$ is independent of the choice of $\left(U_1 \sqcup ... \sqcup U_s \subseteq U\right)$, 
as well as the co-associativity. 

First, for two convex opens $V \subseteq U$ both contain $U_1 \sqcup ... \sqcup U_s$, 
we know the restriction $$\Delta_{U,V}: R\Gamma \left(\bsym{\mathfrak{M}}_{U}^{\operatorname{an}}, \bsym{\varphi}_{U}^{\operatorname{an}}\right) \to R\Gamma \left(\bsym{\mathfrak{M}}_{U}^{\operatorname{an}}, \bsym{\varphi}_{U}^{\operatorname{an}}\right)$$ 
is an isomorphism by Proposition \ref{prop:open-dt-eq}. 
And the map $\Delta_{U, U_1 \sqcup ... \sqcup U_s}$ factors as $\Delta_{V, U_1 \sqcup ... \sqcup U_s} \circ \Delta_{U, V}$, thus $\Delta_{U, U_1 \sqcup ... \sqcup U_s}$ is invariant under shrinking $U$ as long as $U$ contains $U_1 \sqcup ... \sqcup U_s$. 
It is also invariant under shrinking $U_i$ for the same reason. \\
Next, for two pairs of open subsets $(U_1, U_2)$, $(V_1, V_2)$ with $U_1 \sqcup U_2 \subseteq U \supseteq V_1 \sqcup V_2$ and $U_i, V_j$ disjoint convex, 
then there is a natural isomorphism $\Delta_{U, V_1 \sqcup V_2}$ to $\Delta_{U, U_1 \sqcup U_2}$ given by 
$$\left(\Delta_{\mathbb{C}, U_1} \boxtimes \Delta_{\mathbb{C}, U_2}\right) \circ \left(\Delta_{\mathbb{C}, V_1} \boxtimes \Delta_{\mathbb{C}, V_2}\right)^{-1} \circ \Delta_{U, V_1 \sqcup V_2}$$
In general, for two collections of disjoint open subsets $U_1 \sqcup ... \sqcup U_s \subseteq U$ and $V_1 \sqcup ... \sqcup V_s \subseteq U$ such that $V_i \cap U_j = \emptyset$, we deduce 
$\Delta_{U, U_1 \sqcup ... \sqcup U_s} \cong \Delta_{U, V_1 \sqcup ... \sqcup V_s}$. \\
Finally, if $V_i \cap U_j$ is non-empty, we can find $W \subseteq V_i \cap U_j$ open convex and we have 
$$\Delta_{U, U_1 \sqcup ... \sqcup U_s} \xrightarrow{\cong} \Delta_{U, U_1 \sqcup ... \sqcup W \sqcup ... \sqcup U_s} \xleftarrow{\cong} \Delta_{U, V_1 \sqcup ... \sqcup W \sqcup ... \sqcup V_s}$$
by replacing $U_i$ and $V_j$ by $W$ respectively.
Since there are finitely many intersection, we can do the above replacement in finite steps and this shows $\Delta$ does not depend on choice of $U_i$'s. 

Next, we verify if the coproduct is coassociative. 
Let $U_1, U_2, U_3$ be three disjoint convex open in $U$. 
Let $U_1 \sqcup U_2 \subseteq V \subseteq U$ and $U_2 \sqcup U_3 \subseteq V' \subseteq U$, such that $V, V'$ are convex open, $V$ is disjoint from $U_3$, $V'$ disjoint with $U_1$, then the co-associativity amounts to the commutativity of the following 
\begin{equation*}
\begin{tikzcd}
	{R\Gamma (\bsym{\mathfrak{M}}_{U}^{\operatorname{an}}, \bsym{\varphi}_{U}^{\operatorname{an}})} && {R\Gamma (\bsym{\mathfrak{M}}_{V \sqcup U_3}^{\operatorname{an}}, \bsym{\varphi}_{V}^{\operatorname{an}} \boxtimes \bsym{\varphi}_{U_3}^{\operatorname{an}})} \\
	{R\Gamma (\bsym{\mathfrak{M}}_{U_1 \sqcup V'}^{\operatorname{an}}, \bsym{\varphi}_{U_1}^{\operatorname{an}} \boxtimes \bsym{\varphi}_{V'}^{\operatorname{an}})} && {R\Gamma (\bsym{\mathfrak{M}}_{U_1 \sqcup U_2 \sqcup U_3}^{\operatorname{an}}, \bsym{\varphi}_{U_1}^{\operatorname{an}} \boxtimes \bsym{\varphi}_{U_2}^{\operatorname{an}} \boxtimes \bsym{\varphi}_{U_3}^{\operatorname{an}})}
	\arrow[from=1-1, to=1-3]
	\arrow[from=1-1, to=2-1]
	\arrow[from=1-3, to=2-3]
	\arrow[from=2-1, to=2-3]
\end{tikzcd}
\end{equation*} 
Both upper and lower circuits are equivalent to $\Delta_{U, U_1 \sqcup U_2 \sqcup U_3}$. 

Furthermore, we claim that the above coproduct, together with the Hall multiplication $\eis^H$ endows $H_{\bullet}^{\operatorname{BM}}\left(\bhi\right)$ a structure of bialgebra. 

\begin{prop} \label{prop:lang-for-coha}
There is a cohomological version of Langlands formula for $H_{\bullet}^{\operatorname{BM}}\left(\bhi\right)$, 
which integrate the products and coproducts into bialgebra structures.
\end{prop}

\begin{proof}
We have seen $\eis^H$ can be identified with $\star_{\bsym{\mathfrak{M}}_Y}$. 
Pick arbitrary $U_1, U_2, U \subseteq \mathbb{C}$ open convex subsets with $U_1, U_2$ disjoint and $U_1 \sqcup U_2 \subseteq U$. We want to verify the following compatibility 
(up to a sign)
\begin{equation*}
\Delta_{U, U_1 \sqcup U_2} \circ \left(- \star_U - \right) \cong 
(\star_{U_1} \widehat{\otimes} \star_{U_2})
\circ (\operatorname{id}_{U_1} \widehat{\otimes} \operatorname{swap} \widehat{\otimes} \operatorname{id}_{U_2}) \circ \left(\Delta_{U, U_1 \sqcup U_2}(-) \widehat{\otimes} \Delta_{U, U_1 \sqcup U_2}(-)\right)
\end{equation*}
Unwinding the definition, we want to prove the commutativity of the following diagram: 
\begin{equation*}
\adjustbox{scale=0.75}{\begin{tikzcd}
	{R\Gamma \left(\bsym{\mathfrak{M}}_{U}^{\operatorname{an}}, \bsym{\varphi}_U \right) \widehat{\otimes} R\Gamma \left(\bsym{\mathfrak{M}}_{U}^{\operatorname{an}}, \bsym{\varphi}_U \right)} &&&& {R\Gamma \left(\bsym{\mathfrak{M}}_{U}^{\operatorname{an}}, \bsym{\varphi}_U \right)} \\
	\\
	\begin{array}{c} \begin{array}{ccc}R\Gamma \left(\bsym{\mathfrak{M}}_{U_1}^{\operatorname{an}}, \bsym{\varphi}_{U_1} \right) \widehat{\otimes} R\Gamma \left(\bsym{\mathfrak{M}}_{U_2}^{\operatorname{an}}, \bsym{\varphi}_{U_2} \right) \\ \widehat{\otimes}\\  R\Gamma \left(\bsym{\mathfrak{M}}_{U_1}^{\operatorname{an}}, \bsym{\varphi}_{U_1} \right) \widehat{\otimes} R\Gamma \left(\bsym{\mathfrak{M}}_{U_2}^{\operatorname{an}}, \bsym{\varphi}_{U_2} \right) \end{array}  \end{array} && \begin{array}{c} \begin{array}{ccc}R\Gamma \left(\bsym{\mathfrak{M}}_{U_1}^{\operatorname{an}}, \bsym{\varphi}_{U_1} \right) \widehat{\otimes} R\Gamma \left(\bsym{\mathfrak{M}}_{U_1}^{\operatorname{an}}, \bsym{\varphi}_{U_1} \right) \\ \widehat{\otimes}\\  R\Gamma \left(\bsym{\mathfrak{M}}_{U_2}^{\operatorname{an}}, \bsym{\varphi}_{U_2} \right) \widehat{\otimes} R\Gamma \left(\bsym{\mathfrak{M}}_{U_2}^{\operatorname{an}}, \bsym{\varphi}_{U_2} \right) \end{array}  \end{array} && {R\Gamma \left(\bsym{\mathfrak{M}}_{U_1}^{\operatorname{an}}, \bsym{\varphi}_{U_1} \right) \widehat{\otimes} R\Gamma \left(\bsym{\mathfrak{M}}_{U_2}^{\operatorname{an}}, \bsym{\varphi}_{U_2} \right) }
	\arrow["{\star_U}", from=1-1, to=1-5]
	\arrow["{\Delta \widehat{\otimes} \Delta}"', from=1-1, to=3-1]
	\arrow["\Delta", from=1-5, to=3-5]
	\arrow["{\operatorname{id}_{U_1} \widehat{\otimes} \operatorname{swap} \widehat{\otimes} \operatorname{id}_{U_2}}", from=3-1, to=3-3]
	\arrow["{\star_{U_1} \widehat{\otimes} \star_{U_2}}", from=3-3, to=3-5]
\end{tikzcd}}
\end{equation*}
Let $\sigma: \bsym{\mathfrak{M}}_{U_1}^{\operatorname{an}} \times \bsym{\mathfrak{M}}_{U_2}^{\operatorname{an}} \longrightarrow 
\bsym{\mathfrak{M}}_{U_2}^{\operatorname{an}} \times \bsym{\mathfrak{M}}_{U_1}^{\operatorname{an}}$ be the swapping isomorphism, 
then the map $\operatorname{swap}$ is induced by $\sigma^*$. 
We can verify that the following diagram commutes
\begin{equation*}
\begin{tikzcd}
	{R\Gamma \left(\bsym{\mathfrak{M}}_{U}^{\operatorname{an}}, \bsym{\varphi}_U \right) \widehat{\otimes} R\Gamma \left(\bsym{\mathfrak{M}}_{U}^{\operatorname{an}}, \bsym{\varphi}_U \right)} &&&& {R\Gamma \left(\bsym{\mathfrak{M}}_{U}^{\operatorname{an}}, \bsym{\varphi}_U \right)} \\
	{R\Gamma \left(\bsym{\mathfrak{M}}_{U_1 \sqcup U_2}^{\operatorname{an}}, \bsym{\varphi}_{U_1 \sqcup U_2} \right) \widehat{\otimes} R\Gamma \left(\bsym{\mathfrak{M}}_{U_2}^{\operatorname{an}}, \bsym{\varphi}_{U_1 \sqcup U_2} \right)} &&&& {R\Gamma \left(\bsym{\mathfrak{M}}_{U_1}^{\operatorname{an}}, \bsym{\varphi}_{U_1} \right) \widehat{\otimes} R\Gamma \left(\bsym{\mathfrak{M}}_{U_2}^{\operatorname{an}}, \bsym{\varphi}_{U_2} \right)}
	\arrow["{\star_U}", from=1-1, to=1-5]
	\arrow["{\Delta \widehat{\otimes} \Delta}"', from=1-1, to=2-1]
	\arrow["\Delta", from=1-5, to=2-5]
	\arrow["{\star_{U_1 \sqcup U_2}}", from=2-1, to=2-5]
\end{tikzcd}
\end{equation*}
In fact, write $i_{U_1, U_2}: \bsym{\mathfrak{M}}_{U_1 \sqcup U_2} \hookrightarrow \bsym{\mathfrak{M}}_{U}$ the inclusion, we have commutative diagram
\begin{equation*}
\begin{tikzcd}
	{\bsym{\mathfrak{M}}_{U} \times \bsym{\mathfrak{M}}_{U}} && {\bsym{\mathfrak{M}}_{U}^{\operatorname{ext}}} && {\bsym{\mathfrak{M}}_{U}} \\
	{ \bsym{\mathfrak{M}}_{U_1 \sqcup U_2} \times \bsym{\mathfrak{M}}_{U_1 \sqcup U_2}} && {\bsym{\mathfrak{M}}_{U_1 \sqcup U_2}^{\operatorname{ext}}} && {\bsym{\mathfrak{M}}_{U_1 \sqcup U_2}}
	\arrow["{\widetilde{gr}_{U}}"', from=1-3, to=1-1]
	\arrow["{\widetilde{ev}_{U}}", from=1-3, to=1-5]
	\arrow["{i_{U_1 \sqcup U_2} \times i_{U_1 \sqcup U_2}}", hook, from=2-1, to=1-1]
	\arrow[from=2-3, to=1-3]
	\arrow["{\widetilde{gr}_{U_1 \sqcup U_2}}"', from=2-3, to=2-1]
	\arrow["{\widetilde{ev}_{U_1 \sqcup U_2}}", from=2-3, to=2-5]
	\arrow["{i_{U_1 \sqcup U_2}}", hook, from=2-5, to=1-5]
\end{tikzcd}
\end{equation*} 
where the left square is Cartesian. Then 
$\Delta\circ \star_U$ is given by $(i_{U_1 \sqcup U_2})^* (\widetilde{\operatorname{ev}}_U)_! (\widetilde{\operatorname{gr}}_U)^* (\bsym{\varphi}_U)$,
by base change, it is equivalent to 
$ (\widetilde{\operatorname{ev}}_{U_1 \sqcup U_2})_! (\widetilde{\operatorname{gr}}_{U_1 \sqcup U_2})^*  (i_{U_1 \sqcup U_2} \times i_{U_1 \sqcup U_2})^* (\bsym{\varphi}_U)$, which corresponds to $\star_{U_1 \sqcup U_2} \circ \left(\Delta \widehat{\otimes} \Delta\right)$. 
We reduce to show the commutativity of the following
\begin{equation}
\adjustbox{scale=0.75}{\begin{tikzcd}
	{R\Gamma \left(\bsym{\mathfrak{M}}_{U_1 \sqcup U_2}^{\operatorname{an}}, \bsym{\varphi}_{U_1 \sqcup U_2} \right) \widehat{\otimes} R\Gamma \left(\bsym{\mathfrak{M}}_{U_1 \sqcup U_2}^{\operatorname{an}}, \bsym{\varphi}_{U_1 \sqcup U_2} \right)} &&&& {R\Gamma \left(\bsym{\mathfrak{M}}_{U_1 \sqcup U_2}^{\operatorname{an}}, \bsym{\varphi}_{U_1 \sqcup U_2} \right)} \\
	\\
	\begin{array}{c} \begin{array}{ccc}R\Gamma \left(\bsym{\mathfrak{M}}_{U_1}^{\operatorname{an}}, \bsym{\varphi}_{U_1} \right) \widehat{\otimes} R\Gamma \left(\bsym{\mathfrak{M}}_{U_2}^{\operatorname{an}}, \bsym{\varphi}_{U_2} \right) \\ \widehat{\otimes}\\  R\Gamma \left(\bsym{\mathfrak{M}}_{U_1}^{\operatorname{an}}, \bsym{\varphi}_{U_1} \right) \widehat{\otimes} R\Gamma \left(\bsym{\mathfrak{M}}_{U_2}^{\operatorname{an}}, \bsym{\varphi}_{U_2} \right) \end{array}  \end{array} && \begin{array}{c} \begin{array}{ccc}R\Gamma \left(\bsym{\mathfrak{M}}_{U_1}^{\operatorname{an}}, \bsym{\varphi}_{U_1} \right) \widehat{\otimes} R\Gamma \left(\bsym{\mathfrak{M}}_{U_1}^{\operatorname{an}}, \bsym{\varphi}_{U_1} \right) \\ \widehat{\otimes}\\  R\Gamma \left(\bsym{\mathfrak{M}}_{U_2}^{\operatorname{an}}, \bsym{\varphi}_{U_2} \right) \widehat{\otimes} R\Gamma \left(\bsym{\mathfrak{M}}_{U_2}^{\operatorname{an}}, \bsym{\varphi}_{U_2} \right) \end{array}  \end{array} && {R\Gamma \left(\bsym{\mathfrak{M}}_{U_1}^{\operatorname{an}}, \bsym{\varphi}_{U_1} \right) \widehat{\otimes} R\Gamma \left(\bsym{\mathfrak{M}}_{U_2}^{\operatorname{an}}, \bsym{\varphi}_{U_2} \right) }
	\arrow["{\star_{U_1 \sqcup U_2}}", from=1-1, to=1-5]
	\arrow[from=3-1, to=1-1]
	\arrow[from=3-5, to=1-5]
	\arrow["{\operatorname{id}_{U_1} \widehat{\otimes} \operatorname{swap} \widehat{\otimes} \operatorname{id}_{U_2}}", from=3-1, to=3-3]
	\arrow["{\star_{U_1} \widehat{\otimes} \star_{U_2}}", from=3-3, to=3-5]
\end{tikzcd}}
\label{diag:bialg-dt}
\end{equation}
At level of DT-sheaves, we consider the following diagram:
\begin{equation*}
\adjustbox{scale=0.9}{\begin{tikzcd}
	{\bsym{\varphi}_{U_1 \sqcup U_2} \boxtimes \bsym{\varphi}_{U_1 \sqcup U_2}} &&&& {\left((\widetilde{\operatorname{gr}}_{U_1 \sqcup U_2})_* (\widetilde{\operatorname{ev}}_{U_1 \sqcup U_2})^! (\bsym{\varphi}_{U_1 \sqcup U_2}) \right)} \\
	\\
	{\begin{array}{cc}
		\left( \bsym{\varphi}_{U_1} \boxtimes \bsym{\varphi}_{U_2} \right)  \\ 
		\boxtimes \left( \bsym{\varphi}_{U_1} \boxtimes \bsym{\varphi}_{U_2} \right)  
	\end{array}} && {(\operatorname{id} \times \sigma \times \operatorname{id})^* \left( \begin{array}{cc}
	\left(\bsym{\varphi}_{U_1} \boxtimes \bsym{\varphi}_{U_1}\right) \\
	\boxtimes \left(\bsym{\varphi}_{U_1} \boxtimes \bsym{\varphi}_{U_1}\right)
	\end{array} \right)  } && {(\operatorname{id} \times \sigma \times \operatorname{id})^* \left( \begin{array}{cc}
	(\widetilde{\operatorname{gr}}_{U_1})_* (\widetilde{\operatorname{ev}}_{U_1})^! (\bsym{\varphi}_{U_1}) \\
	\boxtimes (\widetilde{\operatorname{gr}}_{U_2})_* (\widetilde{\operatorname{ev}}_{U_2})^! (\bsym{\varphi}_{U_2})
	\end{array}\right)}
	\arrow["\cong", from=1-1, to=1-5]
	\arrow["\cong", from=3-1, to=1-1]
	\arrow["{\operatorname{id} \boxtimes (-1)^{\chi} \boxtimes \operatorname{id}}", from=3-1, to=3-3]
	\arrow["\cong"', from=3-3, to=3-5]
	\arrow["\cong"', from=3-5, to=1-5]
\end{tikzcd}}
\end{equation*}
Take the left adjoint of the top arrow and the bottom right arrow, then take the global section, we can get the desired commutativity of diagram \ref{diag:bialg-dt}. 
\end{proof}

\subsubsection{CoHA for global nilpotent cone} 
We can construct a coproduct over the nilpotent CoHA (i.e. over $H_{\bullet}^{\operatorname{BM}}\left(\bgn\right)$) as well. 
Consider the derived Artin stack of nilpotent Higgs sheaves $\bcoh \left(X_{\mathsf{Dol}}^{\mathsf{nil}}\right)$,
its associated shifted cotangent stack $\mathbf{T}^*[-1] \bcoh \left(X_{\mathsf{Dol}}^{\mathsf{nil}}\right)$ is also $(-1)$-shifted symplectic, we denote the corresponding projection map by 
$\mathbf{T}^*[-1] \bsym{\mathfrak{M}}_{T^* X}^{\mathsf{nil}} \xrightarrow{\pi_{T*X}^{\mathsf{nil}}} \bsym{\mathfrak{M}}_{T^* X}^{\mathsf{nil}}$. 
There is a DT-sheaf on $\mathbf{T}^*[-1] \bsym{\mathfrak{M}}_{T^* X}^{\mathsf{nil}}$, 
however, it may not be directly related to $\bsym{\varphi}$. 
Instead, we consider the following: \\
Let $i: \mathcal{X} \hookrightarrow \mathcal{Y}$ be a closed embedding (not necessarily quasi-smooth) of derived Artin stacks, 
the following diagram induced by $i$ is commutative:
\begin{equation*}
\begin{tikzcd}
	{\mathbf{T}^*[-1] \mathcal{Y}} && {\mathbf{T}^*[-1] \mathcal{Y} \times_{\mathcal{Y}} \mathcal{X}} && {\mathbf{T}^*[-1] \mathcal{X}} \\
	{\mathcal{Y}} && {\mathcal{X}}
	\arrow["{\pi_{\mathcal{Y}}}"', from=1-1, to=2-1]
	\arrow["{\operatorname{pr}_1}"', from=1-3, to=1-1]
	\arrow["{\mathrm{d} i}", from=1-3, to=1-5]
	\arrow["{\operatorname{pr}_2}", from=1-3, to=2-3]
	\arrow["{\pi_{\mathcal{X}}}", from=1-5, to=2-3]
	\arrow["i"', hook', from=2-3, to=2-1]
\end{tikzcd}
\end{equation*}
and we have 
$$(\pi_{\mathcal{X}})_* (\mathrm{d} i)_* (\operatorname{pr}_1)^! \left(\bsym{\varphi}_{\mathbf{T}^*[-1] \mathcal{Y}}\right) \cong 
i^! (\pi_{\mathcal{Y}})_* \left(\bsym{\varphi}_{\mathbf{T}^*[-1]\mathcal{Y}}\right) [\operatorname{codim}_{\mathcal{X}}(\mathcal{Y})]
\cong i^! \mathbb{D}\mathbb{C}_{\mathcal{Y}}[-\operatorname{vdim}(\mathcal{X})] \cong \mathbb{D}\mathbb{C}_{\mathcal{X}}[-\operatorname{vdim}(\mathcal{X})]$$
The later is also isomorphic to $(\pi_{\mathcal{X}})_* \left(\bsym{\varphi}_{\mathbf{T}^*[-1]\mathcal{X}}\right)$.
As a result, to recover $H_{\bullet}^{\operatorname{BM}}(\mathcal{X})$ by dimensional reduction, 
it is not necessary to use $\bsym{\varphi}_{T^* [-1] \mathcal{X}}$, we can use 
$(\mathrm{d} i)_* (\operatorname{pr}_1)^! \left(\bsym{\varphi}_{\mathbf{T}^*[-1] \mathcal{Y}}\right)$ as well. 

In practical, we take the closed embedding to be $\bsym{\mathfrak{M}}_{T^* X}^{\mathsf{nil}} \hookrightarrow \bsym{\mathfrak{M}}_{T^* X}$ 
and we can consider the following diagram (also its analytic version):
\begin{equation}
\begin{tikzcd}
	{\mathbf{T}^*[-1] \bsym{\mathfrak{M}}_{T^*X}} && {\mathbf{T}^*[-1] \bsym{\mathfrak{M}}_{T^*X} \times_{\bsym{\mathfrak{M}}_{T^*X}}\bsym{\mathfrak{M}}_{T^*X}^{\mathsf{nil}}} && {\mathbf{T}^*[-1] \bsym{\mathfrak{M}}_{T^*X}^{\mathsf{nil}}} \\
	{\bsym{\mathfrak{M}}_{T^*X}} && {\bsym{\mathfrak{M}}_{T^*X}^{\mathsf{nil}}}
	\arrow["{\pi_{T^* X}}", from=1-1, to=2-1]
	\arrow["{\operatorname{pr}_1}"', from=1-3, to=1-1]
	\arrow["{\mathrm{d} i}", from=1-3, to=1-5]
	\arrow["{\operatorname{pr}_2}", from=1-3, to=2-3]
	\arrow["{\pi_{T^*X}^{\mathsf{nil}}}", from=1-5, to=2-3]
	\arrow["i"', hook', from=2-3, to=2-1]
\end{tikzcd}
\label{diag:-1-gnc}
\end{equation}
Define $\bsym{\varphi}^{\mathsf{nil}}:= (\mathrm{d}i)_* (\operatorname{pr}_1)^! \left(\bsym{\varphi}_{\mathbf{T}^* [-1] \bsym{\mathfrak{M}}_{T^* X} }\right)$. 
Then we have the dimensional reduction result:
\begin{equation}
\left(\pi_{T^* X}^{\mathsf{nil}}\right)_* \left(\bsym{\varphi}^{\mathsf{nil}}\right)=
\left(\pi_{T^*X}^{\mathsf{nil}}\right)_* (\mathrm{d} i)_* (\operatorname{pr}_1)^! \left(\bsym{\varphi}_{\mathbf{T}^*[-1]\bsym{\mathfrak{M}}_{T^*X}}\right) \cong
\mathbb{D} \mathbb{C}_{\bsym{\mathfrak{M}}_{T^*X}^{\mathsf{nil}}}[-\operatorname{vdim}\left(\bgn\right)]
\label{eq:dim-red-nil}
\end{equation}

For $U \subseteq \mathbb{C}$ analytic open subset of $\mathbb{C}$, recall we have open inclusion 
$\bsym{\mathfrak{M}}_{U}^{\operatorname{an}} \subseteq \bsym{\mathfrak{M}}_{T^* X \times \mathbb{C}}^{\operatorname{an}}$, 
for the same $U$, we denote by $\bsym{\mathfrak{M}}_U^{\mathsf{nil}, \operatorname{an}}$ the image of 
$\bsym{\mathfrak{M}}_{U}^{\operatorname{an}} \times_{\bsym{\mathfrak{M}}_{T^*X}^{\operatorname{an}}} \bsym{\mathfrak{M}}_{T^*X}^{\mathsf{nil}, \operatorname{an}}$ under 
$$(\mathrm{d} i)^{\operatorname{an}}: 
\bsym{\mathfrak{M}}_{Y}^{\operatorname{an}} \times_{\bsym{\mathfrak{M}}_{T^*X}^{\operatorname{an}}} \bsym{\mathfrak{M}}_{T^*X}^{\mathsf{nil}, \operatorname{an}} \to \mathbf{T}^*[-1] \bsym{\mathfrak{M}}_{T^* X}^{\mathsf{nil}, \operatorname{an}}$$
Followed by construction, for $(U_1,...,U_s)$ disjoint open convex subsets, we can identify $\bsym{\mathfrak{M}}_{U_1 \sqcup ... \sqcup U_s}^{\mathsf{nil}, \operatorname{an}}$ with 
$\bsym{\mathfrak{M}}_{U_1}^{\mathsf{nil}, \operatorname{an}} \times ... \times \bsym{\mathfrak{M}}_{U_s}^{\mathsf{nil}, \operatorname{an}}$.
We have the following diagram of analytic stacks:
\begin{equation}
\begin{tikzcd}
	{\bsym{\mathfrak{M}}^{\operatorname{an}}_U} && {\bsym{\mathfrak{M}}^{\operatorname{an}}_U \times_{\bsym{\mathfrak{M}}_{T^*X}^{\operatorname{an}}}\bsym{\mathfrak{M}}_{T^*X}^{\mathsf{nil}, \operatorname{an}}} && {\bsym{\mathfrak{M}}^{\mathsf{nil},\operatorname{an}}_U} \\
	{\mathbf{T}^*[-1] \bsym{\mathfrak{M}}_{T^*X}^{\operatorname{an}}} && {\mathbf{T}^*[-1] \bsym{\mathfrak{M}}_{T^*X}^{\operatorname{an}} \times_{\bsym{\mathfrak{M}}_{T^*X}^{\operatorname{an}}}\bsym{\mathfrak{M}}_{T^*X}^{\mathsf{nil}, \operatorname{an}}} && {\mathbf{T}^*[-1] \bsym{\mathfrak{M}}_{T^*X}^{\mathsf{nil},\operatorname{an}}} \\
	{\bsym{\mathfrak{M}}_{T^*X}^{\operatorname{an}}} && {\bsym{\mathfrak{M}}_{T^*X}^{\mathsf{nil},\operatorname{an}}}
	\arrow["{r_U}", hook, from=1-1, to=2-1]
	\arrow["{\operatorname{pr}_{1,U}}"', from=1-3, to=1-1]
	\arrow["{\mathrm{d} i_U}", from=1-3, to=1-5]
	\arrow["{\widetilde{r}_U}", hook, from=1-3, to=2-3]
	\arrow["{r_U^{\mathsf{nil}}}", hook, from=1-5, to=2-5]
	\arrow["{{\pi_{T^* X}}}", from=2-1, to=3-1]
	\arrow["{{\operatorname{pr}_1}}"', from=2-3, to=2-1]
	\arrow["{{\mathrm{d} i}}", from=2-3, to=2-5]
	\arrow["{{\operatorname{pr}_2}}", from=2-3, to=3-3]
	\arrow["{{\pi_{T^*X}^{\mathsf{nil}}}}", from=2-5, to=3-3]
	\arrow["i"', hook', from=3-3, to=3-1]
\end{tikzcd}
\label{diag:dt-an-nil}
\end{equation}
We define the $U$-local DT-sheaf $\bsym{\varphi}^{\mathsf{nil}}_U$ on $\bsym{\mathfrak{M}}_U^{\mathsf{nil},\operatorname{an}}$ to be $\left(r_U^{\mathsf{nil}}\right)^* \bsym{\varphi}^{\mathsf{nil}}$, then by above diagram \ref{diag:dt-an-nil}
\begin{equation*}
\bsym{\varphi}^{\mathsf{nil}}_U \cong \left(r_U^{\mathsf{nil}}\right)^* (\mathrm{d}i)_* \left(\operatorname{pr}_1\right)^! \left(\bsym{\varphi}\right) 
\cong \left(\mathrm{d}i_U\right)_* \left(\widetilde{r}_U\right)^! (\operatorname{pr}_1)^! \bsym{\varphi} 
\cong \left(\mathrm{d}i_U\right)_* (\operatorname{pr}_{1,U})^! \bsym{\varphi}_U
\end{equation*}
\vspace{-\baselineskip}
\begin{prop} \label{prop:dt-nil-prop}
The sheaf $\bsym{\varphi}^{\mathsf{nil}}$ shares the following properties as $\bsym{\varphi}$: \\
(i) Let $U \subseteq \mathbb{C}$ be a convex open subset, then the restriction induces an isomorphism 
\begin{equation*}
	R\Gamma \left(\mathbf{T}^*[-1]\bsym{\mathfrak{M}}_{T^* X}^{\mathsf{nil}, \operatorname{an}}, \bsym{\varphi}^{\mathsf{nil}}\right) 
	\cong R\Gamma \left(\bsym{\mathfrak{M}}_{U}^{\mathsf{nil}, \operatorname{an}}, \bsym{\varphi}^{\mathsf{nil}}_U \right) 
	\cong R \Gamma \left(\bsym{\mathfrak{M}}_{T^* X}^{\mathsf{nil}}, \mathbb{D}\mathbb{C}_{\bsym{\mathfrak{M}}_{T^* X}^{\mathsf{nil}}}[-\operatorname{vdim}(\bgn)]\right)
\end{equation*}
(ii) Let $\mathbf{T}^*[-1]\bsym{\mathfrak{M}}^{\mathsf{nil}}_{T^* X} \times \mathbf{T}^*[-1]\bsym{\mathfrak{M}}^{\mathsf{nil}}_{T^* X}
\xleftarrow{\widetilde{\operatorname{gr}}^{\mathsf{nil}}}
\mathbf{T}^*[-1]\bsym{\mathfrak{M}}^{\mathsf{nil, ext}}_{T^* X} 
\xrightarrow{\widetilde{\operatorname{ev}}^{\mathsf{nil}}} 
\mathbf{T}^*[-1]\bsym{\mathfrak{M}}^{\mathsf{nil}}_{T^* X}$ be the extension diagram, then 
\begin{equation*}
\bsym{\varphi}^{\mathsf{nil}} \boxtimes \bsym{\varphi}^{\mathsf{nil}} \cong 
\left(\widetilde{\operatorname{gr}}^{\mathsf{nil}}\right)_* \left(\widetilde{\operatorname{ev}}^{\mathsf{nil}}\right)^!  \left(\bsym{\varphi}^{\mathsf{nil}}\right)
\end{equation*}
(iii) Let $U_1, U_2$ be disjoint open convex subset in $\mathbb{C}$, then under the identification 
$\bsym{\mathfrak{M}}_{U_1 \sqcup U_2}^{\mathsf{nil}} \cong \bsym{\mathfrak{M}}_{U_1}^{\mathsf{nil}} \times \bsym{\mathfrak{M}}_{U_1}^{\mathsf{nil}}$
\begin{equation*}
	\bsym{\varphi}^{\mathsf{nil}}_{U_1 \sqcup U_2} \cong 
\bsym{\varphi}^{\mathsf{nil}}_{U_1} \boxtimes 
\bsym{\varphi}^{\mathsf{nil}}_{U_2}
\end{equation*}
\end{prop}

\begin{proof}
For (i), we consider
{
	\allowdisplaybreaks
\begin{align*}
& R\Gamma \left(\bsym{\mathfrak{M}}_{T^* X}^{\mathsf{nil}, \operatorname{an}}, (\pi_{T^*X}^{\mathsf{nil}})_* (r_U^{\mathsf{nil}})_* 
\left(\bsym{\varphi}^{\mathsf{nil}}_U\right)\right)  
= R\Gamma \left(\bsym{\mathfrak{M}}_{T^* X}^{\mathsf{nil}, \operatorname{an}}, (\pi_{T^*X}^{\mathsf{nil}})_* (r_U^{\mathsf{nil}})_* (r_U^{\mathsf{nil}})^*  
(\mathrm{d}i)_* (\operatorname{pr}_1)^! \left(\bsym{\varphi}\right)\right) \\ 
=& R\Gamma \left(\bsym{\mathfrak{M}}_{T^* X}^{\mathsf{nil}, \operatorname{an}}, (\pi_{T^*X}^{\mathsf{nil}})_* (r_U^{\mathsf{nil}})_*(\mathrm{d}i_U)_* (\widetilde{r}_U)^*  
(\operatorname{pr}_1)^! \left(\bsym{\varphi}\right)\right) 
= R\Gamma \left(\bsym{\mathfrak{M}}_{T^* X}^{\mathsf{nil}, \operatorname{an}}, (\pi_{T^*X}^{\mathsf{nil}})_* (\mathrm{d}i)_* (\widetilde{r}_U)_*  (\widetilde{r}_U)^*  
(\operatorname{pr}_1)^! \left(\bsym{\varphi}\right)\right) \\
=& R\Gamma \left(\bsym{\mathfrak{M}}_{T^* X}^{\mathsf{nil}, \operatorname{an}}, (\pi_{T^*X}^{\mathsf{nil}})_* (\mathrm{d}i)_* (\widetilde{r}_U)_*  (\operatorname{pr}_{1,U})^!  
(r_U)^* \left(\bsym{\varphi}\right)\right) 
= R\Gamma \left(\bsym{\mathfrak{M}}_{T^* X}^{\mathsf{nil}, \operatorname{an}}, (\pi_{T^*X}^{\mathsf{nil}})_* (\mathrm{d}i)_* (\operatorname{pr}_1)^! (r_U)_*   
(r_U)^* \left(\bsym{\varphi}\right)\right) \\
=& R\Gamma \left(\bsym{\mathfrak{M}}_{T^* X}^{\mathsf{nil}, \operatorname{an}}, (\pi_{T^*X}^{\mathsf{nil}})_*(\mathrm{d}i)_* 
(\operatorname{pr}_1)^! \left(\bsym{\varphi}\right)\right) 
= R\Gamma \left(\bsym{\mathfrak{M}}_{T^* X}^{\mathsf{nil}, \operatorname{an}}, i^! (\pi_{\bsym{\mathfrak{M}}_{T^* X}^{\operatorname{an}}})_* \bsym{\varphi}\right) 
\end{align*}
}
which is the Borel-Moore complex on $\bsym{\mathfrak{M}}_{T^* X}^{\mathsf{nil},\operatorname{an}}$, identified with
$R \Gamma \left(\mathbf{T}^*[-1]\bsym{\mathfrak{M}}_{T^* X}^{\mathsf{nil}, \operatorname{an}}, \bsym{\varphi}^{\mathsf{nil}}\right)$ due to \ref{eq:dim-red-nil}. \\
The property (ii) can be obtained from the base change of the following diagram
\begin{equation*}
	\begin{adjustbox}{scale=0.8}{
		\begin{tikzcd}
	{\mathbf{T}^*[-1] \bsym{\mathfrak{M}}_{T^* X}} && {\bsym{\mathfrak{M}}_{T^* X \times \mathbb{A}^1}^{\mathsf{ext}}} && {\mathbf{T}^*[-1] \bsym{\mathfrak{M}}_{T^* X} \times \mathbf{T}^*[-1] \bsym{\mathfrak{M}}_{T^* X}} \\
	{\mathbf{T}^*[-1] \bsym{\mathfrak{M}}_{T^* X} \times_{\bsym{\mathfrak{M}}_{T^* X}} \bsym{\mathfrak{M}}_{T^* X}^{\mathsf{nil}}} && {\bsym{\mathfrak{M}}_{T^* X \times \mathbb{A}^1}^{\mathsf{ext}} \times_{\bsym{\mathfrak{M}}_{T^* X}} \bsym{\mathfrak{M}}_{T^* X}^{\mathsf{nil}}} && {\left( \mathbf{T}^*[-1] \bsym{\mathfrak{M}}_{T^* X} \times_{\bsym{\mathfrak{M}}_{T^* X}} \bsym{\mathfrak{M}}_{T^* X}^{\mathsf{nil}} \right) \times \left(\mathbf{T}^*[-1] \bsym{\mathfrak{M}}_{T^* X} \times_{\bsym{\mathfrak{M}}_{T^* X}} \bsym{\mathfrak{M}}_{T^* X}^{\mathsf{nil}}\right)} \\
	{\mathbf{T}^*[-1]\bsym{\mathfrak{M}}_{T^* X}^{\mathsf{nil}}} && {\mathbf{T}^*[-1]\bsym{\mathfrak{M}}_{T^* X}^{\mathsf{nil,ext}}} && {\mathbf{T}^*[-1]\bsym{\mathfrak{M}}_{T^* X}^{\mathsf{nil}} \times \mathbf{T}^*[-1]\bsym{\mathfrak{M}}_{T^* X}^{\mathsf{nil}}}
	\arrow["{\widetilde{\operatorname{ev}}}"', from=1-3, to=1-1]
	\arrow["{\widetilde{\operatorname{gr}}}", from=1-3, to=1-5]
	\arrow["{\operatorname{pr}_1}", from=2-1, to=1-1]
	\arrow["di"', from=2-1, to=3-1]
	\arrow[from=2-3, to=1-3]
	\arrow["{\widetilde{\operatorname{ev}}'}"{description}, from=2-3, to=2-1]
	\arrow["{\widetilde{\operatorname{gr}}'}"{description}, from=2-3, to=2-5]
	\arrow[from=2-3, to=3-3]
	\arrow["{\operatorname{pr}_1 \times \operatorname{pr}_1}"', from=2-5, to=1-5]
	\arrow["{di \times di}", from=2-5, to=3-5]
	\arrow["{\widetilde{\operatorname{ev}}^{\mathsf{nil}}}"', from=3-3, to=3-1]
	\arrow["{\widetilde{\operatorname{gr}}^{\mathsf{nil}}}", from=3-3, to=3-5]
\end{tikzcd}}
\end{adjustbox}
\end{equation*}
Finally, the property (iii) follows directly from the construction of $\bsym{\varphi}^{\mathsf{nil}}$ and the identification 
$\bsym{\mathfrak{M}}_{U_1 \sqcup U_2}^{\mathsf{nil}} \cong \bsym{\mathfrak{M}}_{U_1}^{\mathsf{nil}} \times \bsym{\mathfrak{M}}_{U_2}^{\mathsf{nil}}$.
\end{proof}
The properties (i) - (iii) allows us to construct bialgebra structure on $H_{\bullet}^{\operatorname{BM}} \left(\bgn\right)$ via $\bsym{\varphi}^{\mathsf{nil}}$:
\begin{prop} \label{prop:lang-bm-top}
	The co-factorization property in Proposition \ref{prop:dt-nil-prop} (iii) endows the nilpotent CoHA $H_{\bullet}^{\operatorname{BM}}\left(\bgn\right)$ a coproduct $\Delta^{\mathsf{nil}}$,
	which is compatible with the CoHA structure on $H_{\bullet}^{\operatorname{BM}} \left(\bgn\right)$ in the sense that (up to a sign)
\begin{equation}
	\Delta_{U, U_1 \sqcup U_2}^{\mathsf{nil}} \circ \left(- \star_U - \right) \cong 
(\star_{U_1} \widehat{\otimes} \star_{U_2})
\circ (\operatorname{id}_{U_1} \widehat{\otimes} \operatorname{swap} \widehat{\otimes} \operatorname{id}_{U_2}) \circ 
\left(\Delta_{U, U_1 \sqcup U_2}^{\mathsf{nil}}(-) \widehat{\otimes} \Delta_{U, U_1 \sqcup U_2}^{\mathsf{nil}}(-)\right)
\label{eq:lang-dt-nil}
\end{equation}
holds. 
The algebra morphism 
$H_{\bullet}^{\operatorname{BM}}\left(\bgn\right) \longrightarrow H_{\bullet}^{\operatorname{BM}}\left(\bhi\right)$ is also a co-algebra morphism. \\
Moreover, the coproduct on $H_{\bullet}^{\operatorname{BM}}\left(\bgn\right)$ preserves the top homology, which makes $H_{\operatorname{top}}^{\operatorname{BM}}\left(\bgn\right)$ also a co-algebra.
\end{prop}
\begin{proof}
The proof for coalgebra structure and compatibility with multiplication is identical to the one for $\bsym{\varphi}$.
Finally, for $U_1 \sqcup U_2 \subseteq U$, the map 
$R\Gamma \left(\bsym{\mathfrak{M}}_{U}^{\mathsf{nil},\operatorname{an}}\bsym{\varphi}^{\mathsf{nil}}_U\right) \to 
R\Gamma \left(\bsym{\mathfrak{M}}_{U_1}^{\mathsf{nil},\operatorname{an}}\bsym{\varphi}^{\mathsf{nil}}_{U_1}\right) \widehat{\otimes} 
R\Gamma \left(\bsym{\mathfrak{M}}_{U_2}^{\mathsf{nil},\operatorname{an}}, \bsym{\varphi}^{\mathsf{nil}}_{U_2}\right)$ is of cohomological degree $0$, thus preserves the induced top homology.
\end{proof}

\subsection{Characteristic cycles on stacks} \label{sect:cc-stack}
In the previous section, we have construct the following bialgebras
\begin{equation*}
H_{\operatorname{top}}^{\operatorname{BM}}\left(\bgn\right) \longrightarrow H_{\bullet}^{\operatorname{BM}}\left(\bgn\right) \longrightarrow H_{\bullet}^{\operatorname{BM}}\left(\bhi\right)
\end{equation*}
where the first arrow is a sub-bialgebra and the second one is a bialgebra morphism. 
On the other hand, similar to positive characteristic case, we can construct a bialgebra $K_0 \left(\mathsf{Q}^{\coh}\right)$ from Eisenstein sheaves. 
We are going to relate them in considering the characteristic cycle of Eisenstein sheaves. 
\subsubsection{Characteristic cycles}
Let first consider $X$ a smooth scheme, with cotangent bundle $T^* X$. 
We say a Zariski closed subset $C \subseteq T^* X$ is a conical subset if it is invariant under $\mathbb{G}_m$-action. 
Let $f: W \to X$ be a morphism of smooth schemes and $C \subseteq T^* X$ be a conical subset, 
we say $f$ is $C$-transversal (resp. at a point $w$) if $(W\times_X C) \cap df^{-1} \left(T_W^* W\right)$ is included in the zero section 
$W \times_X T_X^*X \subseteq W \times_X T^*X$ 
(resp. the intersection with point $w$: $\left((W\times_X C) \cap df^{-1} \left(T_W^* W\right)\right)\times_W w$ is included in $W \times_X T_X^*X$). \\
In particular, when $f$ is $C$-transversal, the image $df\left((W\times_X C) \cap df^{-1} \left(T_W^* W\right)\right)$ is a conical subset in $T^* W$. 
Likewise, for $h:X\to Y$ a morphism from smooth scheme $X$ and $C \subseteq T^* X$ conical subset, 
we say $h$ is $C$-transversal if $df^{-1}(C) \subseteq X \times_Y T_Y^*Y$. 
The pair of morphisms $X \stackrel{f}{\longleftarrow} W \stackrel{h}{\longrightarrow} Y$ with $X,W$ smooth is said to be $C$-transversal if 
$f$ is $C$-transversal and $h$ is $df\left((W\times_X C) \cap df^{-1} \left(T_W^* W\right)\right)$-transversal. 
We adapt to the following result of Saito as definition of characteristic cycle:
\begin{thm}
For $\mathcal{F} \in \mathsf{Shv}_{\operatorname{constr}}(X)$ over smooth irreducible scheme $X$ and conical Lagrangian subset $C \subseteq T^* X$ there exists $\mathbb{Z}$-linear combination 
$\operatorname{CC}_C(\mathcal{F})= \sum_a m_a [C_a]$ over irreducible components of $C$ such that 
for any $C$-transversal pair $X \stackrel{f}{\longleftarrow} W \stackrel{h}{\longrightarrow} Y$ that $f$ is étale and $Y$ a smooth curve, we have the following Milnor formula
\begin{equation*}
-\operatorname{dim} \Phi_u \left(f^* \mathcal{F}, h\right) = \left(\operatorname{CC}_C(\mathcal{F}), dh\right)_{T^* W, u}
\end{equation*}
for every at most $C$-isolated point $u \in W$. 
Moreover $\operatorname{CC}_C(\mathcal{F})$ is independent of conical subset $\mathcal{F}$ has micro-support on, 
we thus simplify as $\operatorname{CC}(\mathcal{F})$,
The support $\operatorname{supp}\left(\operatorname{CC}(\mathcal{F})\right) = \bigcup_{m_a \neq 0} C_a$ is exactly $\operatorname{SS}(\mathcal{F})$. 
\end{thm}

\begin{lma} \label{lma:cc-open}
Let $j:X_0 \hookrightarrow X_1$ be an open immersion between smooth irreducible schemes and let $\mathcal{F} \in \mathsf{Shv}_{\operatorname{constr}}(X_1)$ with characteristic cycle 
$\operatorname{CC}(\mathcal{F})= \sum_{a} m_a [\Lambda_a^1]$, then 
\begin{equation*}
\operatorname{CC}\left((j)^* (\mathcal{F})\right)= \sum_a m_a \left[\Lambda_a^0 \right] 
\text{ where } \Lambda_a^0 = \Lambda_a^1 \times_{X_1} X_0 
\end{equation*}
In other words, $\operatorname{CC}(j^* \mathcal{F}) = j^{\circ} \operatorname{CC}(\mathcal{F})$, where $j^{\circ}$ is defined to be $(\mathrm{d}j)_* (\operatorname{pr}_2)^*$, 
and the maps come from
$$T^* X_0 \xleftarrow{\mathrm{d}j} X_0 \times_{X_1} T^* X_1 \xrightarrow{\operatorname{pr}_2} T^* X_1$$
\end{lma}
\subsubsection{Equivariant and inductive characteristic cycles}
We next consider the characteristic cycles for global quotient stack of the form $\left[\mathcal{X}\big/G\right]$, 
where $\mathcal{X}$ is a smooth scheme over $\mathbf{k}$ and $G$ is a reductive group over $\mathbf{k}$. 
Suppose we have diagram $\mathcal{Y} \stackrel{q}{\longleftarrow} \mathcal{V} \stackrel{p}{\longrightarrow} \mathcal{X}$
where $\mathcal{Y}, \mathcal{V}$ admits action of $P \subseteq G$ parabolic subgroup, $\mathcal{X}$ admits an action of $G$ 
and that $q$ is $P$-equivariant smooth map, $p$ is closed $P$-equivariant.
Then we have naturally the diagram 
$\mathcal{Y} \overset{P}{\times} G \longleftarrow \mathcal{V} \overset{P}{\times} G \longrightarrow \mathcal{X}$.
Quotienting $G$ of the diagram, we get 
$[\mathcal{Y}/P] \stackrel{\bar{q}}{\longleftarrow} [\mathcal{V}/P] \stackrel{\bar{p}}{\longrightarrow} [\mathcal{X}/G]$, 
compose $\bar{q}$ with $U(P)$-gerbe $[\mathcal{Y}/P] \to [\mathcal{Y}/L]$, where $L$ is the Levi subgroup of $P$ and $U(P)$ is the unipotent radical of $P$, we get a correspondence diagram: 
\begin{equation*}
[\mathcal{Y}/L] \stackrel{\tilde{q}}{\longleftarrow} [\mathcal{V}/P] \stackrel{\bar{p}}{\longrightarrow} [\mathcal{X}/G]
\end{equation*}
where $\tilde{q}$ is smooth and $\bar{p}$ is proper, we denote $\operatorname{Ind}_{[\mathcal{Y}/L]}^{[\mathcal{X}/G]}:= (\bar{p})_! (\tilde{q})^*[\mathbf{shift}]: \mathrm{D}\left([\mathcal{Y}/L]\right) \longrightarrow \mathrm{D}\left([\mathcal{X}/G]\right)$, 
the equivariant induction, where the shift is given by the relative dimension $\operatorname{dim}[\mathcal{V}/P]-\operatorname{dim}[\mathcal{Y}/L]$.
The $\mathcal{D}$-modules or constructible sheaves on $[\mathcal{Y}/L]$ are $L$-equivariant ones on $Y$.
We define the equivariant characteristic cycle on $[\mathcal{Y}/L]$ to be the same as the characteristic cycle of the sheaf over underlying $Y$. 
In other words, put $\operatorname{Fgt}: \mathrm{D}\left([\mathcal{Y}/L]\right) \longrightarrow \mathrm{D}(\mathcal{Y})$, 
then $\operatorname{CC}(\mathcal{F}):= \operatorname{CC}\left(\operatorname{Fgt}(\mathcal{F})\right)$ for $\mathcal{F} \in \mathrm{D}\left([\mathcal{Y}/L]\right)$. \\
On the other hand, we have the following (equivariant) induction of cotangent spaces:
assume we have a correspondence 
$\mathcal{Y}' \xleftarrow{f} \mathcal{V}' \xrightarrow{g'} \mathcal{X}'$
such that $f$ is smooth, $g$ is proper and $\mathcal{V}' \xrightarrow{(f,g)} \mathcal{Y}' \times \mathcal{X}'$ is closed. 
Then the conormal bundle $T_{\mathcal{V}'}^* \left(\mathcal{X}' \times \mathcal{Y}' \right)$ fits into the following diagram: 
\begin{equation}
\begin{tikzcd}
	{T_{\mathcal{V}'}^* \left(\mathcal{X}' \times \mathcal{Y}' \right)} && {T^* \mathcal{X}' \times_{\mathcal{X}'}\mathcal{V}'} && {T^* \mathcal{X}'} \\
	{T^* \mathcal{Y}' \times_{\mathcal{Y}'}\mathcal{V}'} && {T^* \mathcal{V}'} \\
	{T^* \mathcal{Y}'}
	\arrow["{\psi'}"', from=1-1, to=1-3]
	\arrow["\psi", curve={height=-18pt}, from=1-1, to=1-5]
	\arrow["{\phi'}", from=1-1, to=2-1]
	\arrow["\phi"', shift right=5, curve={height=18pt}, from=1-1, to=3-1]
	\arrow["{\operatorname{pr}^{\mathcal{X}'}}"', from=1-3, to=1-5]
	\arrow["{\mathrm{d}g}", from=1-3, to=2-3]
	\arrow["{\mathrm{d}f}"', from=2-1, to=2-3]
	\arrow["{\operatorname{pr}^{\mathcal{Y}'}}", from=2-1, to=3-1]
\end{tikzcd}
\end{equation} 
where $\phi=\operatorname{pr}^{\mathcal{Y}'} \circ \phi'$  is the natural projection which is l.c.i. and $\psi = \operatorname{pr}^{\mathcal{X}'} \circ \psi'$ is also natural projection which is proper. 
Moreover, \cite[Lemma 3.3]{hennecart2024Geometrica} shows that both $\phi'$ and $\mathrm{d}g$ are l.c.i. 
For $\Lambda \subseteq T^* \mathcal{Y}'$ and $\Lambda' \subseteq T^* \mathcal{X}'$ such that $\psi \left(\phi^{-1} (\Lambda)\right) \subseteq \Lambda'$, then 
$(\psi)_* (\phi)^!$ induces a map 
$H_{\bullet}^{\operatorname{BM}} \left(\Lambda\right) \longrightarrow H_{\bullet+2(\operatorname{dim}\mathcal{X}'-\operatorname{dim}\mathcal{Y}')}^{\operatorname{BM}} \left(\Lambda'\right)$. 
Apply the above model to the correspondence diagram $\mathcal{Y} \stackrel{q}{\longleftarrow} \mathcal{V} \stackrel{p}{\longrightarrow} \mathcal{X}$ as above, 
put $\mathcal{Y}' = \mathcal{Y} \overset{P}{\times} G$ and suppose $\Lambda_0 \subseteq T^* \mathcal{Y}$ which induces $\Lambda = \Lambda \overset{P}{\times} G \subseteq T^* \mathcal{Y}'$ such that $\psi \left(\phi^{-1} (\Lambda)\right) \subseteq \Lambda'$,
we get a map 
\begin{equation*}
\operatorname{Ind}_{[\mathcal{Y}/L]}^{[\mathcal{X}/G]}: H_{2\operatorname{dim}\mathcal{Y}}^{\operatorname{BM}} \left(\Lambda\right) \longrightarrow 
H_{2\operatorname{dim}\mathcal{X}'}^{\operatorname{BM}} \left(\Lambda'\right)
\end{equation*}
There is compatibility between the above cohomological induction and characteristic cycle map: 
\begin{prop}\cite[Theorem 6.3]{hennecart2024Geometrica} \label{prop:cc-ind-equiv}
The cohomological induction is compatible with equivariant characteristic cycle, namely 
\begin{equation*}
\operatorname{CC} \left(\operatorname{Ind}_{[\mathcal{Y}/L]}^{[\mathcal{X}/G]} (\mathcal{F})\right) \cong 
\operatorname{Ind}_{[\mathcal{Y}/L]}^{[\mathcal{X}/G]} \left(\operatorname{CC}(\mathcal{F})\right)
\end{equation*}
\end{prop}
We can generalize the above result to stacks that locally as quotient stack. 
For $j:Y_0 \hookrightarrow Y_1$ is $G$-equivariant open embedding of smooth irreducible schemes which induces $\bar{j}:[Y_0/G] \hookrightarrow [Y_1/G]$,
then Lemma \ref{lma:cc-open} gives
$\overline{j}^{\circ} \left(\operatorname{CC}(\mathcal{F})\right) \cong \operatorname{CC}\left(\overline{j}^* (\mathcal{F})\right)$.
Now we assume that the stack $\mathcal{X}$ is irreducible, locally of finite type and can be written as colimit of quotient stacks $\mathcal{X}:= \operatorname{colim}_i [\mathcal{X}_i/G_i]$, 
such that the colimit is taken along the arrows $[\mathcal{X}_i/G_i] \hookrightarrow [\mathcal{X}_j/G_j]$ whenever $[\mathcal{X}_j/G_j] \cong [\mathcal{X}_j^i/G_i]$ where $\mathcal{X}_i \hookrightarrow \mathcal{X}_j^i$. 
We write $\operatorname{Lagr}\left(T^* \mathcal{X}\right)$ to be the set conical Lagrangian cycles in $T^* \mathcal{X}$ and 
$\operatorname{Lagr}^{\operatorname{lf}} \left(T^*\mathcal{X}\right)$ the group generated by locally finite conical Lagrangian cycles on $T^* \mathcal{X}$.
Then, for $\mathcal{F}:= \operatorname{lim}_{i} \mathcal{F}_i$ as a limit of pullback along open inclusions as above, 
we define the following \textit{inductive characteristic cycle} of $\mathcal{F}$ on $\mathcal{X}$:
\begin{equation*}
\operatorname{CC}^{\mathsf{ind}}\left(\mathcal{F}\right):= \operatorname{lim}_i \operatorname{CC}_{[\mathcal{X}_i/G_i]}(\mathcal{F}_i) \in 
\operatorname{Lagr}^{\operatorname{lf}} \left(T^*\mathcal{X}\right) 
\end{equation*}
such that $j_i^{\circ} \operatorname{CC}^{\mathsf{ind}}(\mathcal{F}) = \operatorname{CC}_{[\mathcal{X}_i/G_i]}(j_i^* \mathcal{F})$,
which is of the form $\sum_{a} m_a^i [\Lambda_a^i]$, 
with $\Lambda_a^i= \Lambda_a \cap T^* \mathcal{X_i}$ is the restriction of the irreducible Lagrangian $\Lambda_a$.
\begin{rmk}
For varieties over $\mathbb{C}$, Saito's construction of characteristic cycles matches with the definition in the literature, also it works for $\ell$-adic setting.  
Since the definition of $\operatorname{CC}$ only depends on local behaviour, one can check if we have a smooth covering of stack $\mathcal{X}$ by compatible system of global quotient as above, 
our construction of $\operatorname{CC}^{\mathsf{ind}}$ for $\mathcal{X}$ is well defined for both $\ell$-adic setting of $\mathcal{X}$ in positive characteristic and $\dmod$ setting for $\mathcal{X}$ over $\mathbb{C}$. 
\end{rmk}
We then consider the compatibility between $\eis^{\coh}$ and $\operatorname{CC}^{\mathsf{ind}}$. 
As $\bcoh_{\alpha}$ can be exhibited as colimit $\operatorname{colim}_{\mathcal{L}} \bcoh_{\alpha}^{>\mathcal{L}}$. 
For two classes $\alpha$ and $\beta$, we can consider $\bcoh_{\alpha}^{>\mathcal{L}} \times \bcoh_{\beta}^{>\mathcal{L}}$, which is isomorphic to 
$\left[\mathsf{Q}_{\alpha}^{\mathcal{L}}\big/ \mathrm{G}_{\alpha}^{\mathcal{L}}\right] \times \left[\mathsf{Q}_{\beta}^{\mathcal{L}}\big/ \mathrm{G}_{\beta}^{\mathcal{L}}\right]$.
We consider $\eis^{\operatorname{Coh}, \mathcal{L},\mathcal{L}'}_{\alpha, \beta}= \left(\mathsf{p}^{\operatorname{Coh}, \mathcal{L},\mathcal{L}'}_{\alpha, \beta}\right)_! \left(\mathsf{q}^{\operatorname{Coh}, \mathcal{L},\mathcal{L}'}_{\alpha, \beta}\right)^*$,
then by Proposition \ref{prop:cc-ind-equiv}, we have: 
\begin{equation*}
\operatorname{CC} \left(\eis^{\operatorname{Coh}, \mathcal{L},\mathcal{L}'}_{\alpha, \beta}(\mathcal{F})\right) \cong  
\operatorname{Ind}_{\left[\mathsf{Q}_{\alpha}^{\mathcal{L}} \times \mathsf{Q}_{\beta}^{\mathcal{L}}\big/ \mathrm{G}_{\alpha}^{\mathcal{L}} \times \mathrm{G}_{\beta}^{\mathcal{L}}\right]}
^{\left[\mathsf{Q}_{\alpha+\beta}^{\mathcal{L},\mathcal{L}'}\big/\mathrm{G}_{\alpha+\beta}^{\mathcal{L}}\right]}\left(\operatorname{CC}(\mathcal{F})\right) 
\end{equation*}
We then move to whole stack $\bcoh_{\alpha} \times \bcoh_{\beta}$, we conclude: 
\begin{prop}\label{prop:cc-ind}
The inductive characteristic cycle $\operatorname{CC}^{\mathsf{ind}}$ induces a map $K_0\left(\mathsf{Q}_{\alpha}^{\coh}\right) \longrightarrow H_{\operatorname{top}}^{\operatorname{BM}}\left(\bgn_{\alpha}\right)$, 
which commutes with $\eis^{\coh}$, namely we have the following commutative diagram: 
\begin{equation}
\begin{tikzcd}
	{K_0(\mathsf{Q}_{\alpha}^{\coh}) \hat{\otimes} K_0(\mathsf{Q}_{\beta}^{\coh})} && {H^{\operatorname{BM}}_{\operatorname{top}} \left(\bgn_{\alpha} \times \bgn_{\beta}\right)} \\
{K_0(\mathsf{Q}_{\alpha + \beta}^{\coh})} && {H^{\operatorname{BM}}_{\operatorname{top}} \left(\bgn_{\alpha+\beta}\right)}
\arrow["{\operatorname{CC}^{\mathsf{ind}}}", from=1-1, to=1-3]
\arrow["{\eis^{\coh}_{\alpha, \beta}}"', from=1-1, to=2-1]
\arrow["{\eis_{\alpha, \beta}^{\Lambda}}", from=1-3, to=2-3]
\arrow["{\operatorname{CC}^{\mathsf{ind}}}", from=2-1, to=2-3]
\end{tikzcd}
\end{equation}
In other words, $\operatorname{CC}^{\mathsf{ind}}$ is an algebra morphism between $K_0(\mathsf{Q}^{\coh})$ and $H^{\operatorname{BM}}_{\operatorname{top}}\left(\bgn\right)$.
\end{prop}

\begin{proof}
First, notice that the objects in $\mathsf{Q}^{\coh}$ has nilpotent singular support, 
then for $\left(\mathbf{F}_1, \mathbf{F}_2\right) \in \mathsf{Q}_{\alpha}^{\coh} \times \mathsf{Q}_{\beta}^{\coh}$, 
the restricted singular support $\operatorname{SS} \left((\mathbf{F}_1 \boxtimes \mathbf{F}_2)|_{\bcoh_{\alpha}^{>\mathcal{L}} \times \bcoh_{\beta}^{>\mathcal{L}}} \right) \subseteq \bgn_{\alpha}^{>\mathcal{L}} \times \bgn_{\beta}^{>\mathcal{L}}$. 
Thus the restriction of cohomological induction 
$\operatorname{Ind}_{\left[\mathsf{Q}_{\alpha}^{\mathcal{L}} \times \mathsf{Q}_{\beta}^{\mathcal{L}}\big/ \mathrm{G}_{\alpha}^{\mathcal{L}} \times \mathrm{G}_{\beta}^{\mathcal{L}}\right]}
^{\left[\mathsf{Q}_{\alpha+\beta}^{\mathcal{L},\mathcal{L}'}\big/\mathrm{G}_{\alpha+\beta}^{\mathcal{L}}\right]}$ to 
$\operatorname{CC} \left((\mathbf{F}_1 \boxtimes \mathbf{F}_2)|_{\bcoh_{\alpha}^{>\mathcal{L}} \times \bcoh_{\beta}^{>\mathcal{L}}}\right)$ coincides with
$$\mathsf{m}_{\alpha, \beta}^{\mathcal{L},\mathcal{L}'}: 
H_{\operatorname{top}}^{\operatorname{BM}} \left(\bgn_{\alpha}^{>\mathcal{L}} \times \bgn_{\beta}^{>\mathcal{L}}\right) \longrightarrow H_{\operatorname{top}}^{\operatorname{BM}} \left(\bgn_{\alpha+\beta}^{>\mathcal{L}'}\right)$$
The image of $\mathbf{F}_1 \boxtimes \mathbf{F}_2$ through the lower circuit of the diagram is given by 
{
	\allowdisplaybreaks
\begin{align*}
&\operatorname{CC}^{\operatorname{ind}} \left(\lim_{\mathcal{L}'} \eis_{\alpha,\beta}^{\coh} \left(\mathbf{F}_1 \boxtimes \mathbf{F}_2 \right)|_{\bcoh_{\alpha+\beta}^{>\mathcal{L}'}} \right) \\
=&\operatorname{CC}^{\operatorname{ind}} \left(
\lim_{\mathcal{L}'} \left(\lim_{\mathcal{L}} \eis_{\alpha,\beta}^{\coh,\mathcal{L},\mathcal{L}'} 
\left((\mathbf{F}_1 \boxtimes \mathbf{F}_2)|_{\bcoh_{\alpha}^{>\mathcal{L}} \times \bcoh_{\beta}^{>\mathcal{L}}}\right)
\right)\right) \\
=& \lim_{\mathcal{L}'} \left(\operatorname{CC}^{\mathsf{ind}} \left(\lim_{\mathcal{L}}
\left(\eis_{\alpha,\beta}^{\coh,\mathcal{L},\mathcal{L}'} 
\left((\mathbf{F}_1 \boxtimes \mathbf{F}_2)|_{\bcoh_{\alpha}^{>\mathcal{L}} \times \bcoh_{\beta}^{>\mathcal{L}}}\right) \right)
\right)\right) \\
=& \lim_{\mathcal{L},\mathcal{L}'} \left(\operatorname{CC} \left(\eis_{\alpha,\beta}^{\coh,\mathcal{L},\mathcal{L}'} 
\left((\mathbf{F}_1 \boxtimes \mathbf{F}_2)|_{\bcoh_{\alpha}^{>\mathcal{L}} \times \bcoh_{\beta}^{>\mathcal{L}}}\right) \right)\right) \\
=& \lim_{\mathcal{L},\mathcal{L}'} 
\left(\mathsf{m}_{\alpha,\beta}^{\mathcal{L},\mathcal{L}'} \left(\operatorname{CC} \left((\mathbf{F}_1 \boxtimes \mathbf{F}_2)|_{\bcoh_{\alpha}^{>\mathcal{L}} \times \bcoh_{\beta}^{>\mathcal{L}}}\right)\right)
\right)\\
=& \lim_{\mathcal{L}'} \left(\mathsf{m}_{\alpha,\beta}^{\mathcal{L}'}
\left(\lim_{\mathcal{L}} \left(\operatorname{CC} \left((\mathbf{F}_1 \boxtimes \mathbf{F}_2)|_{\bcoh_{\alpha}^{>\mathcal{L}} \times \bcoh_{\beta}^{>\mathcal{L}}}\right)\right)
\right)\right)
= \lim_{\mathcal{L}'} \left(\mathsf{m}_{\alpha,\beta}^{\mathcal{L}'} \left(\operatorname{CC}^{\mathsf{ind}} \left(\mathbf{F}_1 \boxtimes \mathbf{F}_2\right)\right)\right) \\
=& \eis_{\alpha,\beta}^{\Lambda} \left(\operatorname{CC}^{\mathsf{ind}} \left(\mathbf{F}_1 \boxtimes \mathbf{F}_2\right)\right). 
\end{align*}}
which matches with the upper circuit, as we want. 
\end{proof}
\noindent Moreover, it reveals that $\operatorname{CC}^{\mathsf{ind}}$ is not only an algebra morphism, it is further an isomorphism, based on the following conjecture: 
\begin{conj} \label{conj:k0-ct-inj}
The conservative functor 
$\prod_{\underline{\alpha}} \ct_{\underline{\alpha}}: \mathsf{Q}_{\alpha}^{\bun} \longrightarrow \mathsf{Q}_{\underline{\alpha}}^{\bun}$ induces an injective map 
$K_0 \left(\prod_{\alpha} \ct^{\bun}_{\underline{\alpha}}\right)$.
\end{conj}
The conjecture is proved when $X$ is over $\mathbb{F}_q$ and $K_0$ replaced by trace of Frobenius. Admitting Conjecture \ref{conj:k0-ct-inj}, we can show
\begin{thm} \label{thm:cc-isom}
The inductive characteristic cycle $\operatorname{CC}^{\mathsf{ind}}$ is a co-algebra morphism from $K_0 (\mathsf{Q}^{\coh})$ to $H_{\bullet}^{\operatorname{BM}} \left(\bgn\right)$, namely we have the following commutative diagram: 
\begin{equation}
\begin{tikzcd}
	{K_0(\mathsf{Q}_{\alpha}^{\coh})} && {H^{\operatorname{BM}}_{\bullet} \left(\bgn_{\alpha}\right)} \\
	{K_0(\mathsf{Q}_{\beta}^{\coh}) \hat{\otimes} K_0(\mathsf{Q}_{\gamma}^{\coh})} && {H^{\operatorname{BM}}_{\bullet} \left(\bgn_{\beta} \times \bgn_{\gamma}\right)}
	\arrow["{{\operatorname{CC}^{\mathsf{ind}}}}", from=1-1, to=1-3]
	\arrow["{{\ct^{\coh}_{\beta, \gamma}}}"', from=1-1, to=2-1]
	\arrow["{{\Delta_{\beta, \gamma}^{\mathsf{nil}}}}", from=1-3, to=2-3]
	\arrow["{{\operatorname{CC}^{\mathsf{ind}}}}", from=2-1, to=2-3]
\end{tikzcd}
\label{diag:co-alg-mor}
\end{equation}
And the characteristic cycle $\operatorname{CC}^{\mathsf{ind}}$ induces an isomorphism of bialgebras $K_0(\mathsf{Q}^{\coh}) \cong H^{\operatorname{BM}}_{\operatorname{top}} \left(\bgn\right)$.
\end{thm}
\subsection{Proof of Theorem \ref{thm:cc-isom}}
The proof of Theorem \ref{thm:cc-isom} will occupy this section. 

First, analogous to Theorem \ref{thm:sph-isom}, we deduce that $K_0\left(\mathsf{Q}^{\coh}_{\alpha}\right)$ is spanned by the classes of  $\eis_{\underline{\alpha}}^{\coh}\left(\mathbf{1}_{\underline{\alpha}}\right)$ for all partitions $\underline{\alpha}$ (not necessarily principal). 
To show this, it is enough to prove that for any $\mathbf{Q} \in \mathsf{P}^{\coh}_{\alpha}$, the corresponding $[\mathbf{P}] \in K_0 \left(\mathsf{Q}^{\coh}_{\alpha}\right)$ is in 
$\operatorname{Span} \left(\left[\eis_{\underline{\alpha}} \left(\mathbf{1}_{\underline{\alpha}}\right)\right]\right)$. 
As in the proof of Theorem \ref{thm:sph-isom}, we divide into two cases: when $\operatorname{supp}(\mathbf{P}) \bigcap \bcoh_{\alpha}^{\mathsf{as}} = \emptyset$, we can use the induction hypothesis to conclude. 
If $\operatorname{supp}(\mathbf{P}) \bigcap \bcoh_{\alpha}^{\mathsf{as}} \neq \emptyset$, we can find $\underline{\beta} \in \operatorname{HN}(\alpha)$ such that $\operatorname{supp}(\mathbf{P}) \bigcap \bhn_{\underline{\beta}} \neq \emptyset$ 
and $\underline{\alpha}$ some principal partition of $\alpha$ such that $\mathbf{P}$ appears in principal series $\eis^{\coh}_{\underline{\alpha}} \left(\mathbf{1}_{\underline{\alpha}}\right)$. 
We then conclude with the Langlands formula and the induction hypothesis applied to $\ct^{\coh}_{\underline{\beta}}$.

Let $\left[\bcoh_{\alpha}\right]$ be the fundamental class in $H_{\operatorname{top}}^{\operatorname{BM}} \left(\bcoh_{\alpha}\right)$. 
As there is an embedding $h_{\alpha}: \bcoh_{\alpha} \hookrightarrow \bgn_{\alpha}$ as an irreducible component $\bgn_{(\alpha)}$, we can identify $(h_{\alpha})_* \left[\bcoh_{\alpha}\right]$ as $[\bgn_{(\alpha)}] \in H_{\operatorname{top}}^{\operatorname{BM}} \left(\bgn_{\alpha}\right)$. 
Also, consider the closed embedding $i: \bsym{\mathfrak{M}}_{T^* X}^{\mathsf{nil}} \hookrightarrow \bsym{\mathfrak{M}}_{T^* X}$, 
whose classical truncation induces $i_{\alpha}: \bgn_{\alpha}\hookrightarrow \bhi_{\alpha}$, 
we write also $\left[\bgn_{(\alpha)}\right]$ the cycle class corresponding to the zero section $(i_{\alpha} \circ h_{\alpha})_* \left[\bcoh_{\alpha}\right] \in H_{\operatorname{mid}}^{\operatorname{BM}} \left(\bhi_{\alpha}\right)$. 

\begin{prop} \label{prop:co-class-h}
On the level of $H_{\bullet}^{\operatorname{BM}} \left(\bhi_{\alpha}\right)$, we have (up to sign)
$\Delta_{\beta, \gamma} \left(\left[\bgn_{(\alpha)}\right] \right) = \left[\bgn_{(\beta)}\right] \otimes \left[\bgn_{(\gamma)}\right] $. 
\end{prop}
\begin{proof}
The coproduct on $H_{\bullet}^{\operatorname{BM}} \left(\bhi\right)$ is given by the co-factorization of $\bsym{\varphi}$ on $T^*[-1] \bsym{\mathfrak{M}}_{T^* X} \cong \bsym{\mathfrak{M}}_{T^*X \times \mathbb{A}^1}$. 
On the other hand, denote by $\bsym{\mathfrak{M}}_{X \times \mathbb{A}^1}$ the derived moduli stack of coherent sheaves with proper support on $X \times \mathbb{A}^1$, then
we have $T^*[-1] \bsym{\mathfrak{M}}_{X \times \mathbb{A}^1} \cong \bsym{\mathfrak{M}}_{T^*X \times \mathbb{A}^1}$, 
so pushing forward along $\pi_{X\times \mathbb{A}^1}: \bsym{\mathfrak{M}}_{T^*X \times \mathbb{A}^1} \to \bsym{\mathfrak{M}}_{X \times \mathbb{A}^1}$
gives $\left(\pi_{X\times \mathbb{A}^1}\right)_* \left(\bsym{\varphi}\right) \cong \mathbb{D}\mathbb{C}_{\bsym{\mathfrak{M}}_{X \times \mathbb{A}^1}} \left[\operatorname{vdim} \left(^{\mathsf{cl}}\bsym{\mathfrak{M}}_{X \times \mathbb{A}^1}\right)\right]$. 
Both $\bsym{\mathfrak{M}}_{T^*X}$ and $\bsym{\mathfrak{M}}_{X \times \mathbb{A}^1}$ map down to $\bcoh(X)$, we have 
\begin{equation}
\begin{tikzcd}
	& {\bsym{\mathfrak{M}}_{T^*X \times \mathbb{A}^1}} & \\
	{\bsym{\mathfrak{M}}_{X \times \mathbb{A}^1}} && {\bsym{\mathfrak{M}}_{T^*X}} \\
	& {\bcoh(X)}
	\arrow["{\pi_{X \times \mathbb{A}^1}}"', from=1-2, to=2-1]
	\arrow["{\pi_{T^* X}}", from=1-2, to=2-3]
	\arrow["{\operatorname{pr}^{\vee}[-1]}"', from=2-1, to=3-2]
	\arrow["{\operatorname{pr}}", from=2-3, to=3-2]
\end{tikzcd}
\label{diag:ft-dual}
\end{equation}
In fact, a point in $\bsym{\mathfrak{M}}_{T^* X \times \mathbb{A}^1}$ classifies $(\mathcal{F}, \varphi, \phi)$, where $(\mathcal{F}, \varphi)$ is a point in $\bsym{\mathfrak{M}}_{T^* X}$, 
which corresponds to a Higgs sheaf and $\phi: (\mathcal{F}, \varphi) \to (\mathcal{F}, \varphi)$ is an endomorphism between Higgs sheaves.  
The map $\pi_{T^* X}: \bsym{\mathfrak{M}}_{T^* X \times \mathbb{A}^1} \to \bsym{\mathfrak{M}}_{T^* X}$ sends $(\mathcal{F}, \varphi, \phi) \mapsto (\mathcal{F}, \varphi)$ while 
$\pi_{X \times \mathbb{A}^1}: (\mathcal{F}, \varphi, \phi) \mapsto (\mathcal{F}, \phi)$ forgets the Higgs field. 
While a point in $\bsym{\mathfrak{M}}_{X \times \mathbb{A}^1}$ classifies $(\mathcal{F},\psi)$ where $\psi$ is an endomorphism of coherent sheaves $\mathcal{F}$ and $\bsym{\mathfrak{M}}_{X \times \mathbb{A}^1} \to \bcoh$ is the forgetful map, 
we write this map as $\operatorname{pr}^{\vee}[-1]$ as the Serre duality reveals that:
\begin{equation*}
\cHom \left(\mathcal{E}, \mathcal{E} \otimes \omega_X \right) \cong \cHom \left(\mathcal{E}, \mathcal{E}\right)^{\vee}[-1], \qquad \forall \mathcal{E} \in \bcoh
\end{equation*}
Thus we may view $\bsym{\mathfrak{M}}_{X \times \mathbb{A}^1}\cong \mathbf{T}[-1] \bcoh$, 
and $\operatorname{pr}^{\vee}[-1]: \bsym{\mathfrak{M}}_{X\times \mathbb{A}^1} \to \bcoh(X)$ is a $(-1)$-shifted dual vector bundle of $\operatorname{pr}: \bsym{\mathfrak{M}}_{T^* X} \to \bcoh(X)$. \\
The irreducible components of $\bsym{\mathfrak{M}}_{X \times \mathbb{A}^1}$ are thus also parametrized by Euler classes of $X$ and we can calculate that 
$\operatorname{vdim} \left(^{\mathsf{cl}}\bsym{\mathfrak{M}}_{X \times \mathbb{A}^1, \alpha}\right) = 0, \forall \alpha \in \mathbf{Z}^+$.
The diagram \ref{diag:ft-dual} can be combined with diagram \ref{diag:-1-gnc} and we get the following complete diagram: 
\begin{equation}
\begin{tikzcd}[ampersand replacement=\&, row sep=3.5em, column sep=5.5em]
\bsym{\mathfrak{M}}_{X\times \mathbb{A}^1} \& 
\bsym{\mathfrak{M}}_{T^*X\times \mathbb{A}^1}\times_{\bsym{\mathfrak{M}}_{T^*X}}\bsym{\mathfrak{M}}^{\mathsf{nil}}_{T^*X} \& 
\bsym{\mathfrak{M}}_{T^*X\times \mathbb{A}^1} \\
\bcoh \& 
\bsym{\mathfrak{M}}^{\mathsf{nil}}_{T^*X} \& 
\bsym{\mathfrak{M}}_{T^*X}
\arrow["{\widetilde{h}}", from=1-1, to=1-2]
\arrow["{\operatorname{pr}^{\vee}[-1]}"', from=1-1, to=2-1]
\arrow["{\operatorname{pr}_1}", from=1-2, to=1-3]
\arrow["{\operatorname{pr}_2}"', from=1-2, to=2-2]
\arrow["{\pi_{T^*X}}", from=1-3, to=2-3]
\arrow["h", from=2-1, to=2-2]
\arrow["i", from=2-2, to=2-3]
\arrow[
  "{\pi_{X\times \mathbb{A}^1}}"{pos=.52, above},
  from=1-3, to=1-1,
  rounded corners=8pt,
  to path={
    -- ([yshift=1.8em]\tikztostart.north)
    -- ([yshift=1.8em]\tikztotarget.north) \tikztonodes
    -- (\tikztotarget.north)
  }
]
\arrow[
  "\operatorname{pr}"{pos=.52, below},
  from=2-3, to=2-1,
  rounded corners=8pt,
  to path={
    -- ([yshift=-1.8em]\tikztostart.south)
    -- ([yshift=-1.8em]\tikztotarget.south) \tikztonodes
    -- (\tikztotarget.south)
  }
]
\end{tikzcd}
\label{diag:ft-complete} 
\end{equation} 
where $i\circ h$ is the section of $\operatorname{pr}: \bsym{\mathfrak{M}}_{T^* X} \cong \mathbf{T}^*[0]\bcoh \to \bcoh$ and 
$\operatorname{pr}_1 \circ \widetilde{h}$ is the section of $\pi_{X \times \mathbb{A}^1}: \mathbf{T}^*[-1] \bsym{\mathfrak{M}}_{X \times \mathbb{A}^1} \to \bsym{\mathfrak{M}}_{X \times \mathbb{A}^1}$. 
We have the following Fourier transform result established in \cite[Theorem 4.23]{khan2025Period}: 
\begin{lma} \label{lma:fourier-perf}
Let $B$ be a derived Artin stack, and $E\to B$ is a perfect complex, then there is a natural isomorphism between Borel-Moore homology groups:
\begin{equation*}
\operatorname{FT}_{E \mapsto E^{\vee}}: 
H_{\bullet}^{\operatorname{BM}} \left(E\right) \cong H_{\bullet- 2\operatorname{rk}(E)}^{\operatorname{BM}}\left(E^{\vee}[-1]\right)
\end{equation*}
Moreover, the cycle class $[B] \in H_{\bullet}^{\operatorname{BM}} \left(E\right)$ is sent to $\left[E^{\vee}[-1]\right]^{\operatorname{vir}}$ the virtual fundamental class of $E^{\vee}[-1]$. 
\end{lma}
\noindent Apply the Lemma \ref{lma:fourier-perf} to our case,
where the base $B$ is taken to be $\bcoh(X)$ and $E \to B$ to be $\bsym{\mathfrak{M}}_{T^* X} \to \bcoh(X)$. 
We can get an isomorphism 
$$
H_{\bullet + (2g_X -2) (\operatorname{rk}(\alpha))^2}^{\operatorname{BM}} \left(\bsym{\mathfrak{M}}_{\alpha}\right) 
\cong H_{\bullet + (2g_X -2) (\operatorname{rk}(\alpha))^2}^{\operatorname{BM}} \left(\bhi_{\alpha}\right) 
\xrightarrow{\cong} H_{\bullet}^{\operatorname{BM}} \left(^{\mathsf{cl}}\bsym{\mathfrak{M}}_{X \times \mathbb{A}^1, \alpha} \right)$$
and that the cycle class $\left[\bgn_{(\alpha)}\right]$ is sent to $\left[^{\mathsf{cl}}\bsym{\mathfrak{M}}_{X \times \mathbb{A}^1, \alpha}\right]^{\operatorname{vir}}$ (see also \cite[Corollary 4.27]{khan2025Period}). 
This isomorphism can be upgraded to an isomorphism of co-algebras. \\
The co-algebra structure on $H_{\bullet}^{\operatorname{BM}} \left(\bsym{\mathfrak{M}}_{X \times \mathbb{A}^1}\right)$ is also inherited from the co-factorization structure of the DT-sheaf $\bsym{\varphi}_{\bsym{\mathfrak{M}}_{T^*X \times \mathbb{A}^1}}$ as the following: \\
For $\underline{\alpha}=(\beta, \gamma)$ a partition of $\alpha$, we have the following commutative diagram of extensions where the right square is cartesian: 
\begin{equation}
\begin{tikzcd}
	{\bsym{\mathfrak{M}}_{T^* X \times \mathbb{A}^1, \beta} \times \bsym{\mathfrak{M}}_{T^* X \times \mathbb{A}^1, \gamma}} && {\bsym{\mathfrak{M}}_{T^* X \times \mathbb{A}^1, \underline{\alpha}}^{\mathsf{ext}}} && {\bsym{\mathfrak{M}}_{T^* X \times \mathbb{A}^1, \alpha}} \\
	{\bsym{\mathfrak{M}}_{X \times \mathbb{A}^1, \beta} \times \bsym{\mathfrak{M}}_{X \times \mathbb{A}^1, \gamma}} && {\bsym{\mathfrak{M}}_{X \times \mathbb{A}^1, \underline{\alpha}}^{\mathsf{ext}}} && {\bsym{\mathfrak{M}}_{X \times \mathbb{A}^1, \alpha}}
	\arrow["{\pi_{X \times \mathbb{A}^1} \times \pi_{X \times \mathbb{A}^1}}"', from=1-1, to=2-1]
	\arrow["{\mathsf{q}_{T^* X \times \mathbb{A}^1}}"', from=1-3, to=1-1]
	\arrow["{\mathsf{p}_{T^* X \times \mathbb{A}^1}}", from=1-3, to=1-5]
	\arrow["{\tilde{\pi}_{X \times \mathbb{A}^1}}"', from=1-3, to=2-3]
	\arrow["{\pi_{X \times \mathbb{A}^1}}", from=1-5, to=2-5]
	\arrow["{\mathsf{q}_{X \times \mathbb{A}^1}}"', from=2-3, to=2-1]
	\arrow["{\mathsf{p}_{X \times \mathbb{A}^1}}", from=2-3, to=2-5]
\end{tikzcd}
\end{equation}
where $\mathsf{p}_{T^* X\times \mathbb{A}^1}$ and $\mathsf{q}_{T^* X \times \mathbb{A}^1}$ are  respectively the restriction of maps $\widetilde{\operatorname{ev}}$ and $\widetilde{\operatorname{gr}}$ in \ref{diag:theta-fil} to the component labelled by $\underline{\alpha}$.
Denote by $\bsym{\varphi}_{\underline{\alpha}}$ the restriction of DT sheaf $\bsym{\varphi} \boxtimes \bsym{\varphi}$ on 
$\bsym{\mathfrak{M}}_{T^* X \times \mathbb{A}^1, \beta} \times \bsym{\mathfrak{M}}_{T^* X \times \mathbb{A}^1, \gamma}$. 
We have seen that $\bsym{\varphi}_{\underline{\alpha}} 
= \left(\mathsf{q}_{T^* X \times \mathbb{A}^1}\right)_*  \left(\mathsf{p}_{T^* X \times \mathbb{A}^1}\right)^! \left(\bsym{\varphi}_{\alpha}\right)$. 
Take the $*$-pushforward long $\pi_{X \times \mathbb{A}^1}$, we get 
$$\mathbb{D}\mathbb{C}_{\bsym{\mathfrak{M}}_{X\times \mathbb{A}^1, \underline{\alpha}}} = \left(\mathsf{q}_{X \times \mathbb{A}^1}\right)_* \left(\mathsf{p}_{X \times \mathbb{A}^1}\right)^! \mathbb{D} \mathbb{C}_{\bsym{\mathfrak{M}}_{X\times \mathbb{A}^1, \alpha}} \left[\mathbf{shift}\right]$$
where the shift is the difference of virtual dimension $$\operatorname{vdim} \left(^{\mathsf{cl}}\bsym{\mathfrak{M}}_{X \times \mathbb{A}^1, \underline{\alpha}}\right) - \operatorname{vdim} \left(^{\mathsf{cl}}\bsym{\mathfrak{M}}_{X \times \mathbb{A}^1, \alpha}\right) = 0$$ 
Thus the co-factorization of $\bsym{\varphi}$ gives rise to the coproduct structure 
$$H_{\bullet}^{\operatorname{BM}} \left(^{\mathsf{cl}} \bsym{\mathfrak{M}}_{X \times \mathbb{A}^1, \alpha}\right) \xrightarrow{\Delta_{\underline{\alpha}}}
H_{\bullet}^{\operatorname{BM}} \left(^{\mathsf{cl}}\bsym{\mathfrak{M}}_{X \times \mathbb{A}^1, \beta}\right) \otimes H_{\bullet}^{\operatorname{BM}} \left(^{\mathsf{cl}}\bsym{\mathfrak{M}}_{X \times \mathbb{A}^1, \gamma}\right)$$
which is a degree $0$-map of Borel-Moore homologies thus can be restricted to $$H_{0}^{\operatorname{BM}} \left(^{\mathsf{cl}}\bsym{\mathfrak{M}}_{X \times \mathbb{A}^1, \alpha}\right) \xrightarrow{\Delta_{\underline{\alpha}}}
H_{0}^{\operatorname{BM}} \left(^{\mathsf{cl}}\bsym{\mathfrak{M}}_{X \times \mathbb{A}^1, \beta}\right) \otimes H_{0}^{\operatorname{BM}} \left(^{\mathsf{cl}}\bsym{\mathfrak{M}}_{X \times \mathbb{A}^1, \gamma}\right)$$ 
The coproduct is compatible with Fourier transform: 
\begin{equation*}
\begin{tikzcd}
	{H_{(2g_X-2)\operatorname{rk}(\alpha)^2}^{\operatorname{BM}} \left(\bhi_{\alpha}\right)} && {H_{(2g_X-2)\operatorname{rk}(\beta)^2}^{\operatorname{BM}} \left(\bhi_{\beta}\right) \otimes H_{(2g_X-2)\operatorname{rk}(\gamma)^2}^{\operatorname{BM}} \left(\bhi_{\gamma}\right)} \\
	{H_{0}^{\operatorname{BM}} \left(^{\mathsf{cl}}\bsym{\mathfrak{M}}_{X \times \mathbb{A}^1, \alpha}\right)} && {H_{0}^{\operatorname{BM}} \left(^{\mathsf{cl}}\bsym{\mathfrak{M}}_{X \times \mathbb{A}^1, \beta}\right) \otimes H_{0}^{\operatorname{BM}} \left(^{\mathsf{cl}}\bsym{\mathfrak{M}}_{X \times \mathbb{A}^1, \gamma}\right)}
	\arrow["{\Delta_{\underline{\alpha}}}", from=1-1, to=1-3]
	\arrow["\cong", from=1-1, to=2-1]
	\arrow["\cong"', from=1-3, to=2-3]
	\arrow["{\Delta_{\underline{\alpha}}}", from=2-1, to=2-3]
\end{tikzcd}
\end{equation*}
Thus, we reduce to show $\Delta \left(\left[^{\mathsf{cl}}\bsym{\mathfrak{M}}_{X \times \mathbb{A}^1}\right]^{\operatorname{vir}} \right) = 
\left[^{\mathsf{cl}}\bsym{\mathfrak{M}}_{X \times \mathbb{A}^1}\right]^{\operatorname{vir}} \otimes \left[^{\mathsf{cl}}\bsym{\mathfrak{M}}_{X \times \mathbb{A}^1}\right]^{\operatorname{vir}}$. 
Since $\bsym{\mathfrak{M}}_{X \times \mathbb{A}^1}$ is quasi-smooth, its classical truncation 
$^{\mathsf{cl}} \bsym{\mathfrak{M}}_{X \times \mathbb{A}^1}$ carries a perfect obstruction given by 
$\mathbb{L}_{\bsym{\mathfrak{M}}_{X \times \mathbb{A}^1} | ^{\mathsf{cl}} \bsym{\mathfrak{M}}_{X \times \mathbb{A}^1}} \to \mathbb{L}_{^{\mathsf{cl}} \bsym{\mathfrak{M}}_{X \times \mathbb{A}^1}}$. 
And the virtual fundamental class of $^{\mathsf{cl}} \bsym{\mathfrak{M}}_{X \times \mathbb{A}^1}$ is given by
\begin{equation*}
\left[^{\mathsf{cl}} \bsym{\mathfrak{M}}_{X \times \mathbb{A}^1}\right] = 
s_{^{\mathsf{cl}} \bsym{\mathfrak{M}}_{X \times \mathbb{A}^1}}^! \left[\mathfrak{C}_{^{\mathsf{cl}} \bsym{\mathfrak{M}}_{X \times \mathbb{A}^1}}\right] 
\end{equation*}
the Gysin pullback of the intrinsic normal cone along zero section $s_{^{\mathsf{cl}} \bsym{\mathfrak{M}}_{X \times \mathbb{A}^1}}: ^{\mathsf{cl}} \bsym{\mathfrak{M}}_{X \times \mathbb{A}^1} \hookrightarrow \mathfrak{C}_{^{\mathsf{cl}} \bsym{\mathfrak{M}}_{X \times \mathbb{A}^1}}$,  
which is the same as derived Gysin pull back $f^![\operatorname{pt}]$ along $f: \bsym{\mathfrak{M}}_{X \times \mathbb{A}^1} \to \operatorname{pt}$.   
Applying the analytification functor, we get perfect obstruction $\mathbb{L}_{\bsym{\mathfrak{M}}_{X \times \mathbb{A}^1} | ^{\mathsf{cl}} \bsym{\mathfrak{M}}_{X \times \mathbb{A}^1}}^{\operatorname{an}} \to \mathbb{L}_{^{\mathsf{cl}} \bsym{\mathfrak{M}}_{X \times \mathbb{A}^1}}^{\operatorname{an}}$, 
this gives the analytic intrinsic normal cone
$\left[\mathfrak{C}_{^{\mathsf{cl}} \bsym{\mathfrak{M}}_{X \times \mathbb{A}^1}^{\operatorname{an}}}\right] $, 
then the same construction gives $\left[^{\mathsf{cl}} \bsym{\mathfrak{M}}_{X \times \mathbb{A}^1}^{\operatorname{an}}\right]^{\operatorname{vir}} $, 
which corresponds to $\left[^{\mathsf{cl}}\bsym{\mathfrak{M}}_{X \times \mathbb{A}^1}\right]^{\operatorname{vir}}$ under the isomorphism of homologies 
$H_{\bullet}^{\operatorname{BM}} \left(\bsym{\mathfrak{M}}_{X \times \mathbb{A}^1}\right) \cong H_{\bullet}^{\operatorname{BM}} 
\left(\bsym{\mathfrak{M}}_{X \times \mathbb{A}^1}^{\operatorname{an}}\right)$. \\
Moreover, the co-factorization structure on $\bsym{\mathfrak{M}}_{T^*X \times \mathbb{A}^1}^{\operatorname{an}}$ descends to $\bsym{\mathfrak{M}}_{X \times \mathbb{A}^1}^{\operatorname{an}}$: 
for $U_1 \sqcup U_2\subseteq U$ convex open subsets, we have $j_{U_1, U_2}: \bsym{\mathfrak{M}}_{X \times (U_1 \sqcup U_2)}^{\operatorname{an}} \cong 
\bsym{\mathfrak{M}}_{X \times U_1}^{\operatorname{an}} \times \bsym{\mathfrak{M}}_{X \times U_2}^{\operatorname{an}} \subseteq  
\bsym{\mathfrak{M}}_{X \times U}^{\operatorname{an}}$ an open inclusion.
Denote by $\pi_{X \times U}: \bsym{\mathfrak{M}}_{T^* X \times U}^{\operatorname{an}} \to \bsym{\mathfrak{M}}_{X \times U}^{\operatorname{an}}$, then
we have 
\begin{equation*}
\begin{tikzcd}
	{R\Gamma \left(\bsym{\mathfrak{M}}_{T^* X \times U}^{\operatorname{an}}, \bsym{\varphi}_U^{\operatorname{an}}\right)} && {R\Gamma \left(\bsym{\mathfrak{M}}_{T^* X \times U_1}^{\operatorname{an}}, \bsym{\varphi}_{U_1}^{\operatorname{an}}\right) \otimes R\Gamma \left(\bsym{\mathfrak{M}}_{T^* X \times U_2}^{\operatorname{an}}, \bsym{\varphi}_{U_2}^{\operatorname{an}}\right)} \\
	{R\Gamma \left(\bsym{\mathfrak{M}}_{X \times U}^{\operatorname{an}}, (\pi_{X \times U})_* (\bsym{\varphi}_U^{\operatorname{an}})\right)} && {R\Gamma \left(\bsym{\mathfrak{M}}_{X \times U_1}^{\operatorname{an}}, (\pi_{X \times U_1})_* (\bsym{\varphi}_{U_1}^{\operatorname{an}})\right) \otimes R\Gamma \left(\bsym{\mathfrak{M}}_{X \times U_2}^{\operatorname{an}}, (\pi_{X \times U_2})_* (\bsym{\varphi}_{U_2}^{\operatorname{an}})\right)}
	\arrow["\Delta", from=1-1, to=1-3]
	\arrow["{(\pi_{X \times U})_*}"', from=1-1, to=2-1]
	\arrow["{(\pi_{X \times (U_1 \times U_2)})_*}", from=1-3, to=2-3]
	\arrow["\Delta", from=2-1, to=2-3]
\end{tikzcd}
\end{equation*}
Thus to prove the desired coproduct formula, we can pass to verification on the analytic side. 
It suffices to show that 
$(j_{U_1, U_2})^! \left[\bsym{\mathfrak{M}}_{X \times U}^{\operatorname{an}}\right]^{\operatorname{vir}}
\cong \left[\bsym{\mathfrak{M}}_{X \times (U_1 \sqcup U_2)}^{\operatorname{an}}\right]^{\operatorname{vir}}$, 
which follows from the fact that $j_{U_1, U_2}$ is open. 
\end{proof}
Use the similar method as in Proposition \ref{prop:co-class-h}, we deduce: 
\begin{prop} \label{prop:ct-dt-nilp}
	On the level of $H_{\bullet}^{\operatorname{BM}} \left(\bgn_{\alpha}\right)$, we have $\Delta^{\mathsf{nil}}_{\beta, \gamma} \left(\left[\bgn_{(\alpha)}\right]\right) \cong (-1)^{\left<\beta, \gamma\right>}
\left[\bgn_{(\beta)}\right] \otimes \left[\bgn_{(\gamma)}\right]$.
\end{prop}
\begin{proof}
In the diagram \ref{diag:ft-complete}, we have seen that $(\widetilde{h})^! (\operatorname{pr}_1)^! \bsym{\varphi} \cong \mathbb{C}_{\bsym{\mathfrak{M}}_{X \times \mathbb{A}^1}}$. 
We denote $\widetilde{\bsym{\varphi}}^{\mathsf{nil}}:= (\operatorname{pr}_1)^! \bsym{\varphi}$, note that $(\mathrm{d}i)_* \widetilde{\bsym{\varphi}}^{\mathsf{nil}} = \bsym{\varphi}^{\mathsf{nil}}$
Thus the adjoint counit induces 
\begin{equation*}
\begin{aligned}
&R\Gamma \left(\bsym{\mathfrak{M}}_{X\times \mathbb{A}^1}, \mathbb{C}\right) \cong 
R\Gamma \left(\bsym{\mathfrak{M}}_{X\times \mathbb{A}^1}, (\widetilde{h})^! \left(\widetilde{\bsym{\varphi}}^{\mathsf{nil}}\right)\right) \\
\stackrel{\eta}{\longrightarrow} &R\Gamma \left(\bsym{\mathfrak{M}}_{T^*X \times \mathbb{A}^1} \times_{\bsym{\mathfrak{M}}_{T^*X}} \bsym{\mathfrak{M}}_{T^*X}^{\mathsf{nil}}, 
\widetilde{\bsym{\varphi}}^{\mathsf{nil}}\right) \cong R\Gamma \left(\bsym{\mathfrak{M}}_{T^*X}^{\mathsf{nil}}, \mathbb{D}\mathbb{C}_{\bsym{\mathfrak{M}}_{T^*X}^{\mathsf{nil}}} \left[ -2\operatorname{dim}\left(\bsym{\mathfrak{M}}_{T^*X}^{\mathsf{nil}}\right) \right]\right)
\end{aligned}
\end{equation*}
On the other hand, we have commutative diagram 
\begin{equation*}
\begin{tikzcd}
	{\bsym{\mathfrak{M}}_{X\times \mathbb{A}^1, \alpha}} && {\bsym{\mathfrak{M}}_{T^* X\times \mathbb{A}^1, \alpha} \times_{\bsym{\mathfrak{M}}_{T^*X, \alpha}} \bsym{\mathfrak{M}}_{T^*X, \alpha}^{\mathsf{nil}}} \\
	{\bcoh_{\alpha}} && {\bsym{\mathfrak{M}}_{T^* X, \alpha}^{\mathsf{nil}}}
	\arrow["{\widetilde{h}}", from=1-1, to=1-3]
	\arrow["{\operatorname{pr}^{\vee}[-1]}"', from=1-1, to=2-1]
	\arrow["{\operatorname{pr}_2}", from=1-3, to=2-3]
	\arrow["h"', from=2-1, to=2-3]
\end{tikzcd}
\end{equation*}
We have $\left(\operatorname{pr}^{\vee}[-1]\right)_* \mathbb{C}_{\bsym{\mathfrak{M}}_{X\times \mathbb{A}^1}, \alpha} \cong \mathbb{D}\mathbb{C}_{\bcoh_{\alpha}} \left[-2 \operatorname{dim}\left(\bcoh_{\alpha}\right)\right]$.
Then apply $(\operatorname{pr}_2)_*$ to the counit $(\widetilde{h})_* (\widetilde{h})^! \bsym{\varphi}_{\alpha}^{\mathsf{nil}} \to \bsym{\varphi}_{\alpha}^{\mathsf{nil}}$, we get a map 
\begin{equation*}
	h_* \mathbb{D} \mathbb{C}_{\bcoh_{\alpha}} \left[-2 \operatorname{dim}\left(\bcoh_{\alpha}\right)\right] \longrightarrow \mathbb{D}\mathbb{C}_{\bsym{\mathfrak{M}}_{T^*X, \alpha}^{\mathsf{nil}}} \left[-2 \operatorname{dim}\left(\bcoh_{\alpha}\right)\right] 
\end{equation*}
Note that $\operatorname{dim}\left(\bcoh_{\alpha}\right)= \operatorname{dim} \left(\bgn_{\alpha}\right)$, thus we deduce that under $\eta$, 
the unit $1_{\alpha} \in H^0 \left(\bcoh_{\alpha}, \mathbb{C}\right)$ is sent to $[\bgn_{(\alpha)}] \in H_{\operatorname{top}}^{\operatorname{BM}}\left(\bgn_{\alpha}\right)$. 

Pass to the analytic stacks, for analytic open $U \subseteq \mathbb{C}$, we use $\bsym{\mathfrak{M}}_{U}^{\mathsf{nil}}$ to denote $\bsym{\mathfrak{M}}_U^{\operatorname{an}} \times_{\bsym{\mathfrak{M}}_{T^*X}^{\operatorname{an}}} \bsym{\mathfrak{M}}_{T^*X}^{\mathsf{nil}, \operatorname{an}}$,
on which lives $\bsym{\varphi}^{\mathsf{nil}}_U$.
Then for disjoint convex open $U_1, U_2 \subseteq U$, we have the following diagram: 
\begin{equation*}
\begin{tikzcd}
	{R\Gamma \left(\bsym{\mathfrak{M}}_{X \times U}^{\operatorname{an}}, \mathbb{C}_{\bsym{\mathfrak{M}}_{X \times U}^{\operatorname{an}}}\right)} && {R\Gamma \left(\bsym{\mathfrak{M}}_{X \times U_1}^{\operatorname{an}}, \mathbb{C}_{\bsym{\mathfrak{M}}_{X \times U_1}^{\operatorname{an}}}\right) \otimes R\Gamma \left(\bsym{\mathfrak{M}}_{X \times U_2}^{\operatorname{an}}, \mathbb{C}_{\bsym{\mathfrak{M}}_{X \times U_2}^{\operatorname{an}}}\right)} \\
	{R\Gamma \left(\bsym{\mathfrak{M}}_{U}^{\mathsf{nil},\operatorname{an}}, \bsym{\varphi}_U^{\mathsf{nil},\operatorname{an}}\right)} && {R\Gamma \left(\bsym{\mathfrak{M}}_{U_1}^{\mathsf{nil},\operatorname{an}}, \bsym{\varphi}_{U_1}^{\mathsf{nil},\operatorname{an}}\right) \otimes R\Gamma \left(\bsym{\mathfrak{M}}_{U_2}^{\mathsf{nil},\operatorname{an}}, \bsym{\varphi}_{U_2}^{\mathsf{nil},\operatorname{an}}\right)}
	\arrow["\Delta", from=1-1, to=1-3]
	\arrow["{\eta_{U}}", from=1-1, to=2-1]
	\arrow["{\eta_{U_1} \otimes \eta_{U_2}}"', from=1-3, to=2-3]
	\arrow["\Delta^{\mathsf{nil}}", from=2-1, to=2-3]
\end{tikzcd}
\end{equation*}
We can see $\Delta_{\beta, \gamma}^{\mathsf{nil}}\left(\eta_U(1_{\alpha})\right) \cong 
\left(\eta_{U_1} \otimes \eta_{U_2}\right) \Delta_{\beta, \gamma} \left(1_{\alpha}\right) = \left(\eta_{U_1} \otimes \eta_{U_2}\right) \left(1_{\beta} \otimes 1_{\gamma}\right)$, which implies that 
\begin{equation*}
	\Delta^{\mathsf{nil}}_{\beta, \gamma} \left(\left[\bgn_{(\alpha)}\right]\right) \cong 
(-1)^{\left<\beta, \gamma\right>}	\left[\bgn_{(\beta)}\right] \otimes \left[\bgn_{(\gamma)}\right] 
\end{equation*}
where the sign $(-1)^{\left<\beta, \gamma\right>}$ comes from the orientation. This provides what we want. 
\end{proof}
We then calculate the upper circuit of the diagram \ref{diag:co-alg-mor}.
For $\eis_{\underline{\alpha}}^{\coh} \left(\mathbf{1}_{\underline{\alpha}}\right)$, 
with $\underline{\alpha} = (\alpha_1,...,\alpha_s)$, 
by Proposition \ref{prop:cc-ind}, the compatibility between $\operatorname{CC}^{\mathsf{ind}}$ and $\eis^{\coh}$ gives: 
\begin{equation*}
\begin{aligned}
\Delta_{\beta, \gamma}\left(\operatorname{CC}^{\mathsf{ind}} \left(\eis^{\coh}_{\underline{\alpha}} \left(\mathbf{1}_{\underline{\alpha}}\right)\right)\right) 
= \Delta_{\beta, \gamma} \left(\eis^{\Lambda}_{\underline{\alpha}} \left(\operatorname{CC}^{\mathsf{ind}} \left(\mathbf{1}_{\underline{\alpha}}\right)\right)\right)
\end{aligned}
\end{equation*}
We notice that $\operatorname{CC}^{\mathsf{ind}} \left(\mathbf{1}_{\underline{\alpha}}\right) = 
\left[\bgn_{(\alpha_1)}\right]  \otimes ... \otimes \left[\bgn_{(\alpha_s)}\right]$. 
Thus the top circuit of the diagram (applying to $\eis^{\coh}$) is 
$\Delta_{\beta, \gamma} \left(\eis^{\Lambda}_{\underline{\alpha}} \left(\left[\bgn_{(\alpha_1)}\right]  \otimes ... \otimes \left[\bgn_{(\alpha_s)}\right]\right) \right)$.
Then the Langlands formula (Proposition \ref{prop:lang-bm-top}) for $H_{\bullet}^{\operatorname{BM}}\left(\bgn\right)$ via $\bsym{\varphi}^{\mathsf{nil}}$ shows that it can be further decomposed as 
\begin{equation*}
\sum_{\underline{\beta}, \underline{\gamma}} 
\left(\prod_{i=1}^s (-1)^{\left<\beta_i, \gamma_i\right>}\right)
\left(\eis^{\Lambda}_{\underline{\beta}} \left(\left[\bgn_{(\beta_1)}\right] \otimes... \otimes 
\left[\bgn_{(\beta_s)}\right]\right)\right) 
\otimes \left(\eis^{\Lambda}_{\underline{\gamma}} \left(\left[\bgn_{(\gamma_1)}\right] \otimes... \otimes 
\left[\bgn_{(\gamma_s)}\right]\right) \right)
\end{equation*}
where $\underline{\beta}=\left(\beta_1,...,\beta_s\right), \underline{\gamma} = \left(\gamma_1,..., \gamma_s \right)$ are partitions of $\beta$ and $\gamma$ respectively, with $\beta_i + \gamma_i = \alpha_i$.  
On the other hand, the Proposition \ref{prop:cc-ind} with Langlands formula on $\mathsf{Q}^{\coh}$ gives the lower circuit:
\begin{equation*}
\begin{aligned}
&\operatorname{CC}^{\mathsf{ind}} \left(\ct_{\beta, \gamma}^{\coh} \circ \eis^{\coh}_{\underline{\alpha}} \left(\mathbf{1}_{\underline{\alpha}}\right)\right) 
= \operatorname{CC}^{\mathsf{ind}} \left(\bigoplus_{\underline{\beta}, \underline{\gamma}} \eis^{\coh}_{\underline{\beta}} \left(\mathbf{1}_{\underline{\beta}}\right) \boxtimes \eis^{\coh}_{\underline{\gamma}} \left(\mathbf{1}_{\underline{\gamma}}\right) \right) \\
= &\sum_{\underline{\beta}, \underline{\gamma}} 
\left(\prod_{i=1}^s (-1)^{\left<\beta_i, \gamma_i\right>}\right)
\left(\eis^{\Lambda}_{\underline{\beta}} \left(\left[\bgn_{(\beta_1)}\right] \otimes... \otimes 
\left[\bgn_{(\beta_s)}\right]\right)\right) 
\otimes \left(\eis^{\Lambda}_{\underline{\gamma}} \left(\left[\bgn_{(\gamma_1)}\right] \otimes... \otimes 
\left[\bgn_{(\gamma_s)}\right]\right) \right)
\end{aligned}
\end{equation*}
with the same index $\underline{\beta}, \underline{\gamma}$ as above. Thus compatibility between $\ct^{\coh}$ and $\Delta^{\mathsf{nil}}$ via $\operatorname{CC}^{\mathsf{ind}}$ is proved.

Next we want to show $\operatorname{CC}^{\mathsf{ind}}$ induces an isomorphism between $K_0 \left(\mathsf{Q}^{\coh}\right)$ and $H_{\operatorname{top}}^{\operatorname{BM}}\left(\bgn\right)$. \\
Back to the diagram \ref{diag:co-alg-mor}, we have $\Delta_{\beta, \gamma} \circ \operatorname{CC}^{\mathsf{ind}} = \operatorname{CC}^{\mathsf{ind}} \circ \ct_{\beta, \gamma}^{\coh}$ for any partition $(\beta, \gamma)$ of $\alpha$. 
We show the injectivity of $\operatorname{CC}^{\mathsf{ind}}$ object-wise. 
For any $[\mathbf{P}] \in K_0 \left(\mathsf{Q}^{\coh}_{\alpha}\right)$, we first consider the torsion constant term: 
\begin{equation*}
K_0 \left(\ct^{\tor}\right):= \prod_{l\geqslant 0}K_0 \left(\ct^{\coh}_{\alpha-\tau l, \tau l}\right): 
K_0 \left(\mathsf{Q}^{\coh}_{\alpha}\right) \longrightarrow \prod_{l\geqslant 0} K_0 \left(\mathsf{Q}^{\bun}_{\alpha-\tau l}\right) \otimes K_0 \left(\mathsf{Q}^{\tor}_{\tau l}\right)
\end{equation*}
write $d_{\mathbf{P}}:= \operatorname{min}\left\{l\geqslant 0\longmid \mathbf{P}|_{\bcoh_{\alpha}^{\operatorname{tor.deg}=l}} \neq 0\right\}$.
Then the proof of Theorem \ref{thm:coh-bun-tor} shows that for simple $\mathbf{P}$, there is a uniquely attached pair 
$\left(\mathbf{P}^{\bun}, \mathbf{P}^{\tor}\right)$ 
such that $\mathbf{P}|_{\bcoh_{\alpha}^{\operatorname{tor.deg}=d_{\mathbf{P}}}} \cong \left(\pi_{\alpha}^{d_{\mathbf{P}}}\right)^* \left(\mathbf{P}^{\bun} \boxtimes \mathbf{P}^{\tor}\right)$, 
where $\pi_{\alpha}^{d_{\mathbf{P}}}: \bcoh_{\alpha}^{\operatorname{tor.deg}=d_{\mathbf{P}}} \to \bbun_{\alpha - d_{\mathbf{P}}} \times \bcoh_{\tau d_{\mathbf{P}}}$.
And for $d > d_{\mathbf{P}}$, $\ct^{\coh}_{\alpha-\tau d, \tau d} ([\mathbf{P}]) = 0$. \\
Thus for any $[\mathbf{Q}]= \sum_{\mathbf{P} \text{ simple}} c_{\mathbf{P}} [\mathbf{P}]$ which is a finite sum, 
we can take $d_{\mathbf{Q}}:= \operatorname{min} \left\{d_{\mathbf{P}} \longmid c_{\mathbf{P}} \neq 0\right\}$. 
Then 
\begin{equation}
\left[\mathbf{Q}\right]|_{\bcoh_{\alpha}^{\operatorname{tor.deg}=d_{\mathbf{Q}}}} 
= (-1)^{\operatorname{rk}(\alpha) \cdot d_{\mathbf{Q}}} 
\sum_{d_{\mathbf{P}}= d_{\mathbf{Q}}} c_{\mathbf{P}} \left(\pi_{\alpha}^{d_{\mathbf{Q}}}\right)^* \left(\left[\mathbf{P}^{\bun} \boxtimes \mathbf{P}^{\tor}\right] \right)
\label{eq:ct-dq}
\end{equation}
Since different simple Lusztig sheaf $\mathbf{P}$ gives distinct pair $\left(\mathbf{P}^{\bun}, \mathbf{P}^{\tor}\right)$, we can see the above is non-vanishing. 
Consequently we can see $K_0 \left(\ct^{\tor}\right)$ is injective. \\
Now for arbitrary nonzero $\mathbf{Q} \in \mathsf{Q}^{\coh}_{\alpha}$,
we have shown $\operatorname{CC}^{\mathsf{ind}}_{\beta, \gamma} \circ \ct^{\coh}_{\beta, \gamma} = \Delta^{\mathsf{nil}}_{\beta, \gamma} \circ \operatorname{CC}^{\mathsf{ind}}_{\alpha}$. 
Thus to show $\operatorname{CC}^{\mathsf{ind}}\left([\mathbf{Q}]\right) \neq 0$, using induction hypothesis on rank, it suffices to show 
$\operatorname{CC}^{\mathsf{ind}}_{\beta, \gamma} \circ \ct^{\coh}_{\beta, \gamma} ([\mathbf{Q}]) \neq 0$ for some $\beta, \gamma$ of positive ranks.
Let $d_{\mathbf{Q}}$ be as above, take $(\pi_{\alpha}^{d_{\mathbf{Q}}})_* \circ \ct^{\coh}_{\alpha-\tau d_{\mathbf{Q}}, \tau d_{\mathbf{Q}}}$, 
we get $\left(\mathbf{Q}^{\bun, d_{\mathbf{Q}}}, \mathbf{Q}^{\tor, d_{\mathbf{Q}}}\right)$ on 
$\bbun_{\alpha -\tau d_{\mathbf{Q}}} \times \bcoh_{\tau d_{\mathbf{Q}}}$. 
In fact, in terms of the formula \ref{eq:ct-dq}, we have 
$$\left[\mathbf{Q}^{\bun, d_{\mathbf{Q}}}\right] = \sum_{d_{\mathbf{P}}= d_{\mathbf{Q}}} c_{\mathbf{P}} [\mathbf{P}^{\bun}]
\text{ and } \left[\mathbf{Q}^{\tor, d_{\mathbf{Q}}}\right] = \sum_{d_{\mathbf{P}}= d_{\mathbf{Q}}} c_{\mathbf{P}} [\mathbf{P}^{\tor}]$$
upto a sign. 
Then combine with the condition in Conjecture \ref{conj:k0-ct-inj}, there is $(\beta', \gamma')$ partition of $\alpha-\tau d_{\mathbf{Q}}$ with positive ranks such that 
$\ct^{\bun}\left(\left[\mathbf{Q}^{\bun, d_{\mathbf{Q}}}\right]\right) \neq 0$. 
The composition $\left(\ct^{\bun}_{\beta', \gamma'} \times \operatorname{Id}_{\tau d_{\mathbf{Q}}}\right) \circ \ct^{\coh}_{\alpha-\tau d_{\mathbf{Q}}, \tau d_{\mathbf{Q}}}$ gives us the desired $\ct^{\coh}_{\beta, \gamma}([\mathbf{Q}]) \neq 0$.
Then the induction hypothesis gives $\operatorname{CC}^{\mathsf{ind}}_{\beta, \gamma} \circ \ct^{\coh}_{\beta, \gamma} ([\mathbf{Q}]) \neq 0$. 

Finally, $\operatorname{CC}^{\mathsf{ind}}:K_0 \left(\mathsf{Q}^{\coh}_{\alpha}\right) \longrightarrow H_{\operatorname{top}}^{\operatorname{BM}}\left(\bgn_{\alpha}\right)$ is surjective, due to the explicit description of irreducible components of $\bgn_{\alpha}$ (see also\cite[Theorem 5.1]{sala2020Cohomological}).
Hence, we obtain that $K_0 \left(\mathsf{Q}^{\coh}\right) \xrightarrow{\operatorname{CC}^{\mathsf{ind}}} H_{\operatorname{top}}^{\operatorname{BM}} \left(\bgn\right)$ is a bialgebra isomorphism.  
\qed

\begin{rmk}
It is natural to ask whether $\operatorname{CC}^{\mathsf{ind}}$ induces a similar isomorphism for arbitrary reductive group. 
More precisely, we conjecture the following to be true:
\begin{conj}
Let $G$ be a reductive group and $T$ a torus in $G$. 
Denote by $\mathsf{Q}_G$ the Laumon-Lusztig category that generated under direct summands by objects $\overline{\eis} \left(\mathbf{1}_{(1,d_1)} \boxtimes ... \boxtimes \mathbf{1}_{(1,d_{\operatorname{rk}(T)})}\right)$.
Write $\bgn_{G}$ the global nilpotent cone in $\bhi_{G}=\mathbf{Maps}\left(X_{\operatorname{Dol}}, \mathbf{B}G\right)$, the stack of $G$-Higgs bundles. 
Then the characteristic cycle map induces an equivalence
\begin{equation*}
\operatorname{CC}^{\mathsf{ind}}: K_0 \left(\mathsf{Q}_G\right) \stackrel{\cong}{\longrightarrow} H_{\operatorname{top}}^{\operatorname{BM}} \left(\bgn_{G}\right)
\end{equation*}
Moreover, for Levi subgroup $M$ of $G$, the following diagram commutes:
\begin{equation*}
\begin{tikzcd}
	{K_0 \left(\mathsf{Q}_M\right)} && {H_{\operatorname{top}}^{\operatorname{BM}} \left(\bgn_{M}\right)} \\
	{K_0 \left(\mathsf{Q}_G\right)} && {H_{\operatorname{top}}^{\operatorname{BM}} \left(\bgn_{G}\right)}
	\arrow["{\operatorname{CC}^{\mathsf{ind}}}", from=1-1, to=1-3]
	\arrow["{\widetilde{\eis}_P}"', from=1-1, to=2-1]
	\arrow["{\eis^{\Lambda}_P}", from=1-3, to=2-3]
	\arrow["{\operatorname{CC}^{\mathsf{ind}}}", from=2-1, to=2-3]
\end{tikzcd}
\end{equation*}
where $P$ is arbitrary parabolic of $G$ that has Levi subgroup $M$ and $\eis_P^{\Lambda}$ is induced by 
$\Lambda_M \xleftarrow{\mathsf{q}_P^{\Lambda}} \Lambda_P \xrightarrow{\mathsf{p}_P^{\Lambda}} \Lambda_G$, 
one can see for example \cite{buCohomologySymmetricStacks2025} for more details about the map $\eis^{\Lambda}_P$.
\end{conj}
\end{rmk}

\begin{rmk}
(1) Note that $H_{\operatorname{top}}^{\operatorname{BM}}(\bgn_G)$ only depends on the genus of the curve, thus it is constant in families of curves of a fixed genus $\mathcal{M}_g$. 
Thus the Conjecture could be viewed as a principal series counterpart of \cite{faergeman2026Local}.\\
(2) In the case when $X$ is defined over $\overline{\mathbb{F}}_q$, both ingredients $H_{\operatorname{top}}^{\operatorname{BM}}\left(\bgn\right)$ and $\operatorname{CC}^{\mathsf{ind}}$ are defined. 
We expect that $\operatorname{CC}^{\mathsf{ind}}$ again gives an isomorphism in this setting, the only missing ingredient to adapt our proof in complex setting is the DT sheaf.
\end{rmk}

\clearpage 
\appendix 

\section{Categorical toolkits} \label{sect:app-a}
\subsection{Recollements and truncatabilities} \label{sect:recoll-trun}
\subsubsection{Recollements and right adjoints} We say a recollement of (stable $\infty$) category $\mathsf{C}$ consists of a collection of categories $\left(\mathsf{C}_0, \mathsf{C}, \mathsf{C}_1\right)$ together with the following diagram of adjunctions: 
\begin{equation*}
\begin{tikzcd}
	{\mathsf{C}_0} && {\mathsf{C}} && {\mathsf{C}_1}
	\arrow["{j_!}", curve={height=-12pt}, from=1-1, to=1-3]
	\arrow["{j_*}"', curve={height=12pt}, from=1-1, to=1-3]
	\arrow["{j^*=j^!}"{description}, from=1-3, to=1-1]
	\arrow["{i^*}", curve={height=-12pt}, from=1-3, to=1-5]
	\arrow["{i^!}"', curve={height=12pt}, from=1-3, to=1-5]
	\arrow["{i_*=i_!}"{description}, from=1-5, to=1-3]
\end{tikzcd}
\end{equation*}
such that the functors $j_!, j_*, i_*$ are fully-faithful and $\operatorname{Ker}(i^*)=\operatorname{Im}(j_!), \operatorname{Ker}(i^!) = \operatorname{Im}(j_*)$. 
Assume there is another recollement $\left(\mathsf{D}_0, \mathsf{D}, \mathsf{D}_1\right)$ for $\mathsf{D}$, then a morphism of recollement data from $\mathsf{C}$ to $\mathsf{D}$ is given by 
functors $\left(\mathsf{F}_0, \mathsf{F}, \mathsf{F}_1\right)$ where $\mathsf{F}_i: \mathsf{C}_i \to \mathsf{D}_i$ and $\mathsf{F}: \mathsf{C} \to \mathsf{D}$ making the following diagram commute: 
\begin{equation}
\begin{tikzcd}
	{\mathsf{C}_0} && {\mathsf{C}} && {\mathsf{C}_1} \\
	{\mathsf{D}_0} && {\mathsf{D}} && {\mathsf{D}_1}
	\arrow["{{\mathsf{F}_0}}", from=1-1, to=2-1]
	\arrow["{{{j^*=j^!}}}"{description}, from=1-3, to=1-1]
	\arrow["{{\mathsf{F}}}", from=1-3, to=2-3]
	\arrow["{{{i_*=i_!}}}"{description}, from=1-5, to=1-3]
	\arrow["{{\mathsf{F}_1}}", from=1-5, to=2-5]
	\arrow["{{\tilde{j}^*=\tilde{j}^!}}"{description}, from=2-3, to=2-1]
	\arrow["{{\tilde{i}_* = \tilde{i}_!}}"{description}, from=2-5, to=2-3]
\end{tikzcd}
\end{equation}

\begin{prop} \label{prop:radj-glue}
Assume $\left(\mathsf{F}_0, \mathsf{F}, \mathsf{F}_1\right)$ is a morphism of recollement data and that both functors $F_0$ and $F_1$ admit right adjoints (denoted by $\mathsf{G}_0$, $\mathsf{G}_1$ respectively), 
then the functor $\mathsf{F}$ is also right adjointable. 
\end{prop}
\begin{proof}
We can construct the right adjoint of $\mathsf{F}$ by gluing $j_* \circ \mathsf{G}_0$ and $i_* \circ \mathsf{G}_1$. 
More precisely, for any object $y \in \mathsf{D}$, the image of right adjoint $\mathsf{G}$ of $\mathsf{F}$ on $y$ is the following fiber product: 
\begin{equation}
\begin{tikzcd}
	{\mathsf{G}(y)} & {i_* \mathsf{G}_1 \tilde{i}^*(y)} \\
	{j_* \mathsf{G}_0 \tilde{j}^*(y)} & {i_* \mathsf{G}_1 \tilde{i}^* \tilde{j}_*\tilde{j}^*(y)}
	\arrow[from=1-1, to=1-2]
	\arrow[from=1-1, to=2-1]
	\arrow[from=1-2, to=2-2]
	\arrow[from=2-1, to=2-2]
\end{tikzcd}
\label{diag:right-adj-glue}
\end{equation}
The map $i_* \mathsf{G}_1 \tilde{i}^*(y) \to i_* \mathsf{G}_1 \tilde{i}^* \tilde{j}_*\tilde{j}^*(y)$ is induced from the unit $\operatorname{id}_{\mathsf{D}} \to \tilde{j}_* \tilde{j}^*$. 
Note that we have 
\begin{equation*}
\operatorname{Maps}_{\mathsf{C}} \left(j_* \mathsf{G}_0 \tilde{j}^*(y), i_* \mathsf{G}_1 \tilde{i}^* \tilde{j}_*\tilde{j}^*(y)\right) 
= \operatorname{Maps}_{\mathsf{D}_1} \left(\mathsf{F}_1 i^* j_* \mathsf{G}_0 \tilde{j}^*(y), 
\tilde{i}^* \tilde{j}_*\tilde{j}^*(y) \right) 
= \operatorname{Maps}_{\mathsf{D}_1} \left(\tilde{i}^* \tilde{j}_* \mathsf{F}_0 \mathsf{G}_0\tilde{j}^*(y), 
\tilde{i}^* \tilde{j}_* \tilde{j}^*(y)\right)
\end{equation*}
The map $j_* \mathsf{G}_0 \tilde{j}^*(y) \to i_* \mathsf{G}_1 \tilde{i}^* \tilde{j}_*\tilde{j}^*(y)$ in diagram \ref{diag:right-adj-glue} is induced by counit $\mathsf{F}_0 \mathsf{G}_0$ applied to $\tilde{j}^* (y)$. 
To verify the adjunction, apply $\operatorname{Hom}_{\mathsf{C}}\left(x,-\right)$ to diagram \ref{diag:right-adj-glue}, we get 
\begin{equation*}
\begin{aligned}
\operatorname{Maps}_{\mathsf{C}} \left(x, \mathsf{G}(y)\right) &= 
\operatorname{Maps} \left(x, i_* \mathsf{G}_1 \tilde{i}^*(y)\right) \times_{\operatorname{Maps} \left(x, i_* \mathsf{G}_1 \tilde{i}^* \tilde{j}_*\tilde{j}^*(y)\right)} \operatorname{Maps} \left(x, j_* \mathsf{G}_0 \tilde{j}^*(y)\right) \\
&= \operatorname{Maps} \left(\tilde{i}_! \mathsf{F}_1 i^* x, y\right) \times_{\operatorname{Maps} \left(\tilde{j}_! \tilde{j}^* \tilde{i}_! \mathsf{F}_1 i^* x , y \right)} 
\operatorname{Maps} \left(\tilde{j}_! \mathsf{F}_0 j^* x, y \right)
\end{aligned}
\end{equation*}
Now by assumption of recollement of $\mathsf{D}$, the element $F(x)$ is the fiber product as the following 
\begin{equation*}
\begin{tikzcd}
	{\mathsf{F}(x)} & {\tilde{i}_*\tilde{i}^*\mathsf{F}(x)} \\
	{\tilde{j}_*\tilde{j}^*\mathsf{F}(x)} & {\tilde{i}_*\tilde{i}^* \tilde{j}_*\tilde{j}^*\mathsf{F}(x)}
	\arrow[from=1-1, to=1-2]
	\arrow[from=1-1, to=2-1]
	\arrow["\ulcorner"{anchor=center, pos=0.125}, draw=none, from=1-1, to=2-2]
	\arrow[from=1-2, to=2-2]
	\arrow[from=2-1, to=2-2]
\end{tikzcd} 
\quad \cong \quad 
\begin{tikzcd}
	{\mathsf{F}(x)} & {\tilde{i}_! \mathsf{F}_1 i^* (x)} \\
	{\tilde{j}_! \mathsf{F}_0 j^* (x)} & {\tilde{j}_! \tilde{j}^* \tilde{i}_! \mathsf{F}_1 i^* (x)}
	\arrow[from=1-1, to=1-2]
	\arrow[from=1-1, to=2-1]
	\arrow["\ulcorner"{anchor=center, pos=0.125}, draw=none, from=1-1, to=2-2]
	\arrow[from=1-2, to=2-2]
	\arrow[from=2-1, to=2-2]
\end{tikzcd}
\end{equation*}
Hence we get $\operatorname{Maps}_{\mathsf{C}}\left(x, \mathsf{G}(y)\right) = \operatorname{Maps}_{\mathsf{D}} \left(\mathsf{F}(x), y\right)$. 
\end{proof}

\subsubsection{Truncatabilities} For an open inclusion $j: \mathcal{U} \hookrightarrow \mathcal{X}$ with closed complement $i: \mathcal{Z} \hookrightarrow \mathcal{X}$, it is not always true that we have recollement of $\dmod(\mathcal{X})$ via $\dmod (\mathcal{U})$ and $\dmod(\mathcal{Z})$. 
\begin{lma}
In \cite{drinfeld2015Compact}, it is proved that the following conditions are equivalent: \\
(i) The left adjoint functor $j_!$ of $j^*$ is well-defined on whole of $\dmod (\mathcal{U})$. \\
(ii) The left adjoint functor $i^*$ to $i_*$ is well-defined on whole of $\dmod(\mathcal{X})$. 
\end{lma}
\noindent Under the assumption that the conditions in the above Lemma hold, we say $\mathcal{Z}$ is \textit{truncative} and $\mathcal{U}$ is \textit{co-truncative} in $\mathcal{X}$. 
And $\mathcal{X}$ is \textit{truncatable} if it can be covered by co-truncative open quasi-compact substacks. 

A typical example of truncative closed substack is given by contraction: suppose $p:W \to S$ is an affine morphism with section $\iota: S \to W$ 
and there is an action of $\mathbb{G}_m$ that contracts 
$W$ to $\iota(S)$. Let $\mathcal{X}:=W\big/\mathbb{G}_m$ and $\mathcal{Z}:= S\big/\mathbb{G}_m$, 
then \cite[Proposition 5.1.2]{drinfeld2015Compact} shows the induced closed embedding $\mathcal{Z} \hookrightarrow \mathcal{X}$ is truncative. 
In general, we say a locally closed substack $\mathcal{Z} \subseteq \mathcal{X}$ is \textit{contractive} if the inclusion is locally of the form $S\big/\mathbb{G}_m \hookrightarrow W\big/\mathbb{G}_m$ as above. 
In such situation, we have 
\begin{lma} \cite[Corollary 5.2.3]{drinfeld2015Compact}
A contractive substack is truncative. 
\end{lma}

\begin{prop} \label{prop:coh-trunc}
The stack $\bcoh_{\alpha}$ is truncatable. 
\end{prop}
\begin{proof}
The proof for $\bcoh_{\alpha}$ is almost identical to the one in \cite{drinfeld2015Compact}. 
Note that any quasicompact open in $\bcoh_{\alpha}$ in contained in one of $\bigsqcup_{\underline{\beta} \succeq \underline{\alpha}} \bhn_{\underline{\alpha}}$, for $\underline{\alpha}$ very unstable,
it suffices to prove that the locally closed substack $\bhn_{\underline{\alpha}}$ for every unstable HN-partition $\underline{\alpha}$ is truncative. 
We adapt \cite[Proposition 9.2.2, Lemma 11.3.4]{drinfeld2015Compact} 
to the following diagram, where the right vertical arrow is the isomorphism in \ref{eq:hn-ext}: 
\begin{equation*}
\begin{tikzcd}
	{\bcoh_{\underline{\alpha}}^{\mathsf{ss}}} & {\widetilde{\bcoh}_{\underline{\alpha}} \times_{\bcoh_{\underline{\alpha}}} \bcoh_{\underline{\alpha}}^{\mathsf{ss}}} \\
	{\widetilde{\bcoh}_{\underline{\alpha}}^- \times_{\bcoh_{\underline{\alpha}}} \bcoh_{\underline{\alpha}}^{\mathsf{ss}}} & {\bhn_{\underline{\alpha}}}
	\arrow["{\iota_{\underline{\alpha}}}", from=1-1, to=1-2]
	\arrow["{\iota_{\underline{\alpha}}^-}"', from=1-1, to=2-1]
	\arrow["{\cong}", from=1-2, to=2-2]
	\arrow[from=2-1, to=2-2]
\end{tikzcd}
\end{equation*}
The upper horizontal arrow $\iota_{\underline{\alpha}}$ is smooth and surjective thanks to Proposition \ref{prop:vb-prop-coh} and the very unstable condition. 
Also there is an action of $\mathbb{A}^1$ on $\widetilde{\bcoh}_{\underline{\alpha}}^- \times_{\bcoh_{\underline{\alpha}}} \bcoh_{\underline{\alpha}}^{\mathsf{ss}}$ via the fibers $\widetilde{\bcoh}_{\underline{\alpha}}^- \to \bcoh_{\underline{\alpha}}$,
and the image $\operatorname{Im}\left(\iota_{\underline{\alpha}}^- \right)$ is contractive with respect to the induced $\mathbb{G}_m$-action.  
\end{proof}

We have seen that the truncatability of a closed substack gives rise to a recollement of $\mathcal{D}$-modules, Combining this with Proposition \ref{prop:radj-glue}, we get the following Lemma, 
which is useful for the second adjunction introduced in the sequel. 
\begin{lma} \label{lma:radj-opclo}
Let $\mathcal{U} \subseteq \mathcal{X}$ and $\mathcal{U}' \subseteq \mathcal{Y}$ be open and co-truncative substack in $\mathcal{X}$ and $\mathcal{Y}$ respectively and 
consider $\mathcal{Z} = \mathcal{X} \backslash \mathcal{U}$, $\mathcal{Z}' = \mathcal{Y}\backslash \mathcal{U}'$. 
Suppose we have a functor $\mathsf{F}: \dmod\left(\mathcal{X}\right) \to \dmod\left(\mathcal{Y}\right)$ that restricts to right adjointable functors $\dmod(U) \to \dmod(U')$, $\dmod(\mathcal{Z}) \to \dmod(\mathcal{Z}')$, then $\mathsf{F}$ admits a right adjoint. 
\end{lma}
\subsection{Hyperbolic localization and the second adjunction}
In \cite{drinfeld2016Geometric}, it was proved that for a fixed coweight $\mu \in \pi_1(G)$ and $P=MU(P)$ parabolic subgroup, 
there is an equivalence of functors 
\begin{equation*}
\ct_{*}^{\mu} \cong \ct_{!}^{\mu,-}: 
\dmod \left(\bbun_G^{\mu}\right) \longrightarrow \dmod \left(\bbun_M^{\mu}\right)
\end{equation*} 
where $\ct_* = (\mathsf{q}_P)_* (\mathsf{p}_P)^!$ and $\ct_!^{-} = (\mathsf{q}_{P^-})_! (\mathsf{p}_{P^-})^*$ is the $!$-constant term functor associated with the opposite parabolic. 
The equivalence gives a right adjoint of $\ct_*^{\mu}$, which is $\eis_*^{\mu,-}$, 
this adjunction is referred to be the \textbf{second adjunction} in \cite{drinfeld2016Geometric}.
Notice that $\ct_!^-$ is a priori not well-defined, however the proof uses the following Braden's theorem about hyperbolic localization to show this functor exists and the above equivalence.
In general, let $\mathcal{Z}$ be an algebraic stack, equipped with an action of $\mathbb{G}_m$. 
Denote 
\begin{equation*}
\mathcal{Z}^0 = \mathbf{Maps}^{\mathbb{G}_m} \left(\operatorname{pt}, \mathcal{Z}\right); \quad
\mathcal{Z}^+ = \mathbf{Maps}^{\mathbb{G}_m} \left(\mathbb{A}^1_+, \mathcal{Z}\right); \quad 
\mathcal{Z}^- = \mathbf{Maps}^{\mathbb{G}_m} \left(\mathbb{A}^1_-, \mathcal{Z}\right)
\end{equation*}
the \textit{fixed points, attractor, repeller} of $\mathcal{Z}$ respectively (with respect to the $\mathbb{G}_m$-action), 
where for for $T, \mathcal{Z}$ with $\mathbb{G}_m$-action and any test scheme $S$, $\operatorname{Maps}\left(S, \mathbf{Maps}^{\mathbb{G}_m} \left(T, \mathcal{Z}\right)\right) = \operatorname{Maps} \left(S \times T, \mathcal{Z}\right)^{\mathbb{G}_m}$. 
Here $\mathbb{A}^1_+$ is $\mathbb{A}^1$ equipped with dilation action of $\mathbb{G}_m$ and $\mathbb{A}^1_-$ is $\mathbb{A}^1$ equipped with opposite $\mathbb{G}_m$-action via $t \mapsto \frac{1}{t}$. 
We have the following diagram 
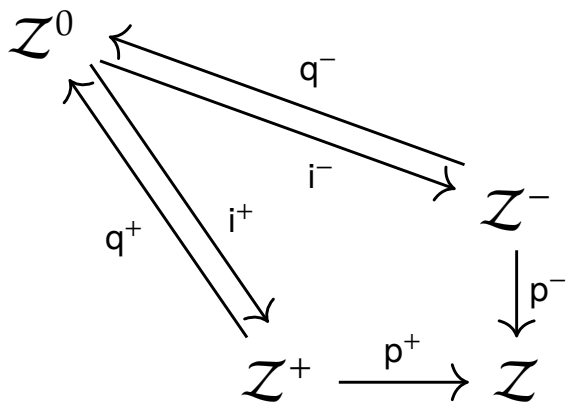
\begin{equation}
 \adjustbox{scale=0.85}{\begin{tikzcd}
	{\mathcal{Z}^0} && \\
	&& {\mathcal{Z}^-} \\
	& {\mathcal{Z}^+} & {\mathcal{Z}}
	\arrow["{\mathsf{i}^-}"'{pos=0.7}, from=1-1, to=2-3]
	\arrow["{\mathsf{i}^+}"{pos=0.7}, shift left=2, from=1-1, to=3-2]
	\arrow["{\mathsf{q}^-}"', shift right=2, from=2-3, to=1-1]
	\arrow["{\mathsf{p}^-}", from=2-3, to=3-3]
	\arrow["{\mathsf{q}^+}", from=3-2, to=1-1]
	\arrow["{\mathsf{p}^+}", from=3-2, to=3-3]
\end{tikzcd}} \label{diag:braden}
\end{equation}
where $\mathsf{p}^{\pm}$ is induced by $\mathbb{A}^1_{\pm} \to \left\{1\right\}$, $\mathsf{q}^{\pm}$ is induced by $\mathbb{G}_m$-equivariant map $0:\operatorname{pt} \to \mathbb{A}^1_{\pm}$ and $\mathsf{i}^{\pm}$ is induced by $\mathbb{A}^1_{\pm} \to \operatorname{pt}$. 
Let $\dmod(\mathcal{Z})^{\mathbb{G}_m-\operatorname{mon}} \subseteq \dmod (\mathcal{Z})$ be the subcategory of $\mathbb{G}_m$-monodromic objects that generated by pullback $\dmod(\mathcal{Z}\big/\mathbb{G}_m) \to \dmod(\mathcal{Z})$. 
\begin{prop} \label{prop:braden} \cite{drinfeld2014Theorem}
(1) Let $\mathcal{Z}$ be an algebraic space and $\mathcal{Z}^0, \mathcal{Z}^{\pm}$ as above,
restrict to $\dmod(\mathcal{Z})^{\mathbb{G}_m-\operatorname{mon}}$, we have an adjunction $$\left(\mathsf{q}^+\right)_* \circ \left(\mathsf{p}^+\right)^!|_{\dmod \left(\mathcal{Z}\right)^{\mathbb{G}_m-\operatorname{mon}}} \dashv 
\left(\mathsf{p}^-\right)_* \circ \left(\mathsf{q}^-\right)^!$$
Also, there is natural transformation $\left(\mathsf{i}^+\right)^* \circ \left(\mathsf{p}^+\right)^! \to 
\left(\mathsf{i}^-\right)_! \circ \left(\mathsf{p}^-\right)^*: 
\dmod \left(\mathcal{Z}\right)^{\mathbb{G}_m-\operatorname{mon}} \to \mathsf{Pro} \left(\dmod\left(\mathcal{Z}^0\right)\right)$ which takes values in $\dmod\left(\mathcal{Z}^0\right) = \dmod \left(\mathcal{Z}^0\right)^{\mathbb{G}_m-\operatorname{mon}}$ and is an isomorphism. \\
(2) Assume further for algebraic stacks $\mathcal{Y}, \mathcal{Y}^0, \mathcal{Y}^{\pm}$, the diagram \ref{diag:braden} extends to a commutative cube 
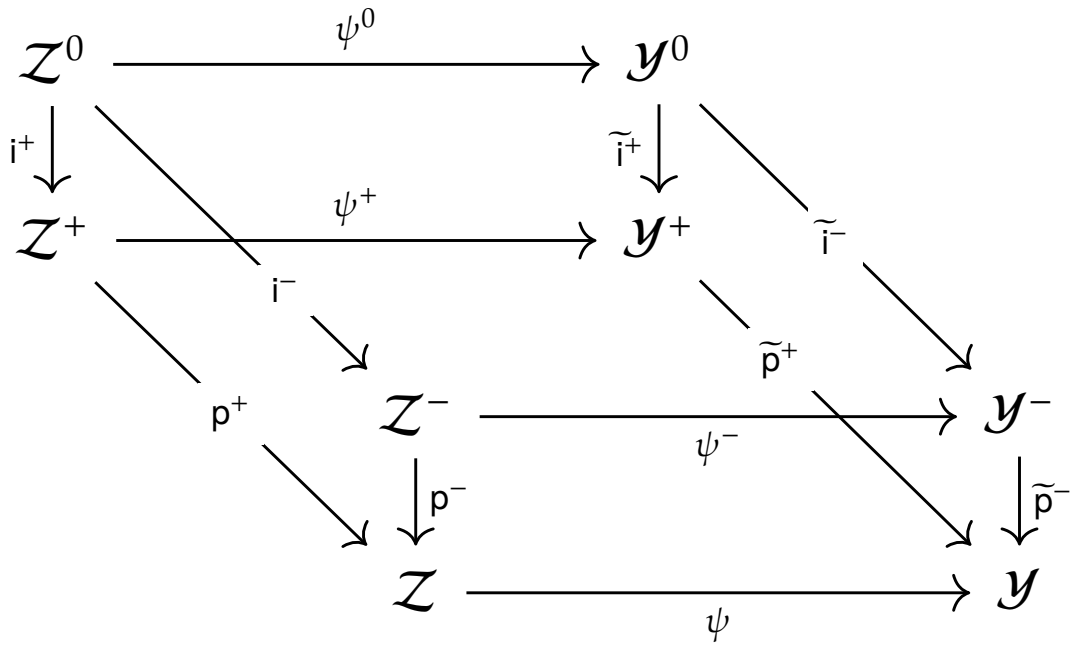
\begin{equation}
 \adjustbox{scale=0.85}{\begin{tikzcd}
	{\mathcal{Z}^0} &&& {\mathcal{Y}^0} && \\
	{\mathcal{Z}^+} &&& {\mathcal{Y}^+} \\
	&& {\mathcal{Z}^-} &&& {\mathcal{Y}^-} \\
	&& {\mathcal{Z}} &&& {\mathcal{Y}}
	\arrow["{\psi^0}", from=1-1, to=1-4]
	\arrow["{{\mathsf{i}^+}}"', from=1-1, to=2-1]
	\arrow["{{\mathsf{i}^-}}"{description, pos=0.7}, from=1-1, to=3-3]
	\arrow["{\widetilde{\mathsf{i}}^+}"', from=1-4, to=2-4]
	\arrow["{\widetilde{\mathsf{i}}^-}"{description}, from=1-4, to=3-6]
	\arrow["{\psi^+}", from=2-1, to=2-4]
	\arrow["{{\mathsf{p}^+}}"{description}, from=2-1, to=4-3]
	\arrow["{\widetilde{\mathsf{p}}^+}"{description, pos=0.3}, from=2-4, to=4-6]
	\arrow["{\psi^-}"', from=3-3, to=3-6]
	\arrow["{{\mathsf{p}^-}}", from=3-3, to=4-3]
	\arrow["{\widetilde{\mathsf{p}}^-}", from=3-6, to=4-6]
	\arrow["\psi"', from=4-3, to=4-6]
\end{tikzcd}}
\end{equation} 
such that $\mathcal{Y}^0$ open embeds to $\mathcal{Y}^+ \times_{\mathcal{Y}} \mathcal{Y}^-$, $\psi, \psi^{\pm}, \psi^0$ are smooth, $\psi^0$ surjective and $\psi$ is $\mathbb{G}_m$-equivariant with respect to trivial $\mathbb{G}_m$-action on $\mathcal{Y}$, 
then $\left(\widetilde{\mathsf{i}^-}\right)^* \left(\widetilde{\mathsf{p}}^- \right)^!: \dmod(\mathcal{Y}) \to \mathsf{Pro}\left(\dmod \left(\mathcal{Y}^0\right)\right)$ takes values in $\dmod \left(\mathcal{Y}^0\right)$. 
Moreover, there is a natrual isomorphism 
$\left(\widetilde{\mathsf{i}^-}\right)^* \left(\widetilde{\mathsf{p}}^- \right)^! \xrightarrow{\cong} \left(\widetilde{\mathsf{i}^+}\right)^! \left(\widetilde{\mathsf{p}}^+ \right)^*$. 
\end{prop}
In the situation of Proposition \ref{prop:braden}(2), 
the following diagram is said to be a \textit{hyperbolic diagram}. 
\begin{equation*}
\begin{tikzcd}
	{\mathcal{Y}^0} & {\mathcal{Y}^-} \\
	{\mathcal{Y}^+} & {\mathcal{Y}}
	\arrow["{\widetilde{\mathsf{i}}^-}"', from=1-1, to=1-2]
	\arrow["{\widetilde{\mathsf{i}}^+}"', from=1-1, to=2-1]
	\arrow["{\widetilde{\mathsf{p}}^-}", from=1-2, to=2-2]
	\arrow["{\widetilde{\mathsf{p}}^+}"'{pos=0.3}, from=2-1, to=2-2]
\end{tikzcd}
\end{equation*} 
Now we want to prove that there is an analogous second adjunction for $\ct^{\coh}$. 
Unfortunately, the method used in \cite{drinfeld2016Geometric} cannot be applied directly into the case of $\bcoh_{\alpha}$ when $\operatorname{rk}(\alpha) \geqslant 1$, 
since there is no unified $\mathbb{G}_m$-action on the torsion part and on locally free part. 
We first treat separately the case of torsion sheaves, namely the constant term to $\dmod \left(\bcoh_{\tau d}\right)$.
Recall $\bcoh_{\tau d}$ is the quotient stack $\left[\mathcal{Q}_{\tau d} \big/\mathrm{GL}_d\right]$, 
where for test scheme $S$, 
$$\mathcal{Q}_{\tau d}(S) \subseteq \operatorname{Quot}_{\tau d}(S) = \left\{\phi: \mathbf{k}^d \otimes \mathcal{O}_{X_S} \twoheadrightarrow \mathcal{T} 
\mid \mathcal{T} \in \mathsf{Coh}(X \times S), 
\mathcal{T}_s \in \mathsf{Tor}^d(X), \forall s \in S\right\}$$ such that 
$H^0(\phi_s)$ induces an isomorphism for any $s\in S$. 
The Levi subgroups of $\mathrm{GL}_d$ are of the form $\mathrm{GL}_{\underline{d}} = \mathrm{GL}_{d_1} \times ... \times \mathrm{GL}_{d_l}$, parametrized by partition $\underline{d}=(d_1,...,d_l)$ of $d$. 
For each partition $\underline{d}$, can find a coweight $\mathbb{G}_m \to T$ such that 
$\mathrm{GL}_d^{\mathbb{G}_m}$ is $\mathrm{GL}_{\underline{d}}$ and the attractor $\operatorname{Attr}(\mathrm{GL}_d) = \left\{g\in \mathrm{GL}_d \mid \lim_{t\to 0} t \cdot g \text{ exists} \right\}$ 
with respect to this $\mathbb{G}_m$-action is $P_{\underline{d}}$. 
This coweight induces $\mathbb{G}_m$-action on $\operatorname{Quot}_{\tau d}$, via $\mathrm{GL}_d$-action on $\mathbf{k}^d$. 
And this action preserves $\mathcal{Q}_{\tau d}$, with fixed point locus equals to $\mathcal{Q}_{\tau d}^{\mathbb{G}_m} \cong \mathcal{Q}_{\tau d_1} \times ... \times \mathcal{Q}_{\tau d_l}$ 
and the space of attractors is $\widetilde{\mathcal{Q}}_{\tau \underline{d}} = \left\{(\phi, \mathcal{T}_{\bullet}=\mathcal{T}_1 \subseteq ... \subseteq \mathcal{T}_{l-1} \subseteq \mathcal{T}_l=\mathcal{T})\mid (\phi, \mathcal{T}) \in \mathcal{Q}_{\tau d}, \phi(\mathbf{k}^{d_i} \otimes \mathcal{O}_X) = \mathcal{T}_{i}/\mathcal{T}_{i-1}\right\}$. 
Moreover, the space of repellers of $\mathbb{G}_m$-action of $\mathrm{GL}_d$ is the opposite parabolic $P_{\underline{d}}^-$, 
the repellers of $\mathcal{Q}_{\tau d}$ is  
$$\widetilde{\mathcal{Q}}_{\tau \underline{d}}^- = 
\left\{\left(\phi, \mathcal{T}= \mathcal{T}_1 \twoheadrightarrow \mathcal{T}_2 \twoheadrightarrow \dots \twoheadrightarrow \mathcal{T}_l\right)
\mid \phi(\mathbf{k}^{d_i} \otimes \mathcal{O}_X) = \operatorname{Ker}\left(\mathcal{T}_i/\mathcal{T}_{i+1}\right)\right\}$$
Passing to the quotient stack $\bcoh_{\tau d} \cong \left[\mathcal{Q}_{\tau d} \big/\mathrm{GL}_d\right]$,
we have the following diagram: 
\begin{equation}
\begin{tikzcd}
	{\left[\mathcal{Q}_{\tau \underline{d}} \big/\mathrm{GL}_{\underline{d}}\right]} && {\left[\widetilde{\mathcal{Q}}_{\tau \underline{d}} \big/P_{\underline{d}}\right]} \\
	\\
	{\left[\widetilde{\mathcal{Q}}_{\tau \underline{d}}^- \big/P_{\underline{d}}^-\right]} && {\left[\mathcal{Q}_{\tau d} \big/\mathrm{GL}_d\right]}
	\arrow["{\mathsf{i}^{\coh}_{\tau \underline{d}}}"', shift right, from=1-1, to=1-3]
	\arrow["{\mathsf{i}^{\coh,-}_{\tau \underline{d}}}", shift left, from=1-1, to=3-1]
	\arrow["{\mathsf{q}^{\coh}_{\tau \underline{d}}}"', shift right=2, from=1-3, to=1-1]
	\arrow["{\mathsf{p}^{\coh}_{\tau \underline{d}}}", from=1-3, to=3-3]
	\arrow["{\mathsf{q}^{\coh,-}_{\tau \underline{d}}}", shift left=3, from=3-1, to=1-1]
	\arrow["{\mathsf{p}^{\coh,-}_{\tau \underline{d}}}", from=3-1, to=3-3]
\end{tikzcd}
\label{diag:hyper-tor}
\end{equation}
\vspace{-\baselineskip}
\begin{prop} \label{prop:2nd-adj-coh0}
For any $d \geqslant 2$ and partitions $\underline{d}=(d_1,...,d_l)$ of $d$, 
the coherent constant term functor $\ct^{\coh}_{\underline{d},*}$ is isomorphic to $\left(\mathsf{i}_{\tau \underline{d}}^{\coh}\right)^* \left(\mathsf{q}_{\tau \underline{d}}^{\coh,-}\right)^!$. 
The above diagram \ref{diag:hyper-tor} is hyperbolic, 
let $\ct^{\coh,-}_{\underline{d},!}:= \left(\mathsf{p}_{\tau \underline{d}}^{\coh,-}\right)_! \left(\mathsf{q}_{\tau \underline{d}}^{\coh,-}\right)^*$,  
it is isomorphic to $\left(\mathsf{i}_{\tau \underline{d}}^{\coh,-}\right)^! \left(\mathsf{q}_{\tau \underline{d}}^{\coh,-}\right)^*$. 
There is a natural isomorphism $\ct_{\underline{d},*}^{\coh} \cong \ct^{\coh,-}_{\underline{d},!}$ that both functors take value in $\dmod\left(\bcoh_{\tau d_1} \times ... \times \bcoh_{\tau d_l}\right)$. We have the second adjunction 
\begin{equation}
\eis^{\coh}_{\underline{d},!} \dashv \ct_{\underline{d},*}^{\coh} \cong \ct_{\underline{d},!}^{\coh,-}
\dashv \eis^{\coh,-}_{\underline{d},*}
\label{eq:2nd-adj-tor}
\end{equation}
\end{prop}
\begin{proof}
By Proposition \ref{prop:vb-prop-coh}(1), the pair 
$\begin{tikzcd}
	{\left[\mathcal{Q}_{\tau \underline{d}} \big/\mathrm{GL}_{\underline{d}}\right]} && {\left[\widetilde{\mathcal{Q}}_{\tau \underline{d}} \big/P_{\underline{d}}\right]}
	\arrow["{\mathsf{i}^{\coh}_{\tau \underline{d}}}"', shift right, from=1-1, to=1-3]
	\arrow["{\mathsf{q}^{\coh}_{\tau \underline{d}}}"', shift right=2, from=1-3, to=1-1]
\end{tikzcd}$ forms a contraction. 
According to \cite[Proposition 4.1.5]{drinfeld2016Geometric}, we have $\left(\mathsf{i}_{\tau \underline{d}}^{\coh, \pm}\right)^* \cong \left(\mathsf{q}_{\tau \underline{d}}^{\coh, \pm}\right)_*$ and $\left(\mathsf{i}_{\tau \underline{d}}^{\coh,\pm}\right)^! \cong \left(\mathsf{q}_{\tau \underline{d}}^{\coh,\pm}\right)_!$ when restricted to  
$\dmod \left(\left[\widetilde{\mathcal{Q}}_{\tau d}^{\pm}\big/ P_{\underline{d}}^{\pm}\right] \right)^{\mathbb{G}_m-\operatorname{mon}}$, which is isomorphic to $\dmod \left(\left[\widetilde{\mathcal{Q}}_{\tau d}^{\pm}\big/ P_{\underline{d}}^{\pm}\right] \right)$. \\
Take $\mathcal{Z} = \mathcal{Q}_{\tau d}, \mathcal{Y}=\bcoh_{\tau d}$, the quotient $\psi: \mathcal{Z} \to \mathcal{Y}$ fits the above diagram into commutative cube as in Proposition \ref{prop:braden}(2), one can check the conditions of Proposition \ref{prop:braden}(2) are satisfied. 
\end{proof}

\subsubsection{Sketch of an alternative proof of Proposition \ref{prop:2nd-adj-coh0}}
Let us first do the case when $d=2$ and the only non-trivial partition is $\underline{d}=(1,1)$. 
The stack $\bcoh_{\tau 2}$ can be decomposed into two parts $\bcoh_{\tau 2}^{\operatorname{rss}}$ and 
$\bcoh_{\tau 2}^{\Delta}= \bcoh_{\tau 2} - \bcoh_{\tau 2}^{\operatorname{rss}}$, 
recall $\left[\bcoh_{\tau 2}^{\operatorname{rss}} \cong \left(X^{(2)}\backslash \Delta\right)\big/(\mathbb{G}_m)^2 \rtimes \mathfrak{S}_2\right]$ has support on distinct points. 
Apply Lemma \ref{lma:radj-opclo}, we reduce to construct the right adjoint to $\ct^{\coh}_{\tau \underline{d},*}$ on $\bcoh_{\tau 2}^{\operatorname{rss}}$ and $\bcoh_{\tau 2}^{\Delta}$ separately. 
Restricting to the regular semisimple locus, the constant term map is pull-push along 
$\left(X^{(2)}\backslash \Delta\right)\big/(\mathbb{G}_m)^2 
\longleftarrow \widetilde{\bcoh}_{\underline{\tau d}} \times_{X^2} \left(X^2 \backslash \Delta\right) 
\longrightarrow \left(X^2 \backslash \Delta\right)\big/ (\mathbb{G}_m)^2$. 
Note that for any torsion sheaves $\mathcal{T}_1, \mathcal{T}_2$ with distinct support, 
$\operatorname{Hom}(\mathcal{T}_1,\mathcal{T}_2)= \operatorname{Ext}^1(\mathcal{T}_1, \mathcal{T}_2)=0$, 
so we identify $\widetilde{\bcoh}_{\underline{\tau d}} \times_{X^2} \left(X^2 \backslash \Delta\right) \cong 
\left(X^2 \backslash \Delta\right)\big/ (\mathbb{G}_m)^2$. 
The actions of $(\mathbb{G}_m)^2$ on both $X^{(2)} \backslash \Delta$ and $X^2\backslash \Delta$ are trivial, 
thus over the disjoint locus, $\ct_{\underline{2},*}^{\coh}$ and $\ct_{\underline{2},!}^{\coh,-}$ are given by $(\operatorname{Sym})^!$ and $(\operatorname{Sym}\circ \operatorname{swap})^*$ respectively.
The two functor thus coincide since $\operatorname{Sym}$ is an étale covering on the regular semisimple locus. 
In fact, we can do the same for any $d\geqslant 1$ and $\underline{d}=(1,...,1)$ as 
$X^{d}\backslash \Delta \to X^{(d)}\backslash \Delta$ is an étale covering. 
This proves $\ct_{\underline{d},*}^{\coh}|_{\bcoh_{\tau d}^{\operatorname{rss}}} \cong \ct_{\underline{d},!}^{\coh,-}|_{\bcoh_{\tau d}^{\operatorname{rss}}}$. \\
Next for $\bcoh_{\tau 2}^{\Delta}$, we consider an affine cover $U_i$ of $X$, such that there exists $U_i \to \mathbb{A}^1$ étale for each $i$. 
The étale map $f_i: U_i \to \mathbb{A}^1$ induces $g_i: \bcoh_{\tau 2}(U_i) \to \bcoh_{\tau 2}(\mathbb{A}^1)$, 
over the locus $\bcoh_{\tau 2}^{\Delta}$, we have 
\begin{equation}
\begin{tikzcd}
	{\Delta(U_i)\big/(\mathbb{G}_m)^2} && {\widetilde{\bcoh}_{\tau \underline{2}}^{\Delta} (\mathbb{A}^1) \times_{\Delta(\mathbb{A}^1)} \Delta(U_i)} & {\bcoh_{\tau 2}^{\Delta} (\mathbb{A}^1) \times_{\mathbb{A}^1} U_i} \\
	{\Delta(\mathbb{A}^1)\big/(\mathbb{G}_m)^2} && {\widetilde{\bcoh}_{\tau \underline{2}}^{\Delta} (\mathbb{A}^1)} & {\bcoh_{\tau 2}^{\Delta} (\mathbb{A}^1)} \\
	{\Delta(U_i)\big/(\mathbb{G}_m)^2} && {\widetilde{\bcoh}_{\tau \underline{2}}^{\Delta} (U_i)} & {\bcoh_{\tau 2}^{\Delta} (U_i)}
	\arrow["{\Delta(f_i)}"', from=1-1, to=2-1]
	\arrow["{'\mathsf{q}_{U_i}^{\Delta,\coh}}"', from=1-3, to=1-1]
	\arrow["{'\mathsf{p}_{U_i}^{\Delta,\coh}}", from=1-3, to=1-4]
	\arrow["{'\widetilde{f_i}}", from=1-3, to=2-3]
	\arrow["{'g_i}", from=1-4, to=2-4]
	\arrow["{\mathsf{q}_{\mathbb{A}^1}^{\Delta,\coh}}"', from=2-3, to=2-1]
	\arrow["{\mathsf{p}_{\mathbb{A}^1}^{\Delta,\coh}}", from=2-3, to=2-4]
	\arrow["{\widetilde{f_i}}", from=3-3, to=2-3]
	\arrow["{g_i}", from=3-4, to=2-4]
	\arrow["{\Delta(f_i)}", from=3-1, to=2-1]
	\arrow["{\mathsf{q}_{U_i}^{\Delta,\coh}}"', from=3-3, to=3-1]
	\arrow["{\mathsf{p}_{U_i}^{\Delta,\coh}}", from=3-3, to=3-4]
\end{tikzcd}
\label{diag:fact-tor2}
\end{equation} 
where $\Delta(U_i)$ (resp. $\Delta(\mathbb{A}^1)$) is the image of diagonal $U_i \to U_i \times U_i$ (resp. $\mathbb{A}^1 \to \mathbb{A}^2$) that $\widetilde{\bcoh}_{\tau \underline{2}}^{\Delta}$ supported on, 
carries with a trivial $(\mathbb{G}_m)^2$-action.  
The functor $\left(\mathsf{q}_{\mathbb{A}^1}^{\Delta, \coh}\right)_! \left(\mathsf{p}_{\mathbb{A}^1}^{\Delta, \coh}\right)^*$ along the middle row is well-defined and isomorphic to 
$\left(\mathsf{q}_{\mathbb{A}^1}^{\Delta, \coh,-}\right)_* \left(\mathsf{p}_{\mathbb{A}^1}^{\Delta, \coh,-}\right)^!$ due the next Proposition \ref{prop:2nd-adj-lie} stating the second adjunction for Lie algebras. 
Now the maps $\Delta(f_i), '\widetilde{f_i}, 'g_i$ are all étale, which implies $\left('\mathsf{q}_{U_i}^{\Delta, \coh}\right)_! \left('\mathsf{p}_{U_i}^{\Delta, \coh}\right)^*$ is well-defined over $('g_i)^* \left(\dmod \left(\bcoh_{\tau 2}^{\Delta}(\mathbb{A}^1)\right)\right)$, 
however, this is whole $\dmod \left(\bcoh_{\tau 2}^{\Delta} (\mathbb{A}^1) \times_{(\mathbb{A}^1)^{(2)}} U_i^{(2)}\right)$, so the functor along the first row is also well-defined. 
In comparison with the diagram for $\widetilde{\bcoh}^{\Delta, -}$, we can further deduce $\left('\mathsf{q}_{U_i}^{\Delta, \coh}\right)_! \left('\mathsf{p}_{U_i}^{\Delta, \coh}\right)^* \cong \left('\mathsf{q}_{U_i}^{\Delta, \coh,-}\right)_* \left('\mathsf{p}_{U_i}^{\Delta, \coh,-}\right)^!$. 
Finally, consider the stack of length $2$-torsion sheaves supported on one point $\bcoh_{\tau 2}^{\Delta,\circ}:=\operatorname{supp}^{-1}(0)$, 
we have $\bcoh_{\tau 2}^{\Delta}(\mathbb{A}^1) \cong \bcoh_{\tau 2}^{\Delta,\circ} \times \mathbb{A}^1$
and that $\bcoh_{\tau 2}^{\Delta} (U_i) \cong \bcoh_{\tau 2}^{\Delta} (\mathbb{A}^1) \times_{\mathbb{A}^1} U_i$ and 
$\widetilde{\bcoh}_{\tau \underline{2}}^{\Delta}(U_i) \cong \widetilde{\bcoh}_{\tau \underline{2}}^{\Delta} (\mathbb{A}^1) \times_{\Delta(\mathbb{A}^1)} \Delta(U_i)$. 
Hence, the bottom and the top lines are equivalent and it shows that $\ct^{\coh}_{\underline{2},*}|_{\bcoh_{\tau 2}^{\Delta}(U_i)} \cong \ct^{\coh,-}_{\underline{2},!}|_{\bcoh_{\tau 2}^{\Delta}(U_i)}$. \\
For general partition $\underline{d}$, we shall stratify the space by number of distinct supports, and repeat the above argument, see the proof of Theorem \ref{thm:coh-mira} in the next section. 

\begin{prop} \label{prop:2nd-adj-lie}
For $G$ a reductive group and with Lie algebra $\mathfrak{g}=\operatorname{Lie}(G)$, let $\mathfrak{p}=\mathfrak{l} \oplus \mathfrak{n}$ be a parabolic subalgebra accompany with $\mathfrak{l}$ the Levi subalgebra. 
Let $\mathfrak{p}^-$ be the opposite parabolic to $\mathfrak{p}$, then we have
\begin{equation*}
\ct_{\mathfrak{g},*}^{\mathfrak{p}} \cong \ct_{\mathfrak{g},!}^{\mathfrak{p}^-}: \dmod \left(\left[\mathfrak{g}\big/G\right] \right) \longrightarrow \dmod \left(\left[\mathfrak{l}\big/L\right]\right)
\end{equation*}
\end{prop}
\begin{proof}
There is $\mathbb{G}_m$-action on $\mathfrak{g}$ via coweight and adjoint action, then Braden's theorem applies, see \cite[Theorem 3.7]{gunningham2018Generalized}. 
One can also deduce this by considering $\bbun_G(\mathbb{P}^1)$ with level structure at $\infty$, see \cite[Remark 0.5.7]{drinfeld2016Geometric}. 
\end{proof}

As a Corollary of Proposition \ref{prop:2nd-adj-coh0}, we have the second adjunction for $\bcoh_{\alpha}$: 
\begin{cor} \label{cor:2nd-aaj-any}
For any $\alpha \in \mathbf{Z}^+$ and partition $\underline{\alpha}$, the $!$-constant term functor $\ct^{\coh}_{\underline{\alpha},!}$ is well defined and the second adjunction $\ct^{\coh}_{\underline{\alpha},*} \cong \ct^{\coh,-}_{\underline{\alpha},!}$ holds. 
\end{cor} 
\begin{proof}
We have the following diagram: 
\begin{equation}
    \adjustbox{scale=1}{\begin{tikzcd}
	&& {\bbun_{P_{\underline{\alpha}}}} && \\
	{\bbun_{\underline{\alpha}}} && {\overline{\bbun}_{\underline{\alpha}}^L} && {\bbun_{\alpha}} \\
	{\bcoh_{\underline{\alpha}}} && {\widetilde{\bcoh}_{\underline{\alpha}}} && {\bcoh_{\alpha}}
	\arrow["{\mathsf{q}_{\underline{\alpha}}^{\bun}}"', from=1-3, to=2-1]
	\arrow["{\jmath_{\underline{\alpha}}^L}", hook', from=1-3, to=2-3]
	\arrow["{\mathsf{p}_{\underline{\alpha}}^{\bun}}", from=1-3, to=2-5]
	\arrow["{\jmath_{\underline{\alpha}}}"', hook', from=2-1, to=3-1]
	\arrow["{\mathsf{p}_{\underline{\alpha}}^L}", from=2-3, to=2-5]
	\arrow["{\mathsf{q}_{\underline{\alpha}}^L}"', from=2-3, to=3-1]
	\arrow["{\widetilde{j}_{\underline{\alpha}}}"', hook', from=2-3, to=3-3]
	\arrow[from=2-3, to=3-5]
	\arrow["{\jmath_{\alpha}}", hook', from=2-5, to=3-5]
	\arrow["{\mathsf{q}_{\underline{\alpha}}^{\coh}}", from=3-3, to=3-1]
	\arrow["{\mathsf{p}_{\underline{\alpha}}^{\coh}}"', from=3-3, to=3-5]
\end{tikzcd}}
\end{equation}
where $\overline{\bbun}_{\underline{\alpha}}^L$ is Laumon's compactification and left rhombus in the diagram is cartesian. 
The map $\mathsf{p}^{\bun}_{\underline{\alpha}}$ factors as $\mathsf{p}_{\underline{\alpha}}^L \circ \jmath_{\underline{\alpha}}^L$. 
Let us use again the notation $\mathsf{p}_{\underline{\alpha}}^L$ for the composition $\jmath_{\alpha} \circ \mathsf{p}_{\underline{\alpha}}^L$, then we have
\begin{equation*}
\begin{aligned}
&\left(\jmath_{\underline{\alpha}}\right)^! \left(\mathsf{q}_{\underline{\alpha}}^{\coh}\right)_* \left(\mathsf{p}^{\coh}_{\underline{\alpha}}\right)^! \left(\jmath_{\alpha}\right)_* 
= 
\left(\jmath_{\underline{\alpha}}\right)^! \left(\mathsf{q}_{\underline{\alpha}}^{\coh}\right)_* \left(\widetilde{j}_{\underline{\alpha}}\right)_* \left(\mathsf{p}_{\underline{\alpha}}^L\right)^! 
= \left(\jmath_{\underline{\alpha}}\right)^! \left(\mathsf{q}_{\underline{\alpha}}^L\right)_* \left(\mathsf{p}_{\underline{\alpha}}^L\right)^! \\
=& \left(\mathsf{q}^{\bun}_{\underline{\alpha}}\right)_* \left(\jmath_{\underline{\alpha}}^L\right)^! \left(\mathsf{p}_{\underline{\alpha}}^L\right)^!
= \left(\mathsf{q}^{\bun}_{\underline{\alpha}}\right)_* \left(\mathsf{p}^{\bun}_{\underline{\alpha}}\right)^! = 
\ct^{\bun}_{\underline{\alpha}, *}
\end{aligned}
\end{equation*}
We then show the Proposition by recurrence on the torsion degree. 
It suffices to show $\ct^{\coh}_{\underline{\alpha},*} $ and $\ct^{\coh,-}_{\underline{\alpha},!}$ matches on $\bcoh_{\alpha}^{\operatorname{tor.deg}\leqslant l}$ for any $l$. 
For $\bcoh_{\alpha}^{\operatorname{tor.deg}\leqslant l} = \bbun_{\alpha} \bigcup \bcoh_{\alpha}^{\operatorname{tor.deg} \in [1,l]}$, 
we want to show the second adjunction result via recollement. 
We first need to show 
\begin{prop} \label{prop:coh-tor-trun}
For any $l \geqslant 1$, $\bcoh_{\alpha}^{\operatorname{tor.deg} =l}$ is truncative in $\bcoh_{\alpha}^{\operatorname{tor.deg} \leqslant l}$.
\end{prop}
\begin{define} \cite[Definition 5.2.1]{drinfeld2015Compact}
Let $i: \mathcal{Z} \subseteq \mathcal{Y}$ be a locally closed embedding. 
Then $\mathcal{Z}$ is said to be contractive in $\mathcal{Y}$ if $i$ is locally of the form $S\big/\mathbb{G}_m \hookrightarrow W\big/\mathbb{G}_m$,
where $W$ carries an action of $\mathbb{A}^1$ and the action of $\mathbb{G}_m \subseteq \mathbb{A}^1$ contracts $W$ to $S$.
\end{define}

\begin{prop} \label{prop:contr-old-new}
Let $i: \mathcal{Z} \subseteq \mathcal{Y}$ be a locally closed embedding of locally QCA stacks, then \\
(1) \cite[Corollary 5.2.3]{drinfeld2015Compact} If $i$ is contractive, then $\mathcal{Z}$ is truncative in $\mathcal{Y}$. \\
(2) If there is a schematic smooth covering $f:\mathcal{X} \to \mathcal{Z}$ with an action of $\mathbb{G}_m$ on the automorphism group of $f$, 
such that all the $\mathbb{G}_m$-weights on $f^* \left(\mathbf{N}^*_{\mathcal{Z}/\mathcal{Y}}\right)$ are strictly positive, 
then $\mathcal{Z}$ is contractive in $\mathcal{Y}$.
\end{prop}

\begin{proof}[Proof of Proposition \ref{prop:contr-old-new}]
The first statement of Proposition \ref{prop:contr-old-new} is proved in \cite{drinfeld2015Compact}. 
The property second statement is in fact the definition of contractiveness in an earlier version of \cite{drinfeld2015Compact}.
We are going to show that the earlier definition implies the later. \\
We can assume $\mathcal{Z}$ is closed in $\mathcal{Y}$ and $\mathcal{I}$ to be the ideal sheaf, 
then $\mathbf{N}^*_{\mathcal{Z}/\mathcal{Y}}\cong \mathcal{I}/\mathcal{I}^2$. 
Write $\mathcal{Z}_n$ to be the $n$-th infinitesimal thickening, corresponds to $\mathcal{I}^n$.
Note that having an $\mathbb{G}_m$-action by automorphisms of $f$ amounts to $\mathbb{G}_m \times \mathcal{X} \to \mathcal{X} \times_{\mathcal{Z}} \operatorname{Inert}(\mathcal{Z})$,
where $\operatorname{Inert}(\mathcal{Z})$ is the inertia stack of $\mathcal{Z}$.
We can work affine locally and assume $S=\operatorname{Spec}R \to \mathcal{Z}$ to be the covering. 
Then the map $\mathbb{G}_m \times S \to S \times_{\mathcal{Z}} \operatorname{Inert}(\mathcal{Z})$ is equivalent to a map 
$\widetilde{f}:\left[S/\mathbb{G}_m\right]\to \mathcal{Z}$ 
such that $\mathbb{G}_m$-action is trivial on $S$ and compose with $S \to [S/\mathbb{G}_m] \cong S \times \mathbf{B}\mathbb{G}_m$ is $f$.
Consider $\widetilde{f}_0 = \left(\widetilde{f}, \operatorname{pr}_2\right): S \times \mathbf{B} \mathbb{G}_m \to \mathcal{Z} \times \mathbf{B}\mathbb{G}_m$,
then the smooth map $\widetilde{f}_0$ can be extended to infinitesimal neighbourhood: for any $n \geqslant 0$, we have 
\begin{equation*}
\begin{tikzcd}
	{\mathcal{W}_n} && {\mathcal{W}_{n+1}} \\
	{\mathcal{Z}_n \times \mathbf{B} \mathbb{G}_m} && {\mathcal{Z}_{n+1} \times \mathbf{B} \mathbb{G}_m}
	\arrow[hook, from=1-1, to=1-3]
	\arrow["{\widetilde{f}_n}"', from=1-1, to=2-1]
	\arrow["{\widetilde{f}_{n+1}}", from=1-3, to=2-3]
	\arrow[""{name=0, anchor=center, inner sep=0}, hook, from=2-1, to=2-3]
	\arrow["\ulcorner"{anchor=center, pos=0.125}, draw=none, from=1-1, to=0]
\end{tikzcd}
\end{equation*}
a Cartesian diagram with $\mathcal{W}_0 \cong S \times \mathbf{B} \mathbb{G}_m$.
In fact, the conormal $\mathbf{N}_{\mathcal{Z}_n/\mathcal{Z}_{n+1}}^* \cong \mathcal{I}^{n+1}/\mathcal{I}^{n+2}$, 
and the obstruction to extend $\widetilde{f}_n$ can be computed by 
\begin{equation*}
	\operatorname{Ext}^2 \left(\mathbb{L}_{\widetilde{f}_n}, (\widetilde{f}_n)^* (\operatorname{pr}_1)^* \left(\mathbf{N}^*_{\mathcal{Z}_n/\mathcal{Z}_{n+1}}\right)\right)
\end{equation*}
which can be regarded as $H^2 \left(\mathcal{W}_0, \mathbf{F}\right)$ for certain quasi-coherent sheaf $\mathbf{F}$ on $\mathcal{W}_0 \cong S \times \mathbf{B}\mathbb{G}_m$, thus vanishes. 
Let $W_n:= \mathcal{W}_n \times_{\mathbf{B}\mathbb{G}_m} \operatorname{pt}$, then $W_n$ is affine and we have Cartesian diagram 
\begin{equation*}
\begin{tikzcd}
	{W_n} && {W_{n+1}} \\
	{\mathcal{Z}_n} && {\mathcal{Z}_{n+1}}
	\arrow[hook, from=1-1, to=1-3]
	\arrow["{f_n}"', from=1-1, to=2-1]
	\arrow["{f_{n+1}}", from=1-3, to=2-3]
	\arrow[""{name=0, anchor=center, inner sep=0}, hook, from=2-1, to=2-3]
	\arrow["\ulcorner"{anchor=center, pos=0.125}, draw=none, from=1-1, to=0]
\end{tikzcd}
\end{equation*}
with $W_0=S$, as we want. We write $W_n= \operatorname{Spec}R^{(n)}$, 
then $\operatorname{Ker}\left(R^{(n+1)} \to R^{(n)}\right) \cong \Gamma(S, f^* \left(\mathcal{I}^{n+1}/\mathcal{I}^{n+2}\right))$. 
On the other hand, $\mathbb{G}_m$-action gives weight decomposition $R^{(n)}= \bigoplus_{d \in \mathbb{Z}} R^{(n)}_d$.
Since $\operatorname{Sym}^{n+1}\left(\mathcal{I}/\mathcal{I}^2\right) \twoheadrightarrow \mathcal{I}^{n+1}/\mathcal{I}^{n+2}$, 
we deduce from the strict positivity that weights in $f^* \left(\mathcal{I}^{n+1}/\mathcal{I}^{n+2}\right)$ are $\geqslant n+1$ and thus 
$R^{(n+1)}_d \to R^{(n)}_d$ is an isomorphism for $d \leqslant n$.
We put $\widetilde{R}:= \bigoplus_{d \geqslant 0} R_d$, with $R_d:=\varprojlim_{n} R_d^{(n)}$.
We can see that $R^{(0)} = R_0 = R$, put $W:= \operatorname{Spec} \widetilde{R}$, 
then it admits an $\mathbb{A}^1$-action by graded piece. 
We have contraction $\begin{tikzcd}
	S && W
	\arrow["i"', shift right, hook', from=1-1, to=1-3]
	\arrow["p"', shift right, from=1-3, to=1-1]
\end{tikzcd}$.
It remains to have $[W/\mathbb{G}_m] \to \mathcal{Y}$ that compatible with $[S/\mathbb{G}_m] \to \mathcal{Z}$.
We have 
\begin{lma}
	There is an equivalence $\mathsf{Coh}\left([W/\mathbb{G}_m]\right) \cong \varprojlim_n \mathsf{Coh}\left([W_n/\mathbb{G}_m]\right)$, which implies that 
\begin{equation*}
\operatorname{Maps} \left([W/\mathbb{G}_m], \mathcal{Y}\right) \cong \varprojlim_n \operatorname{Maps}\left([W_n/\mathbb{G}_m], \mathcal{Y}\right) 
\end{equation*}
\end{lma}
\noindent In fact, one can check if set $J=\bigoplus_{d>0}R_d$, then $\widetilde{R}/J^{n+1} \cong R^{(n)}$, then the second half of the above Lemma follows from \cite[Corollary 2.8]{alper2020Luna}.
Moreover, we deduce that $[W/\mathbb{G}_m] \times_{\mathcal{Y}} \mathcal{Z} \cong [S/\mathbb{G}_m]$.
\end{proof}
\begin{proof}[Proof of Proposition \ref{prop:coh-tor-trun}]
Now turn to the situation where we take 
$\mathcal{Z} \subseteq \mathcal{Y}$ as $\bcoh_{\alpha}^{\operatorname{tor.deg}=l} \subseteq \bcoh_{\alpha}^{\operatorname{tor.deg} \leqslant l}$. 
Then for any point $\mathcal{F} \in \bcoh_{\alpha}^{\operatorname{tor.deg}=l}$, it admits a non-canonical splitting 
$\mathcal{F}^{\tor} \oplus \mathcal{F}^{\bun}$, we can calculate the fiber of corresponding conormal bundle: 
$\left(\mathbf{N}^*_{\mathcal{Z}/\mathcal{X}}\right)_{\mathcal{F}} \cong \operatorname{Ext}^1 \left(\mathcal{F}^{\tor}, \mathcal{F}^{\bun}\right)^{\vee}$. \\
For any smooth schematic cover $f: S \to \mathbf{Coh}_{\alpha}^{\operatorname{tor.deg}=l}$, 
we can consider the universal sheaf on $S \times X$ and $\mathbb{G}_m$ acts on the torsion part with weight $1$.
This gives the $\mathbb{G}_m$-action on $f$ so that weights on $f^* \left(\mathbf{N}_{\mathcal{Z}/\mathcal{Y}}^*\right)$ are strictly positive.
Then we can use Proposition \ref{prop:contr-old-new} to conclude.
\end{proof} 

Back to the proof of Corollary \ref{cor:2nd-aaj-any}, we have shown $\left(\jmath_{\underline{\alpha}}\right)^! \left(\ct^{\coh}_{\underline{\alpha},*}\right)|_{\bcoh_{\alpha}^{\operatorname{tor.deg}\leqslant l}} (\jmath_{\alpha})_*$ is just $\ct^{\bun}_{\underline{\alpha},*}$, thus is right adjointable and isomorphic to $\ct^{\bun,-}_{\underline{\alpha},!}$ according to \cite{drinfeld2016Geometric}. 
For the complement of $\bbun_{\alpha}$ in $\bcoh_{\alpha}^{\operatorname{tor.deg}\leqslant l}$, using the diagram \ref{diag:tor-bun-pull}, we can consider:
\begin{equation}
\adjustbox{scale=1}{\begin{tikzcd}
	{\bbun_{\alpha-\tau l}\times \bcoh_{\tau l}} & {\bcoh_{\alpha}^{\operatorname{tor.deg}=l}} & \\
	{\bcoh_{\alpha-\tau l}\times \bcoh_{\tau l}} & {\widetilde{\bcoh}_{\alpha-\tau l, \tau l}} & {\bcoh_{\alpha}} \\
	& {\boldsymbol{\mathcal{E}}_{\alpha-\tau l,\tau l}^{\underline{\alpha}}} & {\widetilde{\bcoh}_{\underline{\alpha}}} \\
	{\boldsymbol{\mathcal{E}}_{\mathbb{M}}} && {\bcoh_{\underline{\alpha}}}
	\arrow["{\jmath_{\alpha -\tau l} \times \operatorname{id}}"', hook', from=1-1, to=2-1]
	\arrow["{'\mathsf{q}^{\coh}}"', from=1-2, to=1-1]
	\arrow["\ulcorner"{anchor=center, pos=0.125, rotate=-90}, draw=none, from=1-2, to=2-1]
	\arrow["{{\widetilde{\iota}^l}}"', from=1-2, to=2-2]
	\arrow["{{\iota^l}}", hook, from=1-2, to=2-3]
	\arrow["{\mathsf{q}^{\coh}}"', from=2-2, to=2-1]
	\arrow["{{\mathsf{p}^{\coh}_{\alpha-\tau l, \tau l}}}"', from=2-2, to=2-3]
	\arrow["{{\pi_1}}", from=3-2, to=2-2]
	\arrow["\ulcorner"{anchor=center, pos=0.125, rotate=90}, draw=none, from=3-2, to=2-3]
	\arrow["{{\pi_2}}"', from=3-2, to=3-3]
	\arrow["{{\mathsf{p}^{\coh}_{\underline{\alpha}}}}"', from=3-3, to=2-3]
	\arrow["{{\mathsf{q}^{\coh}_{\underline{\alpha}}}}", from=3-3, to=4-3]
	\arrow["{{\pi_{1, \mathbb{M}}}}", from=4-1, to=2-1]
	\arrow["{{\iota_{\mathbb{M}}}}", hook, from=4-1, to=3-2]
	\arrow["{{\pi_{2, \mathbb{M}}}}", from=4-1, to=4-3]
\end{tikzcd}}
\end{equation}
The functor $\ct^{\coh}_{\underline{\alpha},*} \circ (\iota^l)_*$ is thus 
$\left(\mathsf{q}^{\coh}_{\underline{\alpha}}\right)_* \left(\mathsf{p}^{\coh}_{\underline{\alpha}}\right)^! (\iota^l)_* 
= \left(\mathsf{q}^{\coh}_{\underline{\alpha}}\right)_* \left(\pi_2\right)_* \left(\pi_1\right)^! \left(\widetilde{\iota}^l\right)_*$.
We have seen the fiber product $\bsym{\mathcal{E}}_{\alpha-\tau l,\tau l}^{\underline{\alpha}}$ can be stratified by contingency matrices, the functor $\ct^{\coh}_{\underline{\alpha},*} \circ (\iota^l)_*$ is filtered also by contingency matrices.
For each contingency matrix $\mathbb{M} =\begin{bmatrix}
\alpha_1 - \tau l_1 & \alpha_2 - \tau l_2 & \dots & \alpha_s - \tau l_s \\
\tau l_1 & \tau l_2 & \dots & \tau l_s
\end{bmatrix}$, 
denote by $\underline{\alpha'} = \left(\alpha_1 - \tau l_1,..., \alpha_s -\tau l_s\right), 
\tau \underline{l} = \left(\tau l_1 ,..., \tau l_s\right)$ corresponding partitions, 
then the map $\pi_{1,\mathbb{M}}$ factors through $\widetilde{\bcoh}_{\underline{\alpha'}} \times \widetilde{\bcoh}_{\tau \underline{l}}$. 
By diagram chase, we deduce the associated graded piece of the functor is given by 
\begin{equation*}
\begin{aligned}
&\left(\pi_{2,\mathbb{M}}\right)_* \left(\pi_{1,\mathbb{M}}\right)^! \left(\mathsf{q}^{\coh}\right)_* (\iota^l)_* 
\cong \left(\pi_{2,\mathbb{M}}\right)_* \left(\pi_{1,\mathbb{M}}\right)^! \left(\jmath_{\alpha-\tau l} \times \operatorname{id}\right)_* \left('\mathsf{q}^{\coh}\right)_* \\ 
\cong& 
\left(\ct^{\coh}_{\underline{\alpha'},*} \times \ct^{\coh}_{\tau \underline{l}, *}\right)\left(\jmath_{\alpha-\tau l} \times \operatorname{id}\right)_* \left('\mathsf{q}^{\coh}\right)_*
\cong 
\left(\jmath_{\underline{\alpha'}} \times \operatorname{id}\right)_*
\left(\ct^{\bun}_{\underline{\alpha'}} \times \ct^{\coh}_{\tau \underline{l}}\right)
\left('\mathsf{q}^{\coh}\right)_*
\end{aligned}
\end{equation*}
where $\left('\mathsf{q}^{\coh}\right)_*$ is an equivalence and $\ct^{\coh}_{\underline{\alpha'},*} \times \ct^{\coh}_{\tau \underline{l}, *} \cong \ct^{\coh,-}_{\underline{\alpha'},!} \times \ct^{\coh,-}_{\tau \underline{l}, !}$ by induction hypothesis. 
When $l=1$, the desired second adjunction of $\ct^{\coh}_{\underline{\alpha},*} |_{\bcoh_{\alpha}^{\operatorname{tor.deg}\leqslant 1}}$ can be glued from 
$\ct^{\bun}_{\underline{\alpha},*}$ and $\ct^{\coh}_{\underline{\alpha},*} |_{\bcoh_{\alpha}^{\operatorname{tor.deg}=1}}$ from Lemma \ref{lma:radj-opclo}. 
Hence, for general $l \geqslant 1$, the second adjunction of $\ct^{\coh}_{\underline{\alpha},*} |_{\bcoh_{\alpha}^{\operatorname{tor.deg}\leqslant l}}$ can be glued from $\ct^{\coh}_{\underline{\alpha},*} |_{\bcoh_{\alpha}^{\operatorname{tor.deg}\leqslant l-1}}$ by induction and $\ct^{\coh}_{\underline{\alpha},*} |_{\bcoh_{\alpha}^{\operatorname{tor.deg}=l}}$, as we want.
\end{proof}

\subsection{Miraculous duality} \label{sect:sec-mira-tor}
\subsubsection{Some properties of pseudo-identity functor} We recall $\mathcal{X}$ is said to be miraculous if $\operatorname{Ps-Id}_{\mathcal{X},!}: \dmod(\mathcal{X})_{\operatorname{co}} \to \dmod(\mathcal{X})$
induced by kernel $(\Delta_X)_! (\mathbf{e}_X)$ is an equivalence.
It is proved in \cite[Corollary 6.7.2]{gaitsgory2016Functors}
\begin{prop} \label{prop:qca-mira}
If $\mathcal{X}$ is a QCA stack, then it is miraculous if and only if $\operatorname{Ps-Id}_{\mathcal{X},!}$ preserves compact objects. 
\end{prop}
Now we assume that $\mathcal{X}$ is locally QCA. Under this assumption, every quasi-compact open in $\mathcal{X}$ is QCA. 
If we suppose that $\mathcal{X}$ is truncable, then $\operatorname{Ctrnk}(\mathcal{X})$ the poset of co-truncative open substacks in $\mathcal{X}$ is cofinal, and we have 
\begin{equation*}
\dmod(\mathcal{X}) \cong \lim_{U \in \operatorname{Ctrnk}(\mathcal{X})^{\operatorname{op}}} \dmod(U)
\end{equation*}
Let $(\mathcal{U} \subseteq \mathcal{X}) \in \operatorname{Ctrnk}(\mathcal{X})$ be a co-truncative open substack and $\mathcal{Z}$ the closed complement of $\mathcal{X}$ in $\mathcal{X}$. 
Then the definition of truncativeness gives us the following diagram of duality maps: 
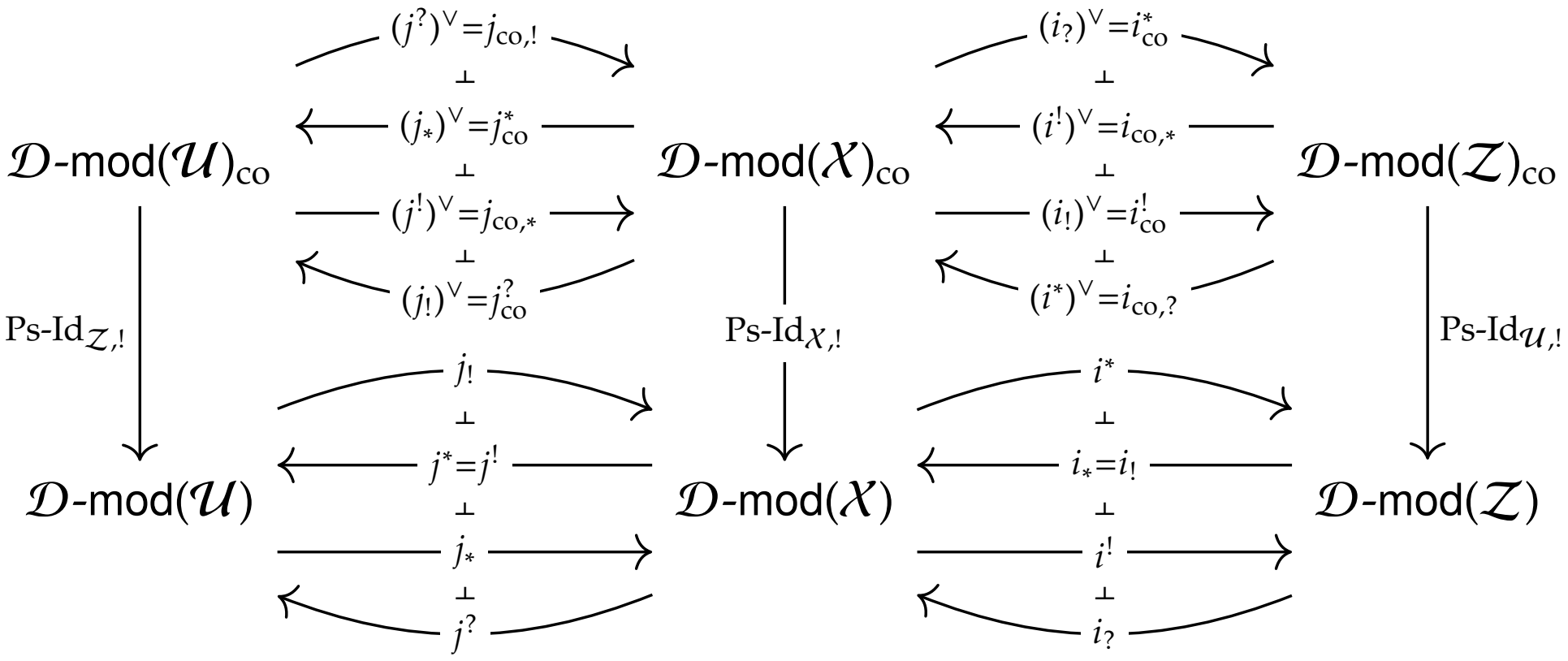
\begin{equation}
\begin{tikzcd}
	{\dmod(\mathcal{U})_{\mathrm{co}}} &&& {\dmod(\mathcal{X})_{\mathrm{co}}} &&& {\dmod(\mathcal{Z})_{\mathrm{co}}} \\
	\\
	\\
	{\dmod(\mathcal{U})} &&& {\dmod(\mathcal{X})} &&& {\dmod(\mathcal{Z})}
	\arrow[""{name=0, anchor=center, inner sep=0}, "{(j^?)^{\vee}=j_{\operatorname{co},!}}"{description}, shift left=5, curve={height=-12pt}, from=1-1, to=1-4]
	\arrow[""{name=1, anchor=center, inner sep=0}, "{(j^!)^{\vee}=j_{\operatorname{co},*}}"{description}, shift right=4, from=1-1, to=1-4]
	\arrow["{\operatorname{Ps-Id}_{\mathcal{Z},!}}"', from=1-1, to=4-1]
	\arrow[""{name=2, anchor=center, inner sep=0}, "{(j_!)^{\vee}=j_{\operatorname{co}}^?}"{description}, shift left=5, curve={height=-12pt}, from=1-4, to=1-1]
	\arrow[""{name=3, anchor=center, inner sep=0}, "{(j_*)^{\vee}=j_{\operatorname{co}}^*}"{description}, shift right=3, from=1-4, to=1-1]
	\arrow[""{name=4, anchor=center, inner sep=0}, "{(i_?)^{\vee}=i_{\operatorname{co}}^*}"{description}, shift left=5, curve={height=-12pt}, from=1-4, to=1-7]
	\arrow[""{name=5, anchor=center, inner sep=0}, "{(i_!)^{\vee}=i_{\operatorname{co}}^!}"{description}, shift right=4, from=1-4, to=1-7]
	\arrow["{\operatorname{Ps-Id}_{\mathcal{X},!}}"{description}, from=1-4, to=4-4]
	\arrow[""{name=6, anchor=center, inner sep=0}, "{(i^!)^{\vee}=i_{\operatorname{co},*}}"{description}, shift right=3, from=1-7, to=1-4]
	\arrow[""{name=7, anchor=center, inner sep=0}, "{(i^*)^{\vee}=i_{\operatorname{co},?}}"{description}, shift left=5, curve={height=-12pt}, from=1-7, to=1-4]
	\arrow["{\operatorname{Ps-Id}_{\mathcal{U},!}}", from=1-7, to=4-7]
	\arrow[""{name=8, anchor=center, inner sep=0}, "{j_!}"{description}, shift left=5, curve={height=-12pt}, from=4-1, to=4-4]
	\arrow[""{name=9, anchor=center, inner sep=0}, "{j_*}"{description}, shift right=4, from=4-1, to=4-4]
	\arrow[""{name=10, anchor=center, inner sep=0}, "{j^*=j^!}"{description}, shift right=3, from=4-4, to=4-1]
	\arrow[""{name=11, anchor=center, inner sep=0}, "{j^?}"{description}, shift left=5, curve={height=-12pt}, from=4-4, to=4-1]
	\arrow[""{name=12, anchor=center, inner sep=0}, "{i^*}"{description}, shift left=5, curve={height=-12pt}, from=4-4, to=4-7]
	\arrow[""{name=13, anchor=center, inner sep=0}, "{i^!}"{description}, shift right=4, from=4-4, to=4-7]
	\arrow[""{name=14, anchor=center, inner sep=0}, "{i_* = i_!}"{description}, shift right=3, from=4-7, to=4-4]
	\arrow[""{name=15, anchor=center, inner sep=0}, "{i_?}"{description}, shift left=5, curve={height=-12pt}, from=4-7, to=4-4]
	\arrow["\dashv"{anchor=center, rotate=-90}, draw=none, from=0, to=3]
	\arrow["\dashv"{anchor=center, rotate=-90}, draw=none, from=1, to=2]
	\arrow["\dashv"{anchor=center, rotate=-90}, draw=none, from=3, to=1]
	\arrow["\dashv"{anchor=center, rotate=-90}, draw=none, from=4, to=6]
	\arrow["\dashv"{anchor=center, rotate=-90}, draw=none, from=5, to=7]
	\arrow["\dashv"{anchor=center, rotate=-90}, draw=none, from=6, to=5]
	\arrow["\dashv"{anchor=center, rotate=-90}, draw=none, from=8, to=10]
	\arrow["\dashv"{anchor=center, rotate=-90}, draw=none, from=9, to=11]
	\arrow["\dashv"{anchor=center, rotate=-90}, draw=none, from=10, to=9]
	\arrow["\dashv"{anchor=center, rotate=-90}, draw=none, from=12, to=14]
	\arrow["\dashv"{anchor=center, rotate=-90}, draw=none, from=13, to=15]
	\arrow["\dashv"{anchor=center, rotate=-90}, draw=none, from=14, to=13]
\end{tikzcd}
\label{diag:trun-psid}
\end{equation}
where the functors on the bottom line are well-defined, thanks to (co)truncativeness. 
As is indicated in the diagram, the functors in the top line are dual functors to those in the bottom.
Moreover, we have the following properties:
\begin{lma} \label{lma:proper-func-trun}
\cite{drinfeld2015Compact}
The functors $i_?, j_!$ are fully faithful. 
The functors $i^!, j^*$ preserves compactness. 
\end{lma}
\begin{rmk}
One should be cautious here: choosing three out of four functors makes the top or bottom a recollement diagram, but the pseudo-identity functors do not give a morphism between recollement data. 
In fact, we have the following strange compatibility result in \cite{gaitsgory2016Functors}: 
\begin{prop}
Assume $\mathcal{U} \subseteq \mathcal{X}$ is co-truncative, then in diagram \ref{diag:trun-psid}, we have
\begin{equation*}
\begin{aligned}
\operatorname{Ps-Id}_{\mathcal{X},!} \circ j_{\operatorname{co},*} \cong j_! \circ \operatorname{Ps-Id}_{\mathcal{U},!} &\qquad  
\operatorname{Ps-Id}_{\mathcal{U},!} \circ j_{\operatorname{co}}^? \cong j^* \circ \operatorname{Ps-Id}_{\mathcal{X},!} \\
i^* \circ \operatorname{Ps-Id}_{\mathcal{X},!} \cong \operatorname{Ps-Id}_{\mathcal{Z},!} \circ i_{\operatorname{co}}^! &\qquad
\operatorname{Ps-Id}_{\mathcal{X},!} \circ i_{\operatorname{co},?} \cong i_* \circ \operatorname{Ps-Id}_{\mathcal{Z},!}
\end{aligned}
\end{equation*}
\end{prop}
\end{rmk}

\begin{prop} \label{prop:u-z-proper}
If $\mathcal{X}$ is a locally QCA truncatable stack, then $\operatorname{Ps-Id}_{\mathcal{X},!}$ is an equivalence if and only if it preserves compactness.
\end{prop}

\begin{proof}
By \cite[Proposition 7.6.4]{gaitsgory2016Functors}, $\mathcal{X}$ is miraculous if and only if every co-truncative quasi-compact open is miraculous. 
Take $(j:\mathcal{U}_i \subseteq \mathcal{X}) \in \operatorname{Ctrnk}(\mathcal{X})$ with $\mathcal{U}_i$ quasicompact, 
then $\mathcal{U}_i$ is automatically QCA, by Proposition \ref{prop:qca-mira}, it is enough to show $\operatorname{Ps-Id}_{\mathcal{U}_i, !}$ preserves compactness. 
For $\mathbf{F} \in \dmod(U_i)_{\operatorname{co}}^c$, we can consider $\operatorname{Ps-Id}_{U_i,!}(\mathbf{F}) \cong 
j^! \circ j_! \circ \operatorname{Ps-Id}_{U_i,!}(\mathbf{F}) \cong 
j^! \circ \operatorname{Ps-Id}_{\mathcal{X},!} \circ j_{\operatorname{co},*}(\mathbf{F})$. 
Since $\mathcal{X}$ is truncatable, by \cite[Corollary 1.9.4]{drinfeld2015Compact}, 
$j_{\operatorname{co},*}(\mathbf{F}) \in \dmod(\mathcal{X})_{\operatorname{co}}$ is compact, this shows the desired result. 
\end{proof}

\begin{prop} \label{prop:lqca-cot}
Let $\mathcal{X}$ be a locally QCA truncatable stack, suppose there is a co-truncative $\mathcal{U} \subseteq \mathcal{X}$ with closed complementary $i: \mathcal{Z} \hookrightarrow \mathcal{X}$,
then if $\mathcal{U}, \mathcal{Z}$ are miraculous and $i_{\operatorname{co}, ?}$ preserves compact objects, 
$\mathcal{X}$ is miraculous.
\end{prop}
\begin{proof}
We can consider the excision triangle 
$j_! j^* \to \operatorname{Id} \to i_* i^*$, taking the dual functors, we get 
\begin{equation}
	j_{\operatorname{co},*} j_{\operatorname{co}}^? \longrightarrow \operatorname{Id}_{\dmod(\mathcal{X})_{\operatorname{co}}} \longrightarrow i_{\operatorname{co},?} i_{\operatorname{co}}^!
\end{equation}
The compact generators of $\dmod(\mathcal{X})_{\operatorname{co}}$ is given by $\left\{j_{\operatorname{co},*}(\mathbf{c}_a), 
i_{\operatorname{co},?}(\mathbf{d}_b)\right\}$, 
where $\left\{\mathbf{c}_a\right\}$ (resp. $\left\{\mathbf{d}_b\right\}$) are compact generators of $\dmod(\mathcal{U})_{\operatorname{co}}$ (resp. $\dmod(\mathcal{Z})_{\operatorname{co}}$). \\
Now $j$ is co-truncative, thus $j_!$ is defined and continuous, its dual $(j_!)^{\vee} = j_{\operatorname{co}}^?$ is continuous, which implies $j_{\operatorname{co},*}$ admits a continuous right adjoint, thus preserves compactness.  
We consider $\operatorname{Ps-Id}_{\mathcal{X},!}\left(j_{\operatorname{co},*}(\mathbf{c}_a)\right) = 
j_! \left(\operatorname{Ps-Id}_{\mathcal{U},!}(\mathbf{c}_a)\right)$, it is compact since $j_!$ preserves compactness and thus 
$\operatorname{Ps-Id}_{\mathcal{X},!}$ preserves compactness of generators of the form $j_{\operatorname{co},*}\left(\mathbf{c}_a\right)$. \\
Similarly, $\operatorname{Ps-Id}_{\mathcal{X},!}\left(i_{\operatorname{co},?}(\mathbf{d}_b)\right) = i_* \left(\operatorname{Ps-Id}_{\mathcal{Z},!}(\mathbf{d}_b)\right)$, 
by extra assumption that $i_{\operatorname{co},?}$ preserves compactness, we know $\operatorname{Ps-Id}_{\mathcal{X},!}$ preserves compactness for $\left\{i_{\operatorname{co},*}(\mathbf{d}_b)\right\}$.
\end{proof}
Besides, we can show that miraculousity transfer with respect to base change: 
\begin{prop} \label{prop:mira-base-ch}
Let $\mathcal{X}$ be an QCA stack with map $\pi: \mathcal{X} \to S$, where $S$ is of finite type. Suppose $S' \to S$ is qcqs and étale, then $\mathcal{Y}$ is miraculous implies that the base change $\mathcal{Y}':= \mathcal{Y}\times_{S} S'$ is also miraculous.
\end{prop}
\begin{proof}
	Since $\mathcal{Y}$ is supposed to be QCA, we identify $\dmod(\mathcal{Y})_{\operatorname{co}}$ with $\dmod(\mathcal{Y})$, the pseudo-identity functor $\operatorname{Ps-Id}_{\mathcal{Y},!}$ is then given by 
	$\operatorname{Ps-Id}_{\mathcal{Y},!}(\mathbf{F}) = \left(p_{2,\mathcal{Y}}\right)_* \left(p_{1,\mathcal{Y}}^!(\mathbf{F})\overset{!}{\otimes} \Delta_{\mathcal{Y},!}(\mathbb{C}_{\mathcal{Y}})\right)$
	where $p_{i,\mathcal{Y}}$ is the projection of $\mathcal{Y} \times \mathcal{Y}$ to $i$-th factor. The diagonal embedding now factors as $\mathcal{Y} \xrightarrow{\delta_{\mathcal{Y}}} \mathcal{Y} \times_{S} \mathcal{Y} \xrightarrow{\operatorname{fgt}} \mathcal{Y} \times \mathcal{Y}$, 
	write $q_{i, \mathcal{Y}}$ the projection of $\mathcal{Y}_{\times S} \mathcal{Y}$ to $\mathcal{Y}$,
	then we can see $\operatorname{Ps-Id}_{\mathcal{Y},!}$ is equivalent to 
	\begin{equation*}
		\operatorname{Ps-Id}_{\mathcal{Y},!}(\mathbf{F}) = \left(q_{2,\mathcal{Y}}\right)_* \left(q_{1,\mathcal{Y}}^!(\mathbf{F})\overset{!}{\otimes} \delta_{\mathcal{Y},!}(\mathbb{C}_{\mathcal{Y}})\right)
	\end{equation*}
	For the base change, consider the following diagrams:
	\begin{equation*}
\begin{tikzcd}
	{\mathcal{Y}'} & {\mathcal{Y}} \\
	{S'} & S
	\arrow["f", from=1-1, to=1-2]
	\arrow[from=1-1, to=2-1]
	\arrow["\pi", from=1-2, to=2-2]
	\arrow["h"', from=2-1, to=2-2]
\end{tikzcd} \qquad 
\begin{tikzcd}
	{\mathcal{Y}' \times_{S'} \mathcal{Y}'} && {\mathcal{Y} \times_{S} \mathcal{Y}} && {\mathcal{Y}} \\
	{\mathcal{Y}'} && {\mathcal{Y}} && S
	\arrow["{f'}", from=1-1, to=1-3]
	\arrow["{q_{2,\mathcal{Y}'}}"', from=1-1, to=2-1]
	\arrow["{q_{1,\mathcal{Y}}}", from=1-3, to=1-5]
	\arrow["{q_{2,\mathcal{Y}}}", from=1-3, to=2-3]
	\arrow[from=1-5, to=2-5]
	\arrow[""{name=0, anchor=center, inner sep=0}, "f", from=2-1, to=2-3]
	\arrow[""{name=1, anchor=center, inner sep=0}, from=2-3, to=2-5]
	\arrow["\ulcorner"{anchor=center, pos=0.125}, draw=none, from=1-1, to=0]
	\arrow["\ulcorner"{anchor=center, pos=0.125}, draw=none, from=1-3, to=1]
\end{tikzcd}
	\end{equation*}
where in the right diagram, both squares are commutative. We deduce that 
\begin{equation*}
\begin{aligned}
f^! \circ \operatorname{Ps-Id}_{\mathcal{Y},!}(\mathbf{F}) &= 
f^! \circ \left(q_{2,\mathcal{Y}}\right)_* \left(q_{1,\mathcal{Y}}^!(\mathbf{F})\overset{!}{\otimes} \delta_{\mathcal{Y},!}(\mathbb{C}_{\mathcal{Y}})\right) \\
&= \left(q_{2,\mathcal{Y}'}\right)_* (f')^! \left(q_{1,\mathcal{Y}}^!(\mathbf{F})\overset{!}{\otimes} \delta_{\mathcal{Y},!}(\mathbb{C}_{\mathcal{Y}})\right) \\
&= \left(q_{2,\mathcal{Y}'}\right)_* \left(q_{1,\mathcal{Y}'}^! \left(f^! (\mathbf{F})\right)\overset{!}{\otimes} \delta_{\mathcal{Y}',!}(\mathbb{C}_{\mathcal{Y}'})\right) 
= \operatorname{Ps-Id}_{\mathcal{Y}',!} \left((f)^!(\mathbf{F})\right)
\end{aligned}
\end{equation*}
By assumption, $f^!$ preserves compactness, also for $\left\{\mathbf{c}_a\right\}$ compact generators of $\dmod(\mathcal{Y})$, $\left\{f^!(\mathbf{c}_a)\right\}$ are compact generators of $\dmod(\mathcal{Y}')$.
Hence if $\operatorname{Ps-Id}_{\mathcal{Y},!}$ preserves compactness, by above calculation, we deduce $\operatorname{Ps-Id}_{\mathcal{Y}',!}$ also does.
\end{proof}

\begin{cor} \label{cor:mira-cover}
Let $\mathcal{Y}$ be an QCA stack with map $\mathcal{Y} \to S$ where $S$ is of finite type. 
Assume there is a finite open covering $\left\{S_a\right\}$ of $S$ that induces a covering $\mathcal{Y}_a := \mathcal{Y} \times_S S_a$ of $\mathcal{Y}$, 
then if all $\mathcal{Y}_a$ are miraculous, the whole stack $\mathcal{Y}$ is also miraculous. 
\end{cor}

\begin{proof}
Let $\mathbf{F} \in \dmod(\mathcal{Y})$, then $\mathbf{F}$ is compact if and only if $\mathbf{F}|_{\mathcal{Y}_a}$ is compact for any $\mathcal{Y}_a$. 
Take $\mathbf{F}$ to be a compact object, then the proof of Proposition \ref{prop:mira-base-ch} shows that 
$\operatorname{Ps-Id}_{\mathcal{Y},!}(\mathbf{F})|_{\mathcal{Y}_a} \cong \operatorname{Ps-Id}_{\mathcal{Y}_a, !} \left(\mathbf{F}|_{\mathcal{Y}_a}\right)$. 
If all $\mathcal{Y}_a$ are miraculous, then $\operatorname{Ps-Id}_{\mathcal{Y},!}(\mathbf{F})|_{\mathcal{Y}_a}$ is compact for any $\mathcal{Y}_a$, which implies $\operatorname{Ps-Id}_{\mathcal{Y},!}(\mathbf{F})$
is also compact, thus $\operatorname{Ps-Id}_{\mathcal{Y},!}$ preserves compactness and $\mathcal{Y}$ is miraculous.
\end{proof}

\subsubsection{Proof of Theorem \ref{thm:coh-mira} for torsions} 
We turn to the proof of miraculousity for $\bcoh_{\tau d}$. To distinguish, we use $\bcoh_{\tau d}(X)$ for the stack of torsion sheaves with degree $d$ on curve $X$, 
then $\bcoh_{\tau d}(\mathbb{A}^1) \cong \left[\mathfrak{gl}_d/\mathrm{GL}_d\right]$.
There is support map $\bcoh_{\tau d}(X) \to \operatorname{Sym}^d(X)$.
Then for $D = \sum_i n_i x_i \in \operatorname{Sym}^d(X)$ be a fixed divisor of degree $d$, one can find an affine open $U_D \subseteq X$ and a map $U_D \to \mathbb{A}^1$ 
which is étale, such that there is an open neighbourhood $\mathcal{U}_D$ of $D$ in $\operatorname{Sym}^d (U_D)$.
Indeed, we can take $x \in X$ such that $x$ differs from $x_i$, 
then for $n \gg 0$, one can find a function $f \in H^0 \left(X, \mathcal{O}_X(n\cdot x)\right)$ such that $\mathrm{d}f(x_i) \neq 0$,
then outside of finite ramification points of $f$ and $x$, $f$ is étale. 
In fact, to guarantee such $f$ exists, consider the map $H^0 \left(X, \mathcal{O}_X(n\cdot x)\right) \to \bigoplus_i \mathcal{O}_X\big/\mathfrak{m}_{x_i}^2$, 
which is induced by $\mathcal{O}_X (n \cdot x - \sum_i 2 \cdot x_i) \hookrightarrow \mathcal{O}_X (n \cdot x)$. Then by Serre duality, the map is surjective when $n$ large enough. 
For such $f$, we take $U_D:= \left\{y\in X \backslash \left\{x\right\}\longmid \mathrm{d}f(y) \neq 0\right\}$.
and the open neighbourhood of $D$ in $\operatorname{Sym}^d(X)$ to be 
$\mathcal{U}_D := \left\{\sum_i m_i y_i \in \operatorname{Sym}^d(X) \longmid f(y_i) \neq f(y_j), \forall y_i \neq y_j\right\}$. \\
Now by varying $D \in \operatorname{Sym}^d(X)$, we get a finite covering of $\operatorname{Sym}^d(X)$ by $\left\{\mathcal{U}_D\right\}$. 
According to Corollary \ref{cor:mira-cover}, it is enough to show that for any $\mathcal{U}_D$, 
$\bcoh_{\tau d}(X) \times_{\operatorname{Sym}^d(X)} \mathcal{U}_D$ is miraculous. 
\begin{lma}
There is an isomorphism 
\begin{equation*}
\bcoh_{\tau d}(X) \times_{\operatorname{Sym}^d(X)} \mathcal{U}_D \cong \bcoh_{\tau d}(\mathbb{A}^1) \times_{\operatorname{Sym}^d (\mathbb{A}^1)} \mathcal{U}_D
\end{equation*}
\end{lma}
\noindent Then if $\bcoh_{\tau d}(\mathbb{A}^1)$ is miraculous, by Proposition \ref{prop:mira-base-ch}, it follows that $\bcoh_{\tau d}(X)$ is also miraculous. 
The miraculousity of $\bcoh_{\tau d}(\mathbb{A}^1) = \left[\mathfrak{gl}_d /\mathrm{GL}_d\right]$ will be shown in \ref{sect:DL-mira-liealg}.

\subsubsection{Proof of Theorem \ref{thm:coh-mira}(2)}
The miraculousity of $\bcoh_{\alpha}$ can be obtained by gluing $\bbun$ and $\bcoh_{\tau d}$.
For each torsion degree $l$, recall we have
\begin{equation*}
\bcoh_{\alpha}^{\operatorname{tor.deg} \leqslant l-1} \stackrel{\jmath_{\alpha}^{\leqslant l}}{\hooklongrightarrow} \bcoh_{\alpha}^{\operatorname{tor.deg} \leqslant l} 
\stackrel{\iota_{\alpha}^{l}}{\hooklongleftarrow} \bcoh_{\alpha}^{\operatorname{tor.deg} =l} 
\end{equation*}
Then $\dmod \left(\bcoh_{\alpha}^{\operatorname{tor.deg} = l}\right) \cong \dmod \left(\bbun_{\alpha-\tau l} \times \bcoh_{\tau l}\right)$, 
which is known to be miraculous by the fact in previous section that $\bcoh_{\tau d}(X)$ is miraculous. 
We put induction hypothesis that $\bcoh_{\alpha}^{\operatorname{tor.deg}\leqslant l-1}$ is miraculous and want to show $\bcoh_{\alpha}^{\operatorname{tor.deg}=l}$ is also miraculous.
Then by Proposition \ref{prop:lqca-cot}, it remains to show $\left(\iota_{\alpha}^{l}\right)_{\operatorname{co},?} = \left(\iota_{\alpha}^{l, *}\right)^{\vee}$ preserves compactness. 
Let us abbreviate $\iota_{\alpha}^{=l}$ as $\iota$, then it suffices to have a left adjoint $(\iota^*)^{\mathsf{L}}$ of $\iota^*$. 
In fact, as both $(\iota^*)^{\mathsf{L}}$ and $\iota^*$ are continuous, then $\left((\iota^*)^{\mathsf{L}}\right)^{\vee}$ and $\left(\iota^*\right)^{\vee}$ are continuous, 
which implies $\left(\iota^*\right)^{\vee} = \iota_{\operatorname{co},?}$ admits a continuous right adjoint. 
We consider the following diagram
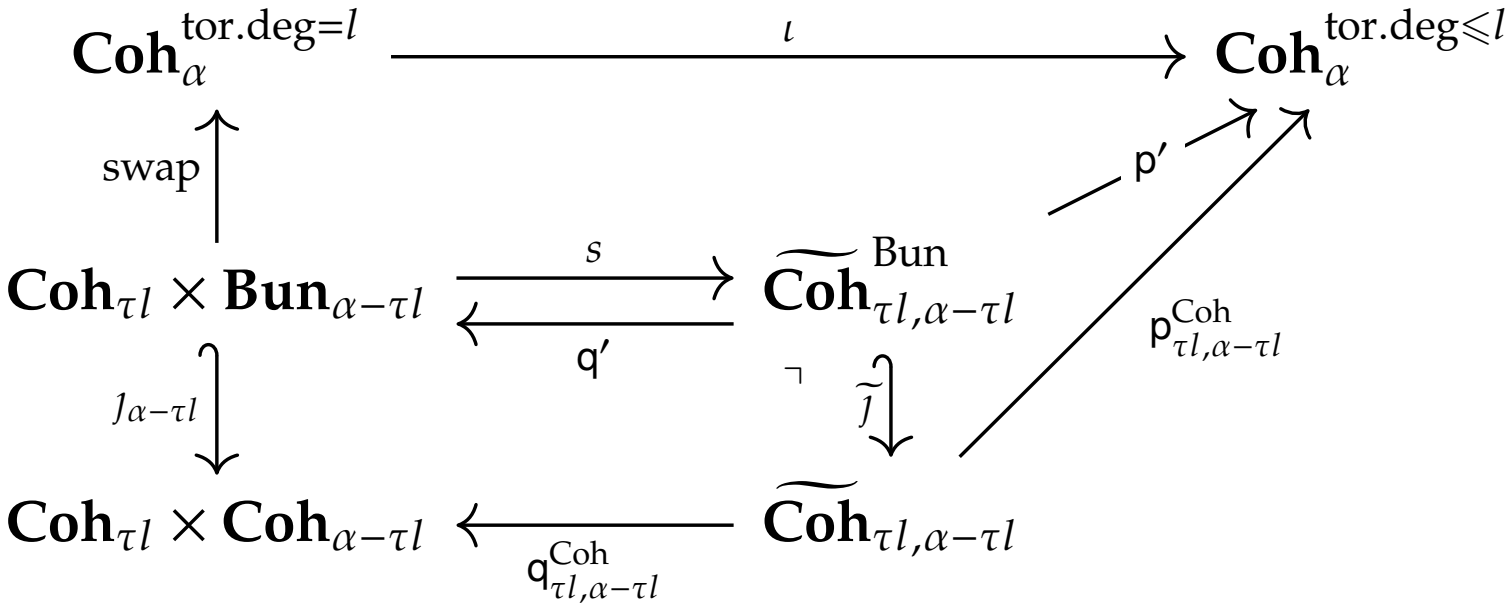
\begin{equation*}
\begin{tikzcd}
	{\bcoh_{\alpha}^{\operatorname{tor.deg}=l}} &&& {\bcoh_{\alpha}^{\operatorname{tor.deg}\leqslant l}} \\
	{\bcoh_{\tau l} \times \bbun_{\alpha -\tau l}} && {\widetilde{\bcoh}^{\bun}_{\tau l, \alpha -\tau l}} \\
	{\bcoh_{\tau l} \times \bcoh_{\alpha -\tau l}} && {\widetilde{\bcoh}_{\tau l, \alpha -\tau l}}
	\arrow["\iota", from=1-1, to=1-4]
	\arrow["{\operatorname{swap}}", from=2-1, to=1-1]
	\arrow["s", shift left, from=2-1, to=2-3]
	\arrow["{\jmath_{\alpha -\tau l}}"', hook', from=2-1, to=3-1]
	\arrow["{\mathsf{p}'}"{description}, from=2-3, to=1-4]
	\arrow["{\mathsf{q}'}", shift left=2, from=2-3, to=2-1]
	\arrow["{\widetilde{\jmath}}"', hook', from=2-3, to=3-3]
	\arrow["{\mathsf{p}^{\coh}_{\tau l, \alpha-\tau l}}"', from=3-3, to=1-4]
	\arrow[""{name=0, anchor=center, inner sep=0}, "{\mathsf{q}^{\coh}_{\tau l, \alpha-\tau l}}", from=3-3, to=3-1]
	\arrow["\ulcorner"{anchor=center, pos=0.125, rotate=-90}, draw=none, from=2-3, to=0]
\end{tikzcd}
\end{equation*}
Note that it differs from diagram \ref{diag:tor-bun-pull} as we change the position of $\bcoh_{\tau l}$.
For any $\left(\mathcal{T}, \mathcal{E}\right) \in \bcoh_{\tau l} \times \bbun_{\alpha - \tau l}$, we can calculate 
\begin{equation*}
\operatorname{Hom} \left(\mathcal{T}, \mathcal{E}\right) = 0;
\quad \operatorname{dim} \left(\operatorname{Ext}^1 \left(\mathcal{T}, \mathcal{E}\right)\right) = \operatorname{rk}(\alpha) \cdot l
\end{equation*}
Thus $\mathsf{q}'$ here is indeed a vector bundle, we write $s$ the zero section of $\mathsf{q}'$, then $s: \left(\mathcal{T}, \mathcal{E}\right) \mapsto \mathcal{T} \oplus \mathcal{E}$.
And let $\mathsf{p}': \left(\mathcal{E} \hookrightarrow \mathcal{F} \to \mathcal{T}\right) \mapsto \mathcal{F}$, then $\mathsf{p}' \cong \mathsf{p}^{\coh}_{\tau l, \alpha-\tau l} \circ \widetilde{\jmath}$ since $\mathcal{F}^{\operatorname{tor}} \hookrightarrow \mathcal{T}$. 
Also we can see $\mathsf{p}'$ is smooth since the obstruction $\operatorname{Ext}^1 \left(\mathcal{E}, \mathcal{T}\right)=0$. We have the upper diagram being commutative, namely $\mathsf{p}' s = \iota \circ \operatorname{swap}$.
By base change, we see that 
$(\iota)^* \cong \left(\left(\operatorname{swap}\right)^*\right)^{-1} \circ (\jmath_{\alpha-\tau l})^! \circ \ct^{\coh}_{\tau l, \alpha-\tau l}$, up to shift, 
then we know that $(\iota)^*$ admits a left adjoint and this shows $\left(\iota_{\alpha}^l\right)_{\operatorname{co},?}$ preserves compactness.

Now we have shown $\bcoh_{\alpha}^{\operatorname{tor.deg}\leqslant l}$ is miraculous for every $l \geqslant 0$.
Each $j_{\alpha}^{l}: \bcoh_{\alpha}^{\operatorname{tor.deg}\leqslant l} \hookrightarrow \bcoh_{\alpha}$ is co-truncative, thus 
\begin{equation*}
	\dmod \left(\bcoh_{\alpha}\right) = \operatorname{lim}_l \dmod \left(\bcoh_{\alpha}^{\operatorname{tor.deg}\leqslant l}\right) \cong 
	\operatorname{colim}_{l} \dmod \left(\bcoh_{\alpha}^{\operatorname{tor.deg}\leqslant l}\right) 
\end{equation*}
where the first limit is respect to $\left(\jmath_{\alpha}^l\right)^!$ and the colimit is with respect to well-defined $\left(\jmath_{\alpha}^l\right)_!$.
Now we have commutative diagram for each $l$: 
\begin{equation*}
\begin{tikzcd}
	{\dmod \left(\bcoh_{\alpha}^{\operatorname{tor.deg} \leqslant l-1} \right)_{\operatorname{co}}} && {\dmod \left(\bcoh_{\alpha}^{\operatorname{tor.deg} \leqslant l} \right)_{\operatorname{co}}} \\
	\\
	{\dmod \left(\bcoh_{\alpha}^{\operatorname{tor.deg} \leqslant l-1} \right)} && {\dmod \left(\bcoh_{\alpha}^{\operatorname{tor.deg} \leqslant l-1} \right)}
	\arrow["{\jmath_{\operatorname{co},*}}", from=1-1, to=1-3]
	\arrow["{\operatorname{Ps-Id}_{!}^{l-1}}"', from=1-1, to=3-1]
	\arrow["{\operatorname{Ps-Id}_{!}^{l}}", from=1-3, to=3-3]
	\arrow["{\jmath_{!}}", from=3-1, to=3-3]
\end{tikzcd}
\end{equation*}
Eventually $\operatorname{Ps-Id}_{\bcoh_{\alpha}, !} \circ \left(\jmath_{\alpha}^l\right)_{\operatorname{co},*} \cong 
\left(\jmath_{\alpha}^l\right)_! \circ \operatorname{Ps-Id}_{\bcoh_{\alpha}^{\operatorname{tor.deg}\leqslant l}, !}$ and 
$\operatorname{Ps-Id}_{\bcoh_{\alpha},!} \cong \operatorname{colim}_l \operatorname{Ps-Id}_{\bcoh_{\alpha}^{\operatorname{tor.deg}\leqslant l},!}$.
This shows that the entire $\bcoh_{\alpha}$ is miraculous.

\subsection{Deligne-Lusztig involution for Lie algebras} \label{sect:DL-mira-liealg}
Let $G$ be a reductive Lie group and $\mathfrak{g}=\operatorname{Lie}(G)$ be its Lie algebra. 
We would like to see that the pseudo-identity functor on $\dmod\left(\left[\mathfrak{g}\big/G\right] \right)$ or $\mathsf{Shv}\left(\left[\mathfrak{g}\big/G\right] \right)$ is (a) an equivalence and, (b) related to Deligne-Lusztig involution. 
Let us use $\mathrm{D}\left(\left[\mathfrak{g}\big/G\right] \right)$ for either two sheaf setups. 

\subsubsection{The wonderful compactification and logarithmic bundles} 
We first assume that $G$ is a connected semisimple adjoint group. 
We consider $\overline{G}$ the De Concini-Procesi wonderful compactification of $G$,
which has a geometric realization: let $\mathfrak{g}_{\Delta}$ denote the image of diagonal embedding $\mathfrak{g} \hookrightarrow \mathfrak{g} \times \mathfrak{g}$, 
then $\overline{G}$ is the closure of $(G \times G)$-orbit of $\mathfrak{g}_{\Delta}$ in $\operatorname{Gr}(\operatorname{dim}(\mathfrak{g}), \mathfrak{g} \times \mathfrak{g})$.
Then $\overline{G}$ contains $G$ as a open subset, also due to the assumption that $G$ is semisimple adjoint, $\overline{G}$ is proper.  \\
We denote by $D_G:= \overline{G}\backslash G$ the divisor in $\overline{G}$, also let 
$T_{D_G}^* \overline{G}$ be the logarithmic cotangent bundle of $\overline{G}$ with respect to the divisor $D_G$ respectively.
From the construction we can see the compactification $\overline{G}$, as well as $D_G$ inherit a $(G \times G)$-action. This also gives rise to $(G \times G)$-action on $T_{D_G}^* \overline{G}$. 
Notice that by construction, the restriction of $T_{D_G}^* \overline{G}$ to $G \subseteq \overline{G}$ has pointwise fiber isomorphic $\mathfrak{g}$. 

Next, we consider the fibers of $T_{D_G}^* \overline{G}$ over $D_G$. As is depicted in \cite{balibanu2023partial}, let $\mathcal{I}_G$ be the set of simple roots of $G$, then the irreducible components of the simple normal crossing divisor $D_G$ can be written as  
\begin{equation*}
	D_G = \overline{G} \backslash G = \bigcup_{\alpha \in \mathcal{I}_G} D_{\alpha}
\end{equation*}
Also the $\left(G \times G\right)$-orbits in $D_G$ are in bijection with proper subsets of $\mathcal{I}_G$, we put the convention that $\mathcal{O}_{\Sigma_G} = G$. 
For $I \subsetneq \mathcal{I}_G$, 
its corresponding orbit $\mathcal{O}_{I}$ satisfies 
\begin{equation*}
\mathcal{O}_I \cong \left(\bigcap_{\alpha \notin I} D_{\alpha}\right) \backslash \left(\bigcup_{\beta \in I} D_{\beta}\right)
\end{equation*}
We denote by $T_{D_G,I}^* \overline{G}$ the restriction of $T_{D_G}^* \overline{G}$ onto $\mathcal{O}_I$. 
We have the following result::
\begin{prop}  \cite[Section 3.3]{balibanu2023partial} \label{prop:strta-log-tg}
The stratification of $D_G$ by $(G \times G)$-orbits gives rise to a stratification of $T_{D_G}^*\overline{G}$ over the divisor $D_G$. 
In particular, for any $z_I \in \mathcal{O}_I$, the $G\times G$ equivariant vector bundle $T_{D_G}^* \overline{G}$ has fiber $\mathfrak{p}_I \times_{\mathfrak{l}_I} \mathfrak{p}_I^-$ over $z_I$, 
where $\mathfrak{l}_I$ is the levi subalgebra of the parabolic $\mathfrak{p}_I = \operatorname{Lie}(P_I)$, determined by $I$.
\end{prop} 
Also, the restriction of $T_{D_G}^* \overline{G}$ to $G$ is given by $T_{D_G}^* \overline{G}|_G \cong \left\{(g,\operatorname{Ad}_g(x), x)\longmid g \in G, x\in \mathfrak{g}\right\}$. 
The diagonal morphism $\left[\mathfrak{g}\big/G\right]  \hooklongrightarrow \left[\mathfrak{g}\big/G\right]  \times \left[\mathfrak{g}\big/G\right] $ factors as the following: 
\begin{equation}
\begin{tikzcd}
	{G\times G \big\backslash \left(T_{D_G}^* \overline{G}|_G \right) \cong \mathfrak{g}\big/G} && {G\times G \big\backslash T_{D_G}^* \overline{G}} \\
	{\mathfrak{g}\big/G \times \mathfrak{g}\big/G} && {G\times G \big\backslash \mathfrak{g} \times \mathfrak{g}}
	\arrow["{\jmath_G}", hook, from=1-1, to=1-3]
	\arrow["\Delta"', from=1-1, to=2-1]
	\arrow["{\overline{\mu}_{G}}", from=1-3, to=2-3]
	\arrow[no head, from=2-3, to=2-1]
	\arrow[shift left, no head, from=2-3, to=2-1]
\end{tikzcd}
\label{diag:diag-lie-alg}
\end{equation}
where $\overline{\mu}_G$ is called the compactified moment map, given by $(g, y, x) \mapsto (y,x)$. It is not hard to verify the diagram \ref{diag:diag-lie-alg} commutes.
In particular, $\overline{\mu}_G$ is proper since $\overline{G}$ is. 
The collection of $T_{D_G,I}^* \overline{G}$ with $I \subsetneq \mathcal{I}_G$ proper subset gives a stratification of the simple normal crossing divisor 
$T_{D_G}^* \overline{G} \backslash T_{D_G}^* \overline{G}|_G$. 
Write $\mathfrak{s}_I = \mathfrak{p}_I \times_{\mathfrak{l}_I} \mathfrak{p}_I^-$, for each $I$, we have  
$G\times G \big\backslash T_{D_G,I}^* \overline{G} \cong \left[P_I \times_{(L_I/Z(L_I))} P_I^- \big\backslash \mathfrak{s}_I \right]$,
where $L_I$ denotes the Levi of $P_I$ and $Z(L_I)$ is its center. \\
We have a map $a_I: \left[P_I \times_{L_I} P_I^- \big\backslash \mathfrak{s}_I\right] \longrightarrow G\times G \big\backslash T_{D_G,I}^* \overline{G}$, 
which is an $Z(L_I)$-torsor.
More concretely, the map is constructed as following: let $\widetilde{D}_{\alpha}$ be the divisor in $T_{D_G}^* \overline{G}$ that corresponds to $D_{\alpha}$. 
We have 
\begin{equation*}
	T_{D_G, I}^* \overline{G} \cong \left(\bigcap_{\alpha \notin I} \widetilde{D}_{\alpha}\right) \backslash \left(\bigcup_{\beta \in I} \widetilde{D}_{\beta}\right) 
\end{equation*}
Then for any $\alpha \notin I$, put $N_{\alpha}:= \mathcal{O}_{T_{D_G}^* \overline{G}} \left(\widetilde{D}_{\alpha}\right)|_{T_{D_G, I}^* \overline{G}}$, it is a line bundle.
Denote $N_{\alpha}^{\times}$ the completion of zero section of $N_{\alpha}$ and set 
\begin{equation*}
N_I^{\times}:= N_{\alpha_1}^{\times} \times_{T_{D_G, I}^* \overline{G}}N_{\alpha_2}^{\times} ... 
\times_{T_{D_G, I}^* \overline{G}}N_{\alpha_s}^{\times}; \quad \mathcal{I}_G \backslash I=\left(\alpha_1,...,\alpha_s\right)
\end{equation*}
namely we require for all direction labelled by those $\alpha_I$, the normal lines are simultaneously nonzero. 
We have $\left[G\times G \big\backslash N_I^{\times}\right] \cong \left[P_I \times_{L_I} P_I^- \big\backslash \mathfrak{s}_I\right]$ and the map $a_I$ is induced by $N_I^{\times} \to T_{D_G,I}^* \overline{G}$.
Indeed, write $L_{\alpha}:= \mathcal{O}_{\overline{G}}(D_{\alpha})|_{\mathcal{O}_I}$, then 
$N_I^{\times} \cong T_{D_G,I}^* \overline{G} \times_{\mathcal{O}_I} \left(L_{\alpha_1}^{\times} \times_{\mathcal{O}_I} ... \times_{\mathcal{O}_I} L_{\alpha_s}^{\times}\right)$, 
and for any $z_I\in \mathcal{O}_I$, we have the product $\prod_{\alpha_i \in \mathcal{I}_G \backslash I} L_{\alpha_i}^{\times}|_{z_I} \cong Z(L_I) \cong \left(\mathbb{G}_m\right)^{\Sigma_G \backslash I}$.

\subsubsection{Deligne-Lusztig duality for Lie algebras} 
We are going to prove the following miraculous duality result for Lie algebras, let $G$ be connected reductive group and $\mathfrak{g}=\operatorname{Lie}(G)$ be its Lie algebra.
\begin{thm} \label{thm:mira-ch}
The stack $\left[\mathfrak{g} \big/G\right]$ is miraculous. 
Moreover, the pseudo-identity functor on $\left[\mathfrak{g} \big/G\right]$ has a filtration, whose associated grading can be viewed as the Deligne-Lusztig functor for Lie algebra $\mathfrak{g}$, namely 
$$\operatorname{gr}\left(\operatorname{Ps-Id}_{\left[\mathfrak{g}/G\right]}\right) \cong \bigoplus_{I \subseteq  \mathcal{I}_G} \eis_{\mathfrak{p}_I^-}^{\mathfrak{g}} \circ \ct_{\mathfrak{g}}^{\mathfrak{p}_I} 
\left[-\operatorname{dim}(Z_{L_I})\right] $$
\end{thm}

\begin{proof}
We first consider the case when $G$ is semisimple and adjoint. 
We have the following diagram: 
\begin{equation*}
\begin{tikzcd}
	{G\times G \big\backslash T_{D_G,I}^* \overline{G}} && {G\times G \big\backslash T_{D_G}^* \overline{G}} && {\left[\mathfrak{g}\big/G \right]} \\
	{\left[P_I \times_{L_I} P_I^- \big\backslash \mathfrak{s}_I\right]} && {\left[ G \times G \big\backslash \mathfrak{g} \times \mathfrak{g}\right]}
	\arrow["{\iota_I}", hook, from=1-1, to=1-3]
	\arrow["{\overline{\mu}_G}", from=1-3, to=2-3]
	\arrow["{\jmath_G}"', hook', from=1-5, to=1-3]
	\arrow["\Delta", from=1-5, to=2-3]
	\arrow["{a_I}", from=2-1, to=1-1]
	\arrow["{\mu_I}", from=2-1, to=2-3]
\end{tikzcd}
\end{equation*}
where $\mu_I$ is the composition $\overline{\mu}_G \circ \iota_I \circ a_I$. 
Consider $(\jmath_G)_! \left(\mathbb{C}_{\left[\mathfrak{g}/G\right]}\right)$, it is filtered by 
$\left(\iota_I\right)_* \left(\iota_I\right)^! (\jmath_G)_! \left(\mathbb{C}_{\left[\mathfrak{g}/G\right]}\right)$. 
Also by contraction principle, we have 
\begin{equation}
\left(\iota_I\right)^! (\jmath_G)_! \left(\mathbb{C}_{\left[\mathfrak{g}/G\right]}\right)
\cong \left(a_I\right)_* \left(\omega_{\left[P_I \times_{L_I} P_I^- \big\backslash \mathfrak{s}_I\right]}\right) \left[-\operatorname{rel.dim}(a_I)\right] 
\label{eq:contract-I}
\end{equation}
In fact, consider $\mathcal{X}_I:= T_{D_G}^* \overline{G} \backslash \left(\bigcup_{\beta\in I} \widetilde{D}_{\beta}\right)$, we have 
$\iota_{I}^{\circ}: T_{D_G,I}^* \overline{G} \hookrightarrow \mathcal{X}_I$ closed embedding with complement $\mathcal{X}_I \backslash \left(\bigcup_{\alpha \notin I} \widetilde{D}_{\alpha}\right)$. 
Write $J= \mathcal{I}_G \backslash I$, then we have another commutative diagram: 
\begin{equation*}
\begin{tikzcd}
	{\left[P_I \times_{L_I} P_I^- \big\backslash \mathfrak{s}_I\right]} && {G\times G \big\backslash T_{D_G,I}^* \overline{G}} && {G\times G \big\backslash \mathcal{X}_I} && {G\times G \big\backslash \left(\mathcal{X}_I - \bigcup_{\alpha \notin I} \widetilde{D}_{\alpha}\right)} \\
	{\operatorname{pt}} && {\mathbf{B}\mathbb{G}_m^J} && {\left[\mathbb{A}^J \big/\mathbb{G}_m^J\right]} && {\left[\mathbb{G}_m^J \big/\mathbb{G}_m^J\right] \cong \operatorname{pt}}
	\arrow["{a_I}", from=1-1, to=1-3]
	\arrow["p"', from=1-1, to=2-1]
	\arrow["{\iota_I^{\circ}}", hook, from=1-3, to=1-5]
	\arrow["{f_I}"', from=1-3, to=2-3]
	\arrow["{\widetilde{f}_I}", from=1-5, to=2-5]
	\arrow["{\jmath_I^{\circ}}"', hook', from=1-7, to=1-5]
	\arrow["{g_I}"', from=1-7, to=2-7]
	\arrow["\sigma", from=2-1, to=2-3]
	\arrow["{\iota_0}", from=2-3, to=2-5]
	\arrow["{\jmath_0}"', from=2-7, to=2-5]
\end{tikzcd}
\end{equation*}
The contraction principle \cite{yomdin2019Deligne} shows $\sigma_! \mathbb{C} \cong (\iota_0)^! (\jmath_0)_! \mathbb{C} \cong \sigma_* \mathbb{C} [-\left|J\right|]$. 
Pullback along $f_I$, we get 
\begin{equation*}
\begin{aligned}
	(a_I)_* p^! \mathbb{C}[-\operatorname{rel.dim}(a_I)] \cong f_I^! \sigma_* \mathbb{C} [-\operatorname{rel.dim}(a_I)] \cong f_I^! (\iota_{0})^! (j_0)_! \mathbb{C} \cong 
	(\iota_I^{\circ})^! (\widetilde{f}_I)^! (\jmath_0)_! \mathbb{C}
\end{aligned}
\end{equation*}
in the above calculation, we use the fact that $\operatorname{rel.dim}(a_I)$ is given by $\operatorname{dim}\left(Z(L_I)\right)= \left|J\right|$.
Restrict to the open locus $T_{D_G}^* \overline{G} \subseteq  \mathcal{X}_I$, we get the desired equivalence \ref{eq:contract-I}. \\
Since $\overline{\mu}_G$ is proper, we have $\Delta_! \left(\mathbb{C}_{\left[\mathfrak{g}\big/G\right]}\right)$
is filtered by $\left(\mu_I\right)_* \left(\omega_{\left[P_I \times_{L_I} P_I^- \big\backslash \mathfrak{s}_I\right]}\right)\left[-\operatorname{rel.dim}(a_I)\right]$. 
To calculate the later, note that 
$\left[P_I \times_{L_I} P_I^- \big\backslash \mathfrak{s}_I\right] \cong 
[\mathfrak{p}_I\big/P_I] \times_{\left[\mathfrak{l}_I\big/L_I\right]} [\mathfrak{p}_I^-\big/P_I^-]$. We consider the following diagram: 
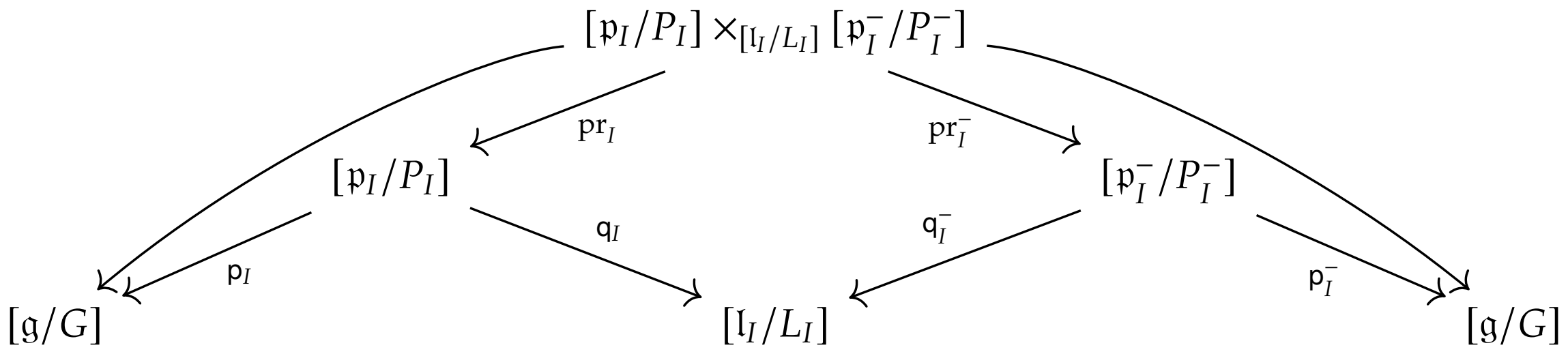
\begin{equation*}
\begin{tikzcd}
	&&& {[\mathfrak{p}_I/P_I] \times_{[\mathfrak{l}_I/L_I]} [\mathfrak{p}_I^-/P_I^-]} &&& \\
	&& {[\mathfrak{p}_I/P_I]} && {[\mathfrak{p}_I^-/P_I^-]} \\
	{[\mathfrak{g}/G]} &&& {[\mathfrak{l}_I/L_I]} &&& {[\mathfrak{g}/G]}
	\arrow["{\operatorname{pr}_{I}}", from=1-4, to=2-3]
	\arrow["{\operatorname{pr}_{I}^-}"', from=1-4, to=2-5]
	\arrow[curve={height=24pt}, from=1-4, to=3-1]
	\arrow[curve={height=-24pt}, from=1-4, to=3-7]
	\arrow["{\mathsf{p}_I}", from=2-3, to=3-1]
	\arrow["{\mathsf{q}_I}", from=2-3, to=3-4]
	\arrow["{\mathsf{q}_I^-}"', from=2-5, to=3-4]
	\arrow["{\mathsf{p}_I^-}"', from=2-5, to=3-7]
\end{tikzcd}
\end{equation*}
The map $\mu_I$ can be written as $\left(p_I \circ \operatorname{pr}_I, p_I^- \circ \operatorname{pr}_I^-\right)$ and thus the kernel 
$\left(\mu_I\right)_* \left(\omega_{\left[P_I \times_{L_I} P_I^- \big\backslash \mathfrak{s}_I\right]}\right)$ is given by 
\begin{equation*}
\begin{aligned}
\left(p_I^- \circ \operatorname{pr}_I^-\right)_* \left(p_I \circ \operatorname{pr}_I\right)^! \cong 
(\mathsf{p}_I^-)_* (\operatorname{pr}_I^-)_* (\operatorname{pr}_I)^! (\mathsf{p}_I)^!
\cong 
(\mathsf{p}_I^-)_* (\mathsf{q}_I^-)^! (\mathsf{q}_I)_* (\mathsf{p}_I)^!
= \eis_{\mathfrak{p}_I^-}^{\mathfrak{g}} \circ \ct_{\mathfrak{g}}^{\mathfrak{p}_I}
\end{aligned}
\end{equation*}
where $(\operatorname{pr}_I^-)_* (\operatorname{pr}_I)^! \cong (\mathsf{q}_I)^! (\mathsf{q}_I)_*$ is by smooth base change. Since we have a cycle of adjunctions:
\begin{equation*}
	\eis_{\mathfrak{p}} \dashv \ct_{\mathfrak{p}} \dashv \eis_{\mathfrak{p}^-} \dashv \ct_{\mathfrak{p}^-} \dashv \eis_{\mathfrak{p}}
\end{equation*}
We can thus deduce that $\operatorname{Ps-Id}_{[\mathfrak{g}/G],!}$ preserves compactness, thus miraculous.\\
Finally, for $G$ connected reductive, we have $\mathfrak{g}=\mathfrak{g}_{\operatorname{ad}} \oplus \mathfrak{z}$, with $\mathfrak{z} = \operatorname{Lie}(Z(G))$. 
Let $\overline{G_{\operatorname{ad}}}$ be the wonderful compactification of the adjoint $G_{\operatorname{ad}}$, then we define 
\begin{equation*}
T_{D_G}^* \overline{G}:= T_{D_{G_{\operatorname{ad}}}}^* \overline{\operatorname{G}_{\operatorname{ad}}} \oplus \left(\mathcal{O}_{\overline{G_{\operatorname{ad}}}} \otimes \Delta_{\mathfrak{z}}\right)
\end{equation*}
Then $\left[G\times G\big\backslash T_{D_G}^* \overline{G}|_{G_{\operatorname{ad}}}\right] \cong \left[\mathfrak{g}/G\right] \times \mathbf{B}Z(G)$. Thus in this case the diagonal factors as 
$$[\mathfrak{g}/G] \to \left[G\times G\big\backslash T_{D_G}^* \overline{G}|_{G_{\operatorname{ad}}}\right] \cong \left[\mathfrak{g}/G\right] \times \mathbf{B}Z(G) 
\hookrightarrow \left[G\times G\big\backslash T_{D_G}^* \overline{G}\right]
\to [\mathfrak{g}/G] \times [\mathfrak{g}/G]$$
where the last map is induced by the inclusion $T_{D_G}^* \overline{G} \hookrightarrow \overline{G_{\operatorname{ad}}} \times \mathfrak{g} \times \mathfrak{g}$.
For $\mathcal{O}_I$ orbit in $\overline{G_{\operatorname{ad}}}\backslash G_{\operatorname{ad}}$, 
the restriction of $T_{D_G}^* \overline{G}$ to $\mathcal{O}_I$ is given by $\left[P_I \times_{(L_I/Z(L_I))} P_I^- \big\backslash \mathfrak{s}_I \right]$, 
where $P_I$ is parabolic of $G$ determined by $I$. 
Then the rest of proof follows from the semisimple, adjoint case as above.
\end{proof}
\subsection{Categorical traces} \label{sect:cat-tr}
\subsubsection{Trace of Frobenius and local terms} 
We have notion of categorical trace for an endo-functor acting on a dualizable category. 
Assume $\mathbf{C}$ is a dualizable object in symmetric monoidal category $\mathbf{O}$, denote $\mathsf{C}^{\vee}$ its dual object in $\mathbf{O}$. 
For $\mathsf{F} \in \operatorname{End}_{\mathbf{O}}\left(\mathsf{C}\right)$, we define $\operatorname{Tr}\left(\mathsf{F}, \mathsf{C}\right) \in \operatorname{End}_{\mathbf{O}} \left(\mathbf{1}_{\mathbf{O}}\right)$, the categorical trace of $\mathsf{F}$ on $\mathsf{C}$
to be the following composition
\begin{equation*}
\mathbf{1}_{\mathbf{O}} \xrightarrow{\mathsf{unit}_{\mathsf{C}}} \mathsf{C} \otimes \mathsf{C}^{\vee} \xrightarrow{\mathsf{F} \otimes \operatorname{id}_{\mathsf{C}}} \mathsf{C} \otimes \mathsf{C}^{\vee} \xrightarrow{\mathsf{counit}_{\mathsf{C}}} \mathbf{1}_{\mathbf{O}}
\end{equation*}
In particular, if we take $\mathbf{O}$ to be $\mathsf{DGCat}_{\operatorname{cont}}$, the result trace is a vector space. 
Assume $\mathcal{X}$ is an Artin stack over $\mathbf{k}=\overline{\mathbb{F}}_q$ but defined over $\mathbb{F}_q$, 
then there is a geometric Frobenius action $\operatorname{Fr}$ on $\mathcal{X}$, which induces a functor $\operatorname{Frob}:= \operatorname{Fr}_* \in \operatorname{End}_{\mathsf{DGCat}} \left(\mathsf{Shv}(\mathcal{X})\right)$. 
We refer $\operatorname{Tr}\left(\operatorname{Frob}, \mathsf{Shv}(\mathcal{X})\right)$ as \textit{categorical trace of Frobenius} on $\mathcal{X}$. 

To compare the categorical trace of Frobenius with functions on $\mathbb{F}_q$-points, \cite{gaitsgory2025Local} studies so-called \textit{local terms}.
Assume $c=(c_l, c_r):C \to \mathcal{X} \times \mathcal{X}$ is a correspondence,
let $\operatorname{Fix}(c)$ be the fiber product 
$\mathcal{X} \times_{\mathcal{X} \times \mathcal{X}} C$, with respect to the diagonal map $\mathcal{X} \xrightarrow{\Delta_{\mathcal{X}}} \mathcal{X} \times \mathcal{X}$ and $c$.
The correspondence $c$ induces a functor $[c]:=(c_l)_* c_r^!: \mathsf{Shv}(\mathcal{X}) \to \mathsf{Shv}(\mathcal{X})$.
Consider the following lax diagram: 
\begin{equation}
\begin{tikzcd}
	{\mathsf{Vect}} && {\mathsf{Shv}(\mathcal{X}) \otimes \mathsf{Shv}(\mathcal{X})} && {\mathsf{Shv}(\mathcal{X}) \otimes \mathsf{Shv}(\mathcal{X})} && {\mathsf{Vect}} \\
	{\mathsf{Vect}} && {\mathsf{Shv}(\mathcal{X} \times \mathcal{X})} && {\mathsf{Shv}(\mathcal{X} \times \mathcal{X})} && {\mathsf{Vect}}
	\arrow["{\mathsf{unit}_{\mathcal{X}}}", from=1-1, to=1-3]
	\arrow["{\operatorname{id}}", from=1-1, to=2-1]
	\arrow["{[c] \otimes \operatorname{id}}", from=1-3, to=1-5]
	\arrow["{\alpha_l}"', Rightarrow, from=1-3, to=2-1]
	\arrow["\boxtimes", from=1-3, to=2-3]
	\arrow["{\mathsf{counit}_{\mathcal{X}}}", from=1-5, to=1-7]
	\arrow["{\alpha_m}"', Rightarrow, from=1-5, to=2-3]
	\arrow["\boxtimes"', from=1-5, to=2-5]
	\arrow["{\alpha_r}"', Rightarrow, from=1-7, to=2-5]
	\arrow["{\operatorname{id}}", from=1-7, to=2-7]
	\arrow["{(\Delta_{\mathcal{X}})_* (\omega_{\mathcal{X}})}"', from=2-1, to=2-3]
	\arrow["{[c \times \operatorname{id}]}"', from=2-3, to=2-5]
	\arrow["{\Gamma \circ \Delta_{\mathcal{X}}^!}"', from=2-5, to=2-7]
\end{tikzcd}
\label{diag:lt-cheat}
\end{equation}
The composition in the bottom line reads 
\begin{equation*}
\Gamma \left(\mathcal{X}, \Delta_{\mathcal{X}} \left[c \times \operatorname{id}\right] \left((\Delta_{\mathcal{X}})_* \left( \omega_{\mathcal{X}}\right)\right)\right) 
\cong \Gamma \left(\operatorname{Fix}(c), \omega_{\operatorname{Fix}(c)}\right)
\end{equation*}
Notice that $\boxtimes: \mathsf{Shv}(\mathcal{X}) \otimes\mathsf{Shv}(\mathcal{X}) \to \mathsf{Shv}(\mathcal{X} \times \mathcal{X})$ is not an isomorphism, 
it admits a right adjoint $\boxtimes^R$.
The unit map $\mathsf{unit}_{\mathcal{X}}$ is then given by $\boxtimes^R \left((\Delta_{\mathcal{X}})_* (\omega_{\mathcal{X}})\right)$
and the $2$-morphism $\alpha_l$ is induced by the counit $\boxtimes \circ \boxtimes^R \to \operatorname{id}$ of the adjunction $\boxtimes \dashv \boxtimes^R$.
The counit map $\mathsf{counit}_{\mathcal{X}}: \mathsf{Shv}(\mathcal{X}) \otimes\mathsf{Shv}(\mathcal{X}) \to \mathsf{Vect}$ is given by $\mathbf{F} \otimes \mathbf{G} \mapsto \Gamma \left(\mathcal{X}, \mathbf{F} \overset{!}{\otimes} \mathbf{G}\right)$.
The lax commutative diagram \ref{diag:lt-cheat} gives the so-called \textit{local term map}:
\begin{equation*}
\operatorname{LT}_{[c]}: \operatorname{Tr} \left([c], \mathsf{Shv}(\mathcal{X})\right) \to 
\Gamma \left(\operatorname{Fix}(c), \omega_{\operatorname{Fix}(c)}\right)
\end{equation*}
More specifically, take $c$ to be the correspondence $(\operatorname{Frob},\operatorname{id}): \mathcal{X} \to \mathcal{X} \times \mathcal{X}$ 
and $\operatorname{Fix}(c)\cong \mathcal{X}(\mathbb{F}_q)$. 
We can get a map $\operatorname{LT}_{\mathcal{X}}: \operatorname{Tr}\left(\operatorname{Frob}, \mathsf{Shv}(\mathcal{X})\right) \longrightarrow 
\Gamma \left(\mathcal{X}(\mathbb{F}_q), \omega_{\mathcal{X}(\mathbb{F}_q)}\right) \cong \operatorname{Funct}\left(\mathcal{X}(\mathbb{F}_q), \overline{\mathbb{Q}_{\ell}}\right)$.
\begin{rmk}
Let $\mathsf{Shv}(\mathcal{X})^{\operatorname{ren}}:= \mathsf{Ind}\left(\mathsf{Shv}_{\operatorname{constr}}(\mathcal{X})\right)$ be the category of renormalized constructible sheaves on $\mathcal{X}$. 
The honest local term map $\operatorname{LT}^{\operatorname{true}}_{[c]}$ is obtained by replacing $\mathsf{Shv}(\mathcal{X})$ in \ref{diag:lt-cheat} with $\mathsf{Shv}(\mathcal{X})^{\operatorname{ren}}$.
We do not distinct those two maps, as in the Frobenius case, \cite{gaitsgory2025Local} shows they are equivalent. 
\end{rmk}

\begin{prop}\label{prop:lt-strata}
Denote by $\operatorname{LT}_{\mathcal{X}}$ local term map for Frobenius trace on $\mathcal{X}$, it satisfies the following properties: \\
(i) $\operatorname{LT}_{\mathcal{X}}$ commutes with $!$-pushforward with respect to proper maps, 
commutes with $*$-pullback with respect to smooth maps and closed embeddings. 
(ii) Assume $i:\mathcal{Z} \subseteq \mathcal{X}$ is a closed substack, with open complement $j:U \subseteq \mathcal{X}$, then $i_!$ and $j_!$ induces an isomorphism: 
\begin{equation*}
\operatorname{Tr}\left(i_!,\operatorname{Frob}\right) \oplus \operatorname{Tr} \left(j_!, \operatorname{Frob}\right): 
\operatorname{Tr}\left(\operatorname{Frob}, \mathsf{Shv}(\mathcal{Z})\right) \oplus \operatorname{Tr} \left(\operatorname{Frob}, \mathsf{Shv}(\mathcal{U})\right) \longrightarrow 
\operatorname{Tr}\left(\operatorname{Frob}, \mathsf{Shv}(\mathcal{X})\right)
\end{equation*}
\end{prop}

\subsubsection{Trace of character sheaves}
It is a highly non-trivial theorem proved in \cite{arinkin2022Automorphica} that
if we take the dualizable category to be $\mathsf{Shv}_{\mathsf{Nilp}} \left(\bbun_G\right)$ 
and $\mathsf{F}$ to be $\operatorname{Frob}$, the endomorphism induced by geometric Frobenius map acting on $\bbun_G$, we have 
\begin{thm}
The following composition is an isomorphism, which realizes automorphic forms as categorical trace of Frobenius:
\begin{equation*}
\operatorname{Tr} \left(\operatorname{Frob}, \mathsf{Shv}_{\mathsf{Nilp}} \left(\bbun_G\right)\right) \longrightarrow 
\operatorname{Tr} \left(\operatorname{Frob}, \mathsf{Shv} \left(\bbun_G\right)\right) \xrightarrow{\operatorname{LT}_{\bbun_G}} 
\operatorname{Funct}_c \left(\bbun_G (\mathbb{F}_q), \overline{\mathbb{Q}_{\ell}}\right)
\end{equation*}
\end{thm}

\begin{rmk}
We wonder if replace $\bbun_G$ by $\bcoh_{\alpha}$, the similar result of trace of Frobenius would also hold. 
Unfortunately, it is false even we take the simplest case $X=\mathbb{P}^1$ and $\bcoh_{\tau 1} \cong \mathbb{P}^1 \times \mathbf{B} \mathbb{G}_m$.
Then $\mathsf{Shv}_{\mathsf{Nilp}} \left(\bcoh_{\tau 1}\right) \cong \mathsf{Shv} \left(\mathbb{P}^1\right)$ 
and the dimension $\operatorname{dim} \operatorname{Tr} \left(\operatorname{Frob}, \mathsf{Shv} \left(\bcoh_{\tau 1}\right)\right)=2$ is not the correct one we want. 
But there are possible cases that categorical trace of Frobenius provides the correct space of functions.
\end{rmk}
Recall that $\bcoh_{\tau d}(\mathbb{A}^1) \cong \left[\mathfrak{gl}_d\big/\mathrm{GL}_d\right]$, we can generalize to other groups and curves.
\begin{define}
	Let $G$ be a reductive group and $X$ be either $\mathbb{A}^1, \mathbb{G}_m$ or an elliptic curve $E$, define the prestack $\bcoh_{0,X}^G$ of \textit{G-torsion sheaves} on $X$ to be the functor
\begin{equation*}
	S\in \mathsf{Sch}_{\mathbf{k}} \mapsto \bcoh_{0,X}^G(S) = \left<
	\begin{array}{ll}
\text{symmetric monoidal }t\text{-exact functors } \operatorname{Rep}(G) \to \mathsf{Tor}_{/S} \left(X \times S\right) \\
\mathsf{Tor}_{0/S} \left(X \times S\right) 
\text{ is the groupoid of } S\text{-flat coherent sheaves that finite over } S
	\end{array}
	\right>
\end{equation*}
\end{define}
By Tannakian formalism, we can deduce
\begin{prop} \label{prop:coh-g-case}
	(i) Take $X=\mathbb{A}^1$, then $\bcoh_{0, \mathbb{A}^1}^G \cong \left[\mathfrak{g}\big/G\right]$. \\
	(ii) Take $X = \mathbb{G}_m$, then $\bcoh_{0, \mathbb{G}_m}^G \cong \left[G \stackrel{\operatorname{ad}}{/} G\right]$. \\
	(iii) Take $X=E$ to be an elliptic curve, then 
	$\bcoh_{0,E}^G \cong \bbun_G^{\mathsf{ss},\circ}\left(\check{E}\right)$ is the moduli stack of degree $0$ semistable $G$-bundles of the dual elliptic curve $\check{E}=\operatorname{Pic}^0(E) \cong E$. 
\end{prop}
\begin{proof}
For the case (i), working Zariski locally over $S$, we can assume $S = \operatorname{Spec}R$.
Write $\operatorname{pr}: S \times \mathbb{A}^1 \to S$ the projection, then an object $\mathcal{F}$ in $\mathsf{Tor}_{/S} \left(\mathbb{A}^1 \times S\right)$ is a finitely generated $R[t]$-module $\mathcal{F}$ such that 
$\mathcal{E}:=\operatorname{pr}_*(\mathcal{F})$ is a finite locally free $R$-module 
and carries an endomorphism $\mathcal{E} \xrightarrow{\cdot t} \mathcal{E}$.
Conversely, given $(\mathcal{E}, T)$ with $\mathcal{E} \in \mathsf{Bun}(S)$ and $T$ an endomorphism of $\mathcal{E}$ recovers $\mathcal{F} \in \mathsf{Tor}_{/S} \left(\mathbb{A}^1 \times S\right)$.
Thus
\begin{equation*}
\mathsf{Tor}_{/S} \left(\mathbb{A}^1 \times S\right) \cong \left\{(\mathcal{E},T) \longmid \mathcal{E} \in \mathsf{Bun}(S), T \in \operatorname{End}_{\mathcal{O}_S}(\mathcal{E})\right\}
\end{equation*}
the monoidal structure on $\mathsf{Tor}_{/S} \left(\mathbb{A}^1 \times S\right)$ is given by 
$\left(\mathcal{E}_1, T_1\right) \otimes \left(\mathcal{E}_2, T_2\right) = \left(\mathcal{E}_1 \otimes \mathcal{E}_2, T_1 \otimes 1 + 1 \otimes T_2\right)$.
It is not hard to check that by Tannakian, a monoidal functor $\operatorname{Rep}(G) \to \mathsf{Tor}_{/S} \left(\mathbb{A}^1 \times S\right)$ is represented by 
$\left(\mathcal{P}, \xi\right)$, where $\mathcal{P}$ is a $G$-torsor over $S$ and $\xi \in \Gamma \left(S, \mathcal{P} \overset{G}{\times} \mathfrak{g}\right)$.
We deduce $\bcoh_{0, \mathbb{A}^1}^G (S)\cong \left[\mathfrak{g}\big/G\right](S)$ as groupoids. 
For (ii), the only difference is 
$\mathsf{Tor}_{/S} \left(\mathbb{G}_m \times S\right) = \left\{\left(\mathcal{E}, T\right) 
\longmid \mathcal{E} \in \mathsf{Bun}(S), T \in \operatorname{Aut}_{\mathcal{O}_S}(\mathcal{E})\right\}$, 
which yields $\bcoh_{0, \mathbb{G}_m}^G \cong \left[G\stackrel{\operatorname{ad}}{/}G\right]$. 
For the case (iii), by Fourier-Mukai we have 
$\mathsf{Tor}(E) \cong \mathsf{Bun}^{\mathsf{ss},\circ}(\check{E})$, 
and thus a functor $\operatorname{Rep}(G) \to \mathsf{Tor}_{/S}\left(S \times E\right)$ is the same as 
$\operatorname{Rep}(G) \to \mathsf{Bun}^{\mathsf{ss},0}_{/S}(\check{E}\times S)$, where 
$\mathsf{Bun}^{\mathsf{ss},0}_{/S}(\check{E}\times S)$ is the category of $S$-family of vector bundles on $\check{E}$ that fiberwise semistable of degree $0$.
\end{proof}

\begin{rmk}
In fact, the case (i) and (ii) can also be obtained by taking $X$ to be a cuspidal (resp. nodal) elliptic curve, see for example \cite{fratilaJordanChevalleyDecomposition2022}.
\end{rmk}

\subsubsection{Character sheaves} \label{sect:char-shv} The best hope for the trace conjecture
\begin{equation*}
\operatorname{Tr} \left(\operatorname{Frob}, \mathsf{Shv}_{\mathsf{Nilp}} \left(\bcoh_{\alpha} \left(X\right)\right)\right) \cong 
\operatorname{Funct}_c \left(\bcoh_{\alpha} \left(X\right)(\mathbb{F}_q), \overline{\mathbb{Q}_{\ell}}\right)
\end{equation*}
to be true would be cases listed in Proposition \ref{prop:coh-g-case}.
In all three cases, the categories $\mathsf{Shv}_{\mathsf{Nilp}}\left(\bcoh_{0,X}^G\right)$ are known to be closely related to \textit{character sheaves}, introduced by Lusztig. 
For any commutative monoid $\mathcal{G}$, we define $\mathsf{Shv}(\mathcal{G})^{\operatorname{mon}}$ to be the full subcategory of $\mathsf{Shv}(\mathcal{G})$ with objects $\mathcal{F}$ satisfying: 
$\mu_{G}^!(\mathcal{F}) \cong \mathcal{F} \boxtimes \mathcal{F}; \mathbf{unit}^!(\mathcal{F})\cong \mathbf{k}$, 
where $\mu_G$ is the multiplication on $\mathcal{G}$. 
The subcategory $\mathsf{Shv}(\mathcal{G})^{\operatorname{mon}} \subseteq \mathsf{Shv}(\mathcal{G})$ is referred as monodromic sheaves on $\mathcal{G}$.\\
We can consider vector space $V$ with additive monoidal structure $\operatorname{add}_V$, let $U \subseteq V$ be a subspace. 
For $\chi \in U^{\vee}$, we define the category $\mathsf{Shv}(V)^{\operatorname{mon}, \chi}$ of $\chi$-monodromic sheaves on $V$ along $U$
to be the full subcategory of $\mathsf{Shv}(V)$ containing $\mathcal{F}$ such that upto shift $(\operatorname{add}_{V})^! (\mathcal{F}) \cong \mathcal{L}_{\chi} \boxtimes \mathcal{F}$,
where $\mathcal{L}_{\chi}$ is the image of $\chi^* (\mathbf{k})$ under Fourier transform $\operatorname{FT}: \mathsf{Shv}\left(U^{\vee}\right) \longrightarrow \mathsf{Shv} \left(U\right)$.\\
Take $\mathfrak{g}$ a connected Lie algebra with Cartan subalgebra $\mathfrak{h}$, 
we define $\mathsf{Shv}\left(\mathfrak{g}\big/G\right)^{\operatorname{ch}} \subseteq 
\mathsf{Shv}\left(\mathfrak{g}\big/G\right)$, the category of character sheaves of Lie algebra $\mathfrak{g}$ in the following way: \\
We denote by $\mathcal{B}$ the flag variety and 
$\left(\mathfrak{g}\big/\mathfrak{n}\right)^{\circ} := \left\{(\mathfrak{b}, x)\longmid x \in \mathfrak{g}\big/[\mathfrak{b},\mathfrak{b}]\right\}$ 
the vector bundle over $\mathcal{B}$ such that the fiber at each point $\mathfrak{b} \in \mathcal{B}$ is $\mathfrak{g}\big/\left[\mathfrak{b},\mathfrak{b}\right] $.
We can similarly define vector bundles $\mathfrak{n}^{\circ}, \mathfrak{b}^{\circ}, \mathfrak{g}^{\circ}$ over $\mathcal{B}$. 
We have the following diagram 
$$\mathfrak{g} \longleftarrow \mathcal{B} \times \mathfrak{g} \longrightarrow \left(\mathfrak{g}\big/\mathfrak{n}\right)^{\circ}$$
both arrows are $G$-equivariant, we can quotient $G$ everywhere in the diagram. 
Pull-pushing along the diagram induces a functor 
\begin{equation*}
\mathsf{H}:\mathsf{Shv}\left(\left(\mathfrak{g}\big/\mathfrak{n}\right)^{\circ}\big/G\right) \longrightarrow 
\mathsf{Shv} \left(\mathfrak{g}\big/G\right)
\end{equation*}
Note that $(\mathfrak{g}\big/\mathfrak{n})^{\circ} \cong \mathfrak{b}^{\circ} \cong G \overset{B}{\times} \mathfrak{b}$ is the Grothendieck-Springer resolution of $\mathfrak{g}$,
we have
\begin{equation}
\mathsf{Shv}\left(\left(\mathfrak{g}\big/\mathfrak{n}\right)^{\circ}\big/G\right) \cong 
\mathsf{Shv}\left(\mathfrak{b}^{\circ}\big/G\right) \cong 
\mathsf{Shv}\left(\mathfrak{b}\big/B\right) \cong
\mathsf{Shv}\left(\left(\mathfrak{g}/\mathfrak{n}\right)\big/B\right)
\label{eq:ft-springer}
\end{equation}
where the first and the third equivalences are induced by Fourier transforms: 
\begin{equation*}
\mathsf{Shv}\left(\mathfrak{b}^{\circ}\right) \xrightarrow{\cong} \mathsf{Shv}\left(\left(\mathfrak{g}\big/\mathfrak{n}\right)^{\circ} \right) \quad 
\mathsf{Shv}\left(\mathfrak{b}\right) \xrightarrow{\cong} \mathsf{Shv}\left(\mathfrak{g}\big/\mathfrak{n}\right)
\end{equation*} 
For $\chi \in \mathbf{h}^*$, denote 
$\mathsf{Shv}\left(\left(\mathfrak{g}/\mathfrak{n}\right)\big/B\right)^{\operatorname{mon},\chi}$ the category of $B$-equivariant objects in 
$\mathsf{Shv}\left(\left(\mathfrak{g}/\mathfrak{n}\right)\right)^{\operatorname{mon},\chi}$, the category of $\chi$-monodromic sheaves on $\mathfrak{g}\big/\mathfrak{n}$ along $\mathfrak{h} \subseteq \mathfrak{g}\big/\mathfrak{n}$.
Put
$$\mathsf{Shv}\left(\left(\mathfrak{g}/\mathfrak{n}\right)\big/B\right)^{\operatorname{mon}}:= 
\bigoplus_{\chi \in \mathfrak{h}^{*}} \mathsf{Shv}\left(\left(\mathfrak{g}/\mathfrak{n}\right)\big/B\right)^{\operatorname{mon},\chi}
\subseteq \bigoplus_{\chi \in \mathfrak{h}^{*}}\mathsf{Shv}\left(\mathfrak{g}/\mathfrak{n}\right)^{\operatorname{mon},\chi}$$
And we write $\mathsf{Shv}\left(\left(\mathfrak{g}\big/\mathfrak{n}\right)^{\circ}\big/G\right)^{\operatorname{mon}} \subseteq \mathsf{Shv}\left(\left(\mathfrak{g}/\mathfrak{n}\right)^{\circ}\big/G\right)$ the image of 
$\mathsf{Shv}\left(\left(\mathfrak{g}/\mathfrak{n}\right)\big/B\right)^{\operatorname{mon}} \subseteq 
\mathsf{Shv}\left(\mathfrak{g}/\mathfrak{n}\right)^{\operatorname{mon}}$ under the above equivalence \ref{eq:ft-springer}. 
\begin{define}
Define the category of character sheaves of Lie algebra $\mathfrak{g}$ to be:
$$
\mathsf{Shv} \left(\mathfrak{g}/G\right)^{\operatorname{ch}}:= \mathsf{H}\left(\mathsf{Shv}\left(\left(\mathfrak{g}/\mathfrak{n}\right)\big/B\right)^{\operatorname{mon}}\right)$$
The irreducible objects in $\mathsf{Shv}\left(\mathfrak{g}\big/G\right)^{\operatorname{ch}}$ are called irreducible character sheaves.
\end{define}
Let $\psi:\mathbb{F}_q \to \overline{\mathbb{Q}_{\ell}}$ be a nontrivial character and $\mathcal{L}_{\psi}$ be the Artin-Schreier sheaf associated with $\psi$. 
Put $\mathcal{Z}:= \left[\mathfrak{g} \times \mathfrak{g}^*\big/G\right]$ with natrual projections 
$p_1: \mathcal{Z} \to \mathfrak{g}^* \big/G;
p_2: \mathcal{Z} \to \mathfrak{g} \big/G$ and evaluation map $a:\mathcal{Z} \to \mathbb{A}^1$. 
The Fourier transform $\operatorname{FT}_{\psi}: \mathsf{Shv}\left(\mathfrak{g}^*\big/G\right) \to \mathsf{Shv}\left(\mathfrak{g}\big/G\right)$ is given by 
$$\mathbf{F} \mapsto (p_2)_! \left(p_1^* \left(\mathbf{F}\right) \otimes a^*(\mathcal{L}_{\psi})\right)\left[\operatorname{dim}(\mathfrak{g})\right].$$
We abbreviate $\operatorname{FT}_{\psi}$ as $\operatorname{FT}$ if no ambiguity on $\psi$.
On the side of dual Lie algebra $\mathfrak{g}^*$, we say an irreducible object in $\mathsf{Shv}\left(\mathfrak{g}^*\big/G\right)$ is an \textit{orbital sheaf} if its support is the closure of single $G$-coadjoint orbit. 
Then Lusztig proved the following:

\begin{thm}[Lusztig]
The irreducible character sheaves of $\mathfrak{g}$ are in bijection with Fourier transform of orbital sheaves on $\mathfrak{g}^*$. 
\end{thm}

We denote by $\mathsf{OShv}\left(\mathfrak{g}^*\right)$ the category that generated by orbital sheaves on $\mathfrak{g}^*$. The above Theorem gives an equivalence 
$\mathsf{Shv}^{\operatorname{ch}}\left(\mathfrak{g}\big/G\right) \cong \operatorname{FT} \left(\mathsf{OShv}\left(\mathfrak{g}^*\right)\right)$. 
For a $G$-orbit $C$ in $\mathfrak{g}^*$, the $L$-packet of character sheaves(Here $L$ refers to Lusztig) corresponding to $C$ is defined to be character sheaves which are Fourier transform of orbital sheaves supported on $\overline{C}$. 
In particular, we write $\mathsf{Shv}^{\operatorname{ch}, \operatorname{nilp}} \left(\mathfrak{g} \big/ G\right)$ the collection of nilpotent $L$-packets, i.e. Fourier transform of orbital sheaves supported in $\mathcal{N}^* \subseteq \mathfrak{g}^*$, where $\mathcal{N}^*$ denotes the nilpotent cone. 

\begin{define}
For any parabolic subgroup $P \subseteq G$ with Levi $L$, we define 
$$\mathsf{Ind}_{\mathfrak{p}}^{\mathfrak{g}}:= (\mathsf{p}_{\mathfrak{p}})_! (\mathsf{q}_{\mathfrak{p}})^*: 
\mathsf{Shv}\left(\mathfrak{l}\big/L\right) \longrightarrow \mathsf{Shv}\left(\mathfrak{g}\big/G\right)$$
to be the induction functor,
where the maps $\mathsf{q}_{\mathfrak{p}}$ and $\mathsf{p}_{\mathfrak{p}}$ come from 
$\mathfrak{l}\big/L \stackrel{\mathsf{q}_{\mathfrak{p}}}{\longleftarrow} \mathfrak{p}\big/P \stackrel{\mathsf{p}_{\mathfrak{p}}}{\longrightarrow} \mathfrak{g}\big/G$. 
The functor $\mathsf{Ind}_{\mathfrak{p}}^{\mathfrak{g}}$ admits a right adjoint $\mathsf{Res}_{\mathfrak{g}}^{\mathfrak{p}} = (\mathsf{q}_{\mathfrak{p}})_* (\mathsf{p}_{\mathfrak{p}})^!$. \\
A sheaf $\mathbf{F}$ in $\mathsf{Shv}\left(\mathfrak{g} \big/G\right)$ is called \textit{cuspidal} if for any proper parabolic subgroup $P$, $\mathsf{Res}_{\mathfrak{g}}^{\mathfrak{q}}(\mathbf{F})=0$ 
and that $\mathbf{F} = \mathbf{F}_c \boxtimes \mathbf{F}'$, where 
$\mathbf{F}_c$ is a character sheaf on $Z_G(\mathfrak{g})$ and $\mathbf{F}' \in \mathsf{Shv}([\mathfrak{g}, \mathfrak{g}])$.
\end{define}
\begin{rmk}
In the above definition, the notion of cuspidality is stronger than the usual one. 
In fact, a sheaf $\mathbf{F}$ in $\mathsf{Shv}\left(\mathfrak{g}\big/G\right)$ is cuspidal if and only if $F$ and $\operatorname{FT}(\mathbf{F})$ support in the nilpotent cone. 
\end{rmk}

\begin{define}
A \textit{cuspidal data} of $\mathfrak{g}^*$ is a triple 
$(L, \mathbb{O}, \mathcal{L})$, 
where $L \subseteq G$ is a Levi subgroup of $G$, $\mathfrak{l}^*$ is the dual Lie algebra of $L$ in $\mathfrak{g}^*$,
$\mathbb{O}$ is a nilpotent orbit in $\mathfrak{l}^*$ and $\mathcal{L}$ is a cuspidal $L$-equivariant local system over $\mathbb{O}$. \\
An \textit{extended cuspidal data} of $\mathfrak{g}^*$ is a tuple $\left(\lambda, L, \mathbb{O},\mathcal{L}\right)$,
where $\lambda \in (\mathfrak{g}^*)^{\operatorname{ss}}$ is a semisimple element of $\mathfrak{g}^*$ with centralizer $Z_{G}(\lambda)$ and 
the rest $(L, \mathbb{O}, \mathcal{L})$ is cuspidal data of $\operatorname{Lie}\left(Z_G(\lambda)\right)^*$. 
\end{define}

We use the notation $\operatorname{CD}(\mathfrak{g}^*)$ and $\operatorname{ECD}(\mathfrak{g}^*)$ as in for the collection of cuspidal data and extended cuspidal data respectively. 
Given a cuspidal datum $\eta = (L, \mathbb{O}, \mathcal{L})$ of $\mathfrak{g}^*$, write $i: \mathbb{O} \hookrightarrow \mathfrak{l}^*$ the locally closed inclusion, 
we denote by $\mathsf{OShv}_{\eta}(\mathfrak{g}^*)$ the category additively generated by 
$\mathsf{Ind}_{\mathfrak{p}}^{\mathfrak{g}}\left(i_! (\mathcal{L})\right)$. \\
Also, for an extended cuspidal datum $\gamma = \left(\lambda, L, \mathbb{O},\mathcal{L}\right)$, we can extract 
$(L, \mathbb{O}, \mathcal{L}) \in \operatorname{CD}\left(Z_{\mathfrak{g}}(\lambda)^*\right)$,
let us denote by $M=Z_G(\lambda), \mathfrak{m}=  Z_{\mathfrak{g}}(\lambda)$,
consider the following map
\begin{equation*}
i_{\lambda}: \mathcal{N}_{\mathfrak{m}}^*\big/M \longrightarrow \lambda+ \mathcal{N}_{\mathfrak{m}}^* \big/M \hookrightarrow \mathfrak{g}^* \big/G
\end{equation*}
Since $\mathsf{OShv}_{(L, \mathbb{O},\mathcal{L})}(\mathfrak{m}^*) \subseteq \mathsf{Shv}\left(\mathcal{N}_{\mathfrak{g}}^* \big/M\right)$,
we let $\mathsf{OShv}_{\gamma}(\mathfrak{g}^*)$ denote the image of $\mathsf{OShv}_{(L,\mathbb{O}, \mathcal{L})}(\mathfrak{m}^*)$ under $(i_{\lambda})_!$.
We have the following result
\begin{thm}\label{thm:cs-decom}
For $q$ good enough, then we have the following orthogonal decomposition: 
\begin{equation*}
\begin{aligned}
\mathsf{Shv} \left(\mathcal{N}_{\mathfrak{g}}^* \big/G\right)
&\cong \bigoplus_{\eta \in \operatorname{CD}(\mathfrak{g})\big/G} \operatorname{FT} \left(\mathsf{OShv}_{\eta}(\mathfrak{g}^*)\right) \\
\mathsf{Shv}^{\operatorname{ch}} \left(\mathfrak{g}\big/G\right)
&= \bigoplus_{\gamma \in \operatorname{ECD}(\mathfrak{g})\big/G} \operatorname{FT} \left(\mathsf{OShv}_{\gamma}(\mathfrak{g}^*)\right)
\end{aligned}
\end{equation*}
\end{thm}
\subsubsection{Trace of character sheaves}
We assume that $G_0$ is a connected reductive group over $\mathbb{F}_q$ and $G = G_0 \times_{\mathbb{F}_q} \mathbf{k}$.
As a conclusion of the above block decomposition, we deduce the following:
\begin{thm}
Let $\mathfrak{g}$ be reductive Lie algebra of $G$.
For good $q$, the local term map induces an isomorphism:
\begin{equation*}
\operatorname{Tr}\left(\operatorname{Frob}, \mathsf{Shv}^{\operatorname{ch}}\left(\mathfrak{g}\big/G\right)\right) 
\stackrel{\cong}{\longrightarrow} \operatorname{Funct}\left(\left[\mathfrak{g}_0\big/G_0\right](\mathbb{F}_q), \overline{\mathbb{Q}_{\ell}}\right)
\end{equation*}
\end{thm}

\begin{proof}
For $\lambda \in (\mathfrak{g}^*)^{\operatorname{ss}}$ a semisimple element in $\mathfrak{g}^*$, 
denote by $Y_{\lambda}:= \mathcal{N}_{\mathfrak{m}}^*\big/M$, where $M=Z_G(\lambda), \mathfrak{m}=\operatorname{Lie}(M)$ as above. 
According to Theorem \ref{thm:cs-decom}, we have 
\begin{equation*}
\mathsf{Shv}^{\operatorname{ch}}\left(\mathfrak{g}\big/G\right) \cong 
\operatorname{FT} \left(\bigoplus_{\gamma=(\lambda, \eta) \in \operatorname{ECD}(\mathfrak{g})/G}
(i_{\lambda})_! \mathsf{OShv}_{\eta}\left(\mathfrak{m}^* \right)\right)
\cong 
\operatorname{FT} \left(\bigoplus_{\lambda \in (\mathfrak{g}^*)^{\operatorname{ss}}\big/G (\mathbf{k})} (i_{\lambda})_! \mathsf{Shv} (Y_{\lambda})
\right).
\end{equation*}
Apply Frobenius trace to Fourier transform, we get an equivalence
\begin{equation}
\operatorname{Tr}\left(\operatorname{Frob}, \operatorname{FT}\right): 
\operatorname{Tr}\left(\operatorname{Frob}, \mathsf{OShv}\left(\mathfrak{g}^*\big/G\right)\right) \stackrel{\cong}{\longrightarrow} 
\operatorname{Tr}\left(\operatorname{Frob}, \mathsf{Shv}^{\operatorname{ch}}\left(\mathfrak{g}\big/G\right)\right) 
\label{eq:tr-trob-ch-os}
\end{equation}
The Fourier transform on the function level is given by 
$$\operatorname{FT}(f)(x):= (-1)^{\operatorname{dim}(\mathfrak{g})} \sum_{\xi \in \mathfrak{g}_0^*\left(\mathbb{F}_q\right)}
f(\xi) \psi \left(\left<\xi, x\right>\right), f \in \operatorname{Funct}\left(\mathfrak{g}^*\big/G(\mathbb{F}_q)\right)$$
The local term maps are compatible with Fourier transform and induce the following commutative diagram: 
\begin{equation}
\begin{tikzcd}
	{\operatorname{Tr} \left(\operatorname{Frob}, \mathsf{OShv}\left(\mathfrak{g}^*\big/G\right) \right)} && {\operatorname{Tr} \left(\operatorname{Frob}, \mathsf{Shv}^{\operatorname{ch}}\left(\mathfrak{g}\big/G\right) \right)} \\
	{\operatorname{Tr} \left(\operatorname{Frob}, \mathsf{Shv}\left(\mathfrak{g}^*\big/G\right) \right)} && {\operatorname{Tr} \left(\operatorname{Frob}, \mathsf{Shv}\left(\mathfrak{g}\big/G\right) \right)} \\
	{\operatorname{Funct} \left(\mathfrak{g}_0^*\big/G_0 (\mathbb{F}_q), \overline{\mathbb{Q}_{\ell}} \right)} && {\operatorname{Funct} \left(\mathfrak{g}_0 \big/G_0 (\mathbb{F}_q), \overline{\mathbb{Q}_{\ell}} \right)}
	\arrow["{\operatorname{Tr} \left(\operatorname{Frob}, \operatorname{FT} \right)}", from=1-1, to=1-3]
	\arrow["{\operatorname{Tr} \left(\operatorname{Frob}, \bigoplus_{\lambda} (i_{\lambda})_! \right)}"', from=1-1, to=2-1]
	\arrow["{\operatorname{Tr} \left(\operatorname{Frob}, \iota \right)}", from=1-3, to=2-3]
	\arrow["{\operatorname{Tr} \left(\operatorname{Frob}, \operatorname{FT} \right)}", from=2-1, to=2-3]
	\arrow["{\operatorname{LT}_{\mathfrak{g}^*}}"', from=2-1, to=3-1]
	\arrow["{\operatorname{LT}_{\mathfrak{g}}}", from=2-3, to=3-3]
	\arrow["{\operatorname{FT}}", from=3-1, to=3-3]
\end{tikzcd}
\label{diag:ch-tr-ft}
\end{equation}
where $\operatorname{Tr}\left(\operatorname{Frob}, \bigoplus_{\lambda} (i_{\lambda})_!\right)$ is the trace of $(i_{\lambda})_!$'s and 
$\operatorname{Tr} \left(\operatorname{Frob}, \iota\right)$ is the trace of inclusion of subcategory $\mathsf{Shv}^{\operatorname{ch}}\left(\mathfrak{g}\big/G\right) \stackrel{\iota}{\hookrightarrow} \mathsf{Shv} \left(\mathfrak{g}\big/G\right)$. \\
We then consider the Frobenius trace of $\bigoplus_{\lambda \in (\mathfrak{g}^*)^{\operatorname{ss}}\big/G (\mathbf{k})} \mathsf{Shv}(Y_{\lambda})$. 
For $\lambda_0 \in (\mathfrak{g}_0^*)^{\operatorname{ss}}$, 
let $M_{\lambda_0}:= Z_{G_0}(\lambda_0), \mathfrak{m}_{\lambda_0}:= \operatorname{Lie}(M_{\lambda_0}), \mathcal{N}_{\mathfrak{m}_{\lambda_0}}^* \subseteq \mathfrak{m}_{\lambda_0}$ 
the nilpotent cone in $\mathfrak{m}_{\lambda_0}$and 
$Y_{\lambda_0}:= \mathcal{N}_{\mathfrak{m}_{\lambda_0}}^*\big/M_{\lambda_0}$.
We denote $\left[(\mathfrak{g}^*)^{\operatorname{ss}}\big/G\right](\mathbf{k})$ by $\mathcal{S}$ the $G$-orbits in the semisimple locus and write $\mathcal{S}^{\operatorname{Frob}}$ to be the Frobenius fixed semisimple orbits, which is a finite set. 
Lang's theorem for connected reductive group $G_0$ ensures that each class in $\mathcal{S}^{\operatorname{Frob}}$ contains an element $\lambda_0 \in (\mathfrak{g}_0^*)^{\operatorname{ss}}(\mathbb{F}_q)$.
We use $\lambda_0$ to index its corresponding class in $\mathcal{S}^{\operatorname{Frob}}$.
We claim that 
\begin{equation}
\operatorname{Tr} \left(\operatorname{Frob}, \bigoplus_{\lambda \in \left[(\mathfrak{g}^*)^{\operatorname{ss}}\big/G\right](\mathbf{k})} \mathsf{Shv}(Y_{\lambda}) \right)
\cong 
\operatorname{Tr} \left(\operatorname{Frob}, \bigoplus_{\lambda_0 \in \mathcal{S}^{\operatorname{Frob}}} \mathsf{Shv} \left(Y_{\lambda_0} \times_{\mathbb{F}_q} \mathbf{k}\right)\right)
\label{eq:frob-orbshv}
\end{equation}
It is shown in \cite[Remark 6.7(b)]{gaitsgory2025Local} that if $\mathcal{X}$ is Verdier-compatible (see \cite[4.10(a)]{gaitsgory2025Local}) and has finitely many isomorphism classes of $\mathbb{F}_q$-points, then 
$\operatorname{LT}_{\mathcal{X}}$ is an isomorphism. 
Note that $Y_{\lambda_0} \times_{\mathbb{F}_q} \mathbf{k}$ is a quotient stack, thus Verdier-compatible by \cite[4.10(b)]{gaitsgory2025Local} and it has finitely many isomorphism classes (namely nilpotent orbits).
Combine with Proposition \ref{prop:lt-strata}, the right hand side of \ref{eq:frob-orbshv} can thus be further reduced to 
$\bigoplus_{\lambda_0 \in \mathcal{S}^{\operatorname{Frob}}} \operatorname{Funct}\left(Y_{\lambda_0}(\mathbb{F}_q), \overline{\mathbb{Q}_{\ell}}\right)$. 
According to Jordan decomposition or Lusztig's stratification, we have an equivalence of groupoids
$\bbigsqcup_{\lambda_0 \in \mathcal{S}^{\operatorname{Frob}}} Y_{\lambda_0}(\mathbb{F}_q) \cong \left[\mathfrak{g}_0^*\big/G_0\right](\mathbb{F}_q)$.
Hence 
\begin{equation*}
	\operatorname{Tr} \left(\operatorname{Frob}, \mathsf{Shv}^{\operatorname{ch}} \left(\mathfrak{g} \big/G\right)\right) 
\cong 
\operatorname{FT} \left(\bigoplus_{\lambda_0 \in \mathcal{S}^{\operatorname{Frob}}} \operatorname{Funct}\left(Y_{\lambda_0}(\mathbb{F}_q), \overline{\mathbb{Q}_{\ell}}\right)\right) 
\cong \operatorname{Funct} \left(\left[\mathfrak{g}_0\big/G_0\right](\mathbb{F}_q), \overline{\mathbb{Q}_{\ell}}\right)
\end{equation*}
as we want. It reduces to show \ref{eq:frob-orbshv}, which can be deduced from the following Lemma
\begin{lma} \label{lma:tr-fix-index}
Assume there is an orthogonal decomposition $\mathsf{C}= \bigoplus_{s \in \mathcal{S}} \mathsf{C}_s$, an endomorphism $\sigma: \mathcal{S} \to \mathcal{S}$ of the index.
Suppose $F: \mathsf{C} \to \mathsf{C}$ is a continuous endomorphism of $\mathsf{C}$ and has a continuous right adjoint. Assume in addition that $F \left(\mathsf{C}_s\right) \subseteq \mathsf{C}_{\sigma(s)}$. 
Then $$\operatorname{Tr} \left(F, \mathsf{C}\right)\cong \operatorname{Tr} \left(F, \bigoplus_{s \in \mathcal{S}^{\sigma}} \mathsf{C}_s \right)$$
\end{lma}
\begin{proof}[Proof of Lemma \ref{lma:tr-fix-index}]
Let $\mathsf{A}:=\mathsf{C}^c$, then the categorical trace of $F$ on $\mathsf{C}$ can be computed as Hochschild homology $HH_{\bullet} \left(\mathsf{A}, \mathsf{M}_{F}\right)$, 
where $\mathsf{M}_F$ is $\mathsf{A}^{\operatorname{op}} \otimes \mathsf{A}$-bimodule, given by $(c_1, c_2) \mapsto \operatorname{Maps}\left(c_1, F(c_2)\right)$. 
We have 
\begin{equation*}
	\operatorname{Tr} \left(F, \mathsf{C}\right) \cong HH_{\bullet} \left(\mathsf{A}, \mathsf{M}_F\right)
=: \int_{\mathsf{A}} \mathsf{M}_F(a,a)
\end{equation*}
Moreover, it is shown in \cite{hoyois2015Higher} that for any pair $(\mathsf{A}, \mathsf{M}) \in \mathsf{Cat}^{\operatorname{Mor}}\left(\mathsf{DGCat}\right)$, there is an equivalence 
\begin{equation}
HH_{\bullet} \left(\mathsf{A}, \mathsf{M}\right) \cong \colim C_{\bullet} \left(\mathcal{K}, \mathsf{M}\right)
\label{eq:hoch-colim}
\end{equation}
where for a set $\mathcal{K}$ of objects in $\mathsf{A}$, the simplicial object $C_{\bullet} \left(\mathcal{K}, \mathsf{M}\right)$ is given by 
\begin{equation*}
	C_n \left(\mathcal{K}, \mathsf{M}\right) = \bigoplus_{a_0,...,a_n \in \mathcal{K}} \operatorname{Maps}_{\mathsf{A}} \left(a_n, a_{n-1}\right) \otimes ... \otimes
\operatorname{Maps}_{\mathsf{A}} \left(a_1, a_0\right) \otimes \mathsf{M}(a_0, a_n)
\end{equation*}
and the colimit in \ref{eq:hoch-colim} runs over sets of objects that meet all equivalence classes in $\mathsf{A}$.
Take $\mathsf{M}$ to be $\mathsf{M}_F$, the last term becomes $\mathsf{M}_F (a_0, a_n) = \operatorname{Maps}(a_0, F(a_n))$.
By the orthogonal decomposition of $\mathsf{C}$, it is enough to choose $a_i \in \mathsf{C}_{s_i}$ for some $s_i \in \mathcal{S}$, 
and we notice that $C_n \left(\mathcal{K}, \mathsf{M}\right) \neq 0$ only if each $a_i$ has the same index $s$ as well as $F(a_n)$.
By assumption $F(\mathsf{C}_s) \subseteq \mathsf{C}_{\sigma(s)}$, then this forces $\sigma(s)=s$.
This shows the corresponding Hochschild homology $\operatorname{Tr}\left(F, \mathsf{C}\right)$ is the same as 
$\operatorname{Tr} \left(F, \bigoplus_{s \in \mathcal{S}^{\sigma}} \mathsf{C}_s \right)$.
\end{proof}
We now take $\mathsf{C}$ to be $\mathsf{OShv}\left(\mathfrak{g}^*\big/G\right)$ with orthogonal decomposition by extended cuspidal data and take $F$ to be $\left(\operatorname{Frob}\right)^*$.
The claim \ref{eq:frob-orbshv} then follows directly from Lemma \ref{lma:tr-fix-index}.
\end{proof}

\clearpage

\section{Analytic stacks} \label{sect:app-b}
\subsection{Derived analytic stacks and analytification functor} \label{sect:app-ana}
In the construction of comultiplication of CoHA, we use the analytification of (derived) stack in the sense of \cite{lurieDerived},
we recall some terminologies and properties there.
Roughly speaking, we would define a derived analytic space to be a pair $X=\left(\mathcal{X}, \mathcal{O}_{X}\right)$ with extra conditions, where $\mathcal{X}$ is an $\infty$-topos and 
$\mathcal{O}_X$ is a $\mathcal{T}_{\operatorname{an}}$-structure for the pregeometry $\mathcal{T}_{\operatorname{an}}$. 
Let us unpack the definitions in the sequel: 
\begin{define}
For an $\infty$-category $\mathcal{G}$, its admissibility structure is \\
(1) A subcategory $\mathcal{G}^{\operatorname{ad}} \subseteq \mathcal{G}$ contains every object of $\mathcal{G}$ and with morphisms said to be admissible that satisfy the following properties: 
\begin{itemize}
\item Pullback of admissible morphism along any morphism is admissible. 
\item For any morphisms $f, g$, if $g$ and $g\circ f$ are admissible, then $f$ is admissible.
\item Any retract of admissible morphism is admissible.
\end{itemize}
(2) A Grothendieck topology on $\mathcal{G}$ that generated by admissible morphisms. \\
A \textit{pregeometry} $\mathcal{T}$ is an $\infty$-category accompany with an admissibility structure and with finite products.
\end{define}
\begin{define}
For a pregeometry $\mathcal{T}$ and an $\infty$-topos $\mathcal{X}$,
a $\mathcal{T}$\textit{-structure on }$\mathcal{X}$ is a finite-product preserving functor $\mathcal{O}: \mathcal{T} \to \mathcal{X}$ such that:\\
(1) For the following left pullback square in $\mathcal{T}$ with admissible $f$
\begin{equation*}
\begin{tikzcd}
	{U'} & U \\
	{X'} & X
	\arrow[from=1-1, to=1-2]
	\arrow[from=1-1, to=2-1]
	\arrow["f", from=1-2, to=2-2]
	\arrow[from=2-1, to=2-2]
\end{tikzcd}
\qquad
\begin{tikzcd}
	{\mathcal{O}(U')} & {\mathcal{O}(U)} \\
	{\mathcal{O}(X')} & {\mathcal{O}(X)}
	\arrow[from=1-1, to=1-2]
	\arrow[from=1-1, to=2-1]
	\arrow["{\mathcal{O}(f)}", from=1-2, to=2-2]
	\arrow[from=2-1, to=2-2]
\end{tikzcd}
\end{equation*}
the induced diagram in right-above is a pullback square in $\mathcal{X}$.\\
(2) For admissible covering $\left\{U_{\alpha} \to X\right\}$, the induced map $\coprod \mathcal{O}(U_{\alpha}) \to \mathcal{O}(X)$ is an effective epimorphism.
\end{define}
For our usage, we consider the following pregeometries $\mathcal{T}_{\operatorname{disc}}, \mathcal{T}_{\teta}, \mathcal{T}_{\operatorname{an}}$. 
The pregeometry $\mathcal{T}_{\operatorname{disc}}$ is defined to be $\operatorname{N}\left(\operatorname{Poly}_{\mathbb{C}}\right)^{\operatorname{op}}$, 
where $\operatorname{Poly}_{\mathbb{C}}$ is the category of polynomials over $\mathbb{C}$ and $\operatorname{N}$ denotes the nerve. 
The admissible morphisms in $\mathcal{T}_{\operatorname{disc}}$ are those isomorphisms and the Grothendieck topology is taken so that $U_{\alpha} \to X$ is a covering if and only if it is non-empty. 
The pregeometry $\mathcal{T}_{\teta}$ has underlying $\infty$-category to be $\operatorname{N}\left(\mathsf{SmSch}_{\mathbb{C}}\right)$,
the category of smooth schemes over $\mathbb{C}$ and 
a morphism is admissible if it is étale. 
The Grothendieck topology is taken to be the étale topology.
Finally $\mathcal{T}_{\operatorname{an}}$ has the underlying $\infty$-category to be (the nerve of) complex manifolds and a morphism is admissible if it is étale (namely locally biholomorphic). 
The Grothendieck topology is also taken to be the étale topology. \\
For any $\mathcal{T}_{\operatorname{an}}$-structured topos $\left(\mathcal{X}, \mathcal{O}_X\right)$, we can associate $\mathcal{O}_X^{\operatorname{alg}}$ sheaf of connective $\mathbb{E}_{\infty}$-algebras, see \cite[Construction 11.7]{lurieDerived}.
In particular, a complex analytic space $X$ can be regarded as a pair $\left(\mathcal{X}, \mathcal{O}_X^{\operatorname{alg}}\right)$, where 
$\mathcal{X} = \mathsf{Sh}\left(X^{\operatorname{top}}\right)$ is the $\infty$-category of sheaves on the underlying topological space $X^{\operatorname{top}}$ and 
$\mathcal{T}_{\operatorname{an}}$-structure on $\mathcal{O}_X^{\operatorname{alg}}$ is a functor that sends $V \in \mathcal{T}_{\operatorname{an}}$ to sheaf $\mathcal{O}_{X}^{\operatorname{alg}}(V) \in \mathcal{X}$ such that 
$\mathcal{O}_{X}^{\operatorname{alg}}(V)(U):= \operatorname{Hom} \left(\mathcal{O}_V, \mathcal{O}_X^{\operatorname{alg}}|_{U}\right)$ for any open $U \subseteq X$ and here $\mathcal{O}_V$ is sheaf of germs of holomorphic functions on $V$. 
\begin{define}
A \textit{derived complex analytic space} is a pair $\left(\mathcal{X}, \mathcal{O}_X\right)$, where $\mathcal{X}$ is an $\infty$-topos and $\mathcal{O}_X$ is a $\mathcal{T}_{\operatorname{an}}$-structure on $\mathcal{X}$ such that there exists an effective epimorphism 
$\prod U_{i} \to \mathbf{1}_{\mathcal{X}}$ with properties: \\
(1) Locally on $U_i$, the $\infty$-topos $\mathcal{X}_{/U_i}$ is the category of sheaves on a topological space $X_i$. \\
(2) Locally on $U_i$, the pair $\left(X_i, \pi_0 \left(\mathcal{O}_X^{\operatorname{alg}}|_{U_i}\right)\right)$ is a complex analytic space. \\
(3) For each $k\geqslant 0$, the sheaf $\pi_k \left(\mathcal{O}_X^{\operatorname{alg}}|_{U_i}\right)$ is a coherent sheaf of $\pi_0 \left(\mathcal{O}_X^{\operatorname{alg}}|_{U_i}\right)$-modules.
\end{define}
By definition we can regard the usual complex analytic spaces as $0$-truncated derived complex analytic spaces, but it is unclear this induces an embedding of categories since the category of derived complex analytic spaces is not defined.
In fact, for any pregeometry $\mathcal{T}$, we can consider $^{R} \mathsf{Top}(\mathcal{T})$ the $\infty$-category of $\mathcal{T}$-structured $\infty$-topoi, then it can be shown that derived complex analytic spaces 
form a subcategory in $^{R} \mathsf{Top}(\mathcal{T})$ and we use $\mathsf{dAn}_{\mathbb{C}}$ to denote the $\infty$-category of derived analytic spaces.
Moreover, we have the following Theorem of Lurie.
\begin{thm} \cite[Theorem 12.8]{lurieDerived}
The above construction sending complex analytic space $X$ to $\left(\mathsf{Sh}\left(X^{\operatorname{top}}\right), \mathcal{O}_X^{\operatorname{alg}}\right)$ gives a fully-faithful embedding $\operatorname{N}\left(\mathsf{An}_{\mathbb{C}}\right) \hooklongrightarrow \mathsf{dAn}_{\mathbb{C}}$.
A derived complex analytic stack $X=(\mathcal{X}, \mathcal{O}_X)$ is in $\mathsf{An}_{\mathbb{C}}$ if and only if $\mathcal{X}$ is $0$-localic and $\mathcal{O}_X$ is $0$-truncated.
\end{thm}
For $X=(\mathcal{X}, \mathcal{O}_X) \in \mathsf{dAn}_{\mathbb{C}}$, we use $t_0(X)$ to denote $\left(\mathcal{X}, \pi_0(\mathcal{O}_X)\right)$. 
We say $X \in \mathsf{dAn}_{\mathbb{C}}$ is \textit{derived affinoid} if $t_0(X)$ is a complex affinoid space, 
we denote by $\mathsf{dAfd}_{\mathbb{C}}$ the category of derived affinoid spaces.
\begin{define}
The $\infty$-category of derived analytic stacks is defined to be $\mathsf{Sh}\left(\mathsf{dAfd}_{\mathbb{C}}, \tau_{\teta}\right)^{\wedge}$
the hypercomplete sheaves on derived affinoid spaces with respect to the étale topology. 
\end{define}
On the contrary, we recall the $\infty$-category of derived (algebraic) stacks is defined to be 
$\mathsf{Sh}\left(\mathsf{dAff}_{\mathbb{C}}, \tau_{\teta}\right)^{\wedge}$, denoted by $\mathsf{dSt}_{\mathbb{C}}$.
There is a subcategory of $\mathsf{dSt}_{\mathbb{C}}$ given by the almost finitely presented condition:
$\mathsf{dSt}_{\mathbb{C}}^{\operatorname{afp}}:= \mathsf{Sh}\left(\mathsf{dAff}_{\mathbb{C}}^{\operatorname{afp}}, \tau_{\teta}\right)^{\wedge}$, 
where $\mathsf{dAff}_{\mathbb{C}}^{\operatorname{afp}}$ is the category of almost finitely presented derived affine schemes, which can be regarded as a subcategory of ${}^R \mathsf{Top}\left(\mathcal{T}_{\teta}\right)$.
We have the following adjunction for categories of structured topoi induced by functor between pregeometries: $(-)^{\operatorname{an}}: \mathcal{T}_{\teta} \to \mathcal{T}_{\operatorname{an}}$: 
\begin{equation*}
\begin{tikzcd}
	{{}^R\mathsf{Top} \left(\mathcal{T}_{\operatorname{an}} \right)} && {{}^R\mathsf{Top} \left(\mathcal{T}_{\teta} \right)}
	\arrow[""{name=0, anchor=center, inner sep=0}, "{(-)^{\operatorname{alg}}}", curve={height=-12pt}, from=1-1, to=1-3]
	\arrow[""{name=1, anchor=center, inner sep=0}, "{(-)^{\operatorname{an}}}", curve={height=-12pt}, from=1-3, to=1-1]
	\arrow["\dashv"{anchor=center, rotate=-90}, draw=none, from=0, to=1]
\end{tikzcd}
\end{equation*}
Then it restricts to the functor $(-)^{\operatorname{an}}: \mathsf{dAff}_{\mathbb{C}}^{\operatorname{afp}} \to \mathsf{dAn}_{\mathbb{C}}$.
The analytification functor $(-)^{\operatorname{an}}: \mathsf{dSt}_{\mathbb{C}} \to \mathsf{dAnSt}_{\mathbb{C}}$ is then induced from right Kan extension 
$\mathsf{dAff}_{\mathbb{C}}^{\operatorname{afp}} \hookrightarrow \mathsf{dAff}_{\mathbb{C}}$ applied to the following functor:
\begin{equation*}
(-)^{\operatorname{an}}: 
\mathsf{dSt}_{\mathbb{C}}^{\operatorname{afp}}=\mathsf{Shv}\left(\mathsf{dAff}_{\mathbb{C}}^{\operatorname{afp}}, \tau_{\teta}\right)^{\wedge}
\longrightarrow \mathsf{dAnSt}_{\mathbb{C}}=\mathsf{Shv}\left(\mathsf{dAfd}_{\mathbb{C}}, \tau_{\teta}\right)^{\wedge} 
\end{equation*}
For our purpose, we need the derived analytic stack of Higgs sheaves, which is expected to be the analytification of the (derived) stack of Higgs sheaves 
$\mathcal{R}\bhi:= \bcoh(X_{\mathsf{Dol}})$. We recall \cite{holstein2025Analytification}:
\begin{eg} \label{eg:dol-shape}
For a geometric derived stack $X$, consider its tangent bundle defined as 
$$TX:= \operatorname{Spec}_{X}\left(\operatorname{Sym}_{\mathcal{O}_X}\left(\mathbb{L}_X\right)\right) \longrightarrow X$$
where $\mathbb{L}_X$ is the cotangent complex of $X$. Along the zero section of the projection $TX \to X$ we take the formal completion and denote by $\widehat{TX}$, 
in other words, $\widehat{TX}:= (X)_{\operatorname{dR}} \times_{(TX)_{\operatorname{dR}}} TX$. 
Also, the projection $TX \to X$ gives a relative group structure on $X$ so that we can construct a simplicial space $T^{\bullet}X: \boldsymbol{\Delta}^{\operatorname{op}} \to \mathsf{dSt}_{\mathbb{C}}$ that sends $n$ to $T^n X= TX \times_X TX \times_X ... \times_X TX$, 
similarly we can construct $\widehat{T^{\bullet} X}: \boldsymbol{\Delta}^{\operatorname{op}} \to \mathsf{dSt}_{\mathbb{C}}$. 
We define the \textit{Dolbeault shape} of $X$ to be $X_{\mathsf{Dol}}:=\left|\widehat{T^{\bullet} X}\right| \in \left(\mathsf{dSt}_{\mathbb{C}}\right)_{/X}$ the geometric realization of $\widehat{T^{\bullet} X}$ 
and the \textit{nilpotent Dolbeault shape} of $X$ to be 
$X_{\mathsf{Dol}}^{\mathsf{nil}}:= \left|T^{\bullet} X\right| \in \left(\mathsf{dSt}_{\mathbb{C}}\right)_{/X}$, 
with canonical map $X_{\mathsf{Dol}} \to X_{\mathsf{Dol}}^{\mathsf{nil}}$. 
\begin{prop}
Assume the cotangent complex of $X$ is dualizable, i.e. there exists a tangent complex $\mathbb{T}_X$ dual to $\mathbb{L}_X$ then we have equivalence of category 
\begin{equation*}
\mathsf{QCoh}\left(X_{\mathsf{Dol}}\right) \cong \mathsf{Mod}_{\operatorname{Sym}_{\mathcal{O}_X} \left(\mathbb{T}_X\right)} \left(\mathsf{QCoh}(X)\right)
\end{equation*}
Also, $\mathsf{Coh}(X_{\mathsf{Dol}})$ (resp. $\mathsf{Coh} (X_{\mathsf{Dol}}^{\mathsf{nil}})$) can be identified with the category of (resp. nilpotent) Higgs sheaves on $X$.
\end{prop}
\noindent On the other hand, we can formalize the same procedure to construct Dolbeault shape of an analytic stack. We have the following fact: For $X$ a locally afp geometric stack, $\left(X_{\mathsf{Dol}}\right)^{\operatorname{an}} \cong \left(X^{\operatorname{an}}\right)_{\mathsf{Dol}}$.
\end{eg}

\begin{eg}
Another example is the stack of perfect modules/coherent sheaves on a derived stack $\mathcal{X}$. 
Recall for $A \in \mathsf{dAff}$, then perfect $A$-modules are compact objects in the category $A\mathchar`-\mathsf{Mod}=: \mathsf{QCoh}\left(\operatorname{Spec}A\right)$, almost perfect $A$-modules are those $M \in A\mathchar`-\mathsf{Mod}$ such that $\pi_i(M)=0$ for $i \ll 0$ and 
that the truncation $\tau^{\leqslant n}(M)$ is compact in $A\mathchar`-\mathsf{mod}^{\leqslant n}$ 
and coherent sheaves are almost perfect $A$-modules of Tor-amplitude $\leqslant 0$.
For $\mathcal{X} \in \mathsf{dSt}$, the corresponding $\infty$-categories are given by 
\begin{equation*}
\begin{aligned}
	\mathsf{QCoh}(\mathcal{X}) = \varprojlim_{\operatorname{Spec}A \to \mathcal{X}} \mathsf{QCoh}\left(\operatorname{Spec}A\right);& \quad
\mathsf{Perf}(\mathcal{X}) = \varprojlim_{\operatorname{Spec}A \to \mathcal{X}} \mathsf{Perf}\left(\operatorname{Spec}A\right); \\
	\mathsf{APerf}(\mathcal{X}) = \varprojlim_{\operatorname{Spec}A \to \mathcal{X}} \mathsf{APerf}\left(\operatorname{Spec}A\right);& \quad
\mathsf{Coh}(\mathcal{X})= \mathsf{APerf}^{\leqslant 0}(X).
\end{aligned}
\end{equation*}
Correspondingly, we define the moduli stacks of perfect modules/coherent sheaves as functors: 
\begin{equation*}
\begin{aligned}
& \mathbf{Perf}(\mathcal{X}): \mathsf{dAff}^{\operatorname{op}} \longrightarrow \mathsf{Spc}; S \mapsto \mathsf{Perf}(\mathcal{X} \times S)^{\simeq} \quad
\mathbf{APerf}(\mathcal{X}): \mathsf{dAff}^{\operatorname{op}} \longrightarrow \mathsf{Spc}; S \mapsto \mathsf{APerf}(\mathcal{X} \times S)^{\simeq} \\
& \mathbf{Perf}(\mathcal{X}): \mathsf{dAff}^{\operatorname{op}} \longrightarrow \mathsf{Spc}; S \mapsto \mathsf{Perf}(\mathcal{X} \times S)^{\simeq} \quad
\mathbf{APerf}(\mathcal{X}): \mathsf{dAff}^{\operatorname{op}} \longrightarrow \mathsf{Spc}; S \mapsto \mathsf{APerf}(\mathcal{X} \times S)^{\simeq} \\
& \mathbf{Coh}(\mathcal{X}): \mathsf{dAff}^{\operatorname{op}} \longrightarrow \mathsf{Spc}; S \mapsto \mathsf{Coh}_S(\mathcal{X} \times S)^{\simeq}=\mathsf{APerf}_S^{\leqslant 0} \left(\mathcal{X} \times S\right)^{\simeq}
\end{aligned}
\end{equation*}
where $\mathsf{APerf}_S^{\leqslant 0}$ means the tor-amplitude $\leqslant 0$ relative to $S$. 
\begin{prop}
Assume $\mathcal{X}$ is a smooth proper scheme over $\mathbb{C}$, let $T^* \mathcal{X}= \operatorname{Spec} \left(\operatorname{Sym} (\mathbb{T}_X)\right)$ be the cotangent space of $\mathcal{X}$, then 
\begin{equation*}
\mathsf{Perf} \left(\mathcal{X}_{\mathsf{Dol}}\right) = \mathsf{Perf}_{\operatorname{prop}} \left(T^* \mathcal{X}\right); \quad 
\mathsf{Perf} \left(\mathcal{X}_{\mathsf{Dol}}^{\mathsf{nil}}\right) = \mathsf{Perf}_{\mathcal{X}} \left(T^* \mathcal{X}\right)
\end{equation*}
where $\mathsf{Perf}_{\operatorname{prop}}(T^* \mathcal{X})$ means perfect complexes on $T^* \mathcal{X}$ with proper support with respect to the projection $T^* \mathcal{X} \to \mathcal{X}$
and $\mathsf{Perf}_{\mathcal{X}} \left(T^* \mathcal{X}\right) \subseteq \mathsf{Perf}_{\operatorname{prop}}(T^* \mathcal{X})$ is subcategory of those supported on the zero section. 
\end{prop}
On the other hand, we have the analytic counterpart of the above construction, by replacing $\mathsf{dAff}$ with $\mathsf{dAfd}_{\mathbb{C}}$.
We denote by $\mathbf{AnPerf}(\mathcal{X})$ and $\mathbf{AnCoh}(\mathcal{X})$ the corresponding stack of analytic perfect modules/coherent sheaves on $\mathcal{X} \in \mathsf{dAnSt}_{\mathbb{C}}$.
\begin{thm}\cite{holstein2025Analytification} \label{thm:an-map-coh}
(1) Assume $\mathcal{X} \in \mathsf{dSt}_{\mathbb{C}}$ is locally almost finitely presented and proper and that $\mathbf{Maps}\left(\mathcal{X}, \mathbf{Perf}_{\mathbb{C}}\right)$ is locally geometric and locally almost finitely presented, then there is an equivalence: 
\begin{equation*}
\left(\mathbf{Maps}\left(\mathcal{X}, \mathbf{Perf}\right)\right)^{\operatorname{an}} \stackrel{\cong}{\longrightarrow} \mathbf{AnMaps} \left(\mathcal{X}^{\operatorname{an}}, \mathbf{AnPerf}_{\mathbb{C}}\right)
\end{equation*}
(2) Assume $X$ is a proper scheme or one of the Simpson shapes of a proper scheme, then there is an equivalence:
\begin{equation*}
\left(\mathbf{Coh}(\mathcal{X})\right)^{\operatorname{an}} \stackrel{\cong}{\longrightarrow} \mathbf{AnCoh}\left(\mathcal{X}^{\operatorname{an}}\right)
\end{equation*}
\end{thm}
\end{eg}
\noindent Combining Theorem \ref{thm:an-map-coh} with Example \ref{eg:dol-shape}, we have the following analytification of derived stack of Higgs sheaves (resp. nilpotent Higgs sheaves) on curve $X$: 
\begin{equation*}
\begin{aligned}
\left(\mathcal{R}\mathbf{Higgs}\right)^{\operatorname{an}} = \left(\mathbf{Coh}\left(X_{\mathsf{Dol}}\right)\right)^{\operatorname{an}}
\cong \mathbf{AnCoh}\left(\left(X_{\mathsf{Dol}}\right)^{\operatorname{an}}\right)
\cong \mathbf{AnCoh}\left((X^{\operatorname{an}})_{\mathsf{Dol}}\right) \\
\left(\mathcal{R}\bgn \right)^{\operatorname{an}} = \left(\mathbf{Coh}\left(X_{\mathsf{Dol}}^{\mathsf{nil}}\right)\right)^{\operatorname{an}}
\cong \mathbf{AnCoh}\left(\left(X_{\mathsf{Dol}}^{\mathsf{nil}}\right)^{\operatorname{an}}\right)
\cong \mathbf{AnCoh}\left((X^{\operatorname{an}})_{\mathsf{Dol}}^{\mathsf{nil}}\right)
\end{aligned}
\end{equation*}

\subsection{The Donaldson-Thomas sheaves}
\subsubsection{shifted symplectic structure} \label{sect:s-symp} 
For a smooth scheme $X$ over $\mathbb{C}$ of characteristic zero, a symplectic structure of $X$ corresponds to a closed $2$-form, namely an element $\omega \in H^2 (X, \Omega_{X/\mathbb{C}}^{2,\operatorname{cl}})$,
which is further non-degenerate.
More precisely, being a non-degenerate $2$-form means the map $\Theta_{\omega}: T_{X/\mathbb{C}} \to \Omega^1_{X/\mathbb{C}}$ is an isomorphism.
In \cite{pantev2013Shifted}, this is generalized to derived stacks.\\
We now need to replace $\Omega_X$ by cotangent complex $\mathbb{L}_X$ and allow degree shifts.  
For derived Artin stack $\mathcal{X}$, let $\omega \in \mathcal{A}^2(\mathcal{X},n)$ be a $2$-form of degree $n$, 
then it corresponds to a map
$\mathcal{O}_{\mathcal{X}} \to \left(\Lambda^2_{\mathcal{O}_{\mathcal{X}}} \mathbb{L}_{\mathcal{X}/\mathbb{C}}\right)[n]$.
Taking the dual, it corresponds to a map
$\Lambda^2_{\mathcal{O}_{\mathcal{X}}} \mathbb{T}_{{\mathcal{X}}/\mathbb{C}} \to \mathcal{O}_{\mathcal{X}} [n]$, which gives 
$\Theta_{\omega}: \mathbb{T}_{\mathcal{X}/\mathbb{C}} \to \mathbb{L}_{\mathcal{X}/\mathbb{C}}[n]$.
The map $\Theta_{\omega}$ could be regarded as the $n$-shifted analogue of the classical one.
\begin{define}
Let $\mathcal{X}$ be a derived Artin stack, for any $n \in \mathbb{Z}$, 
an element $\omega \in \mathcal{A}^2 \left(\mathcal{X},n\right)$ is said to be \textit{non-degenerate} if $\Theta_{\omega}$ is an equivalence in $\mathsf{QCoh}(\mathcal{X})$.
Denote $\mathcal{A}^{2, \operatorname{non-deg}} \left(\mathcal{X},n\right)$ the full subspace of non-degenerate $2$-forms (of degree $n$) in $\mathcal{A}^2 \left(\mathcal{X},n\right)$.
\end{define}

\begin{define}
Let $\mathcal{X}$ be a derived Artin stack, define the space of $n$-shifted symplectic structures on $\mathcal{X}$ to be the fiber product 
\begin{equation*}
\begin{tikzcd}
	{\mathcal{S}\text{ymp}_{\mathbb{C}} \left(\mathcal{X},n\right)} && {\mathcal{A}_{\mathbb{C}}^{2, \operatorname{cl}} \left(\mathcal{X},n\right)} \\
	{\mathcal{A}_{\mathbb{C}}^{2, \operatorname{non-deg}} \left(\mathcal{X},n\right)} && {\mathcal{A}_{\mathbb{C}}^{2} \left(\mathcal{X},n\right)}
	\arrow[from=1-1, to=1-3]
	\arrow[from=1-1, to=2-1]
	\arrow[from=1-3, to=2-3]
	\arrow[from=2-1, to=2-3]
\end{tikzcd}
\end{equation*}
\end{define}
The pair $(\mathcal{X}, \omega_{\mathcal{X}})$, where $\omega_{\mathcal{X}} \in \mathcal{S}\text{ymp}_{\mathbb{C}}(\mathcal{X},n)$ is called an \textit{n-shifted symplectic structure} on $\mathcal{X}$. 
All the above definitions apply to derived complex analytic stacks. 
Notice that if $\mathcal{X}$ is $(-1)$-shifted symplectic, then $\mathcal{X}^{\operatorname{an}}$ is also, since we have $\mathbb{L}_{\mathcal{X}^{\operatorname{an}}} \cong \left(\mathbb{L}_{\mathcal{X}}\right)^{\operatorname{an}}$. 
\subsubsection{d-critical structures} \label{sect:d-crit}
In \cite{joyce2015classical}, Joyce introduced the \textit{derived critical structure} for Artin stacks, both algebraically and analytically. 
Let $X$ be a complex analytic space. Define a sheaf $\mathcal{S}_X$ such that locally for $R \subseteq X$ open subset with a closed embedding $i: R \hookrightarrow V$ into a complex manifold, 
$\mathcal{S}_{X}|_R$ is the kernel $\operatorname{Ker} \left(i^{-1} \left(\mathcal{O}_V\big/\mathcal{I}^2 \right) \xrightarrow{d_{\operatorname{dR}}} i^{-1} \left(\Omega_V \big/\mathcal{I}\cdot \Omega_V\right)\right)$. 
It is shown that there is a direct decomposition $\mathcal{S}_X \cong \mathcal{S}_X^{0} \oplus \mathbb{C}_X$, where
\begin{equation*}
\mathcal{S}_X^0 = \operatorname{Ker} \left(\mathcal{S}_X \xrightarrow{\beta_X} \mathcal{O}_X \to \mathcal{O}_{X^{\operatorname{red}}}\right)
\end{equation*}
where $\beta_X$ is glued from $\mathcal{S}_X|_R \to i^{-1} \left(\mathcal{O}_V\big/\mathcal{I}^2\right) \to i^{-1} \left(\mathcal{O}_V\big/\mathcal{I}\right)$.
\begin{define}
For $X$ a complex analytic space, a \textit{d-critical structure} on $X$ is a section $s \in \Gamma\left(X, \mathcal{S}_X^0\right)$ that locally on $R \subseteq X$, $\exists i: R \hookrightarrow V$ closed embedding and $f: V \to \mathbb{A}^1$ holomorphic function such that 
\begin{equation*}
V \cong \operatorname{Crit}(f); \quad s|_R \equiv [f] (\operatorname{mod} \mathcal{I}^2); \quad f|_{R^{\operatorname{red}}}=0
\end{equation*} 
The tuple $\mathfrak{R}=(R, V, f, i)$ is called a d-critical chart on $X$. 
For a (classical) analytic Artin stack $\mathcal{X}$, the sheaf $\mathcal{S}_{\mathcal{X}}^0$ can be defined using smooth descent and one can define d-critical analytic Artin stacks. 
For an (algebraic) Artin stack $\mathcal{X}$, its d-critical structure is equipped on its analytification $\mathcal{X}^{\operatorname{an}}$.  
\end{define}

For our purpose, we focus on derived stacks with a $(-1)$-shifted symplectic structure, example includes moduli stack of objects of $3$-Calabi-Yau category or $(-1)$-shifted cotangent stacks (of quasi-smooth derived Artin stacks).
We have the following result:
\begin{thm} \cite{ben-bassat2015Darboux}
For $(\mathfrak{X}, \omega_{\mathfrak{X}})$ a $(-1)$-shifted symplectic derived stack, there exists a canonical d-critical structure on the classical truncation $\mathcal{X} = {}^{\mathsf{cl}} \mathfrak{X}$. 
\end{thm}

The above Theorem gives the intuition that for $(-1)$-shifted symplectic $\mathfrak{X}$, one can define the vanishing cycles locally on charts of critical loci. 
To glue them up, we need the orientation data. 
\begin{define}
Let $\mathfrak{X}$ be a $(-1)$-shifted symplectic stack. Write $\widehat{\operatorname{det} \left(\mathbb{L}_{\mathfrak{X}}\right)}:= \operatorname{det} \left(\mathbb{L}_{\mathfrak{X}}|_{({}^{\mathsf{cl}}\mathfrak{X})^{\operatorname{red}}}\right)$. 
Then an orientation data on $\mathfrak{X}$ is a locally $\mathbb{Z}/2\mathbb{Z}$-graded square root of $\widehat{\operatorname{det} \left(\mathbb{L}_{\mathfrak{X}}\right)}$, 
namely a pair $(\mathcal{L}, \mathbf{o})$ where $\mathcal{L}$ is a line bundle on $\mathfrak{X}$ with locally a $\mathbb{Z}/2\mathbb{Z}$-grading and 
$\mathbf{o}: \mathcal{L}^{\otimes 2} \xrightarrow{\cong} \widehat{\operatorname{det} \left(\mathbb{L}_{\mathfrak{X}}\right)}$ is an isomorphism. 
\end{define} 

\begin{rmk}
Locally on critical chart, assume $\mathfrak{X} = \mathbf{Crit} \left(f:V \to \mathbb{C}\right)$ is the derived critical locus, write $\mathcal{X}= \left({}^{\mathsf{cl}} \mathfrak{X}\right)^{\operatorname{red}}$ 
then $\mathbb{L}_{\mathfrak{X}}|_{\mathcal{X}}$ can be computed explicitly as 
\begin{equation*}
\mathbb{L}_{\mathfrak{X}}|_{\mathcal{X}} \cong \left[T_V|_{\mathcal{X}} \xrightarrow{\operatorname{Hess}(f)} \Omega_V^1|_{\mathcal{X}}\right] 
\end{equation*}
Take the determinant line bundle, we get $\widehat{\operatorname{det} \left(\mathbb{L}_{\mathfrak{X}}\right)}$ is isomorphic to $K_V^{\otimes 2}|_{\mathcal{X}}$, where $K_V$ denotes the canonical sheaf. 
In this case, we get a natural orientation $\mathbf{o}_{\mathfrak{X}}: (K_V|_{\mathcal{X}})^{\otimes 2}\xrightarrow{\cong} \widehat{\operatorname{det} \left(\mathbb{L}_{\mathfrak{X}}\right)}$ by taking the square root to be $K_V|_X$ 
and we denote the canonical orientation on critical locus to be $\mathbf{o}^{\operatorname{can}}_{\mathfrak{X}}:= (-1)^{\operatorname{dim}(V)} \mathbf{o}_{\mathfrak{X}}$. 
\end{rmk}

Assume there is an orientation $(\mathcal{L}, \mathbf{o})$ such that on the d-critical chart $\mathfrak{R}=(R,V,f,i)$,
the grading on $\mathcal{L}$ agrees with the parity of $\operatorname{dim}(V)$, 
then one can define a $\mathbb{Z}/2\mathbb{Z}$-local system $Q_{\mathfrak{R}}^{\mathbf{o}}$ parametrizes local isomorphisms $\mathbf{o}|_{\mathfrak{R}} \cong \mathbf{o}^{\operatorname{can}}|_{\mathfrak{R}}$.  
For a given d-critical chart $\mathfrak{R}=(R,V,f,i)$, it can be extended to another chart by setting
$\mathfrak{R}'= \left(R, V \times \mathbb{A}^{2n}, f \boxplus (x_1 y_1 +...+x_n y_n), (i,0)\right)$. 
Then we have $\mathbf{o}^{\operatorname{can}}|_{\mathfrak{R}} \cong \mathbf{o}^{\operatorname{can}}|_{\mathfrak{R}'}$ given by 
$$K_V \xrightarrow{\cong} K_{V \times \mathbb{A}^{2n}}; v \mapsto v \wedge \left(dx_1 \wedge ... dx_n \wedge dy_1 \wedge ... \wedge dy_n \right)$$
Correspondingly, there is an isomorphism $\beta_{\mathfrak{R}, \mathfrak{R}'}: Q_{\mathfrak{R}}^{\mathbf{o}} \cong Q_{\mathfrak{R}'}^{\mathbf{o}}$. 
\begin{thm}\cite[Theorem 6.9]{brav2015Symmetries} \label{thm:dt-exist}
Let $(\mathcal{X},s)$ be a d-critical analytic space (or a d-critical scheme), then for any chosen orientation data $\mathbf{o}$, there exists a perverse sheaf $\bsym{\varphi}_{\mathcal{X}, s, \mathbf{o}} \in \mathsf{Perv}(\mathcal{X})$, 
called \textit{Donaldson-Thomas sheaf} (DT sheaf in short) that locally over chart $\mathfrak{R}$, equipped with fixed isomorphism 
\begin{equation*}
\omega_{\mathfrak{R}}: \bsym{\varphi}_{\mathcal{X}, s, \mathbf{o}}|_R \cong \varphi_{f}|_R \otimes_{\mathbb{Z}/2\mathbb{Z}} Q_{\mathfrak{R}}^{\mathbf{o}}
\end{equation*}
where $\bsym{\varphi}_f:= \varphi_f(\mathbb{C}_V [\operatorname{dim}V])$ is the vanishing cycle (with respect to $f$) applied to constant sheaf. 
Moreover $\bsym{\varphi}_{\mathcal{X}, s, \mathbf{o}}$ satisfies the following compatibilities, given $\mathfrak{R}=(R, V, f, i)$, then: \\
(i) If $\mathfrak{R}'=(R', V', f', i')$ is another d-critical chart with $R \subseteq R'$ open, then the following diagram commutes
\begin{equation*}
\begin{tikzcd}
	{\bsym{\varphi}_{\mathcal{X}, s, \mathbf{o}}|_{R}} &&& {\bsym{\varphi}_{f'}|_R \otimes_{\mathbb{Z}/2\mathbb{Z}} Q_{\mathfrak{R}'}^{\mathbf{o}}} \\
	{\bsym{\varphi}_{\mathcal{X}, s, \mathbf{o}}|_{R}} &&& {\bsym{\varphi}_f|_R \otimes_{\mathbb{Z}/2\mathbb{Z}} Q_{\mathfrak{R}}^{\mathbf{o}}}
	\arrow["{\omega_{\mathfrak{R}'}|_R}", from=1-1, to=1-4]
	\arrow[no head, from=1-1, to=2-1]
	\arrow[shift left, no head, from=1-1, to=2-1]
	\arrow["\cong", from=1-4, to=2-4]
	\arrow["{\omega_{\mathfrak{R}}}", from=2-1, to=2-4]
\end{tikzcd}
\end{equation*}
\\
(ii) Let $\mathfrak{R}'= \left(R, V \times \mathbb{A}^{2n}, f \boxplus (x_1 y_1 +...+x_n y_n), (i,0)\right)$, then the following diagram commutes
\begin{equation*}
\begin{tikzcd}
	{\bsym{\varphi}_{\mathcal{X}, s, \mathbf{o}}|_{R}} &&& {\bsym{\varphi}_f|_R \otimes_{\mathbb{Z}/2\mathbb{Z}} Q_{\mathfrak{R}}^{\mathbf{o}}} \\
	{\bsym{\varphi}_{f \boxplus \sum_{i=1}^n x_iy_i} \otimes_{\mathbb{Z}/2\mathbb{Z}} Q_{\mathfrak{R}'}^{\mathbf{o}}} &&& {\left(\bsym{\varphi}_f \boxtimes \bsym{\varphi}_{\sum_{i=1}^n x_iy_i} \right) \otimes_{\mathbb{Z}/2\mathbb{Z}} Q_{\mathfrak{R}'}^{\mathbf{o}} }
	\arrow["{\omega_{\mathfrak{R}}}", from=1-1, to=1-4]
	\arrow["{\omega_{\mathfrak{R}'}}"', from=1-1, to=2-1]
	\arrow["{\beta_{\mathfrak{R}, \mathfrak{R}'}}", from=1-4, to=2-4]
	\arrow["{\operatorname{TS}}", from=2-1, to=2-4]
\end{tikzcd}
\end{equation*}
where $\operatorname{TS}$ at the bottom is the Thom-Sebastiani for vanishing cycles. 
\end{thm}
Moreover, for $(\mathcal{X}, s, \mathbf{o})$ an oriented d-critical Artin stack, one can use smooth descent to construct a perverse sheaf $\bsym{\varphi}_{\mathcal{X}, s, \mathbf{o}}$. This is based on the following: 
\begin{prop} \cite[Section 4.2]{kinjo2026Cohomological}
Let $h: \mathcal{X}_1 \to \mathcal{X}_2$ be a smooth morphism between d-critical spaces, fix $s_2, \mathbf{o}_2$ d-critical structure and orientation respectively on $\mathcal{X}_2$. Then:\\
(i) For $h(x_1)=x_2$, one can find $\mathfrak{R}^{\mathcal{X}_1} = (R_1, V_1, f_1, i_1)$ and $\mathfrak{R}^{\mathcal{X}_2}= (R_2. V_2, f_2, i_2)$ d-critical charts in $\mathcal{X}_1$ and $\mathcal{X}_2$ contain $x_1$ and $x_2$ respectively such that there exists smooth morphism $H_0: R_1 \to R_2$ and morphism $H: V_1 \to V_2$ making the following diagram commutes:
\begin{equation*}
\begin{tikzcd}
	{R_1} && {V_1} && \\
	{R_2} && {V_2} && {\mathbb{A}^1}
	\arrow["{i_1}", hook, from=1-1, to=1-3]
	\arrow["{H_0}", from=1-1, to=2-1]
	\arrow["H"', from=1-3, to=2-3]
	\arrow["{f_1}", from=1-3, to=2-5]
	\arrow["{i_2}", hook, from=2-1, to=2-3]
	\arrow["{f_2}"{pos=0.4}, from=2-3, to=2-5]
\end{tikzcd}
\end{equation*}
(ii) Let $s_1:=h^* s_2, \mathbf{o}_1:= h^* \mathbf{o}_2$, then there is a natural isomorphism $\Theta_h:h^* \bsym{\varphi}_{\mathcal{X}_2, s_2, \mathbf{o}_2} \cong \bsym{\varphi}_{\mathcal{X}_1, s_1, \mathbf{o}_1}[-\operatorname{dim}h]$ such that for d-critical charts $\mathfrak{R}^{\mathcal{X}_1}$ and $\mathfrak{R}^{\mathcal{X}_2}$ as in (i), the following diagram commutes:
\begin{equation*}
\begin{tikzcd}
	{\bsym{\varphi}_{\mathcal{X}_1, s_1, \mathbf{o}_1}|_{R}} &&& {\bsym{\varphi}_{f_1}|_{R_1} \otimes_{\mathbb{Z}/2\mathbb{Z}} Q_{\mathfrak{R}^{\mathcal{X}_1}}^{\mathbf{o}_1}|_{R_1}} \\
	{h^* \bsym{\varphi}_{\mathcal{X}_2, s_2, \mathbf{o}_2}[\operatorname{dim} h]} &&& {H_0^*(\bsym{\varphi}_{f_2})|_{R_1} \otimes_{\mathbb{Z}/2\mathbb{Z}} H_0^* (Q_{\mathfrak{R}^{\mathcal{X}_2}}^{\mathbf{o}_2}) [\operatorname{dim} h]}
	\arrow["{\omega_{\mathfrak{R}^{\mathcal{X}_1}}}", from=1-1, to=1-4]
	\arrow["{(\Theta_h)^{-1}}"', from=1-1, to=2-1]
	\arrow[from=1-4, to=2-4]
	\arrow["{\omega_{\mathfrak{R}^{\mathcal{X}_2}}}", from=2-1, to=2-4]
\end{tikzcd}
\end{equation*}
\end{prop}
Similar to the Thom-Sebastiani for vanishing cycles, we have the Thom-Sebastiani for DT-sheaves: 
\begin{prop}\cite[Proposition 4.1]{kinjo2026Cohomological}
Let $(\mathcal{X}_1, s_1, \mathbf{o}_1)$ and $(\mathcal{X}_2, s_2, \mathbf{o}_2)$ be two oriented d-critical spaces. Then there is a natural isomorphism over $\mathcal{X}_1 \times \mathcal{X}_2$. 
\begin{equation*}
\operatorname{TS}: \bsym{\varphi}_{\mathcal{X}_1, s_1, \mathbf{o}_1} \boxtimes \bsym{\varphi}_{\mathcal{X}_2, s_2, \mathbf{o}_2} 
\cong \bsym{\varphi}_{\mathcal{X}_1 \times \mathcal{X}_2, s_1 \boxplus s_2, \mathbf{o}_1 \boxtimes \mathbf{o}_2} 
\end{equation*}
\end{prop}
\begin{proof}[Sketch of Proof]
We construct the isomorphism on charts. Let $\mathfrak{R}_i$ be d-critical chart on $\mathcal{X}_i$ for $i=1,2$, 
then there is an isomorphism between canonical orientation $\mathbf{o}_{\mathfrak{R}_1}^{\operatorname{can}} \boxtimes \mathbf{o}_{\mathfrak{R}_2}^{\operatorname{can}} \cong \mathbf{o}_{\mathfrak{R}_1 \times \mathfrak{R}_2}^{\operatorname{can}}$, 
which induces a natural isomorphism on $\mathbb{Z}/2\mathbb{Z}$-local system $\alpha_{\mathfrak{R}_1, \mathfrak{R}_2}: Q_{\mathfrak{R}_1}^{\mathbf{o}_1} \boxtimes Q_{\mathfrak{R}_2}^{\mathbf{o}_2} \cong Q_{\mathfrak{R}_1 \times \mathfrak{R}_2}^{\mathbf{o}_1 \boxtimes \mathbf{o}_2}$. \\
Then the Thom-Sebastiani isomorphism is locally constructed as the following composition 
\begin{equation*}
\begin{aligned}
\bsym{\varphi}_{\mathcal{X}_1, s_1, \mathbf{o}_1}|_{R_1} \boxtimes \bsym{\varphi}_{\mathcal{X}_2, s_2, \mathbf{o}_2}|_{R_2} \xrightarrow{\omega_{\mathfrak{R}_1} \boxtimes \omega_{\mathfrak{R}_2}}
\left(\bsym{\varphi}_{f_1}|_{R_1} \otimes_{\mathbb{Z}/2\mathbb{Z}} Q_{\mathfrak{R}_1}^{\mathbf{o}_1}\right) \boxtimes 
\left(\bsym{\varphi}_{f_2}|_{R_2} \otimes_{\mathbb{Z}/2\mathbb{Z}} Q_{\mathfrak{R}_2}^{\mathbf{o}_2}\right) \\
\xrightarrow{\operatorname{TS}_{f_1, f_2} \otimes (\alpha_{\mathfrak{R}_1, \mathfrak{R}_2})} 
\bsym{\varphi}_{f_1 \boxplus f_2}|_{R_1 \times R_2} \otimes_{\mathbb{Z}/2\mathbb{Z}} Q_{\mathfrak{R}_1 \times \mathfrak{R}_2}^{\mathbf{o}_1 \boxtimes \mathbf{o}_2} 
\xrightarrow{\left(\omega_{\mathfrak{R}_1 \times \mathfrak{R}_2}\right)^{-1}} 
\bsym{\varphi}_{\mathcal{X}_1 \times \mathcal{X}_2, s_1 \boxplus s_2, \mathbf{o}_1 \boxtimes \mathbf{o}_2}|_{R_1 \times R_2}
\end{aligned}
\end{equation*}
We refer to \cite[Theorem 3.25, Proposition 4.1]{kinjo2026Cohomological} for the gluing argument. 
\end{proof}

\clearpage

\nocite{*}
\printbibliography
\end{document}